\documentclass[10pt,a4paper]{amsart}

\usepackage[T1]{fontenc}	
\usepackage{totpages}
\usepackage{graphicx}
\usepackage{amsmath, amsthm, amssymb}
\usepackage{upgreek}
\usepackage{mathrsfs}
\usepackage{pdfsync}
\usepackage[a4paper,top=3.5cm,bottom=3.5cm,left=3cm,right=3cm, bindingoffset=0mm]{geometry}
\usepackage{cite}
\usepackage[usenames,dvipsnames]{xcolor}
\usepackage[inline,shortlabels]{enumitem}
\usepackage[hyphens]{url}									%per gli url in bliografia
\usepackage{verbatim}								%per commentare cose lunghe
\usepackage{dsfont}									%doublestroke \mathds
\usepackage{bbm}
\usepackage{bm}
\usepackage[all]{xy}
\usepackage{soul}
\usepackage[normalem]{ulem}

\usepackage{mathtools}
\usepackage{xparse}
\usepackage{microtype}

\usepackage{subcaption}
\usepackage{graphicx}
\usepackage[font=small]{caption}

\usepackage[pdftex,bookmarks,
						hidelinks,					%nasconde i link: antagonista di colorlinks (s 1 E no 2)
						colorlinks,				%link a colori invece che riquadrati
						breaklinks,%unicode,
						citecolor=OliveGreen,
						linkcolor=Maroon,
						]{hyperref} %hyperref deve stare per ultimo

\usepackage{mathtools}

\RequirePackage{silence}
\allowdisplaybreaks

\usepackage{xparse}

\ExplSyntaxOn
\NewDocumentCommand{\makeabbrev}{mmm}
 {
  \yoruk_makeabbrev:nnn { #1 } { #2 } { #3 }
 }

\cs_new_protected:Npn \yoruk_makeabbrev:nnn #1 #2 #3
 {
  \clist_map_inline:nn { #3 }
   {
    \cs_new_protected:cpn { #2 } { #1 { ##1 } }
   }
 }
 \ExplSyntaxOff

\makeabbrev{\textbf}{tbf#1}{a,b,c,d,e,f,g,h,i,j,k,l,m,n,o,p,q,r,s,t,u,v,w,x,y,z,A,B,C,D,E,F,G,H,I,J,K,L,M,N,O,P,Q,R,S,T,U,V,W,X,Y,Z}

\makeabbrev{\textbf}{bf#1}{a,b,c,d,e,f,g,h,i,j,k,l,m,n,o,p,q,r,s,t,u,v,w,x,y,z,A,B,C,D,E,F,G,H,I,J,K,L,M,N,O,P,Q,R,S,T,U,V,W,X,Y,Z}

\makeabbrev{\textsf}{tsf#1}{a,b,c,d,e,f,g,h,i,j,k,l,m,n,o,p,q,r,s,t,u,v,w,x,y,z,A,B,C,D,E,F,G,H,I,J,K,L,M,N,O,P,Q,R,S,T,U,V,W,X,Y,Z}

\makeabbrev{\mathsf}{mss#1}{a,b,c,d,e,f,g,h,i,j,k,l,m,n,o,p,q,r,s,t,u,v,w,x,y,z,A,B,C,D,E,F,G,H,I,J,K,L,M,N,O,P,Q,R,S,T,U,V,W,X,Y,Z}

\makeabbrev{\mathfrak}{mf#1}{a,b,c,d,e,f,g,h,i,j,k,l,m,n,o,p,q,r,s,t,u,v,w,x,y,z,A,B,C,D,E,F,G,H,I,J,K,L,M,N,O,P,Q,R,S,T,U,V,W,X,Y,Z,
sl,gl
}

\makeabbrev{\mathrm}{mrm#1}{a,b,c,d,e,f,g,h,i,j,k,l,m,n,o,p,q,r,s,t,u,v,w,x,y,z,A,B,C,D,E,F,G,H,I,J,K,L,M,N,O,P,Q,R,S,T,U,V,W,X,Y,Z}

\makeabbrev{\mathbf}{mbf#1}{a,b,c,d,e,f,g,h,i,j,k,l,m,n,o,p,q,r,s,t,u,v,w,x,y,z,A,B,C,D,E,F,G,H,I,J,K,L,M,N,O,P,Q,R,S,T,U,V,W,X,Y,Z}

\makeabbrev{\mathcal}{mc#1}{A,B,C,D,E,F,G,H,I,J,K,L,M,N,O,P,Q,R,S,T,U,V,W,X,Y,Z}

\makeabbrev{\mathbb}{mbb#1}{A,B,C,D,E,F,G,H,I,J,K,L,M,N,O,P,Q,R,S,T,U,V,W,X,Y,Z}

\makeabbrev{\mathscr}{ms#1}{A,B,C,D,E,F,G,H,I,J,K,L,M,N,O,P,Q,R,S,T,U,V,W,X,Y,Z}

\makeabbrev{\mathrm}{#1}{
id,ran,rk,diag,stab,ann,conv,pr,ev,tr,End,Hom,sgn,im,op,can,fin,ext,red,tot,lex,Aut,Inn,unit,hor,ver,new,eucl,old,cone,ind,
rot,usc,lsc,Lip,lip,bSymLip,osc,AC,loc,coz,z,
supp,Opt,Adm,Cpl,Geo,GeoOpt,GeoAdm,GeoCpl,reg,res,ord,
bd,co,Ric,Exp,dExp,dist,seg,Seg,cut,fcut,Cut,SDiff,Iso,Isom,diam,cl,Homeo,Diff,Der,vol,dvol,inj,relint,Graph,sub,rad,
var,law,Var,Poi,pa,iso,fs,inv,pqi,mix,erg,form,
TestF,
ob,cod,inp,
}

\makeabbrev{\mathsf}{#1}{CD,BE,MCP,Ent,wMTW,MTW,Ch,RCD,EVI,Rad,dRad,SL,cSL,dSL,ScL,Irr,SC,wFe,VA,MetMeas,UMeas,CSMet,Met,USp,Meas,Mbl,alg,Alg}

\makeabbrev{\mathsc}{#1}{mmaf,cg,tv,gm,lm}

\renewcommand{\gm}{{{\mathsc{g}}}}
\renewcommand{\lm}{{{\mathsc{l}}}}

\newcommand{\Gam}[1]{\mssG_{#1}}
\newcommand{\GP}[1]{\mcG_{#1}}
\newcommand{\LP}[1]{\mcL_{#1}}
\newcommand{\DF}[1]{\mcD_{#1}}
\newcommand{\PD}[1]{\Pi_{#1}}

\newcommand{\boldGamma}{\boldsymbol\Gamma}
\newcommand{\boldDelta}{\boldsymbol\Delta}

\newcommand{\boldLambda}{\boldsymbol\Lambda}

\newcommand{\boldXi}{\boldsymbol\Xi}

\newcommand{\mssBeta}{\mathsf{B}}
\newcommand{\bmssBeta}{\boldsymbol{\mathsf{B}}}

\newcommand{\sotimes}{\otimes}

\newcommand{\scup}{\cup}

\newcommand{\Leb}{\msL}

\renewcommand{\div}{\mathrm{div}}

\newcommand{\T}{\tau} %TOPOLOGY
\newcommand{\Bo}[1]{\msB_{#1}} %BOREL SIGMA-ALGEBRA

\newcommand{\PTSD}{\mathrm{PredTM}}

\newcommand{\Mbppaiso}{\msM^{\mathrm{pa}}_\mathrm{iso}}

\newcommand{\defeq}{\eqqcolon}

\newcommand{\mathsc}[1]{\text{\textsc{#1}}}
\newcommand{\emparg}{{\,\cdot\,}}

\newcommand{\forallae}[1]{{\textrm{\,for ${#1}$-a.e.~}}}
\newcommand{\as}[1]{\quad #1\text{-a.e.}}

\newcommand{\dom}[1]{D(#1)}

\DeclareMathOperator{\eqdef}{\coloneqq}

\newcommand{\hCylP}[2]{\widehat{\mcA}^{#1}_{#2}}
\newcommand{\Cyl}[2]{\mcA^{#1}_{#2}}

\newcommand{\tym}[1]{{\scriptscriptstyle\times #1}}

\newcommand{\asym}[1]{{\scriptscriptstyle[#1]}}

\newcommand{\boldnabla}{\boldsymbol\nabla}

\newcommand{\longrar}{\longrightarrow}

\newcommand{\nlim}{\lim_{n}}								%omesso \rightarrow\infty

\newcommand{\diff}{\mathop{}\!\mathrm{d}}						%Differenziale esatto
		
\newcommand{\ttabs}[1]{\lvert#1\rvert}	
\newcommand{\tabs}[1]{\big\lvert#1\big\rvert}	
\newcommand{\abs}[1]{\left\lvert#1\right\rvert}						%Modulo
\newcommand{\tnorm}[1]{\big\lVert#1\big\rVert}					%Norma
\newcommand{\norm}[1]{\left\lVert#1\right\rVert}					%Norma
\newcommand{\trinorm}[1]{\ttabs{\!\ttabs{\!\ttabs{#1}\!}\!}}				%Norma
\newcommand{\ttnorm}[1]{\lVert#1\rVert}					%Norma
\newcommand{\set}[1]{\left\{#1\right\}}							%Insieme, graffe
\newcommand{\tset}[1]{\big\{#1\big\}}							%Insieme, graffe
\newcommand{\ttset}[1]{\{#1\}}									%Insieme, graffe
\newcommand{\paren}[1]{\left(#1\right)}							%Tonde
\newcommand{\tparen}[1]{\big({#1}\big)}
\newcommand{\ttparen}[1]{({#1})}
\newcommand{\braket}[1]{\left[#1\right]}							%Quadre
\newcommand{\tbraket}[1]{\big[#1\big]}
\newcommand{\ttbraket}[1]{[#1]}
\newcommand{\sharpb}[1]{\left\langle#1\right\rangle}							%Sharp bracket
\newcommand{\tsharpb}[1]{\big\langle#1\big\rangle}

\newcommand{\reptwo}[1]{\tilde{#1}}							%Rappresentante
\newcommand{\ttscalar}[2]{\langle #1 \, |\, #2\rangle}	
\newcommand{\tscalar}[2]{\big\langle #1 \, \big |\, #2\big\rangle}			%Prodotto scalare
\newcommand{\scalar}[2]{\left\langle #1 \,\middle |\, #2\right\rangle}		%Prodotto scalare	
\newcommand{\seq}[1]{\paren{#1}}								%Successione
\newcommand{\tseq}[1]{{\big(#1\big)}}
\newcommand{\ttseq}[1]{(#1)}
\newcommand{\Cb}{\mcC_b}									%funzioni continue e limitate 
\newcommand{\Cc}{\mcC_c}									%funzioni continue e limitate 
\newcommand{\Cinfty}{\mcC^\infty}
\newcommand{\Bb}{\mcB_b}									%Bdd Borel
\newcommand{\Bpo}{\mcB_{\mrmo}}

\newcommand{\EM}{\mathrm{em}}

\newcommand{\pfwd}{\sharp}
\DeclareMathOperator*{\esssup}{esssup}

\DeclareMathOperator{\car}{\mathbf 1}

\DeclareMathOperator{\emp}{\varnothing}
\newcommand{\N}{{\mathbb N}}
\newcommand{\R}{{\mathbb R}}
\DeclareMathOperator{\Q}{{\mathbb Q}}
\newcommand{\restr}[1]{\big\lvert_{#1}}

\newcommand{\comma}{\,\mathrm{,}\;\,}
\newcommand{\semicolon}{\,\mathrm{;}\;\,}
\newcommand{\fstop}{\,\mathrm{.}}

\DeclareMathOperator{\zero}{{\mathbf 0}}

\newcommand{\Defi}{\mfd}

\newcommand{\trid}{\star}

\newcommand{\gradW}{\boldnabla^{\hor}}
\newcommand{\gradH}{\boldnabla^{\ver}}
\newcommand{\HK}{{\mathsf H\!\!\mathsf K}}

\usepackage{scrextend}						%KOMA: confligge quindi deve stare qui

\let\temp\phi
\let\phi\varphi
\let\varphi\temp

\let\temp\epsilon
\let\epsilon\varepsilon
\let\varepsilon\temp
\newcommand{\eps}{\epsilon}

\numberwithin{equation}{section}
\theoremstyle{plain}
\newtheorem{theorem}{Theorem}[section]
\newtheorem*{theorem*}{Theorem}

\newtheorem{proposition}[theorem]{Proposition}%[section]
\newtheorem{lemma}[theorem]{Lemma}%[section]
\newtheorem{corollary}[theorem]{Corollary}%[section]

\theoremstyle{definition}
\newtheorem{definition}[theorem]{Definition}%[section]
\newtheorem*{defs*}{Definition}%[section]
\theoremstyle{remark}
\newtheorem{remark}[theorem]{Remark}%[section]
\newtheorem{assumption}[theorem]{Assumption}%[section]
\newtheorem*{ass*}{Assumption}%[section]
\renewcommand{\paragraph}[1]{\medskip\emph{#1}.\quad}
\newcommand{\nparagraph}[1]{\medskip\emph{#1}\quad}

\newcommand{\bmssP}{\boldsymbol\mssP}

\usepackage{tikz-cd}

\begin{document}

\title[Essential self-adjointness for Vershik and Gamma diffusions]{Essential self-adjointness for the generators\\of the Vershik and Gamma diffusions}

\author[L.~Dello Schiavo]{Lorenzo Dello Schiavo}
\address{Dipartimento di Matematica -- Universit\`a degli Studi di Roma ``Tor Vergata''
\\
Via della Ricerca Scientifica 1\\
00133 Roma\\
Italy
}
\email{delloschiavo@mat.uniroma2.it} 

\author[G.~E. Sodini]{Giacomo Enrico Sodini}
\address{Institute of Analysis and Scientific Computing -- TU Wien
\\
Wiedner Hauptstra\ss e 8-10\\
1040 Wien\\
Austria}
\email{giacomo.sodini@tuwien.ac.at}

\begin{abstract}
Let~$M$ be a closed Riemannian manifold of dimension~$d\geq 2$, and let~$\mathscr{M}$ be the space of all finite non-negative Borel measures on~$M$, endowed with the Hellinger--Kantorovich geometry.
We study the canonical diffusions on~$\mathscr{M}$ that are reversible with respect to the multiplicative infinite-dimensional Lebesgue measure and to the Gamma measure, which we call the Vershik and the Gamma diffusions.
Our main result is that the generators of both diffusions are essentially self-adjoint on explicit spaces of exponential cylinder functions.
As applications, the Vershik and the Gamma diffusions are, up to equivalence, the unique special standard processes that have the respective reference measure as a sub-invariant measure and solve the associated martingale problems. Moreover, we prove that the corresponding stochastic partial differential equation, a Dean–Kawasaki–Dawson–Watanabe-type equation, is well-posed.
\end{abstract}


\maketitle

\setcounter{tocdepth}{3}
\enlargethispage{\baselineskip}
\tableofcontents

\section{Introduction}\label{s:Intro}

Let~$(M,g)$ be a smooth, connected, oriented, closed (i.e.\ compact and without boundary) Riemannian manifold of dimension~$d\geq 2$, with Riemannian distance~$\mssd_g$ and normalized volume measure~$\nu\eqdef\vol_g/\vol_g(M)$.
We denote by~$\msM$ the cone of all non-negative finite Borel measures on~$M$, endowed with the \emph{Hellinger--Kantorovich distance}~$\HK_{\mssd_g}$ induced by~$\mssd_g$, see e.g.~\cite{LieMieSav17,ChiPeySchVia16,KonMonVor16}.
A general relaxation approach to unbalanced optimal transport problems, encompassing the one defining~$\HK_{\mssd_g}$, is developed in~\cite{SavSod24}, see also~\cite{SavSod22}.

This is the second work in a series devoted to the study of the \emph{canonical diffusion} on~$\msM$, that is, the Brownian motion of the Hellinger--Kantorovich geometry of~$\msM$.
In the first work of the series~\cite{LzDSSod25}, we have shown that two natural constructions of this diffusion coincide: the \emph{geometric} one, via the canonical Dirichlet form induced on~$\msM$ by the action of diffeomorphisms and multipliers of~$M$; and the \emph{metric measure} one, via the Cheeger energy induced by~$\HK_{\mssd_g}$. 
This identification relies on the density in energy of cylinder functions in the Sobolev space induced by~$\HK_{\mssd_g}$, obtained by extending to the Hellinger--Kantorovich setting the approach developed for Wasserstein Sobolev spaces in~\cite{ForSavSod23,Sod23}.
In both cases, the reference measure is the multiplicative infinite-dimensional Lebesgue measure~$\LP{\theta,\nu}$.
We call the corresponding Markov process the \emph{Vershik diffusion}.

The main result of the present work is the \emph{essential self-adjointness}, on explicit classes of test functions, of the generator of the Vershik diffusion and of the generator of its counterpart relative to the \emph{Gamma measure}~$\GP{\theta,\nu}$, which we call the \emph{Gamma diffusion}; see Theorem~\ref{t:IntroESA} below.
Its proof reduces an infinite-dimensional problem to the analysis of the heat semigroup of a weighted Laplace--Beltrami operator on a singular manifold of dimension~$d+1$, namely the Riemannian cone over~$M$, which governs the evolution of a single atom (\S\ref{ss:IntroStrategy}).
Essential self-adjointness is the key analytic ingredient for the \emph{uniqueness} of solutions to the martingale problems associated with these two diffusions, which we discuss in~\S\ref{ss:IntroMP}.

In turn, the ultimate goal of the series is to identify the unique solution of a stochastic partial differential equation (\textsc{spde}) combining the \emph{Dean--Kawasaki} and the \emph{Dawson--Watanabe} space-time white noise (see~\eqref{eq:IntroDKDW} in~\S\ref{ss:IntroDKDW}) with the empirical measure of an infinite system of diffusing particles carrying \emph{diffusing} masses;~\S\ref{ss:IntroOutlook}. The \emph{well-posedness} of this \textsc{spde} is established in the present work.

We proceed to explain our results and their motivations in greater detail.

\subsection{The canonical diffusion on~\texorpdfstring{$\msM$}{M}}\label{ss:IntroSetting}
Let us briefly recall the setting of~\cite{LzDSSod25}, referring to~\S\ref{s:pre} below for precise definitions.

\paragraph{Hellinger--Kantorovich geometry}
The space~$\msM$ carries natural actions of two infinite-dimensional Lie groups: the group of diffeomorphisms of~$M$, acting on measures by push-forward, and the group of multipliers, i.e.\ of positive smooth functions on~$M$, acting on measures by multiplication.
The former moves mass along~$M$;
the latter changes
the amount of mass in place, without moving it.
Accordingly, differentiating a function~$u\colon\msM\to\R$ along the curves~$t\mapsto(\psi^w_t)_\pfwd\mu$ induced by the flows~$\psi^w_\bullet$ of smooth vector fields~$w$ on~$M$, resp.\ along the curves~$t\mapsto e^{ta}\mu$ for smooth functions~$a$ on~$M$, defines the \emph{horizontal gradient}~$(\gradW u)_\mu$, resp.\ the \emph{vertical gradient}~$(\gradH u)_\mu$, of~$u$ at~$\mu\in\msM$, with values in the \emph{horizontal}, resp.\ \emph{vertical}, \emph{tangent space}
\[
T^\hor_\mu\eqdef L^2(M\to TM, \mu)\comma \qquad \text{resp.} \qquad T^\ver_\mu\eqdef L^2(M,\mu)\fstop
\]
The \emph{total gradient}~$(\boldnabla u)_\mu\eqdef\tparen{(\gradW u)_\mu,(\gradH u)_\mu}$ of~$u$ at~$\mu$ takes values in the \emph{tangent space}
\[
T_\mu\eqdef T^\hor_\mu\oplus T^\ver_\mu\comma
\]
endowed with the scalar product
\begin{equation}\label{eq:IntroTangent}
\tscalar{(U^\hor,U^\ver)}{(V^\hor,V^\ver)}_{T_\mu}\eqdef \int_M g(U^\hor,V^\hor)\diff\mu + 4\int_M U^\ver\, V^\ver\diff\mu \fstop
\end{equation}
The horizontal part of~\eqref{eq:IntroTangent} induces the \emph{$L^2$-Kantorovich--Rubinstein geometry} of optimal transportation, while its vertical part induces the \emph{Hellinger} (also: \emph{Fisher--Rao}) \emph{geometry}.
Together, they induce the \emph{Hellinger--Kantorovich geometry of~$\msM$}. (The factor~$4$ arises as a consequence of the normalization of~$\HK_{\mssd_g}$.)
At the level of distances, the fact that the Hellinger--Kantorovich geometry is derived from the $L^2$-Kantorovich--Rubinstein and the Hellinger geometries is reflected in the identification of~$\HK_{\mssd_g}$ with the metric infimal convolution of the corresponding distances, as suggested in~\cite[Rmk.~8.19]{LieMieSav17} and proved in~\cite{DePSodTam25}.

\paragraph{Reference measures}
For each~$\theta>0$, we denote by~$\LP{\theta,\nu}$ the \emph{multiplicative infinite-dimensional Lebesgue measure} on~$\msM$ with shape parameter~$\theta$ and intensity measure~$\nu$, introduced by N.V.~Tsilevich, A.M.~Vershik, and M.~Yor in~\cite{TsiVerYor01}, see also~\cite{Ver07,Ver08b}.
It is a $\sigma$-finite measure on~$\msM$, concentrated on purely atomic measures, projectively invariant under the action of multipliers, and invariant under the action of $\nu$-preserving diffeomorphisms.
In fact, we have shown in~\cite{LzDSSod25} that the measures~$\LP{\theta,\nu}$, $\theta>0$, are, up to a multiplicative constant, the unique natural measures for the Hellinger--Kantorovich geometry of~$\msM$ in terms of these invariance properties.
Their normalized counterparts are the \emph{Gamma measures}
\[
\diff\GP{\theta,\nu}(\mu)\eqdef e^{-\mu M}\diff\LP{\theta,\nu}(\mu)\comma
\]
the laws of the Gamma random measure with shape parameter~$\theta$ and intensity measure~$\nu$.
A $\GP{\theta,\nu}$-distributed random measure~$\mu$ is almost surely purely atomic, and its atoms, regarded as the points~$(\mu_x,x)$, with~$\mu_x\eqdef\mu\set{x}>0$, of the space~$\widehat M\eqdef\R^+\times M$, form a Poisson point process on~$\widehat M$ with intensity measure
\begin{equation}\label{eq:IntroLevy}
\diff\hat\nu^\gm(s,x)\eqdef\theta\, s^{-1}e^{-s}\diff s\diff\nu(x)\fstop
\end{equation}

\paragraph{Dirichlet forms and diffusions}
For~$\mcQ$ either~$\LP{\theta,\nu}$ or~$\GP{\theta,\nu}$, the \emph{canonical form}
\begin{equation}\label{eq:IntroForm}
\mcE_\mcQ(u,v)\eqdef \int_\msM \tscalar{(\boldnabla u)_\mu}{(\boldnabla v)_\mu}_{T_\mu}\diff\mcQ(\mu)
\end{equation}
is closable on a suitable class of cylinder functions.
We denote by~$\tparen{\mcE^\lm,\dom{\mcE^\lm}}$, resp.~$\tparen{\mcE^\gm,\dom{\mcE^\gm}}$, its closure on~$L^2(\LP{\theta,\nu})$, resp.~$L^2(\GP{\theta,\nu})$, and by~$\tparen{\mcL^\lm,\dom{\mcL^\lm}}$, resp.~$\tparen{\mcL^\gm,\dom{\mcL^\gm}}$, its generator.

In~\cite{LzDSSod25} we have shown that~$\tparen{\mcE^\lm,\dom{\mcE^\lm}}$ is a quasi-regular conservative strongly local Dirichlet form, recurrent if~$\theta\in(0,1]$ and transient if~$\theta\in(1,\infty)$.
In~\S\ref{s:pre} below we complement these results by showing that~$\tparen{\mcE^\lm,\dom{\mcE^\lm}}$, as well as its horizontal and vertical parts, is regular with respect to the narrow topology (Theorem~\ref{t:Main}), and that analogous statements hold for~$\tparen{\mcE^\gm,\dom{\mcE^\gm}}$, which is recurrent for every~$\theta>0$ (Corollary~\ref{cor:closgamma}).
In particular,~$\tparen{\mcE^\lm,\dom{\mcE^\lm}}$ is properly associated with an $\LP{\theta,\nu}$-symmetric Hunt diffusion on~$\msM$, the \emph{Vershik diffusion}, i.e.\ the $\LP{\theta,\nu}$-reversible Brownian motion of the Hellinger--Kantorovich geometry of~$\msM$.
We call the $\GP{\theta,\nu}$-reversible diffusion properly associated with~$\tparen{\mcE^\gm,\dom{\mcE^\gm}}$ the \emph{Gamma diffusion}.

Heuristically, either diffusion acts on each atom~$\mu_x\delta_x$ of~$\mu$ in two independent ways.
Horizontally, the location~$x$ of the atom diffuses on~$M$ with speed inversely proportional to its mass~$\mu_x$, as in the massive particle systems considered by the first named author in~\cite{LzDS25}.
Vertically, the mass~$\mu_x$ of the atom performs a one-dimensional diffusion of branching type.
Contrary to the setting of~\cite{LzDS25}, the masses of the atoms thus evolve in time, which makes the analysis considerably more involved.

\subsection[Main result]{Main result}\label{ss:IntroESA}
While the closability of the forms~$\mcE^\lm$ and~$\mcE^\gm$, their \mbox{(quasi-)}regular\-ity, and thus the \emph{existence} of the associated diffusions follow from by now standard arguments, the \emph{identification} of these diffusions ---e.g., as the unique solutions to some \textsc{spde}, or as the empirical measures of some particle system--- requires a much finer understanding of their generators.
A first, fundamental step in this direction is to show that each generator is uniquely determined by its action on an explicit class of test functions, i.e.\ that it is \emph{essentially self-adjoint} on such a class.

\paragraph{One atom on a cone}
Since an atom~$s\delta_x$ is identified by its mass~$s>0$ and its location~$x\in M$, the space~$\widehat M=\R^+\times M$ is the natural state space for the evolution of a single atom.
We endow it with the Riemannian metric
\begin{equation}\label{eq:IntroCone}
\hat g\eqdef\frac{\diff s^2}{4s}+s\,g \comma
\end{equation}
which is the metric induced by~\eqref{eq:IntroTangent} on the atoms of a measure.
Indeed, given a function~$u$ on~$\msM$ and a measure~$\mu$ with~$\mu_x=0$, set~$\hat u_\mu(s,x)\eqdef u(\mu+s\delta_x)$.
Then, the contribution of the atom~$s\delta_x$ to the squared norm of~$(\boldnabla u)_{\mu+s\delta_x}$ in~\eqref{eq:IntroTangent} is precisely
\[
\tabs{\nabla^{\hat g}\hat u_\mu}^2_{\hat g}(s,x)=4s\tabs{\partial_s\hat u_\mu(s,x)}^2+s^{-1}\tabs{\nabla\hat u_\mu(s,x)}^2_g\comma
\]
where~$\nabla^{\hat g}$ denotes the gradient of~$(\widehat M,\hat g)$.
In the coordinate~$r\eqdef\sqrt{s}$ one has~$\hat g=\diff r^2+r^2g$, so that~$(\widehat M,\hat g)$ is the Riemannian \emph{cone} over~$(M,g)$: an incomplete Riemannian manifold, whose metric completion is obtained by adding the tip~$\mrmo$, a conical singularity corresponding to the vanishing of the atom. 
We endow~$(\widehat M,\hat g)$ with the measure~$\hat\nu^\gm$ in~\eqref{eq:IntroLevy}, resp.\ with the measure~$\hat\nu^\lm\eqdef\theta\,s^{-1}\diff s\otimes\nu$, and we denote by~$\hat\Delta^\gm$, resp.~$\hat\Delta^\lm$, the corresponding weighted Laplace--Beltrami operator.
Explicitly,
\begin{equation}\label{eq:IntroConeLaplacian}
\hat\Delta^\gm = 4s(\partial_s^2-\partial_s)+s^{-1}\Delta \qquad \text{and} \qquad \hat\Delta^\lm = 4s\,\partial_s^2+s^{-1}\Delta \comma
\end{equation}
where~$\Delta$ is the Laplace--Beltrami operator of~$(M,g)$.
The angular part~$s^{-1}\Delta$ of both operators arises from the horizontal part of the canonical form, while their radial part arises from its vertical part.
Thanks to the factor~$4$ in~\eqref{eq:IntroTangent}, the two parts precisely assemble into the weighted Laplace--Beltrami operator of the \emph{single} Riemannian metric~\eqref{eq:IntroCone}.
Both weights are singular at the tip: $\hat\nu^\gm$ and~$\hat\nu^\lm$ are infinite in every neighborhood of~$\mrmo$, and~$\hat\nu^\lm$ is infinite also at infinity.

\paragraph{Exponential cylinder functions}
For a measure~$\mu\in\msM$, we write~$x\in\mu$ to indicate that~$x$ is an atom of~$\mu$, i.e.\ that~$\mu_x>0$.
To a function~$\hat\varrho\colon\widehat M\to[0,1)$, which we call a \emph{profile}, we associate the \emph{exponential cylinder function}
\begin{equation}\label{eq:IntroExpCyl}
u^{\hat\varrho}(\mu)\eqdef\prod_{x\in\mu}\tparen{1-\hat\varrho(\mu_x,x)}\comma \qquad \mu\in\msM^\pa\comma
\end{equation}
where~$\msM^\pa$ is the space of non-zero purely atomic measures on~$M$, of full measure for both~$\LP{\theta,\nu}$ and~$\GP{\theta,\nu}$.
Equivalently,
\[
u^{\hat\varrho}=\exp\tbraket{-\tparen{\hat\varphi_{\hat\varrho}}^\trid}\comma \qquad \hat\varphi_{\hat\varrho}(s,x)\eqdef -\frac{\log\tparen{1-\hat\varrho(s,x)}}{s}\comma
\]
where~$\hat f^\trid(\mu)\eqdef\int_M \hat f(\mu_x,x)\diff\mu(x)$ for every function~$\hat f$ on~$\widehat M$. 
In the Poisson representation of~$\GP{\theta,\nu}$, the functions~$u^{\hat\varrho}$ are multiplicative stochastic functionals of the point process of the atoms.

We denote by~$\mcU^\gm$ the linear span of the functions~$u^{\hat\varrho}$ with profiles~$\hat\varrho$ in the class~$\widehat\msR^\gm$ of smooth profiles satisfying, for some constant~$C>0$,
\begin{equation}\label{eq:RGammaIntro}
\sup_{\widehat M}\hat\varrho<1\comma \qquad 0\leq \hat\varrho(s,x)\leq C s \comma \qquad \tabs{\hat\Delta^\gm\hat\varrho(s,x)}\leq C s\comma \qquad (s,x)\in\widehat M\comma
\end{equation}
together with a Dirichlet condition at the tip, see~\eqref{eq:HatR}.
Analogously, we denote by~$\mcU^\lm$ the linear span of the functions
\[
v^{\hat\rho}(\mu)\eqdef \prod_{x\in\mu}\hat\rho(\mu_x,x)\comma \qquad \mu\in\msM^\pa\comma
\]
with profiles~$\hat\rho$ (here the profile enters directly, and plays the role of~$1-\hat\varrho$) in the class~$\widehat\msR^\lm$ of smooth profiles satisfying~$e^{-Cs}\leq \hat\rho(s,x)\leq e^{-cs}$ for some constants~$0<c\leq C$, together with further conditions on~$\hat\Delta^\lm\hat\rho$ and at the tip, see~\eqref{eq:HatPLeb}.
We write~$\widehat\msR^\lm_{c,C}$ for the class of such profiles with given constants~$c$ and~$C$.
The conditions at the tip encode a boundary condition: profiles in~$\widehat\msR^\gm$ vanish at~$\mrmo$, while profiles in~$\widehat\msR^\lm$ tend to~$1$ at~$\mrmo$.
Our main result is the following.

\begin{theorem}[Thms.~\ref{t:ESAGamma} and~\ref{t:ESALebesgue}]\label{t:IntroESA}
For every~$\theta>0$,
\begin{enumerate}[$(i)$]
\item\label{i:t:IntroESA:1} the generator~$\mcL^\gm$ of the Gamma diffusion is essentially $L^2(\GP{\theta,\nu})$-self-adjoint on~$\mcU^\gm\subset\dom{\mcL^\gm}$;
\item\label{i:t:IntroESA:2} the generator~$\mcL^\lm$ of the Vershik diffusion is essentially $L^2(\LP{\theta,\nu})$-self-adjoint on~$\mcU^\lm\subset\dom{\mcL^\lm}$.
\end{enumerate}
\end{theorem}

\subsection[Strategy of the proof: the heat flow on a cone]{Strategy of the proof: the heat flow on a cone}\label{ss:IntroStrategy}
Our proof of Theorem~\ref{t:IntroESA} relies on reducing the problem to the analysis of a single atom on the cone~$\widehat M$.
Indeed, the generators~$\mcL^\gm$ and~$\mcL^\lm$ act on exponential cylinder functions through the weighted Laplacians~\eqref{eq:IntroConeLaplacian} and a boundary term at the tip.
For instance, for every~$\hat\varrho\in\widehat\msR^\gm$ we show that~$u^{\hat\varrho}\in\dom{\mcL^\gm}$ and
\begin{equation}\label{eq:IntroGenerator}
\mcL^\gm u^{\hat\varrho}(\mu)= -u^{\hat\varrho}(\mu)\braket{\sum_{x\in\mu}\frac{\hat\Delta^\gm\hat\varrho(\mu_x,x)}{1-\hat\varrho(\mu_x,x)}+\mssF(\hat\varrho)} \comma \qquad \mu\in\msM^\pa\comma
\end{equation}
where
\[
\mssF(\hat\varrho)\eqdef 4\theta\lim_{s\downarrow 0}\int_M\partial_s\hat\varrho(s,x)\diff\nu(x)
\]
is the \emph{flux} of~$\hat\varrho$ through the tip~$\mrmo$ of the cone.
Furthermore, denoting by~$\mcT^\gm_\bullet$ the semigroup generated by~$\mcL^\gm$, and by~$\hat P^{\gm,0}_\bullet$ the heat semigroup of~$\hat\Delta^\gm$ with Dirichlet boundary conditions at~$\mrmo$, we show that
\begin{equation}\label{eq:IntroSemigroup}
\mcT^\gm_t u^{\hat\varrho} = \exp\braket{-\int_0^t\mssF\tparen{\hat P^{\gm,0}_r\hat\varrho}\diff r}\, u^{\hat P^{\gm,0}_t\hat\varrho}\comma \qquad t\geq 0\fstop
\end{equation}
Analogous formulas hold in the Lebesgue case.
As a consequence,~$\mcU^\gm$ is invariant under~$\mcT^\gm_\bullet$ as soon as~$\widehat\msR^\gm$ is invariant under~$\hat P^{\gm,0}_\bullet$.
Since~$\mcU^\gm$ is dense in~$L^2(\GP{\theta,\nu})$ and contained in~$\dom{\mcL^\gm}$, the essential self-adjointness of~$(\mcL^\gm,\mcU^\gm)$ then follows from E.~Nelson's criterion in the form of~\cite[Thm.~X.49, p.~241]{ReeSim80b}.
That is, the infinite-dimensional problem is reduced to a problem about the heat flow on the singular weighted manifold~$(\widehat M,\hat g,\hat\nu^\gm)$.
In the Gamma case, the invariance of~$\widehat\msR^\gm$ under~$\hat P^{\gm,0}_\bullet$ rests on the fact that the radial coordinate~$\hat\msss\colon(s,x)\mapsto s$ is an eigenfunction of the Dirichlet Laplacian, viz.~$\hat\Delta^\gm\hat\msss=-4\hat\msss$, which allows for comparison arguments: comparing~$\hat\varrho$ and~$\hat\Delta^\gm\hat\varrho$ with multiples of~$\hat\msss$, and using that~$\hat P^{\gm,0}_\bullet$ is order-preserving and commutes with~$\hat\Delta^\gm$, one obtains that~$\hat P^{\gm,0}_t\hat\varrho$ satisfies the bounds defining~$\widehat\msR^\gm$ with the same constant~$C$ in~\eqref{eq:RGammaIntro} (Proposition~\ref{p:FixedHatR}).

\medskip

The Lebesgue case is considerably more delicate.

Firstly, the measure~$\hat\nu^\lm$ is infinite both at infinity and in a neighborhood of the tip.
For this reason,~$\hat\Delta^\lm$ has no eigenfunction suitable for comparison: the radial coordinate~$\hat\msss$ is $\hat\Delta^\lm$-harmonic, but it is not $\hat\nu^\lm$-square-integrable.
Its role is taken by the family of exponential profiles~$g_a\eqdef e^{-a\hat\msss}$,~$a>0$, which are transported (as opposed to: fixed) by the heat flow.
Namely,~$g_{a_t}$ solves the heat equation for~$\hat\Delta^\lm$ with initial datum~$g_a$, where~$a_t\eqdef a/(1+4at)$ solves the Riccati equation~$\dot a=-4a^2$ with initial datum~$a$.
Since~$g_a$ is not $\hat\nu^\lm$-square-integrable at the tip, expressing this evolution by a semigroup requires an extension of the Dirichlet heat semigroup.
This extended semigroup~$\hat P^\lm_\bullet$, the \emph{absorbing extension}, for which the tip acts as a heat reservoir, acts on functions with a limit at the tip, and satisfies~$\hat P^\lm_t g_a=g_{a_t}$.

Secondly, since~$\LP{\theta,\nu}$ is an infinite measure ---in particular, not the law of a Poisson random measure---, the integrability of all objects must be ensured by exponential factors of the form~$e^{-c\,\mu M}$, and no Fock-space technique is available.

Similar proofs of essential self-adjointness on exponential cylinder functions for generators of infinite-dimensional diffusions have appeared before in the case of the configuration space, cf.~\cite{AlbKonRoe98,LzDSSuz22a}.
One major difficulty of this approach is finding a suitable class of profiles ---~$\widehat\msR^\gm$ and~$\widehat\msR^\lm$ here~---, which needs to be addressed on a case-by-case basis.
In the present setting, this is on the one hand particularly delicate because of (non-)integrability and boundary conditions, and on the other hand insightful, since the cone picture makes the dynamics of a single atom transparent.

\subsection[Application I: Uniqueness for the martingale problem]{Application I: Uniqueness for the martingale problem}\label{ss:IntroMP}
Essential self-adjointness is in general strictly stronger than Markov uniqueness, i.e.\ than the uniqueness of a sub-Markovian self-adjoint extension of~$(\mcL^\gm,\mcU^\gm)$.
Combining it with the Dirichlet-form approach of S.~Albeverio and M.~R\"ockner~\cite{AlbRoe95}, we show in Theorem~\ref{t:MP} that the Gamma diffusion is, up to equivalence, the \emph{unique} $\GP{\theta,\nu}$-\emph{special standard process} having~$\GP{\theta,\nu}$ as a sub-invariant measure and solving the martingale problem for~$(\mcL^\gm,\mcU^\gm)$; and analogously for~$(\mcL^\lm,\mcU^\lm)$ and the Vershik diffusion.
Furthermore, the invariance of~$\mcU^\gm$ under~$\mcT^\gm_\bullet$ in~\eqref{eq:IntroSemigroup} yields uniqueness beyond the class of Markov processes: for every initial law with square-integrable density with respect to~$\GP{\theta,\nu}$, the law of the Gamma diffusion is the unique solution to the martingale problem among all ---not necessarily Markovian--- processes whose one-dimensional marginals have densities with respect to~$\GP{\theta,\nu}$ which are square-integrable, locally uniformly in time (Theorem~\ref{t:SPDEWellPosed}); and analogously for the Vershik diffusion.
This is the key to the well-posedness of the \textsc{spde} discussed below.

\subsection[Application II: The Dean--Kawasaki--Dawson--Watanabe equation]{Application II: The Dean--Kawasaki--Dawson--Watanabe equation}\label{ss:IntroDKDW}
The first named author showed in~\cite{LzDS25,LzDS22} that the empirical measure~$\mu_t\eqdef\sum_i s_i\,\delta_{X^i_t}$ of a \emph{free massive particle system}, i.e.\ of an infinite system of independent particles on~$M$ carrying \emph{constant} masses~$s_i>0$ and moving according to
\[
X^i_t=\mssW^i_{t/s_i}
\]
for independent Brownian motions~$\mssW^i$ on~$M$ (here and below, Brownian motions are generated by the Laplacian; as opposed to: by the halved Laplacian), is the unique solution to the \emph{Dean--Kawasaki equation}~\cite{Dea96,Kaw94} \emph{with singular drift}, cf.~\cite{KonvRe17,KonvRe18},
\begin{equation}\label{eq:IntroDK}
\diff\mu_t=\div(\sqrt{\mu_t}\,\xi)+\sum_{x\in\mu_t}\Delta\delta_x\diff t \fstop
\end{equation}
Here,~$\xi$ is a $TM$-valued space-time white noise on~$M$.
The singular drift~$\sum_{x\in\mu_t}\Delta\delta_x$ replaces the term~$\Delta\mu_t$ of the classical Dean--Kawasaki equation, and accounts for the fact that an atom of mass~$s$ diffuses with speed~$s^{-1}$.

For the Gamma diffusion, reasoning similar to~\cite{LzDS25,LzDS22}  
suggests that~$\mu_\bullet$ solves the \textsc{spde}
\begin{equation}\label{eq:IntroDKDW}
\diff\mu_t=\div\tparen{\sqrt{\mu_t}\,\xi^\hor}+2\sqrt{\mu_t}\,\xi^\ver+\paren{\sum_{x\in\mu_t}\Delta\delta_x+4\theta\,\nu-4\mu_t}\diff t \comma
\end{equation}
where~$\xi^\hor$ is a $TM$-valued and~$\xi^\ver$ is a real-valued space-time white noise on~$M$, independent of each other.
Here and in~\eqref{eq:IntroDK}, the white noises are normalized consistently with our convention that Brownian motions are generated by the Laplacian: tested against~$f\in\Cinfty(M)$, the martingale part of~\eqref{eq:IntroDKDW} has quadratic variation~$2\int_M\tparen{\abs{\nabla f}^2_g+4f^2}\diff\mu_t\diff t$, i.e.\ twice the carr\'e du champ of~$\mu\mapsto\int_M f\diff\mu$, cf.~\eqref{eq:IntroTangent}.
The drift~$4\theta\nu$ accounts for the immigration of atoms of infinitesimal mass at the tip of the cone~$\widehat M$, and it is the counterpart of the flux~$\mssF$ in~\eqref{eq:IntroGenerator}; see Remark~\ref{r:ItoHeuristics}.
\begin{itemize}[leftmargin=1.5em]
\item The \emph{horizontal noise}~$\div\tparen{\sqrt{\mu_t}\,\xi^\hor}$ is a \emph{Dean--Kawasaki noise}: it is in divergence form, hence conservative, and it is dual to the horizontal gradient~$\gradW$; together with the singular drift~$\sum_{x\in\mu_t}\Delta\delta_x$, it describes the motion of the atoms on~$M$ as in~\eqref{eq:IntroDK}, now at a speed~$\mu_x^{-1}$ which changes in time together with the mass~$\mu_x$ of the atom.
\item The \emph{vertical noise}~$2\sqrt{\mu_t}\,\xi^\ver$ is a \emph{Dawson--Watanabe noise}: it is not conservative, and it is dual to the vertical gradient~$\gradH$; together with the drift~$4\theta\nu-4\mu_t$, it describes a subcritical Dawson--Watanabe superprocess with trivial spatial motion and immigration measure~$4\theta\nu$, see e.g.~\cite{Daw93,Eth00,Per02}, i.e.\ the branching, the annihilation, and the creation of mass in place.
Consistently, for every Borel~$A\subset M$, the Gamma distribution with shape parameter~$\theta\, \nu A$ and scale parameter~$1$, i.e.\ the law of~$\mu A$ under~$\GP{\theta,\nu}$, is the stationary distribution of the total mass in~$A$ of this superprocess.
\end{itemize}

The independence of the two noises reflects the orthogonality of the horizontal and of the vertical tangent spaces in~\eqref{eq:IntroTangent}.
We call~\eqref{eq:IntroDKDW} the \emph{Dean--Kawasaki--Dawson--Watanabe equation}.
The Vershik diffusion formally solves the same equation without the damping term~$-4\mu_t\diff t$.

As is the case for the Dean--Kawasaki equation, see~\cite{KonLehvRe19,LzDS25}, equation~\eqref{eq:IntroDKDW} is a formal equation, the rigorous content of which is the martingale problem for~$(\mcL^\gm,\mcU^\gm)$.
Indeed, tested against a function~$f\in\Cinfty(M)$ with~$\Delta f\not\equiv 0$, the singular drift in~\eqref{eq:IntroDKDW} reads~$\sum_{x\in\mu_t}\Delta f(x)$, a series over the infinitely many atoms of~$\mu_t$ which is \emph{not} unconditionally convergent whenever~$\mu_t$ is $\GP{\theta,\nu}$-distributed, or has a law absolutely continuous with respect to~$\GP{\theta,\nu}$.
In fact, by~\eqref{eq:GammaPushForward}, the locations of the atoms of a $\GP{\theta,\nu}$-distributed random measure are i.i.d.\ $\nu$-distributed, so that infinitely many of the terms~$\Delta f(x)$ exceed some~$\eps>0$ in absolute value, by the Borel--Cantelli lemma; in particular, this series does not converge absolutely.
By contrast, the series in~\eqref{eq:IntroGenerator} converges absolutely, since the bound~$\tabs{\hat\Delta^\gm\hat\varrho}\leq C\hat\msss$ compensates the singular factor~$s^{-1}$ in the angular part of~$\hat\Delta^\gm$: the series is dominated by~$C(1-\sup\hat\varrho)^{-1}\sum_{x\in\mu}\mu_x=C(1-\sup\hat\varrho)^{-1}\mu M$.
For this reason, exponential cylinder functions form a natural class of test functions for~\eqref{eq:IntroDKDW}.

Accordingly, in~\S\ref{s:SPDE} we define solutions to~\eqref{eq:IntroDKDW} as \emph{$\GP{\theta,\nu}$-admissible} solutions to the martingale problem for~$(\mcL^\gm,\mcU^\gm)$, i.e.\ with one-dimensional marginals having square-integrable densities with respect to~$\GP{\theta,\nu}$, locally uniformly in time. 
As consequence of Theorem~\ref{t:IntroESA}, we show that~\eqref{eq:IntroDKDW} is well-posed for every initial law with square-integrable density with respect to~$\GP{\theta,\nu}$, its unique solution being the Gamma diffusion (Theorem~\ref{t:SPDEWellPosed}).
Weak solutions driven by a noise on the tangent bundle are then unique in law, by the It\^o formula for exponential cylinder functions (Corollary~\ref{c:WeakUnique}); we do not address their existence here, cf.\ Remark~\ref{r:WeakExistence}.
The same holds for the Vershik diffusion and the undamped equation, for initial laws with square-integrable density with respect to~$\LP{\theta,\nu}$.

\subsection[Outlook: Massive particle systems with moving masses]{Outlook: Massive particle systems with moving masses}\label{ss:IntroOutlook}
In the third work of the series, we will show that the Gamma diffusion is the empirical measure of an infinite massive particle system with \emph{moving} masses.

Precisely, the Gamma diffusion started at~$\GP{\theta,\nu}$ may be represented as
\begin{equation}\label{eq:IntroMPS}
\mu_t=\sum_i S^i_t\,\delta_{Y^i_t}\comma \qquad t\geq 0\comma
\end{equation}
where the sum runs over all particles present at time~$t$.
Each particle present at time~$0$ evolves, until its death, as an independent diffusion~$(S^i_\bullet,Y^i_\bullet)$ on the cone~$\widehat M$ with generator~$\hat\Delta^\gm$, killed at the tip~$\mrmo$.
Explicitly, the masses~$S^i_\bullet$ solve the one-dimensional \textsc{sde}s
\begin{equation}\label{eq:IntroMasses}
\diff S^i_t = -4S^i_t\diff t+2\sqrt{S^i_t}\,\diff\beta^i_t\comma \qquad t<\zeta^i\eqdef\inf\set{r>0: S^i_r=0}\comma
\end{equation}
while the locations~$Y^i_\bullet$ are time-changed Brownian motions
\begin{equation}\label{eq:IntroLocations}
Y^i_t=\mssW^i_{\tau^i_t}\comma \qquad \tau^i_t\eqdef\int_0^t\frac{\diff r}{S^i_r}\comma \qquad t<\zeta^i\comma
\end{equation}
where~$\ttseq{\beta^i}_i$ are independent Brownian motions on~$\R$, and~$\ttseq{\mssW^i}_i$ are independent Brownian motions on~$M$, independent of~$\ttseq{\beta^i}_i$. 
Each particle disappears at the almost surely finite time~$\zeta^i$ at which its mass vanishes, i.e.\ when it hits the tip of the cone, while new particles of infinitesimal mass are continuously created at the tip, and then evolve in the same way, so that, at every time~$t$, the points~$(S^i_t,Y^i_t)$ form a Poisson point process on~$\widehat M$ with intensity~$\hat\nu^\gm$.

This is in sharp contrast with the free massive particle systems in~\cite{LzDS25}.
Firstly, for constant masses~$S^i_t\equiv s_i$ the random clock~$\tau^i_t$ in~\eqref{eq:IntroLocations} reduces to the linear time change~$t/s_i$, while here it is an additive functional of the mass process itself.
Secondly, since the masses of distinct particles do cross each other, the particles cannot be enumerated in decreasing order of their masses consistently in time.
Therefore, the system is a configuration of points on the cone~$\widehat M$, rather than a system on an infinite product of copies of~$M$.
Combining the representation~\eqref{eq:IntroMPS} with the well-posedness of~\eqref{eq:IntroDKDW} established in Theorem~\ref{t:SPDEWellPosed}, we will identify the unique solution to~\eqref{eq:IntroDKDW} started at~$\GP{\theta,\nu}$ with the empirical measure~\eqref{eq:IntroMPS}.
The analogous results for the multiplicative infinite-dimensional Lebesgue measure will also be proved.

\subsection{Comparison with previous work}\label{ss:IntroHistory}
Let us briefly review four related lines of work.
We refer to~\cite{LzDSSod25} for a more detailed discussion.

\paragraph{Cones and the Camassa--Holm equation}
T.~Gallou\"et and F.-X.~Vialard~\cite{GalVia17} identified the semidirect product of diffeomorphisms and multipliers of~$M$ with the automorphism group of the cone over~$M$ with metric~$\diff r^2+r^2g$, i.e.~\eqref{eq:IntroCone} with~$r=\sqrt{s}$, and showed that its action on densities is (formally) a Riemannian submersion of its $L^2$-metric onto~$\HK_{\mssd_g}$.
The isotropy subgroup~$\tset{(\psi,\sqrt{\abs{\det D\psi}}): \psi\in\Diff(M)}$ of~$\vol_g$, isomorphic to~$\Diff(M)$, inherits the $H(\div)$-metric~$\int_M\tparen{\abs{v}_g^2+\tfrac14\abs{\div v}^2}\diff\vol_g$. 
The geodesic curves of this metric solve the Camassa--Holm equation if~$\dim M=1$, and a generalization thereof if~$\dim M>1$.
They yield solutions of the incompressible Euler equation on the cone with weight~$r^{-3-d}\vol_{\hat g}$. (Cf.~$\hat\nu^\lm\propto r^{-1-d}\vol_{\hat g}$.)
On this basis, Gallou\"et, A.~Natale, and Vialard~\cite{GalNatVia20} constructed Brenier-type generalized solutions of the Camassa--Holm variational problem, as measures on paths on the cone, see also~\cite{NatVia19}, while Gallou\"et, R.~Ghezzi, and Vialard~\cite{GalGheVia25} deduced the regularity of $\HK$-optimal maps from a Ma--Trudinger--Wang condition on the cone.

\paragraph{Information geometry of diffeomorphism groups}
B.~Khesin, J.~Lenells, G.~Misio{\l}ek, and S.C.~Preston~\cite{KheLenMisPre13} showed that a right-invariant $\dot H^1$-metric on~$\Diff(M)$ descends to the Fisher--Rao metric on probability densities, cf.~the vertical part of~\eqref{eq:IntroTangent}, making them isometric to a subset of an infinite-dimensional sphere.
K.~Modin and coauthors expanded this geometry: Modin~\cite{Mod15} solved an optimal information transport problem by a Fisher--Rao analogue of Brenier's polar factorization; Khesin, Misio{\l}ek, and Modin~\cite{KheMisMod19,KheMisMod21} studied Newton's equations on~$\Diff(M)$ and on densities in both the Kantorovich--Rubinstein (there: \emph{Wasserstein--Otto}) and Fisher--Rao geometries, via the Madelung transform.
Khesin, Modin, and L.~Volk~\cite{KheModVol24} replaced the semidirect product underlying~$\HK$ by~$\Diff(M)\times\R^+$, i.e.\ by constant multipliers: the cone over the $L^2$-metric of~$\Diff(M)$ submerges onto a \emph{conical Wasserstein} metric on volume forms of any mass, along whose geodesics the total mass has constant acceleration.
They compared this model with~$\HK$, showing that the conical Fisher--Rao metric is flat. 
\paragraph{Diffusions in Gamma analysis}
Yu.G.~Kondratiev and coauthors studied Dirichlet forms relative to the Gamma measure on Euclidean spaces and non-compact manifolds.
D.~Hagedorn, Kondratiev, T.~Pasurek, and M.~R\"ockner~\cite{HagKonPasRoe13} constructed Gibbs perturbations of the Gamma measure, and of laws of measure-valued L\'evy processes, on the cone~$\mbbK(\R^d)$ of purely atomic Radon measures on~$\R^d$. 
Kondratiev, E.~Lytvynov, and A.M.~Vershik~\cite{KonLytVer15} let the semidirect product of compactly supported diffeomorphisms and multipliers of a non-compact manifold~$X$ act on~$\mbbK(X)$, and defined the Laplace operator via a notion of \emph{partial} quasi-invariance; see also our first work~\cite{LzDSSod25}.
For a tangent space weighted by the counting measure of the atoms ---so that atoms move independently of their masses---, they proved its essential self-adjointness and explicitly constructed the diffusion: locations move as independent Brownian motions, masses as independent one-dimensional diffusions.
For the natural tangent space considered here, they noted that the explicit construction is ``\emph{still an open problem, even at a heuristic level}''~\cite[p.~2950]{KonLytVer15}.
D.~Conache, Kondratiev, and Lytvynov~\cite{ConKonLyt16} proved the existence of conservative diffusions on~$\mbbK(\R^d)$, $d\geq 2$, for Dirichlet forms of this type, also for Gibbs perturbations, without any explicit description of the process.

\paragraph{Essential self-adjointness in Gamma analysis}
In~\cite{HagKonLytVer16}, Hagedorn, Kondratiev, Lytvynov, and Vershik studied a family of Laplace operators on the $L^2$-space of the Gamma measure on~$\mbbK(\R^d)$, defined by Dirichlet forms in which the horizontal part is weighted by a coefficient~$c=c(s)$ depending on the mass parameter~$s$.
By means of a unitary isomorphism of the latter space onto a symmetric Fock space, they showed that these operators are second quantizations of the one-particle operators
\[
\frac{c(s)}{s}\Delta_x + s(\partial_s^2-\partial_s) \qquad \text{on} \quad L^2\tparen{\R^d\times\R^+, \diff x\otimes s^{-1}e^{-s}\diff s}\comma
\]
cf.~\eqref{eq:IntroConeLaplacian}.
Using the Fourier transform on~$\R^d$ and an essential-self-adjointness criterion via quasi-analytic vectors, they proved the essential self-adjointness of these second-quantization operators on smooth cylinder functions whenever~$c(s)=a_1s+a_2s^2+a_3s^3$ for some~$a_1,a_2,a_3\geq 0$, not all vanishing~\cite[Thm.~5.1]{HagKonLytVer16}.
As stressed by the authors~\cite[p.~122]{HagKonLytVer16}, this result does not cover the case when~$c$ is identically equal to~$1$, the open problem being the essential self-adjointness of the corresponding differential operator on~$\R^d\times\R^+$.

Comparing with~\eqref{eq:IntroConeLaplacian}, the form~$\mcE^\gm$ corresponds, in the notation of~\cite{HagKonLytVer16}, to the constant coefficient~$c\equiv 1/4$, i.e.\ up to a constant rescaling of time and of the metric~$g$, precisely to the case~$c\equiv 1$ left open there.
Theorem~\ref{t:IntroESA}\ref{i:t:IntroESA:1} thus provides the essential self-adjointness of the generator in (the analogue of) this case ---albeit on a different class of test functions---, with~$\R^d$ replaced by an arbitrary closed Riemannian manifold of dimension~$d\geq 2$; the case of~$\R^d$ itself remains open.
This complements~\cite{HagKonLytVer16} in the following respects:
\begin{itemize}[leftmargin=1.5em]
\item The case of constant~$c$ is the geometrically canonical one.
It corresponds to the Hellinger--Kantorovich geometry of~$\msM$, and thus to the identification of the canonical form with a Cheeger energy in~\cite{LzDSSod25}; furthermore, it is the case in which the horizontal and vertical parts of the one-particle operator assemble into the Laplacian of the Riemannian cone~\eqref{eq:IntroCone} over~$M$.
\item It is the case relevant for the \textsc{spde}~\eqref{eq:IntroDKDW}: an atom of mass~$s$ moves with speed~$s^{-1}$, which produces the singular drift in~\eqref{eq:IntroDK}, cf.~\cite{LzDS25}.
\item Our method does not rely on the Fourier transform, but only on the heat flow on the cone~$\widehat M$, and therefore applies to curved ambient spaces.
Furthermore, it does not rely on a Fock-space representation, and thus applies as well to the Vershik diffusion, Theorem~\ref{t:IntroESA}\ref{i:t:IntroESA:2}, for which no such representation is available.

\item Our class of test functions is invariant under the semigroup, by~\eqref{eq:IntroSemigroup}, which is precisely what we need for the uniqueness of solutions to the martingale problem beyond the class of Markov processes, and thus for the well-posedness of~\eqref{eq:IntroDKDW}; see Lemma~\ref{l:Marginals}.
\end{itemize}
Finally, we note that, in the present setting, the closability of~$\mcE^\gm$, its regularity, and the existence of the Gamma diffusion are obtained in Corollary~\ref{cor:closgamma} from the corresponding results for~$\mcE^\lm$ in~\cite{LzDSSod25} and in Theorem~\ref{t:Main}, by means of a Girsanov (i.e.\ ground-state) transform~\cite{Ebe96}; for the corresponding statements on~$\mbbK(\R^d)$ see~\cite{ConKonLyt16,HagKonLytVer16}.

\subsection*{Plan of the work}
In~\S\ref{s:pre} we collect preliminaries on spaces of measures, on the relevant reference measures, and on cylinder functions, and we complement the results of~\cite{LzDSSod25} on the forms~$\mcE^{\lm,\sharp}$ and~$\mcE^{\gm,\sharp}$, with~$\sharp=\emp,\hor,\ver$, where the superscript~$\emp$ denotes the full form and~$\hor$, $\ver$ its horizontal and vertical parts (Theorem~\ref{t:Main} and Corollary~\ref{cor:closgamma}).
In~\S\ref{s:ESA} we prove Theorem~\ref{t:IntroESA}.
We first introduce the cone manifold~$(\widehat M,\hat g)$ and the weighted Laplacians~$\hat\Delta^\gm$ and~$\hat\Delta^\lm$, and we construct classes of profiles stable under the respective heat semigroups, the Lebesgue case requiring the absorbing extension of the Dirichlet heat semigroup discussed above (\S\ref{sss:LebesgueStable}).
We then introduce the exponential cylinder functions and prove their density (\S\ref{ss:ExpCyl}), compute the generators and the semigroups on them, and conclude the proof of essential self-adjointness (Theorems~\ref{t:ESAGamma} and~\ref{t:ESALebesgue}).
In~\S\ref{s:MP} we draw the consequences of essential self-adjointness for the uniqueness of solutions to the martingale problems (Theorem~\ref{t:MP}).
Finally, in~\S\ref{s:SPDE} we define solutions to the Dean--Kawasaki--Dawson--Watanabe equation~\eqref{eq:IntroDKDW} as solutions to the martingale problem, prove its well-posedness (Theorem~\ref{t:SPDEWellPosed}), and show that weak solutions driven by a noise on the tangent bundle are unique in law (Corollary~\ref{c:WeakUnique}).

\section{Preliminaries}\label{s:pre}
Let~$(M,g)$ be a smooth, connected, oriented, closed (i.e.~compact and without boundary) Riemannian manifold of dimension~$d\geq 2$. We denote by~$\vol_g$ the (finite, non-negative, Borel) Riemannian volume measure and by~$\mssd_g$ the intrinsic Riemannian distance induced on~$M$ by~$g$.

\subsection{Product spaces and spaces of measures}

\subsubsection{Product spaces}
Let~$\mbfM\eqdef M^\tym{\infty}$ and set
\[
\mbfM_\circ \eqdef \set{ \mbfx \in \mbfM : x_i \ne x_j \text{~~for all~}i\ne j}\fstop
\]
Let~$\mbfI\eqdef [0,1]^\tym{\infty}$, let us denote~$\boldDelta\eqdef\set{\mbfs\in \mbfI : \norm{\mbfs}_{\ell^1}=1}$, and set
\begin{equation}\label{eq:DeltaTau}
\begin{aligned}
\mbfT\eqdef&\set{\mbfs\eqdef \seq{s_i}_i \in \boldDelta : s_i \geq s_{i+1} \geq 0 \text{~~for all~}i} \comma
\\
\mbfT_\circ\eqdef&\set{\mbfs\eqdef \seq{s_i}_i \in \boldDelta : s_i > s_{i+1} > 0 \text{~~for all~}i} \fstop
\end{aligned}
\end{equation}
Set
\[
\widehat\mbfM\eqdef  \R^+ \times \mbfT\times\mbfM\qquad \text{and} \qquad \widehat\mbfM_\circ\eqdef  \R^+ \times \mbfT_\circ\times\mbfM_\circ \fstop
\]

We also set
\[
\widehat M \eqdef \R^+ \times M \qquad \text{and} \qquad \widehat M_0 \eqdef \R_0^+ \times M \fstop
\]

The spaces~$\widehat\mbfM, \mbfI$, and~$\widehat M_0$ are endowed with their product topologies and each of their subspaces with the corresponding trace topology.

We denote these topologies by the same symbol~$\T_\mrmp$, since it will always be clear from the context which topology we are referring to.

\paragraph{The Poisson--Dirichlet measure on~$\mbfT$}
For~$\theta>0$, denote by~$\mssBeta_\theta$ the Beta distribution on~$[0,1]$ with parameters~$1$ and~$\theta$, viz.
\begin{equation}\label{eq:BetaDistr}
\diff\mssBeta_\theta(r)\eqdef \theta(1-r)^{\theta-1}\diff r \comma
\end{equation}
and by~$\bmssBeta_\theta\eqdef \sotimes^\infty \mssBeta_\theta$ the infinite product measure of~$\mssBeta_\theta$ on~$\mbfI$.
Denote by~$\boldXi\colon \boldDelta\to\mbfT$ the map reordering the entries of points in~$\boldDelta$ in non-increasing order.
Further let~$\boldLambda\colon \mbfI\to\mbfI$ be defined by
\begin{gather*}
\Lambda_1(r_1)\eqdef r_1\comma \qquad \Lambda_i(r_1,\dotsc, r_i)\eqdef r_i \prod_{k=1}^{i-1} (1-r_k)\comma
\\
\boldLambda\colon \mbfr \longmapsto \seq{\Lambda_1(r_1), \Lambda_2(r_1,r_2), \dotsc} \fstop
\end{gather*}
Note that~$\boldLambda(\mbfr)\in\boldDelta$ for~$\bmssBeta_\theta$-a.e.~$\mbfr\in\mbfI$.

The \emph{Poisson--Dirichlet measure~$\PD{\theta}$ with parameter~$\theta$} on~$\mbfT$ is the Borel probability measure
\[
\PD{\theta}\eqdef (\boldXi\circ\boldLambda)_\pfwd \bmssBeta_\theta \fstop
\]
See Lemma~\ref{l:SupportPD} for a proof that $\PD{\theta}$ is concentrated on~$\mbfT_\circ$ and has full support on~$\mbfT$.

\subsubsection{Spaces of measures}
Let~$\msM$ be the space of non-negative, finite, Borel measures on~$M$ and~$\msP$ its subspace of Borel probability measures; let~$\msM^\pa$ be the subset of all (non-zero) purely atomic measures on~$M$, and set~$\msP^\pa\eqdef\msM^\pa\cap\msP$; finally, let~$\Mbppaiso\subset \msM$ be the subset of all purely atomic finite non-negative measures on~$M$ with infinitely many atoms, all of mutually different masses, and set~$\msP^\pa_\iso\eqdef\msP\cap \Mbppaiso$. 
The set~$\msM$ and its subsets are endowed with the \emph{narrow topology}~$\T_\mrmn$, the coarsest topology which makes continuous the maps
\[
\msM \ni \mu \mapsto \int_M \phi \diff \mu \comma \quad \phi \in \mcC_b(M) \comma
\]
where~$\mcC_b(M)$ is the space of real-valued, continuous, and bounded functions on~$M$. 
The space~$(\msM,  \T_\mrmn)$ is Polish and, by Prokhorov's theorem, locally compact.
Occasionally, we shall also use a different topology, introduced in~\cite{EthKur94}, called the \emph{weak atomic topology} and denoted by~$\T_\mrma$.
The topologies~$ \T_\mrmn$ and~$ \T_\mrma$ share the same Borel sets, see~\cite[p.~5]{EthKur94}.

Define a map~$\EM\colon \widehat\mbfM \longrar \msM$ by
\begin{equation}\label{eq:TransferMap}
\begin{aligned}
\EM\colon (\gamma, \mbfs,\mbfx)&\longmapsto \gamma\sum_{k=1}^\infty s_k\delta_{x_k} \fstop
\end{aligned}
\end{equation}

\paragraph{The Dirichlet--Ferguson, Gamma, and Lebesgue measures}
Let~$\theta>0$ and~$\nu \in \msP$ be fixed.
The \emph{Dirichlet--Ferguson measure~$\DF{\theta\nu}$ with intensity~$\theta\nu$}~\cite{Fer73} is the Borel probability measure on~$\msP$ defined by
\begin{equation}\label{eq:DF}
\DF{\theta\nu}\eqdef \EM(1,\emparg,\emparg)_\pfwd\tparen{\PD{\theta}\otimes (\sotimes^\infty \nu)}\comma
\end{equation}
see~\cite{Fer73} for the original construction by Kolmogorov consistency, \cite{Set94} for the representation~\eqref{eq:DF}, and~\cite{LzDS19a} for a characterization via Fourier transform.
We recall that it is concentrated on~$\msP^\pa$, e.g.~\cite[Thm.~2, p.~219]{Fer73}.

Define the two non-negative Borel measures~$\Gam{\theta}$ and~$\lambda_\theta$ on~$\R^+$ by
\[
\diff \Gam{\theta}(t) \eqdef \frac{e^{-t} t^{\theta-1}}{\Gamma(\theta)} \diff t  \qquad \text{and} \qquad \diff\lambda_\theta(t)\eqdef\frac{t^{\theta-1}}{\Gamma(\theta)} \diff t \fstop
\]
Note that $\Gam{\theta}$ is the Gamma distribution on $\R^+$ with scale parameter~$1$ and shape parameter~$\theta$, and that~$\lambda_\theta$ is~$\sigma$-finite.

The \emph{Gamma measure~$\GP{\theta,\nu}$ with shape parameter~$\theta>0$ and intensity measure~$\nu$} is the Borel probability measure on~$\msM$ defined by
\begin{equation}\label{eq:GammaPushForward}
\GP{\theta,\nu} \eqdef \EM_\pfwd (\Gam{\theta} \otimes \Pi_{\theta} \otimes (\sotimes^\infty \nu)) \fstop
\end{equation}
The \emph{multiplicative infinite-dimensional Lebesgue measure~$\LP{\theta,\nu}$ with shape parameter~$\theta>0$ and intensity measure~$\nu$} is the non-negative $\sigma$-finite Borel measure on~$\msM$ defined by
\begin{equation}\label{eq:LebPushForward}
\LP{\theta,\nu} \eqdef \EM_\pfwd (\lambda_{\theta} \otimes \Pi_{\theta} \otimes (\sotimes^\infty \nu)) \fstop
\end{equation}
Recall that~$\LP{\theta,\nu}$ is Radon, see~\cite[Rmk.~2.2]{LzDSSod25}. We see that
\begin{equation}\label{eq:gavsleb}
\diff \GP{\theta,\nu} (\mu) = e^{-\mu M} \diff \LP{\theta,\nu} (\mu)\fstop
\end{equation}
Denoting by~$\boldsymbol{0}$ the zero measure on~$M$, we let~$J\colon \msM \setminus \{ \boldsymbol{0}\} \to \R^+ \times \msP$ and~$N\colon \msM \setminus \{ \boldsymbol{0}\} \to \msP$ be the maps defined as
\[
N\colon \mu\longmapsto \mu/\mu M \comma \quad J\colon \mu\longmapsto \tparen{\mu M,N(\mu)}  \fstop
\]
The measures~$\GP{\theta,\nu}$ and~$\LP{\theta,\nu}$ disintegrate as
\begin{equation}\label{eq:Disintegration}
J_\pfwd \GP{\theta,\nu} = \Gam{\theta}\otimes \DF{\theta\nu} \comma \qquad J_\pfwd \LP{\theta,\nu} = \lambda_\theta\otimes \DF{\theta\nu} \fstop
\end{equation}
That is,~$\DF{\theta\nu}$ is the common \emph{simplicial part} of~$\LP{\theta,\nu}$ and of~$\GP{\theta,\nu}$, the shape~$\mu/\mu M$ and the total mass~$\mu M$ being independent under both, the latter with (improper, $\sigma$-finite) law~$\lambda_\theta$ under~$\LP{\theta,\nu}$ and law~$\Gam{\theta}$ under~$\GP{\theta,\nu}$.
 
\paragraph{Mecke identities}
Recall that~$\mssBeta_\theta$ denotes the Beta distribution~\eqref{eq:BetaDistr}, and set
\begin{equation}\label{eq:DFShorthand}
\eta^x_r\eqdef (1-r)\,\eta+r\,\delta_x \in\msP \comma \qquad \eta\in\msP\comma\ x\in M\comma\ r\in [0,1] \fstop
\end{equation}
The following characterization of~$\GP{\theta,\nu}$,~$\LP{\theta,\nu}$, and~$\DF{\theta\nu}$ by Mecke-type integral identities plays a key role throughout.
 
\begin{proposition}[Mecke identities]\label{p:Mecke}
Let~$\theta>0$ and let~$\nu\in\msP$ be diffuse. Then, the following assertions hold.
\begin{enumerate}[$(i)$]
\item\label{i:p:Mecke:Gamma} \emph{(Gamma measure, \cite[Eqn.~(2.4)]{LzDSLyt17}, \cite[Eqn.~(5.9)]{LzDSSod25}.)}
For every Borel~$H\colon\msM\times\R^+_0\times M\to\R^+_0$,
\begin{equation}\label{eq:MeckeGamma}
\begin{aligned}
\int_\msM\!\int_M H(\mu,\mu_x,x)&\diff\mu(x)\diff\GP{\theta,\nu}(\mu) =
\\
& \theta \int_\msM\!\int_0^\infty \! \int_M H(\mu+s\delta_x,s,x)\, e^{-s} \diff\nu(x)\,\diff s \diff\GP{\theta,\nu}(\mu)\semicolon
\end{aligned}
\end{equation}
 
\item\label{i:p:Mecke:Lebesgue} \emph{(Multiplicative infinite-dimensional Lebesgue measure, \cite[Prop.~5.7]{LzDSSod25}.)}
For every Borel~$H\colon\msM\times\R^+_0\times M\to\R^+_0$,
\begin{equation}\label{eq:MeckeLebesgue}
\begin{aligned}
\int_\msM\!\int_M H(\mu,\mu_x,x)&\diff\mu(x)\diff\LP{\theta,\nu}(\mu) =
\\
&\theta\int_\msM\!\int_0^\infty\!\int_M H(\mu+s\delta_x,s,x)\diff\nu(x)\,\diff s\,\diff\LP{\theta,\nu}(\mu)\semicolon
\end{aligned}
\end{equation}
 
\item\label{i:p:Mecke:DF} \emph{(Dirichlet--Ferguson measure, \cite{LzDSLyt17}, cf.~\cite{Set94}.)}
For every Borel~$F\colon\msP\times [0,1] \times M\to\R^+_0$,
\begin{equation}\label{eq:MeckeDF}
\begin{aligned}
\int_\msP\!\int_M F(\eta,\eta_x,x)&\diff\eta(x)\diff\DF{\theta\nu}(\eta) =
\\
&\int_\msP\!\int_0^1\!\int_M F(\eta^x_r,r,x)\diff\nu(x)\,\diff\mssBeta_\theta(r)\,\diff\DF{\theta\nu}(\eta)\comma
\end{aligned}
\end{equation}
with~$\eta^x_r$ as in~\eqref{eq:DFShorthand}.
\end{enumerate}
\end{proposition}

When~$\mu$ is a $\GP{\theta,\nu}$-distributed random measure, the point process~$(\mu_x,x)$ of the atoms of~$\mu$ is a Poisson point process on~$\widehat M$ with intensity~$\hat\nu^\gm$ as in~\eqref{eq:IntroLevy}.
Equation~\eqref{eq:MeckeGamma} is then a rewriting of the \emph{Mecke identity}, e.g.~\cite[Thm.~4.1]{LasPen17}, under the representation of~$(\mu_x,x)$ by~$\mu$.

In turn,~\eqref{eq:MeckeLebesgue} follows by applying~\eqref{eq:MeckeGamma} to~$e^{\mu M}H(\mu,s,x)$ in place of~$H(\mu,s,x)$, cf.~\eqref{eq:gavsleb}, since the factor~$e^{s}$ produced by~$e^{(\mu+s\delta_x)M}=e^{\mu M}e^{s}$ cancels~$e^{-s}$.
Finally,~\eqref{eq:MeckeDF} is the projection of~\eqref{eq:MeckeLebesgue} on the simplicial part in~\eqref{eq:Disintegration}, the Beta distribution~$\mssBeta_\theta$ arising as the law of the mass~$\eta_x$ of the atom added at~$x$ \emph{after} renormalization.
Both~\eqref{eq:MeckeGamma} and~\eqref{eq:MeckeDF} are in fact characterizations:~$\GP{\theta,\nu}$ is the unique Borel \emph{probability} measure on~$\msM$ concentrated on~$\msM^\pa$ and satisfying~\eqref{eq:MeckeGamma}~\cite[Thm.~4.1]{LasPen17}, and~$\DF{\theta\nu}$ is the unique Borel probability measure on~$\msP$ satisfying~\eqref{eq:MeckeDF}~\cite{LzDSLyt17}.
No such statement holds for~\eqref{eq:MeckeLebesgue}, both sides of which are $1$-homogeneous in~$\LP{\theta,\nu}$.

From now on, we work under the following assumption.
\begin{assumption}
The measure~$\nu$ is the normalized volume measure~$\nu\eqdef \vol_g / \vol_g(M)$.
\end{assumption}

In particular,~$\nu \in \msP$ is diffuse.
Under this assumption, it is not difficult to show that both~$\LP{\theta,\nu}$ and~$\GP{\theta,\nu}$ have full support on~$(\msM^\pa,\T_\mrma)$ (hence on $(\msM^\pa,\T_\mrmn)$ and on~$(\msM,\T_\mrmn)$) and are concentrated on~$\Mbppaiso$; see Proposition~\ref{p:supp} and Corollary~\ref{c:Support} for the details.

\subsection{Cylinder functions}
We define several classes of \emph{cylinder functions} on~$\msM$.
Firstly, note that every Borel function~$\hat f\colon \widehat M \to \R$ extends to a (non-relabeled) Borel function~$\hat f \colon \widehat M_0 \to \R$ by setting~$\hat f(0,\emparg)\equiv 0$ on~$M$.
We shall only consider this particular extension, irrespective of whether other natural (e.g., continuous) extensions exist.
This convention only concerns functions given on~$\widehat M$; functions defined on~$\widehat M_0$ from the outset (e.g.\ the elements of~$\widehat\msA_\flat$ below,~$\car\otimes\car$, and~$\car\otimes f$) are taken with their own values at~$s=0$.

\begin{definition}[Testing functionals]
For each Borel function~$\hat f \colon \widehat M_0 \to \R$ satisfying
\begin{equation}\label{eq:sbound}
\tabs{\hat f (s,x)} \le h(s) \comma \quad (s,x) \in \widehat M_0
\end{equation}
for some non-decreasing function~$h\colon \R^+_0 \to \R^+_0$, we define a functional on~$\msM$ by
\begin{align}\label{eq:FundAugmentedCyl}
\hat f^\trid(\mu)\eqdef \int_M \hat f(\mu_x,x) \,\diff\mu(x) \fstop
\end{align}

Note that condition~\eqref{eq:sbound} ensures that~$\hat f^\trid$ is well-defined since
\[
\int_M \tabs{\hat f (\mu_x,x)} \,\diff\mu(x) \le h(\mu M)\, \mu M \fstop
\]
Given~$k\in\N_0$ and Borel~$\hat f_0,\dotsc,\hat f_k\colon\widehat M_0\to\R$ each satisfying~\eqref{eq:sbound}, we set~$\hat\mbff\eqdef(\hat f_0,\dotsc,\hat f_k)$ and
\[
\hat \mbff^\trid \eqdef \tseq{\hat f_0^\trid,\dotsc, \hat f_k^\trid}\colon \msM\longrar\R^{k+1} \fstop
\]
We also write
\begin{equation}\label{eq:SimpleTrid}
f^\trid \eqdef (\car\otimes f)^\trid \colon \mu\longmapsto \int f \diff\mu \comma \qquad f\in \Bb(M)\fstop
\end{equation}
\end{definition}

\begin{definition}
Let us write~$\widehat\msA_\flat \eqdef \mcC_\flat^\infty(\widehat M_0) \subset \Bb(\widehat M_0)$ for~$\flat=b,c$, where~$\mcC^\infty_b$ denotes the space of smooth functions which are bounded together with all their derivatives (on~$\widehat M_0$, up to the boundary~$\set{0}\times M$), and~$\mcC^\infty_c$ the space of smooth functions with compact support.
Set
\begin{equation}\label{eq:MassAlgebra}
\widehat\msA_{\flat,\eps} \eqdef \set{\hat f \in\widehat\msA_\flat : \supp \hat f \subset (\eps, \infty)\times M}\comma \qquad \eps\in\R_0^+\comma\, \flat= b,c \fstop
\end{equation}
\end{definition}

Note that~$\scup_{\eps>0} \widehat\msA_{\flat,\eps} = \widehat\msA_{\flat,0} \subsetneq \widehat\msA_\flat$ for~$\flat=b,c$,~$\widehat\msA_{c,\eps} \subseteq \widehat\msA_{b,\eps}$ for every~$\eps \in \R_0^+$, and~$\widehat\msA_{c} \subseteq \widehat\msA_{b}$.

\medskip

\begin{definition}[Cylinder functions]\label{d:CylinderF}
Set
\begin{subequations}
\begin{align} 
\Cyl{\natural}{} \eqdef& \set{u\colon \msM\to\R : \begin{gathered} u=F\circ \mbff^\trid\comma F\in \mcC_{\natural}^\infty(\R^{k+1}) \comma
\\
k\in \N_0\comma \seq{f_i}_{1 \leq i\leq k}\subset \mcC^\infty(M)\comma f_0=\car \end{gathered}}\comma
\\ \label{eq:cylhatA}
\hCylP{\natural}{\flat}\eqdef& \set{u\colon \msM\to\R : \begin{gathered} u=F\circ \hat\mbff^\trid\comma F\in \mcC_{\natural}^\infty(\R^{k+1}) \comma
\\
k\in \N_0\comma \ttseq{\hat f_i}_{1 \leq i\leq k}\subset \widehat\msA_{\flat}\comma \hat f_0=\car \otimes \car \end{gathered}}\comma
\intertext{and, for every~$\eps\in\R_0^+$,}
\label{eq:HCylinderFEps}
\hCylP{\natural}{\flat, \eps}\eqdef& \set{u\colon \msM\to\R : \begin{gathered} u=F\circ \hat\mbff^\trid\comma F\in \mcC_{\natural}^\infty(\R^{k+1}) \comma
\\
k\in \N_0\comma \ttseq{\hat f_i}_{1 \leq i\leq k}\subset \widehat\msA_{\flat,\eps}\comma \hat f_0=\car \otimes \car \end{gathered}}\comma
\end{align}
\end{subequations}
with~$\natural=\emp, b, c$,~$\flat=b,c$, and~$\mbff^\trid\eqdef(f_0^\trid,\dotsc,f_k^\trid)$ as in~\eqref{eq:SimpleTrid}.
\end{definition}
Among the many possible inclusions between these sets, we point out that all of them are included in the largest~$\hCylP{}{b}$ and
\[ 
\hCylP{c}{c,0} \subseteq \hCylP{c}{b,0} \subseteq  \hCylP{b}{b,0}  \subseteq \hCylP{b}{b} \subseteq \hCylP{}{b} \comma \qquad \mcA^c \subseteq \hCylP{c}{b} \subseteq \hCylP{}{b} \fstop
\]
We also note that $\hCylP{c}{b} \subset L^2(\LP{\theta,\nu})$, since~$\LP{\theta, \nu}$ assigns finite measure to mass-bounded sets (see~\cite[Lem.~5.1]{LzDSSod25}), and~$\hCylP{b}{b} \subset L^2(\GP{\theta,\nu})$, since~$\GP{\theta,\nu}$ is a probability measure.
Arguing as in the proof of~\cite[Prop.~4.9]{LzDS22}, one shows that functions in~$\hCylP{}{b}$ are continuous on~$(\msM^\pa, \T_\mrma)$, see Lemma~\ref{l:tauacont} for a detailed proof.

For later use, we establish the approximate differentiability of a specific family of functions: given~$u \in \hCylP{}{b}$ and~$\mu \in \msM$, we define the Borel function~$\hat u_\mu \colon \widehat M_0 \to \R$ as
\begin{equation}\label{eq:umu}
\hat u_\mu(s,x) \eqdef u(\mu + s \delta_x) \comma \qquad (s,x) \in \widehat M_0 \comma
\end{equation}
and we set
\[
N^\mu \eqdef \set{ x \in M : \mu_x>0} \fstop
\]

\begin{lemma}\label{l:local} Let~$u= F \circ \hat \mbff^\trid\in\hCylP{}{b}$ be as in~\eqref{eq:cylhatA} and~$\mu \in \msM$. Then
\[
\hat u_\mu(s,x) = F \paren{ \hat f_0^\trid(\mu) + s\hat f_0(s,x), \dots, \hat f_k^\trid(\mu) + s\hat f_k(s,x) } \comma \quad (s,x) \in \R^+_0 \times (M \setminus N^\mu) \fstop
\]
In particular,~$\hat u_\mu$ admits approximate derivatives of any order in~$\R^+_0 \times (M \setminus N^\mu)$ and its approximate derivatives~$\tilde\partial,\tilde\partial^2$ in~$s$ and approximate gradient and Laplacian~$\tilde\nabla,\tilde\Delta$ in~$x$ are given, at any~$(s,x) \in \R^+_0 \times (M \setminus N^\mu)$, by
\begin{align*}
\tilde \partial \hat u_\mu(s,x) & = \sum_{i=0}^k \partial_i F (\hat \mbff^\trid(\mu+ s \delta_x)) \braket{s \partial_s \hat f_i(s, x) + \hat f_i(s, x)}\comma
\\
\tilde \nabla \hat u_{\mu}(s,x) &= s \sum_{i=0}^k \partial_i F (\hat \mbff^\trid(\mu+ s \delta_x)) \nabla \hat f_i(s, x)\comma
\\
\tilde \partial^2 \hat u_{\mu}(s,x) & = \sum_{i,j=0}^{k} (\partial^2_{ij} F)\tparen{\hat\mbff^\trid(\mu+s\delta_x)} \braket{\hat f_i(s,x)+s \partial_s \hat f_i(s,x)} 
\braket{\hat f_j(s,x)+s \partial_s \hat f_j(s,x)} 
\\
& \quad + \sum_{i=0}^k (\partial_i F)\tparen{\hat\mbff^\trid(\mu+s\delta_x)} \braket{2\partial_s \hat f_i(s,x)+s \partial_s^2 \hat f_i(s,x)} \comma
\\
\tilde \Delta \hat u_\mu(s,x) & = s^2\sum_{i,j=0}^k (\partial^2_{ij} F)\tparen{\hat\mbff^\trid(\mu+s\delta_x)}\, g_x\tparen{\nabla\hat f_i(s,x),\nabla\hat f_j(s,x)} 
\\
& \quad + s\sum_{i=0}^k (\partial_i F)\tparen{\hat\mbff^\trid(\mu+s\delta_x)} \Delta \hat f_i(s,x)  \fstop
\end{align*}
\end{lemma}

\begin{proof} To prove the first assertion, it is sufficient to consider~$u= \hat f^\trid$ for some~$\hat f \in \widehat\msA_b$. For every~$(s,x) \in \R^+_0 \times (M \setminus N^\mu)$ we have
\begin{align*}
\hat u_\mu(s,x) &=  \hat f^\trid(\mu+ s \delta_x) = \int_M \hat f((\mu+s \delta_x)_y, y) \diff (\mu+ s\delta_x)(y)
\\
&=\int_M \hat f((\mu+s \delta_x)_y, y) \diff \mu(y) + s \hat f((\mu+ s \delta_x)_x, x)
\\
&=\int_M \hat f(\mu_y, y) \diff \mu(y) + s \hat f(s, x)
\\
&= \hat f^\trid(\mu) +  s \hat f(s, x) \fstop
\end{align*}
Since~$N^\mu$ is at most countable,~$\hat u_\mu$ coincides~$\Leb^1\otimes \vol_g$-a.e.~with a smooth function. The formulas for the approximate derivatives follow from the chain rule.
\end{proof}

\subsection{Gradients, forms, generators}

\subsubsection{Gradients and forms}\label{sec:grad} For any~$\mu \in \msM$ define the tangent spaces
\[
T_\mu^\hor \eqdef L^2(M\to TM, \mu)\comma \quad T_\mu^\ver \eqdef L^2(M, \mu) \comma \quad T_\mu \eqdef T_\mu^\hor \oplus T_\mu^\ver
\]
with the first two spaces endowed with their natural Hilbertian inner products, and the last one with the Hilbertian inner product
\[
\tscalar{(U^\hor, U^\ver)}{(V^\hor, V^\ver)}_{T_\mu} \eqdef \tscalar{U^\hor}{V^\hor}_{T_\mu^\hor} + 4\tscalar{U^\ver}{V^\ver}_{T_\mu^\ver} \fstop
\]
The corresponding tangent bundles are denoted by
\[
T^\sharp \eqdef \bigsqcup_{\mu \in \msM} T^\sharp_\mu \comma \quad \sharp=\emp, \hor, \ver \fstop
\]
For a function~$u\colon\msM \to \R$ and~$\mu \in \msM$ we denote:
\begin{enumerate}[$(i)$]
\item by~$(\gradW u)_\mu$ (provided it exists) the unique element of~$T^\hor_\mu$ such that
\[
\diff_t\restr{t=0} u \tparen{(\psi^w_t)_\pfwd \mu} = \tscalar{ (\gradW u)_\mu}{w}_{T^\hor_\mu}\comma \qquad w \in \mfX^\infty(M)\comma
\]
where~$\mfX^\infty(M)$ is the space of smooth vector fields on~$M$ and~$\psi^w_t$ is the \emph{flow} of~$w$ at time~$t$ defined by
\[
\begin{aligned}
\diff_t \psi^w_t(x) &= w\tparen{\psi^w_t(x)}
\\
\psi^w_0(x)&= x
\end{aligned}\comma
\qquad x\in M\comma t\in\R \semicolon
\]
\item\label{i:vder} by~$(\gradH u)_\mu$ (provided it exists) the unique element of~$T^\ver_\mu$ such that
\[
\diff_t\restr{t=0} u (e^{at} \mu) = \scalar{ (\gradH u)_\mu}{a}_{T^\ver_\mu}\comma \qquad a \in \mcC^\infty(M)\semicolon
\]
\item by~$(\boldnabla u)_\mu$ (provided both~$(\gradW u)_\mu$ and~$(\gradH u)_\mu$ exist) the element of $T_\mu$ given by the pair
\[
(\boldnabla u)_\mu \eqdef \tparen{(\gradW u)_\mu, (\gradH u)_\mu}\fstop
\]
\end{enumerate}
The above definitions are meaningful for functions in~$\hCylP{}{b}$, and the gradients are given explicitly in the next proposition; cf.~\cite[Lemmas~5.14 and 5.17]{LzDSSod25} for a smaller class of functions, and Appendix~\ref{proof:p:grad} for the extension to~$\hCylP{}{b}$ and for the integrability of gradients.

\begin{proposition}\label{p:grad}
Let~$u= F \circ \hat \mbff^\trid\in\hCylP{}{b}$ be as in~\eqref{eq:cylhatA}.
Then, for every~$(\mu,x) \in \msM \times M$
\begin{align}\label{eq:p:grad:0}
\tparen{(\gradW u)_\mu(x), (\gradH u)_\mu(x)} = \sum_{i=0}^k \partial_i F (\hat \mbff^\trid(\mu)) \tparen{\nabla \hat f_i(\mu_x, x), \mu_x \partial_s \hat f_i(\mu_x, x) + \hat f_i(\mu_x, x)}\fstop
\end{align}
Furthermore, with~$\sharp= \emp, \hor, \ver$, we have that
\begin{enumerate}[$(i)$]
\item\label{i:p:grad:1} $\boldnabla^\sharp u \in L^2(\msM\to T^\sharp, \LP{\theta,\nu})$ for every~$u \in \hCylP{c}{b} \subset \hCylP{}{b}$;
\item\label{i:p:grad:2} $\boldnabla^\sharp u \in L^2(\msM\to T^\sharp, \GP{\theta,\nu})$ for every~$u \in \hCylP{b}{b} \subset \hCylP{}{b}$.
\end{enumerate}
Finally, if~$\mu \in \msM$, and~$(s,x) \in \widehat M$ are such that~$\mu_x=0$, then
\begin{align} \label{eq:cor:expl:hor}
(\gradW u)_{\mu+s\delta_x} (x) &= \tfrac{1}{s}\tilde \nabla \hat u_\mu (s,x) \comma
\\ \label{eq:cor:expl:ver}
(\gradH u)_{\mu+s\delta_x} (x) &=  \tilde \partial \hat u_\mu(s,x) \comma
\end{align}
where~$\hat u_\mu$ is as in~\eqref{eq:umu}.
\end{proposition}

Throughout, when an object~$\mcO$ is attached to the multiplicative infinite-dimensional Lebesgue measure~$\LP{\theta,\nu}$, it carries the superscript~$\lm$ and, when it is attached to the Gamma measure~$\GP{\theta,\nu}$, the superscript~$\gm$; when a further decoration~$\sharp$ is present we write~$\mcO^{\lm,\sharp}$,~$\mcO^{\gm,\sharp}$, with the convention that~$\mcO^{\lm,\emp}\eqdef\mcO^\lm$ and~$\mcO^{\gm,\emp}\eqdef\mcO^\gm$.

For every $u,v \in \hCylP{c}{b}$ we define
\begin{align}
\widehat\mcE^{\lm,\sharp} (u,v) &\eqdef \int \tscalar{ (\boldnabla^\sharp u)_\mu}{ (\boldnabla^\sharp v)_\mu}_{T^\sharp_\mu} \diff \LP{\theta,\nu}(\mu) \comma \qquad \sharp = \emp, \hor, \ver \fstop
\end{align}
For every $u,v \in \hCylP{b}{b}$ we define
\begin{align}
\widehat\mcE^{\gm,\sharp} (u,v) &\eqdef \int \tscalar{ (\boldnabla^\sharp u)_\mu}{ (\boldnabla^\sharp v)_\mu}_{T^\sharp_\mu} \diff \GP{\theta,\nu}(\mu) \comma \qquad \sharp =\emp,  \hor, \ver \fstop
\end{align}

\subsubsection{Generators} 
We now define operators on~$\hCylP{c}{c,0}$ which, by Theorem~\ref{t:Closability} below, are the restrictions to this class of the generators of the forms~$\mcE^{\lm,\sharp}$. (For the well-posedness of the definition see Lemmas~\ref{l:horwp} and~\ref{l:verwp}.)

\begin{definition}[Generators]\label{d:vergen}
For every~$u= F \circ \hat \mbff^\trid\in\hCylP{c}{c,0}$ as in~\eqref{eq:HCylinderFEps} and every~$\mu \in \msM$ we set
\begin{align} \label{eq:Lver}
(\widehat \mcL^{\lm,\ver}  u)_\mu&\eqdef \int_M  \tilde\partial^2_s\restr{s=\mu_x} u(\mu+s\delta_x-\mu_x\delta_x) \diff\mu(x)  + \theta \partial_0 F(\hat \mbff^\trid(\mu))  \comma
\\
(\widehat \mcL^{\lm,\hor}  u)_\mu&\eqdef \int_M \frac{\tilde \Delta_z\restr{z=x}  u(\mu+\mu_x\delta_z-\mu_x\delta_x)}{{\mu_x}^2} \car_{\R^+}(\mu_x)\diff\mu(x) \comma
\\
(\widehat \mcL^\lm  u)_\mu&\eqdef (\widehat \mcL^{\lm,\hor}  u)_\mu + 4(\widehat \mcL^{\lm,\ver}  u)_\mu \fstop
\end{align}
\end{definition}

The following result is contained in~\cite[Props.~5.12, 5.14]{LzDSSod25}.

\begin{theorem}[Closability]\label{t:Closability}
For every~$u,v\in \hCylP{c}{c,0}$ and~$\sharp=\emp,\hor,\ver$, we have 
\[ \widehat \mcE^{\lm,\sharp}(u,v) = \tscalar{u}{-\widehat{\mcL}^{\lm,\sharp} v}_{L^2(\LP{\theta,\nu})}\fstop\]
Furthermore,~$(\widehat\mcE^{\lm,\sharp}, \hCylP{c}{c,0})$ is closable in~$L^2(\LP{\theta,\nu})$ and its closure~$(\mcE^{\lm,\sharp}, \dom{\mcE^{\lm,\sharp}})$ is a Dirichlet form with generator the Friedrichs extension~$(\mcL^{\lm,\sharp}, \dom{\mcL^{\lm,\sharp}})$ of~$(\widehat{\mcL}^{\lm,\sharp}, \hCylP{c}{c,0})$, for~$\sharp=\emp, \hor, \ver$.
\end{theorem}

The following is a slight extension of the main result of~\cite{LzDSSod25}; we add some technical details to its proof in~Appendix~\ref{proof:closstand}.

\begin{proposition}\label{prop:restr}
We have that~$\mcA^c \subseteq \dom{\mcE^{\lm,\sharp}}$ and that~$\mcE^{\lm,\sharp}=\widehat \mcE^{\lm,\sharp}$ on~$\mcA^c$. In particular, the form~$(\widehat \mcE^{\lm,\sharp}, \mcA^c)$ is densely defined and closable in~$L^2(\LP{\theta,\nu})$. Furthermore, its closure coincides with~$(\mcE^{\lm,\sharp}, \dom{\mcE^{\lm,\sharp}})$, for~$\sharp=\emp, \hor, \ver$.
\end{proposition}

In the following theorem, complementing~\cite[Thm.~5.20]{LzDSSod25} (which considered only~$\sharp=\emp$), we make use of some of the terminology related to Dirichlet forms: \emph{conservativeness} is defined in~\cite[above Lemma~1.6.5, p.~56]{FukOshTak11}, \emph{(strong) locality} in~\cite[Def.~($\mcE$.6), ($\mcE$.7), p.~6]{FukOshTak11}, \emph{transience} in~\cite[above Thm.~1.5.1, p.~40]{FukOshTak11}, \emph{recurrence} in~\cite[eq.~(1.6.2), p.~55]{FukOshTak11}, and \emph{regularity} in~\cite[Def.~($\mcE$.5), p.~6]{FukOshTak11}.
The definition of \emph{$\mssm$-symmetric Hunt process} can be found in e.g.~\cite[beginning of p.~152, end of p.~388]{FukOshTak11}, and we say that a regular Dirichlet form is \emph{properly associated} with a (unique, up to equivalence, see~\cite[Thm.~4.2.8, p.~167]{FukOshTak11}) $\mssm$-symmetric Hunt process if the relation in~\cite[beginning of p.~160]{FukOshTak11} holds. Finally, the definition of \emph{diffusion process} can be found in e.g.~\cite[above eq.~(4.5.2), p.~179]{FukOshTak11}.

\begin{theorem}[Properties of the forms] \label{t:Main}
The following assertions hold for~$\sharp=\emp,\hor,\ver$:
\begin{enumerate}[$(i)$]
\item\label{i:t:Main:3} the form $(\mcE^{\lm,\sharp}, \dom{\mcE^{\lm,\sharp}})$ is a $\T_\mrmn$-regular Dirichlet form on~$L^2(\LP{\theta,\nu})$, and~$\Cyl{c}{}$ is a core for it;

\item\label{i:t:Main:1} the form $(\mcE^{\lm,\sharp},\dom{\mcE^{\lm,\sharp}})$ is conservative and strongly local on $L^2(\LP{\theta,\nu})$;

\item\label{i:t:Main:2} when~$\sharp=\emp, \ver$, the form~$(\mcE^{\lm,\sharp}, \dom{\mcE^{\lm,\sharp}})$ is \emph{recurrent} if~$\theta \in (0,1]$ and \emph{transient} if~$\theta \in (1,\infty)$, while~$(\mcE^{\lm,\hor}, \dom{\mcE^{\lm,\hor}})$ is recurrent for every~$\theta>0$;

\item\label{i:t:Main:4} the form $(\mcE^{\lm,\sharp}, \dom{\mcE^{\lm,\sharp}})$ is properly associated with an~$\LP{\theta,\nu}$-symmetric
Hunt diffusion process~$\mu^\sharp_\bullet$ with state space~$(\msM, \T_\mrmn)$.
When~$\sharp=\emp, \ver$, the process~$\mu^\sharp_\bullet$ is \emph{recurrent} if~$\theta\in (0,1]$ and \emph{transient} if~$\theta\in (1,\infty)$, while~$\mu^\hor_\bullet$ is \emph{recurrent} for every~$\theta>0$.
\end{enumerate}
\end{theorem}

For~$\sharp=\emp$, conservativeness, strong locality, and recurrence/transience are proven in~\cite[Thm.~5.20]{LzDSSod25}; the remaining assertions are new also in this case. The proof is given in Appendix~\ref{proof:ident}.
We conclude this preliminary section with a corollary of the above theorem.

\begin{corollary}[Form with the Gamma measure]\label{cor:closgamma} The form~$(\widehat\mcE^{\gm,\sharp}, \hCylP{c}{c,0})$ is densely defined and closable in~$L^2(\GP{\theta,\nu})$ and its closure~$(\mcE^{\gm,\sharp}, \dom{ \mcE^{\gm,\sharp})}$ is a $\T_\mrmn$-regular strongly local recurrent Dirichlet form with generator~$(\mcL^{\gm,\sharp}, \dom{\mcL^{\gm,\sharp}})$, for~$\sharp=\emp, \hor, \ver$. For all~$u \in \hCylP{c}{c,0}$,
\begin{align}
\label{eq:lgver}
(\mcL^{\gm,\ver} u)_\mu &= ( {\widehat\mcL}^{\lm,\ver} u)_\mu- \int_M (\gradH u)_\mu \diff \mu\comma \quad \forallae{\GP{\theta,\nu}} \mu \in \msM   \comma
\\
\mcL^{\gm,\hor} u &=  {\widehat\mcL}^{\lm,\hor} u \comma
\\
\mcL^\gm u &=  \mcL^{\gm,\hor} u + 4 \mcL^{\gm,\ver} u\fstop
\end{align}
Finally, the form $(\mcE^{\gm,\sharp}, \dom{\mcE^{\gm,\sharp}})$ is properly associated with a~$\GP{\theta,\nu}$-symmetric recurrent (in particular: conservative) Hunt diffusion process with state space~$(\msM, \T_\mrmn)$.

\end{corollary}
\begin{proof} We divide the proof into four parts.

\paragraph{Closability and strong locality}
We want to apply~\cite[Thm.~1.1]{Ebe96} to our situation, so we briefly explain why it fits the setting of~\cite{Ebe96}: hypothesis (D1) therein is equivalent (see the remark preceding the proof of Theorem~\ref{t:Main}\ref{i:t:Main:1} in Appendix~\ref{proof:ident}) to the strong local property of~$(\mcE^{\lm,\sharp}, \dom{\mcE^{\lm,\sharp}})$ coming from Theorem~\ref{t:Main}\ref{i:t:Main:1}.
Hypothesis (D2) in~\cite{Ebe96} follows from~\cite[Cor.~I.4.2.3]{BouHir91} with~$H$ in condition~(R3) therein being equal to~$\hCylP{c}{c,0}$, from which we also deduce that~$\boldsymbol{\Gamma}^\sharp$ as in~\cite[hypothesis (D2)]{Ebe96} satisfies
\begin{equation}\label{eq:cdc}
\boldsymbol{\Gamma}^\sharp(u,v)(\mu) = \tscalar{(\boldnabla^\sharp u)_\mu}{(\boldnabla^\sharp v)_\mu}_{T_\mu^\sharp} \comma \qquad u,v \in \hCylP{c}{c,0}\comma \forallae{\LP{\theta,\nu}}\mu\in\msM\semicolon
\end{equation}
hypothesis (D3) in~\cite{Ebe96} (with the choice~$\msC=\set{0}$) is satisfied since~$\hCylP{c}{c,0} \subseteq \dom{\mcL^{\lm,\sharp}}$ is dense in~$\dom{\mcE^{\lm,\sharp}}$; finally, by~\eqref{eq:gavsleb}, we have that~$\GP{\theta,\nu} = \phi^2 \LP{\theta,\nu}$ with
\[
\phi(\mu)\eqdef e^{-\mu M /2}\comma \qquad \mu \in \msM \fstop
\] 
We claim that~$\phi \in \dom{\mcE^{\lm,\sharp}}$.
By~\cite[Lem.~I.2.12, p.~22]{MaRoe92}, it suffices to find a sequence~$(\phi_n)_n \subseteq \dom{\mcE^{\lm,\sharp}}$ such that
\begin{equation}
\sup_n  \mcE^{\lm,\sharp} (\phi_n) < \infty \quad \text{ and } \quad   \phi_n \to \phi \text{ in } L^2( \LP{\theta,\nu}) \text{ as } n \to \infty\fstop
\end{equation}
Let~$\chi \in \mcC^\infty_c(\R_0^+)$ be a non-increasing function such that
\begin{equation}\label{eq:chigamma}
\chi\equiv 1 \quad \text{on}\quad [0,1]\comma \qquad \chi\equiv 0 \quad\text{on}\quad [2,\infty) \comma \qquad \abs{\chi'(t)} \leq 2 \quad \text{on} \quad [1,2]\comma
\end{equation}
and set
\[
\phi_n(\mu) \eqdef \phi(\mu) \chi(\mu M /n) \comma \qquad  \mu \in \msM \comma \quad n \in \N\fstop
\]
It is readily verified that~$(\phi_n)_n \subseteq \mcA^c \subseteq \dom{\mcE^{\lm,\sharp}}$, where the last inclusion follows from Proposition~\ref{prop:restr}. By Proposition~\ref{p:grad} we have
\[
\tparen{(\gradW \phi_n)_\mu, (\gradH \phi_n)_\mu} = \phi(\mu) \braket{-\frac{1}{2} \chi(\mu M /n) + \frac{1}{n} \chi'(\mu M /n)}\tparen{0,1}\fstop
\]
By the dominated convergence theorem, we get that~$\phi_n \to \phi$ in~$L^2( \LP{\theta,\nu})$ as~$n \to \infty
$.
Furthermore, since~$\chi$ is non-increasing with~$0\le\chi\le 1$ and~$\abs{\chi'}\le 2$, we have~$\abs{(\gradH\phi_n)_\mu}\le \tparen{\frac12+\frac2n}\phi(\mu)$. Using again Proposition~\ref{prop:restr}, we thus get
\[
\sup_n \mcE^{\lm,\sharp}(\phi_n) \le 4\sup_n \mcE^{\lm,\ver}(\phi_n) \le 4\sup_n\paren{\frac12+\frac2n}^2 \int
_{\msM} e^{-\mu M} \mu M \diff \LP{\theta,\nu}(\mu) = 25\,\theta < \infty \fstop
\]
This concludes the proof that~$\phi \in \dom{\mcE^{\lm,\sharp}}$. Finally, let us set
\[
\bar \mcE^{\gm,\sharp} (u,v) \eqdef \int_\msM \boldsymbol{\Gamma}^\sharp(u,v) \diff \GP{\theta,\nu} \comma \qquad u,v \in \dom{\mcE^{\lm,\sharp}}\fstop
\]
By~\cite[Thm.~1.1]{Ebe96} we deduce that the quadratic form~$(\bar \mcE^{\gm,\sharp}, \dom{\mcE^{\lm,\sharp}})$ is densely defined and closable in~$L^2(\GP{\theta,\nu})$ and its closure is a strongly local Dirichlet form.
By~\eqref{eq:cdc}, we have that~$(\widehat \mcE^{\gm,\sharp}, \hCylP{c}{c,0}) \subset (\bar \mcE^{\gm,\sharp}, \dom{\mcE^{\lm,\sharp}})$.
By the chain rule,~$\psi\circ u\in\hCylP{c}{c,0}$ and~$\widehat\mcE^{\gm,\sharp}(\psi\circ u)\le\widehat\mcE^{\gm,\sharp}(u)$ for every~$u\in\hCylP{c}{c,0}$ and every smooth~$\psi\colon\R\to\R$ with~$\psi(0)=0$ and~$\abs{\psi'}\le1$ (cf.~\cite[Thm.~3.1.1]{FukOshTak11}), thus the form~$(\widehat\mcE^{\gm,\sharp},\hCylP{c}{c,0})$ is Markovian.
As a consequence, the closure~$(\mcE^{\gm,\sharp}, \dom{ \mcE^{\gm,\sharp}})$ of~$(\widehat \mcE^{\gm,\sharp}, \hCylP{c}{c,0})$ is a strongly local Dirichlet form with generator~$(\mcL^{\gm,\sharp}, \dom{\mcL^{\gm,\sharp}})$.
 
\paragraph{Regularity and recurrence}
Recall that~$(\msM,\T_\mrmn)$ is locally compact Polish and that~$\GP{\theta,\nu}$ has full $\T_\mrmn$-support by Corollary~\ref{c:Support}. The regularity then follows by the very same argument as in the proof of Theorem~\ref{t:Main}\ref{i:t:Main:3} with~$\GP{\theta,\nu}$ in place of~$\LP{\theta,\nu}$, provided we show that~$\Cyl{c}{}$ is~$\mcE^{\gm, \sharp}_1$-dense in~$\dom{\mcE^{\gm,\sharp}}$.
To see that, take any~$u \in \Cyl{c}{} \subset \dom{\mcE^{\lm, \sharp}}$, by Proposition~\ref{prop:restr}, and let~$\seq{u_n}_n \subset \hCylP{c}{c,0}$ be a sequence such that~$\mcE^{\lm, \sharp}_1\text{-} \lim_n u_n =u$ (which exists since~$\hCylP{c}{c,0}$ is a core for~$(\mcE^{\lm, \sharp}, \dom{\mcE^{\lm, \sharp}})$.
Using that~$\GP{\theta, \nu} \le \LP{\theta, \nu}$ and Lemma~\ref{l:usef}, we get that~$\Cyl{c}{} \subset \dom{\mcE^{\gm, \sharp}}$ and that~$\mcE^{\gm, \sharp}= \widehat\mcE^{\gm,\sharp}$ on~$\Cyl{c}{}$. Now, since~$\hCylP{c}{c,0}$ is~$\mcE^{\gm, \sharp}_1$-dense in~$\dom{\mcE^{\gm,\sharp}}$ by construction, it suffices to show that~$\Cyl{c}{}$ is~$\mcE^{\gm, \sharp}_1$-dense in~$\hCylP{c}{c,0}$; thus, given~$u \in \hCylP{c}{c,0}$, again by Proposition~\ref{prop:restr}, we take a sequence~$\seq{u_n}_n \subset \Cyl{c}{}$ such that~$\mcE^{\lm, \sharp}_1\text{-} \lim_n u_n =u$.

Since, for every~$w\in\dom{\mcE^{\gm,\sharp}}\cap\dom{\mcE^{\lm,\sharp}}$, we have~$\mcE^{\gm,\sharp}(w)=\int\boldsymbol{\Gamma}^\sharp(w)\diff\GP{\theta,\nu}\le\int\boldsymbol{\Gamma}^\sharp(w)\diff\LP{\theta,\nu}=\mcE^{\lm,\sharp}(w)$, with~$\boldsymbol{\Gamma}^\sharp$ the carr\'e du champ of~$\mcE^{\lm,\sharp}$, applying this to~$w=u_n-u$ we get that~$\mcE^{\gm, \sharp}_1\text{-} \lim_n u_n =u$, thus proving that~$\Cyl{c}{}$ is~$\mcE^{\gm, \sharp}_1$-dense in~$\dom{\mcE^{\gm,\sharp}}$. 

Recurrence follows, by~\cite[Thm.~1.6.3, p.~58]{FukOshTak11}, if we show that~$\car\in \dom{\mcE^{\gm,\sharp}}$ with~$\mcE^{\gm,\sharp}(\car)=0$; define~$u_n\eqdef \chi(\car^\trid/n)$,~$n \in \N$, where~$\chi$ is as in~\eqref{eq:chigamma}. Clearly~$\seq{u_n}_n \subset \hCylP{c}{c,0}$ and~$u_n \uparrow \car$ as~$n \to \infty$. Since~$\GP{\theta, \nu}$ is a probability measure, we also have~$u_n \to \car$ in~$L^2(\GP{\theta, \nu})$. Moreover
\[
\mcE^{\gm, \sharp}(u_n)= \widehat \mcE^{\gm, \sharp} (u_n) \le 4\int_{\msM} \int_M  \abs{\frac{\chi'(\mu M /n)}{n}}^2
\diff \mu \diff\GP{\theta, \nu} \le \frac{16}{n^2} \int_{\msM} \mu M \diff \GP{\theta, \nu}(\mu)=\frac{16\,\theta}{n^2}
\]
so that an application of~Lemma~\ref{l:usef} gives that~$\car\in \dom{\mcE^{\gm,\sharp}}$ with~$\mcE^{\gm,\sharp}(\car)=0$.

\paragraph{Formulas for the generator}
Let~$u,v \in \hCylP{c}{c,0}$; note that~$v \phi^2 \in \hCylP{c}{c,0}$ so that, using the Leibniz rule for~$\boldnabla^\sharp$, the following chain of equalities shows the formulas for the generators:
\begin{align*}
\mcE^{\gm,\sharp} (u,v) &= \int_\msM \tscalar{\boldnabla^\sharp u}{\boldnabla^\sharp v}_{T_\cdot^\sharp} \phi^2 \diff \LP{\theta, \nu} 
\\
&= \int_{\msM} \braket{ \tscalar{\boldnabla^\sharp u}{\boldnabla^\sharp (\phi^2 v)}_{T_\cdot^\sharp} - \tscalar{\boldnabla^\sharp u}{\boldnabla^\sharp \phi^2}_{T_\cdot^\sharp} v} \diff \LP{\theta, \nu}
\\
&= \begin{cases} - \displaystyle\int_{\msM} (\mcL^{\lm,\hor} u) v \phi^2 \diff \LP{\theta, \nu } \quad & \text{ if } \sharp = \hor \comma
\\
- \displaystyle\int_\msM \braket{(\mcL^{\lm,\ver} u)_\mu - \int_M (\boldnabla^\ver u)_\mu \diff \mu} v(\mu) \phi^2(\mu) \diff \LP{\theta, \nu }(\mu) \quad & \text{ if } \sharp = \ver
\end{cases}
\\
& = \begin{cases} - \displaystyle\int_{\msM} (\mcL^{\lm,\hor} u) v \diff \GP{\theta, \nu } \quad & \text{ if } \sharp = \hor \comma
\\
- \displaystyle\int_\msM \braket{(\mcL^{\lm,\ver} u)_\mu - \int_M (\boldnabla^\ver u)_\mu \diff \mu} v(\mu) \diff \GP{\theta, \nu }(\mu) \quad & \text{ if } \sharp = \ver \fstop 
\end{cases}
\end{align*}
The case~$\sharp=\emp$ follows from~$\mcE^\gm=\mcE^{\gm,\hor}+4\mcE^{\gm,\ver}$. Since the right-hand sides above belong to~$L^2(\GP{\theta,\nu})$ and~$\hCylP{c}{c,0}$ is a core for~$\mcE^{\gm,\sharp}$, this shows that~$u\in\dom{\mcL^{\gm,\sharp}}$ with the asserted formulas.

\paragraph{Associated process}
The statement about the process follows exactly as in the proof of Theorem~\ref{t:Main}\ref{i:t:Main:4}; see Appendix~\ref{proof:ident}.
\end{proof}

\section{Essential self-adjointness}\label{s:ESA}

The aim of this section is to prove the \emph{essential self-adjointness} of the operators~$(\mcL^\gm,\mcU^\gm)$, resp.~$(\mcL^\lm,\mcU^\lm)$ on~$L^2(\GP{\theta,\nu})$, resp.~$L^2(\LP{\theta,\nu})$, for suitable subsets~$\mcU^\gm$, resp.~$\mcU^\lm$, of their respective domains. The strategy is the same for both cases: for~$\sharp=\gm, \lm$ we
\begin{itemize}
\item[(\S\ref{ssec:1})] define a metric~$\hat g$ on~$\widehat M$, a (weighted volume) measure~$\hat \nu^\sharp$ on~$(\widehat M, \hat g)$, the corresponding~$L^2$-space~$L^2(\hat \nu^\sharp)$, and the weighted Sobolev space~$W^1(\hat \nu^\sharp)$;
\item[(\S\ref{ssec:2})] consider a class of smooth functions~$\widehat\msR^\sharp \subset \mcC^\infty(\widehat M)$ suitably compatible with the action of a semigroup related to the weighted Laplacian~$\hat \Delta^\sharp$ of~$(\widehat M, \hat g, \hat \nu^\sharp)$;
\item[(\S\ref{ss:ExpCyl})] define, starting from~$\widehat\msR^\sharp$, a class of functions~$\mcU^\sharp$ on~$\msM$ dense in the respective~$L^2$ space;
\item[(\S\ref{ssec:4})] compute explicitly the generator~$\mcL^\sharp$ on~$\mcU^\sharp$;
\item[(\S\ref{ssec:5})] prove that~$\mcU^\sharp$ is invariant for the semigroup~$\mcT^\sharp_\bullet$ associated with~$\mcL^\sharp$ and conclude by Nelson's Theorem~\cite[Thm.~X.49, p.~241]{ReeSim80b}.
\end{itemize}

\subsection{The cone manifold}\label{ssec:1}
Throughout, we denote by
\begin{equation}\label{eq:RadialCoordinate}
\hat\msss\colon \widehat M\longrar\R^+\comma \qquad \hat\msss\colon (s,x)\longmapsto s\comma
\end{equation}
the \emph{radial coordinate function} of the cone.
We endow~$\widehat M$ with the cone Riemannian metric
\begin{equation}\label{eq:MetricCone}
\hat g_{s,x} \eqdef \frac{\diff s^2}{4s}+ sg_x \comma \quad (s,x) \in \widehat M \fstop 
\end{equation}
Indeed, in the coordinate~$r\eqdef\sqrt{s}$ we have~$\hat g=\diff r^2+r^2g$, so that $(\widehat M,\hat g)$ is the (one-sided) infinite open \emph{cone} over~$(M,g)$.
In particular,~$(\widehat M,\hat g)$ is an \emph{incomplete} Riemannian manifold, and its metric completion
(obtained by adding the tip~$\mrmo$ of the cone) has a conical singularity at the tip.
This is consistent with our interpretation of~$\widehat M$ as the coordinate space for~$s\delta_x$: when~$s=0$, the measures~$0\delta_x$ and~$0\delta_y$ are identified (as the zero measure) for every~$x,y\in M$.

By a standard computation, the gradient~$\nabla^{\hat g}$ and the Laplace--Beltrami operator~$\Delta^{\hat g}$ of~$\widehat M$ are 
\begin{equation}\label{eq:gradlapl}
\nabla^{\hat g} = 4\hat\msss\, \partial_s +\hat \msss^{-1}\, \nabla \comma \qquad \Delta^{\hat g} = 4\hat\msss\,\partial_s^2 + 2(d+1)\,\partial_s+ \hat \msss^{-1}\Delta \fstop
\end{equation}
In particular, for every smooth~$\hat f\colon\widehat M\to\R$,
\begin{equation}\label{eq:gradnorm}
\tabs{\nabla^{\hat g}\hat f}^2_{\hat g} \eqdef \hat g \tparen{\nabla^{\hat g} \hat f ,\nabla^{\hat g} \hat f}= 4\hat\msss\,\tabs{\partial_s \hat f}^2+\hat \msss^{-1}\,\tabs{\nabla \hat f}^2_g \fstop
\end{equation}
We denote by $\widehat\msD$ the space of test functions on~$\widehat M$ with its standard topology.

\subsubsection{Weighted Sobolev spaces and Laplace--Beltrami operators}
We define two (non-negative)~$\sigma$-finite Borel measures on~$\widehat M$ by
\begin{equation}\label{eq:ParabolicWeight}
\hat \nu^\gm \eqdef \theta \, \hat\msss^{-1} e^{-\hat\msss} \Leb^1\otimes \nu \comma \qquad \hat \nu^\lm \eqdef  \theta\, \hat\msss^{-1} \Leb^1\otimes\nu \fstop
\end{equation}
It is not difficult to see that
\[
\hat \nu^\gm = h^2 \vol_{\hat g} \comma \qquad h^2 =  \frac{2\theta}{\vol_g(M)} e^{-\hat\msss}\,\hat\msss^{-(d+1)/2} \comma \qquad \hat\nu^\lm=e^{\hat\msss}\,h^2 \vol_{\hat g} \comma
\]
so that, for~$\sharp=\gm, \lm$, the weighted Laplace--Beltrami operator of~$(\widehat M,\hat g,\hat\nu^\sharp)$, e.g.~\cite[Eqn.~(2.4)]{Gri05}, initially defined on~$\widehat\msD$, satisfies
\begin{align}\label{eq:WeightedLaplacianParabolic}
\hat \Delta^\gm &= \Delta^{\hat g} + 2\hat g(\nabla^{\hat g} \log h,\nabla^{\hat g}\emparg) = 4\hat\msss(\partial_s^2-\partial_s) + \hat\msss^{-1}\Delta \comma
\\ \label{eq:WeightedLaplacianParabolicLeb}
\hat \Delta^\lm &= \Delta^{\hat g} + 2\hat g(\nabla^{\hat g} \log (h e^{\hat\msss/2}),\nabla^{\hat g}\emparg) = 4\hat\msss\, \partial_s^2+ \hat\msss^{-1}\Delta \fstop 
\end{align}
For~$\sharp=\gm, \lm$, let now~$W^1(\hat\nu^\sharp)$ be the space of all functions~$\hat f$ in~$L^2(\hat \nu^\sharp)$ with distributional gradient~$\nabla^{\hat g} \hat f$ in~$L^2(\widehat M\to T\widehat M, \hat \nu^\sharp)$, endowed with the standard Sobolev inner product and Hilbert norm.
Further let~$W^1_0(\hat\nu^\sharp)$ be the closure of~$\widehat\msD$ in~$W^1(\hat\nu^\sharp)$ and define
\[
W^2_0(\hat\nu^\sharp)\eqdef \set{\hat f\in W^1_0(\hat\nu^\sharp) : \hat\Delta^\sharp \hat f \in L^2(\hat \nu^\sharp)} \fstop
\]
The \emph{weighted Dirichlet Laplacian}~$\tparen{\hat\Delta^\sharp,W^2_0(\hat\nu^\sharp)}$ is a non-positive self-adjoint operator on~$L^2(\hat \nu^\sharp)$, and the unique self-adjoint extension of~$\tparen{\hat\Delta^\sharp,\widehat\msD}$ with domain contained in~$W^1_0(\hat\nu^\sharp)$, see, e.g.,~\cite[Thm.~2.2]{Gri05}.
We let~$\hat P_t^{\sharp,0}\colon L^2(\hat \nu^\sharp)\to L^2(\hat \nu^\sharp)$ be the corresponding (\emph{weighted}) \emph{Dirichlet heat semigroup}.
For every~$\hat f\in L^2(\hat \nu^\sharp)$, the function
\begin{equation}\label{eq:P0}
(t,s,x)\longmapsto (\hat P_t^{\sharp,0} \hat f)(s,x)
\end{equation}
has a version~$\hat u^\sharp\in\Cinfty(\R^+\times\widehat M)$, in the sense that, for every~$t>0$,~$\hat u^\sharp(t,\emparg)$ is a $\hat\nu^\sharp$-version of~$\hat P^{\sharp,0}_t\hat f$ and belongs to~$W^2_0(\hat\nu^\sharp)$.
The function~$\hat u^\sharp$ satisfies the initial value problem for the heat equation, e.g.,~\cite[Thm.~3.1]{Gri05},
\begin{equation}\label{eq:WeightedHeatEq}
\begin{cases}
\partial_t \hat u^\sharp = \hat\Delta^\sharp \hat u^\sharp \comma \quad t>0\comma
\\
L^2(\hat \nu^\sharp) \text{-} \displaystyle\lim_{t\downarrow 0} \hat u^\sharp(t,\emparg) = \hat f 
\end{cases}
\end{equation}
and the estimate
\begin{equation}\label{eq:OrderPresEstimate}
\hat f \ge 0 \implies  0 \leq \hat u^\sharp \leq \hat\nu^\sharp \text{-}\esssup \hat f \fstop
\end{equation}
In other words, the Dirichlet heat semigroup~$\hat P_t^{\sharp,0}\colon L^2(\hat \nu^\sharp)\to L^2(\hat \nu^\sharp)$ is sub-Markovian.

\subsection{Stable classes for the two heat semigroups}\label{ssec:2}
In this subsection we introduce a class of real-valued functions~$\widehat\msR^\gm$, resp.~$\widehat\msR^\lm$, on~$\widehat M$, stable under the action of the heat semigroup~$\hat P^{\gm,0}_\bullet$, resp.\ a suitable extension of the Dirichlet heat semigroup~$\hat P^{\lm,0}_\bullet$.
Due to the fact that~$\hat\nu^\lm$ is an infinite measure with density integrable neither at~$\infty$ nor at the cone tip~$\mrmo$ (while the density of~$\hat\nu^\gm$ is integrable at~$\infty$), the case~$\sharp=\lm$ is more delicate than the case~$\sharp=\gm$.
We will briefly deal with the $\gm$-case first, and then extensively discuss the $\lm$-case by providing detailed heuristics which will complete the picture also in the $\gm$-case.

\subsubsection{The Gamma case}
The stability of~$\widehat\msR^\gm$ under the heat flow will rest on the fact that the radial coordinate function~$\hat\msss$ belongs to~$W^2_0(\hat\nu^\gm)$ and is an eigenfunction of the weighted Dirichlet Laplacian~$\hat\Delta^\gm$ with eigenvalue~$-4$, so that the order-preserving semigroup~$\hat P^{\gm,0}_\bullet$ maps the cone of functions dominated by (a multiple of)~$\hat\msss$ into itself.

On smooth functions~$\hat \varrho \colon \widehat M\to\R$ define the weighted $L^\infty$ graph norm
\begin{equation}\label{eq:Trinorma}
\trinorm{\hat \varrho}\eqdef \sup_{\widehat M}\ \hat\msss^{-1}\tparen{ \ttabs{\hat \varrho} \vee \ttabs{\hat\Delta^\gm \hat \varrho}}\fstop
\end{equation}

Further define a family of functions
\begin{equation}\label{eq:HatR}
\widehat\msR^\gm\eqdef \set{\hat\varrho \in \Cinfty(\widehat M)\cap W^2_0(\hat\nu^\gm) : 0 \leq \hat\varrho \le \norm{\hat\varrho}_{L^\infty}<1\comma \trinorm{\hat\varrho}<\infty } \fstop
\end{equation}

\begin{proposition}\label{p:FixedHatR}
$\hat P_t^{\gm,0} \widehat\msR^\gm\subset \widehat\msR^\gm$ and~$\trinorm{\hat P_t^{\gm,0} \hat\varrho}\leq \trinorm{\hat\varrho}$ for every~$t>0$.
\begin{proof}
Fix~$\hat\varrho\in \widehat\msR^\gm$,~$t>0$, and set~$\hat\varrho_t\eqdef \hat P_t^{\gm,0}\hat\varrho$, identified with its $\Cinfty$-smooth $\hat\nu^\gm$-version on~$\widehat M$. By construction~$\hat \varrho_t \in \Cinfty(\widehat M)\cap W^2_0(\hat\nu^\gm)$.
By \eqref{eq:OrderPresEstimate}, we have~$\hat\varrho_t\geq 0$ and~$\norm{\hat\varrho_t}_{L^\infty}\leq \ttnorm{\hat\varrho}_{L^\infty}<1$.

It remains to show that~$\trinorm{\hat\varrho_t}\leq \trinorm{\hat\varrho}$.
Let~$\hat\msss$ be the radial coordinate function~\eqref{eq:RadialCoordinate}.
We want to show that~$\hat\msss \in W^2_0(\hat \nu^\gm)$.
It is apparent from~\eqref{eq:ParabolicWeight} that~$\hat\msss\in L^2(\hat \nu^\gm)$ and
\[
\hat g(\nabla^{\hat g} \hat\msss,\nabla^{\hat g} \hat\msss) = \hat g(4\hat\msss\, \partial_s, 4\hat\msss\, \partial_s) = 4\hat\msss\comma
\]
which shows that~$\hat g(\nabla^{\hat g} \hat\msss,\nabla^{\hat g} \hat\msss) \in L^1(\hat \nu^\gm)$.
Moreover, in the sense of distributions, we have by~\eqref{eq:WeightedLaplacianParabolic} that~$\hat\Delta^\gm \hat\msss = -4\hat\msss \in L^2(\hat \nu^\gm)$.
To show that~$\hat\msss \in W^2_0(\hat\nu^\gm)$ we are left to show that~$\hat\msss \in W^1_0(\hat \nu^\gm)$: let~$\seq{\chi_n}_n \subset \mcC^\infty_c(\R^+)$ be a sequence of functions such that
\begin{equation}\label{eq:chin0}
\chi_n \uparrow \car\comma \quad \car_{[2/n, n]} \le \chi_n \le \car_{[1/n, 2n]}\comma \quad |\chi'_n| \le 2n \car_{[1/n, 2/n]} + \frac{2}{n} \car_{[n,2n]} \comma \quad n \geq 2 \comma
\end{equation}
and set~$\hat\msss_n\eqdef\hat\msss\chi_n$,~$n \ge 2$.
Clearly~$\hat\msss_n \in \widehat\msD$ and
\begin{align*}
\| \hat\msss- \hat\msss_n\|^2_{L^2(\hat \nu^\gm)} = \theta \int_0^\infty  |1-\chi_n(s)|^2 s e^{-s} \diff s \to 0 \quad \text{ as } n\to \infty \comma
\end{align*}
by dominated convergence with dominating function~$s \mapsto se^{-s} \in L^1(\R^+)$. On the other hand,
\begin{align*}
\int_{\widehat M} &\abs{ \nabla^{\hat g} (\hat\msss - \hat\msss_n) }_{\hat g}^2 \diff \hat\nu^\gm 
\\
&= 4\theta\int_0^\infty  (1-\chi_n(s)-s\chi'_n(s))^2 e^{-s} \diff s
\\
& \le 8\theta \int_0^\infty |1-\chi_n(s)|^2 e^{-s} \diff s + 32\theta n^2 \int_0^{2/n}s^2 \diff s + \frac{32\theta}{n^2} \int_0^\infty s^2 e^{-s} \diff s
\\
&=8\theta \int_0^\infty |1-\chi_n(s)|^2 e^{-s} \diff s + \frac{256\theta}{3n}+ \frac{32\theta}{n^2} \int_0^\infty s^2 e^{-s} \diff s  \xrightarrow{n\to\infty} 0  \comma
\end{align*}
where the first integral tends to~$0$ by dominated convergence with dominating function~$s \mapsto e^{-s} \in L^1(\R^+)$.

This proves that~$\hat\msss \in W_0^2(\hat\nu^\gm)$ and, in particular, that~$-4$ is in the pure-point spectrum of~$\hat\Delta^\gm$.
Thus,~$\hat P_t^{\gm,0} \hat\msss = e^{-4t} \hat\msss$ by the standard functional calculus for~$\hat\Delta^\gm$ on~$L^2(\hat\nu^\gm)$.
Now, by assumption on~$\hat\varrho$,
\[
0\leq \hat\varrho \leq \trinorm{\hat\varrho}\, \hat\msss \qquad \text{and} \qquad \ttabs{\hat\Delta^\gm \hat\varrho} \leq \trinorm{\hat\varrho}\, \hat\msss \fstop
\]
As a consequence, since~$\hat P_t^{\gm,0}$ is order-preserving, we get
\begin{equation*}
\begin{gathered}
\hat\varrho_t = \hat P_t^{\gm,0} \hat\varrho \leq \hat P_t^{\gm,0} (\trinorm{\hat\varrho}\, \hat\msss) = \trinorm{\hat\varrho} \hat P_t^{\gm,0} \hat\msss = \trinorm{\hat\varrho} e^{-4t}\hat\msss  \leq \trinorm{\hat\varrho}\, \hat\msss \comma
\\
\ttabs{\hat\Delta^\gm \hat \varrho_t} = \ttabs{\hat\Delta^\gm \hat P_t^{\gm,0} \hat \varrho} = \ttabs{\hat P_t^{\gm,0} \hat\Delta^\gm \hat\varrho} \leq \hat P_t^{\gm,0} \ttabs{\hat\Delta^\gm \hat\varrho} \leq \hat P_t^{\gm,0} (\trinorm{\hat\varrho}\, \hat\msss) \leq \trinorm{\hat\varrho}\, \hat\msss \comma
\end{gathered}
\end{equation*}
from which we conclude that
\[
\hat\varrho_t \vee \ttabs{\hat\Delta^\gm \hat \varrho_t} \leq \trinorm{\hat\varrho} \, \hat\msss\comma
\]
that is~$\trinorm{\hat\varrho_t}\leq \trinorm{\hat\varrho}$.
\end{proof}
\end{proposition}

\subsubsection{Heuristics for the Lebesgue case}

Proposition~\ref{p:FixedHatR} has no direct counterpart in the Lebesgue case.
Indeed,~$\hat\Delta^\lm\hat\msss=0$ by~\eqref{eq:WeightedLaplacianParabolicLeb}, while~$\int_{\widehat M}\hat\msss^2\diff\hat\nu^\lm=\theta\int_0^\infty s\diff s=\infty$ by~\eqref{eq:ParabolicWeight}.
More generally, the radial part~$4s\,\partial_s^2$ of~$\hat\Delta^\lm$, regarded as an operator on~$L^2(\theta\,s^{-1}\diff s)$, has spectrum~$(-\infty,0]$ and is diagonalized by the Hankel transform of order~$1$ in the variable~$\sqrt{s}$, its generalized eigenfunctions being the functions~$s\mapsto\sqrt{s}\,J_1(\sqrt{\lambda s})$, with generalized eigenvalue~$-\lambda<0$.
Since the Bessel function of the first kind~$J_1$ oscillates about~$0$, these generalized eigenfunctions change sign infinitely many times, and are therefore not suitable for comparison arguments.
We will show that the role of the single function~$\hat\msss$ is played by a one-parameter family of positive, radial, exponentially decaying functions, whose evolution under the heat flow we can explicitly compute.
(These functions are not $\hat\nu^\lm$-integrable near the tip~$\mrmo$, but their derivatives in the parameter are.)

\paragraph{Exponential profiles}
For~$a,t \in \R_0^+$ set
\begin{equation}\label{eq:LebFamily}
g_a\eqdef \exp\braket{-a\hat\msss}\comma \qquad h_a\eqdef \hat\msss\, g_a \comma \qquad a_t\eqdef \frac{a}{1+4at}\fstop
\end{equation}
We regard~$a_t$ as a function of either~$a$ or~$t$, depending on context.
Since both~$g_a$ and~$h_a$ in~\eqref{eq:LebFamily} are radial,
the angular part~$\hat\msss^{-1}\Delta$ of~$\hat\Delta^\lm$ in~\eqref{eq:WeightedLaplacianParabolicLeb} annihilates them, and
\begin{equation}\label{eq:an:RadialAction}
\hat\Delta^\lm g_a = 4a^2\,h_a \comma \qquad \hat\Delta^\lm h_a = 4\ttparen{a^2\hat\msss-2a}h_a\comma \qquad \hat\Delta^\lm\car=\hat\Delta^\lm\hat\msss=0\fstop
\end{equation}
Since~$h_a=-\partial_a g_a$, the first identity in~\eqref{eq:an:RadialAction} may be rewritten as
\begin{equation}\label{eq:an:VectorField}
\hat\Delta^\lm g_a = V(a)\,\partial_a g_a\comma \qquad V(a)\eqdef -4a^2\comma \qquad a\in\R^+_0\fstop
\end{equation}
Thus, whereas the functions~$g_a$ are not proper eigenfunctions of~$\hat\Delta^\lm$, the latter operator acts on the curve~$a\mapsto g_a$ as the vector field~$V\partial_a$ acts on the parameter space~$\R^+_0$.
Accordingly, the heat equation restricted to this curve reduces to the Riccati equation
\begin{equation}\label{eq:an:Riccati}
\dot a=-4a^2\comma
\end{equation}
whose solution with initial datum~$a$ is precisely~$t\mapsto a_t$.
As a consequence,
\[
\partial_t\, g_{a_t} = -\hat\msss\,(\partial_t a_t)\, g_{a_t} = 4a_t^2\, h_{a_t} = \hat\Delta^\lm g_{a_t} \qquad \text{everywhere on } \R^+_0\times\widehat M\fstop
\]
We shall prove that~$\hat P^\lm_t g_a = g_{a_t}$, where~$\hat P^\lm_\bullet$ is a suitable extension of the Dirichlet heat semigroup~$\hat P^{\lm,0}_\bullet$, discussed below.

\paragraph{Radially tangent vectors}
Since~$h_a=-\partial_ag_a$, the function~$h_a$ is, up to sign, the tangent vector at~$g_a$ to the curve~$a\mapsto g_a$.
Differentiating the identity~$\hat P^\lm_t g_a=g_{a_t}$ in~$a$,
\[
\hat P^\lm_t h_a = (\partial_a a_t)\, h_{a_t}= \frac{h_{a_t}}{(1+4at)^2}\comma
\]
that is, tangent vectors are transported by the differential~$\partial_a a_t=(1+4at)^{-2}$ of the Riccati flow~$a\mapsto a_t$.
For~$a>0$ the function~$h_a$ belongs to~$L^2(\hat\nu^\lm)$, while~$g_a$ does not, since~$g_a\geq e^{-a}$ on~$(0,1]\times M$ and~$\hat\nu^\lm\tparen{(0,1]\times M}=\infty$.
For this reason, the order of the arguments below is reversed: we first prove the last identity for the Dirichlet heat semigroup, by a uniqueness argument for the Cauchy problem in~$L^2(\hat\nu^\lm)$, and then deduce the action on~$g_a$ by integration in the parameter, using that~$g_a=\int_a^\infty h_b\diff b$ on~$\widehat M$.

\paragraph{Comparison with the Gamma case}
The same mechanism underlies Proposition~\ref{p:FixedHatR}.
By~\eqref{eq:WeightedLaplacianParabolic}, one has~$\hat\Delta^\gm g_a = 4(a^2+a)\,h_a = V^\gm(a)\,\partial_ag_a$, with~$V^\gm(a)\eqdef -4a(a+1)$.
The point~$a=0$, corresponding to~$g_0=\car$, is a fixed point of the flow of~$V^\gm$, and differentiating the identity~$\hat\Delta^\gm g_a=V^\gm(a)\,\partial_ag_a$ in~$a$ at~$a=0$ gives~$\hat\Delta^\gm h_0 = (V^\gm)'(0)\, h_0$, i.e.~$\hat\Delta^\gm\hat\msss=-4\hat\msss$.
That is, the eigenfunction~$\hat\msss=h_0$ is the tangent vector at the fixed point, and its eigenvalue is the derivative of~$V^\gm$ at the fixed point.
Since~$(V^\gm)'(0)<0$, the fixed point is hyperbolic, and the solutions of~$\dot a=V^\gm(a)$ converge to~$0$ exponentially fast.
In the Lebesgue case, the fixed point~$a=0$ is degenerate,~$V'(0)=0$: the same computation gives~$\hat\Delta^\lm\hat\msss=0$, the tangent vector~$\hat\msss=h_0$ is preserved rather than contracted, and~$a_t \sim(4t)^{-1}$ as~$t\to\infty$, so that~$a_t$ converges to~$0$ only at an algebraic rate.
The functions preserved by the heat flow,~$\car=g_0$ and~$\hat\msss=h_0$, do not decay at infinity, and thus provide no useful bound.
This is why the stable class below is defined in terms of the whole family~$\ttset{g_a}_{a>0}$, whose members are moved, and not fixed, by the heat flow.

\paragraph{The absorbing extension beyond~$L^2$}
We stress that no boundary condition at the tip can be imposed at the level of~$L^2(\hat\nu^\lm)$, and that the extension~$\hat P^\lm_\bullet$ of the Dirichlet heat semigroup~$\hat P^{\lm,0}_\bullet$ is \emph{not} obtained from another self-adjoint realization of~$\hat\Delta^\lm$ on~$L^2(\hat\nu^\lm)$.
Indeed, the solutions of~$4s\,u''(s)=0$ on~$\R^+$ are spanned by~$\car$ and~$s$, but the function~$\car$ is not square-integrable with respect to~$s^{-1}\diff s$ near~$0$, and neither function is square-integrable at infinity.
We shall see that~$\hat P^{\lm,0}_\bullet$ and~$\hat P^\lm_\bullet$ differ only on functions with non-zero value at the tip, and no such function belongs to~$L^2(\hat\nu^\lm)$, since~$\hat\nu^\lm\ttparen{(0,\eps)\times M}=\infty$ for every~$\eps>0$.
The absorbing extension therefore requires leaving~$L^2(\hat\nu^\lm)$, and it will be defined below on a space of Borel functions on~$\widehat M$ with a limit at the tip and at most linear growth at infinity.
On this space, the two evolutions differ by the limiting value~$\hat f(\mrmo)$ times the \emph{deficiency function}~$\car-\hat P^{\lm,0}_t\car=g_{1/(4t)}$.

\paragraph{Caloric interpretation}
Let us consider a caloric function~$\hat \rho_t\eqdef \hat P^\lm_t \hat \rho$, with~$\hat\rho\geq 0$, as the temperature on the cone~$\widehat M$, with heat capacity~$\hat\nu^\lm$.
In the absorbing evolution, the tip is held at the constant temperature~$\hat\rho(\mrmo)$, acting as a heat reservoir.
The profiles~$\hat\rho$ that we shall consider satisfy~$\hat\rho(\mrmo)=1$ and~$\hat\rho\le g_c\le\car$ for some~$c>0$, so that the reservoir is at least as hot as every point of the cone, and heat flows from the reservoir into the cone.
The rate of this inflow is~$-\mssF(\hat\rho)$, where
\[
\mssF(\hat\rho)\eqdef 4\theta\lim_{s\downarrow0}\int_M\partial_s\hat\rho(s,x)\diff\nu(x)
\]
is the \emph{flux of~$\hat\rho$ through the tip, cf.~\eqref{eq:Flux} below. We shall show that the limit exists, that~$-\mssF(\hat\rho)$ coincides with}~$\int_{\widehat M}\hat\Delta^\lm\hat\rho\diff\hat\nu^\lm$ by a Gauss--Green formula on~$(\widehat M,\hat g,\hat\nu^\lm)$ (with the cone tip~$\mrmo$ as the only boundary point), and that~$4\theta c\le-\mssF(\hat\rho)\le4\theta C$ whenever~$g_C\le\hat\rho\le g_c$.

While the heat content~$\int_{\widehat M}\hat\rho\diff\hat\nu^\lm$ is infinite, since~$\hat\rho$, which tends to~$1$ at~$\mrmo$, is not~$\hat\nu^\lm$-integrable near~$\mrmo$, its increments are finite, and they balance the inflow through~$\mrmo$.
For~$\hat\rho=g_a$, we have
\begin{equation}\label{eq:an:FluxBalance}
\int_{\widehat M}\ttparen{g_{a_t}-g_a}\diff\hat\nu^\lm=\theta\log\frac{a}{a_t}=\theta\log(1+4at)=\int_0^t 4\theta\,a_r\diff r\comma \qquad a,t>0\comma
\end{equation}
and the right-hand side is the time-integral of the inflow rate~$-\mssF(g_{a_r})=4\theta a_r$,~$r\in[0,t]$.
The same balance holds, at least formally, for every profile~$\hat\rho$ in the class~$\widehat\msR^\lm$ introduced below: the increment~$\int_{\widehat M}\ttparen{\hat P^\lm_t\hat\rho-\hat\rho}\diff\hat\nu^\lm$ equals the time integral over~$[0,t]$ of the inflow rate~$-\mssF(\hat\rho_{\emparg})$, as follows by integrating in time the heat equation solved by~$r\mapsto \hat\rho_r$ and applying the Gauss--Green formula at each time.

Finally, let us note that the flux of~$\car$ vanishes: the constant temperature~$\car$ is in equilibrium with the reservoir, consistently with the conservativeness~$\hat P^\lm_t\car=\car$ proven below.

\paragraph{The stable class}
The aforementioned considerations motivate the class~$\widehat\msR^\lm$ introduced below, consisting of smooth profiles~$\hat\rho$ satisfying~$g_C\le\hat\rho\le g_c$ for some~$0<c\le C<\infty$, a bound of~$\ttabs{\hat\Delta^\lm\hat\rho}$ by a multiple of~$h_c$, and a Dirichlet-type condition at the tip relative to~$g_{1/2}$.
On this class the functions~$g_a$ act as \emph{barriers}: since~$\hat P^\lm_\bullet$ is order-preserving and~$\hat P^\lm_tg_a=g_{a_t}$, the two-sided bound~$g_C\le\hat\rho\le g_c$ propagates to~$g_{C_t}\le\hat P^\lm_t\hat\rho\le g_{c_t}$, each profile remaining confined between two exponential profiles whose parameters flow independently along the Riccati flow~\eqref{eq:an:Riccati}.

\subsubsection{The Lebesgue case}\label{sss:LebesgueStable}
Let us now turn to technical details and proofs.
By~\eqref{eq:ParabolicWeight}, for every~$a$,~$\gamma>0$,
\begin{equation}\label{eq:an:Moments}
\int_{\widehat M}\hat\msss^\gamma g_a\diff\hat\nu^\lm=\theta\,\frac{\Gamma(\gamma)}{a^\gamma} \qquad \text{and} \qquad
\int_{\widehat M}\ttparen{\hat\msss^\gamma g_a}^2\diff\hat\nu^\lm = \theta\,\frac{\Gamma(2\gamma)}{(2a)^{2\gamma}}\fstop
\end{equation}
In particular, choosing~$\gamma=1$,
\begin{equation}\label{eq:SigmaGcIntegrals}
\int_{\widehat M}h_a\diff\hat\nu^\lm = \frac{\theta}{a}\comma \qquad \int_{\widehat M}h_a^2\diff\hat\nu^\lm = \frac{\theta}{4a^2}\comma
\end{equation}
and~$h_a\in L^1 \cap L^\infty(\hat \nu^\lm)$ for every~$a>0$, whereas
\begin{equation}\label{eq:an:NotL2}
\car\comma \hat\msss\comma g_a \notin L^2(\hat\nu^\lm)\comma\qquad a>0\fstop
\end{equation}

\paragraph{The absorbing extension of the heat semigroup}
By, e.g.,~\cite[Thm.~7.13, Rem.~7.14, p.~198]{Gri09} the weighted Dirichlet Laplacian~$\tparen{\hat\Delta^\lm,W^2_0(\hat\nu^\lm)}$ admits a \emph{heat kernel}: a symmetric non-negative function~$\hat p^\lm\in\Cinfty\ttparen{\R^+\times\widehat M^\tym{2}}$, satisfying the Chapman--Kolmogorov identity
\[
\hat p^\lm_{t+t'}(\hat x,\hat y) = \int_{\widehat M} \hat p^\lm_t(\hat x,\hat z)\, \hat p^\lm_{t'}(\hat z,\hat y) \diff \hat\nu^\lm(\hat z)\comma \qquad t,t'>0\comma \quad \hat x, \hat y \in\widehat M \comma
\]
and such that
\begin{equation}\label{eq:an:Kernel}
\hat P^{\lm,0}_t\hat f(\hat x) = \int_{\widehat M}\hat f(\hat y)\,\hat p^\lm_t(\hat x,\hat y)\diff\hat\nu^\lm(\hat y)\comma\qquad \hat x \in\widehat M\comma\quad t>0\comma
\end{equation}
is the smooth~$\hat\nu^\lm$-version of the Dirichlet heat semigroup applied to~$\hat f\in L^2(\hat\nu^\lm)$.
Formula~\eqref{eq:an:Kernel} is meaningful, with values in~$[0,\infty]$, for \emph{every} Borel~$\hat f\ge0$. For a Borel function~$\hat f$ such that~$\hat P^{\lm,0}_t\ttabs{\hat f}<\infty$ everywhere on~$\widehat M$ for every~$t>0$, we set~$\hat P^{\lm,0}_t\hat f\eqdef \hat P^{\lm,0}_t\hat f^+-\hat P^{\lm,0}_t\hat f^-$.
With this definition,~$\hat P^{\lm,0}_\bullet$ is a linear, order-preserving, sub-Markovian semigroup, extended as the identity at~$t=0$.
\begin{definition}\label{d:an:Bbo}
We denote by~$\Bpo$ the set of Borel functions~$\hat f\colon\widehat M\to\R$ with \emph{limit at~$\mrmo$} and \emph{at most linear radial growth at infinity}, that is, such that
\begin{enumerate}[$(a)$]
\item the limit
\[
\hat f(\mrmo)\eqdef\lim_{s\downarrow0}\hat f(s,x)
\]
exists, uniformly in~$x\in M$;
\item\label{i:d:an:Bbo:2} $\ttabs{\hat f}\leq C\ttparen{\car+\hat\msss}$ on~$\widehat M$, for some~$C>0$.
\end{enumerate}
\end{definition}

Note that~$\Bpo$ is a vector space, and~$\hat f\mapsto\hat f(\mrmo)$ is a linear functional on it with~$\ttabs{\hat f(\mrmo)}\leq C$, with~$C$ as in~\ref{i:d:an:Bbo:2}, as is readily seen by letting~$s\downarrow0$ in~\ref{i:d:an:Bbo:2}.
It contains in particular the functions~$\car$ and~$g_a$, with value~$1$ at the tip~$\mrmo$, and~$\hat\msss$ and~$h_a$, with value~$0$.

\begin{definition}[Deficiency function and absorbing extension]
We define the \emph{deficiency function} and the \emph{absorbing extension}~$\hat P^\lm_\bullet$ of the semigroup~$\hat P^{\lm,0}_\bullet$ by
\begin{equation}\label{eq:an:Absorbing}
\Defi_t\eqdef \car-\hat P^{\lm,0}_t\car\comma \qquad \hat P^\lm_t\hat f\eqdef \hat P^{\lm,0}_t\hat f + \hat f(\mrmo)\,\Defi_t\comma \qquad \hat f\in\Bpo\comma
\end{equation}
whenever~$\hat P^{\lm,0}_t\ttabs{\hat f}<\infty$ everywhere on~$\widehat M$, so that~$\hat P^{\lm,0}_t\hat f$ is defined as above.
\end{definition}

On functions vanishing at the tip~$\mrmo$ (in particular, on all~$\hat f\in L^2(\hat\nu^\lm)\cap\Bpo$) the semigroups~$\hat P^{\lm,0}_\bullet$ and~$\hat P^\lm_\bullet$ coincide, so that~\eqref{eq:an:Absorbing} defines an extension to~$\Bpo$ of the restriction to~$L^2(\hat\nu^\lm)\cap\Bpo$ of the Dirichlet heat semigroup.

We collect several auxiliary computations which will eventually allow us to prove that~$\hat P^\lm_\bullet$ is a conservative Markovian semigroup on~$\Bpo$.

\begin{lemma}\label{l:an:Core}
For every~$a>0$ one has~$h_a\in W^2_0(\hat\nu^\lm)$, the map~$\R^+ \ni a\mapsto h_a\in W^2_0(\hat\nu^\lm)$ is continuous for the graph norm, and
\begin{equation}\label{eq:an:Core}
\hat P^{\lm,0}_t h_a = \frac{h_{a_t}}{(1+4at)^2}\comma \qquad t\ge 0\fstop
\end{equation}
\begin{proof}
\paragraph{Step 1:~$h_a\in W^2_0(\hat\nu^\lm)$}
By~\eqref{eq:SigmaGcIntegrals} we have~$h_a\in L^2(\hat\nu^\lm)$, and by~\eqref{eq:gradnorm}
\[
\tabs{\nabla^{\hat g}h_a}^2_{\hat g}=4\hat\msss\, (1-a\hat\msss)^2g_a^2 \in L^1(\hat\nu^\lm)\comma
\]
by~\eqref{eq:an:Moments}.
Additionally,~$\hat\Delta^\lm h_a=4(a^2\hat\msss-2a)h_a\in L^2(\hat\nu^\lm)$ by~\eqref{eq:an:RadialAction} and~\eqref{eq:an:Moments},~\eqref{eq:SigmaGcIntegrals}.
It remains to prove~$h_a\in W^1_0(\hat\nu^\lm)$.
Let~$(\chi_n)_n\subset\Cc^\infty(\R^+)$ be the truncations~\eqref{eq:chin0} and set~$h_{a,n}\eqdef \chi_n h_a\in\widehat\msD$.
Then
\[
\norm{h_a-h_{a,n}}^2_{L^2(\hat \nu^\lm)}=\theta\int_0^\infty(1-\chi_n)^2s\,e^{-2as}\diff s\xrightarrow{\,n\to\infty\,}0
\]
by dominated convergence, with dominating function~$s\mapsto se^{-2as}\in L^1(\R^+)$.
Furthermore, by~\eqref{eq:gradnorm} and~$(a+b)^2\leq 2(a^2+b^2)$,
\begin{align*}
\int_{\widehat M}&\tabs{\nabla^{\hat g}\ttparen{h_a-h_{a,n}}}^2_{\hat g}\diff\hat\nu^\lm
\\
&= 4\theta\int_0^\infty \tabs{\ttparen{1-\chi_n}\ttparen{1-as}-s\chi_n'}^2e^{-2as}\diff s
\\
&\le 8\theta\int_0^\infty\ttparen{1-\chi_n}^2\ttparen{1-as}^2e^{-2as}\diff s+8\theta\int_0^\infty s^2\ttabs{\chi_n'}^2e^{-2as}\diff s
\\
&\le 8\theta\int_0^\infty\ttparen{1-\chi_n}^2\ttparen{1-as}^2e^{-2as}\diff s
+32\theta n^2\!\!\int_0^{2/n}\!\!\! s^2\diff s+\frac{32\theta}{n^2}\int_0^\infty\!\! s^2e^{-2as}\diff s
\\
&= 8\theta\int_0^\infty\ttparen{1-\chi_n}^2\ttparen{1-as}^2e^{-2as}\diff s+\frac{256\,\theta}{3n}+\frac{32\theta}{n^2}\int_0^\infty s^2e^{-2as}\diff s \xrightarrow{\,n\to\infty\,}0\comma
\end{align*}
where the first integral tends to~$0$ by dominated convergence, with dominating function~$s\mapsto \abs{1-as}^2e^{-2as}\in L^1(\R^+)$.
As a consequence,~$h_{a,n}\to h_a$ in~$W^1(\hat\nu^\lm)$ and therefore~$h_a\in W^1_0(\hat\nu^\lm)$.
Continuity of~$a\mapsto h_a$ in the graph norm is clear from~\eqref{eq:an:RadialAction} and~\eqref{eq:an:Moments}, all the relevant integrals being continuous in~$a$ on~$(0,\infty)$.

\paragraph{Step 2: solution to the Cauchy problem}
Set~$\beta_t\eqdef(1+4at)^{-2}$, $t\ge0$, and define
\[
v\colon t\longmapsto  \beta_t\,h_{a_t}=\beta_t\,\hat\msss\, g_{a_t}\comma \qquad t\ge0\comma
\]
so that~$v_0=h_a$ and, by Step~1,~$v_t\in W^2_0(\hat\nu^\lm)$ for every~$t\ge0$.
Since~$\dot a_t=-4a_t^2$ and~$\dot\beta_t=-8a_t\beta_t$, the map~$v$ is of class~$\mcC^1$ from~$[0,\infty)$ to~$L^2(\hat\nu^\lm)$ (by dominated convergence, since~$\hat\msss^{\,k}g_{a_t}\le\hat\msss^{\,k}g_{a_T}\in L^2(\hat\nu^\lm)$ for~$t\le T$ and~$k=1,2$, by~\eqref{eq:an:Moments}), with
\[
\dot v_t=\dot\beta_t\,\hat\msss\,g_{a_t}-\beta_t\dot a_t\,\hat\msss^{\,2}g_{a_t}
= \beta_t\ttparen{-8a_t\hat\msss+4a_t^2\hat\msss^{\,2}}g_{a_t}\fstop
\]
On the other hand, by~\eqref{eq:an:RadialAction},
\[
\hat\Delta^\lm v_t = \beta_t\,\hat\Delta^\lm h_{a_t}=\beta_t\,4\ttparen{a_t^2\hat\msss-2a_t}\hat\msss\, g_{a_t}= \dot v_t\fstop
\]
In other words,~$v$ is a~$\mcC^1(\R^+_0;H)\cap \mcC(\R^+_0; \dom{A})$-solution to the Cauchy problem for the maximal monotone operator~$A=\tparen{-\hat\Delta^\lm,W^2_0(\hat\nu^\lm)}$ on the Hilbert space~$H=L^2(\hat\nu^\lm)$.
By uniqueness of solutions to such problems (e.g.~\cite[Thm.~7.4, p.~185]{Bre11}), we conclude~\eqref{eq:an:Core} as an identity in~$L^2(\hat\nu^\lm)$, hence everywhere on~$\widehat M$, since the functions on both sides are continuous.
\end{proof}
\end{lemma}

\begin{lemma}[Absorption probability at~$\mrmo$]\label{l:an:Transfer}
For every~$a>0$ and~$t>0$,
\begin{equation}\label{eq:an:Transfer}
\hat P^{\lm,0}_tg_a=g_{a_t}-g_{1/(4t)}\comma \qquad \hat P^{\lm,0}_t\car=\car-g_{1/(4t)}\comma \qquad \hat P^{\lm,0}_t\hat\msss=\hat\msss\fstop
\end{equation}
In particular,~$\Defi_t=g_{1/(4t)}$.
\begin{proof}
Since~$\int_a^\infty h_b(s)\diff b=\int_a^\infty s\,e^{-bs}\diff b=g_a(s)$ for every~$s>0$, and since the integrand is non-negative and jointly measurable, Tonelli's theorem and~\eqref{eq:an:Core} give
\[
\hat P^{\lm,0}_tg_a=\int_a^\infty \hat P^{\lm,0}_th_b\diff b=\int_a^\infty\frac{\hat\msss\,g_{b_t}}{(1+4bt)^2}\diff b\fstop
\]
The change of variable~$\tau\eqdef b_t=b/(1+4bt)$ is a smooth increasing bijection of~$(a,\infty)$ onto~$\tparen{a_t,\tfrac1{4t}}$ with~$\diff\tau=(1+4bt)^{-2}\diff b$, whence
\[
\hat P^{\lm,0}_tg_a=\int_{a_t}^{1/(4t)}\hat\msss\, \exp(-\tau\, \hat\msss)\diff\tau=g_{a_t}-g_{1/(4t)}\fstop
\]
Letting~$a\downarrow0$, we have~$g_a\uparrow\car$ and~$a_t\downarrow0$, so~$g_{a_t}\uparrow\car$, and the second identity in~\eqref{eq:an:Transfer} follows by monotone convergence; the third follows likewise from~$h_a\uparrow\hat\msss$ as~$a\downarrow0$ and
\[
\hat P^{\lm,0}_t\hat\msss=\lim_{a\downarrow0}\frac{\hat\msss\, g_{a_t}}{(1+4at)^2}=\hat\msss\fstop
\]
The last assertion is the definition~\eqref{eq:an:Absorbing} of~$\Defi_t$.
\end{proof}
\end{lemma}

\begin{lemma}[Action on some profiles]\label{l:BESQ}
For every~$a> 0$ and~$t\ge0$,
\begin{equation}\label{eq:BESQ}
\hat P^\lm_t g_a = g_{a_t}\comma \qquad \hat P^\lm_t\car=\car \comma \qquad \hat P^\lm_t h_a = \frac{h_{a_t} }{(1+4at)^2} \comma \qquad \hat P^\lm_t \hat\msss = \hat\msss\fstop
\end{equation}
\begin{proof}
All four functions are in~$\Bpo$, with
\[
g_a(\mrmo)=\car(\mrmo)=1\comma\qquad h_a(\mrmo)=\hat\msss(\mrmo)=0\fstop
\]
For the first and second, by~\eqref{eq:an:Absorbing} and Lemma~\ref{l:an:Transfer},
\[
\hat P^\lm_tg_a=\ttparen{g_{a_t}-g_{1/(4t)}}+1\cdot\Defi_t=g_{a_t}\comma \qquad \hat P^\lm_t\car=\ttparen{\car-g_{1/(4t)}}+1\cdot\Defi_t=\car\fstop
\]
The third and fourth identities in~\eqref{eq:BESQ} are therefore~\eqref{eq:an:Core} and the third identity of~\eqref{eq:an:Transfer}, since the correction term in~\eqref{eq:an:Absorbing} vanishes.
\end{proof}
\end{lemma}

\begin{lemma}[Stability of~$\Bpo$]\label{l:an:Stability}
Let~$\hat f\in\Bpo$, let~$C>0$ be as in Definition~\ref{d:an:Bbo}\ref{i:d:an:Bbo:2} for~$\hat f$, and let~$t\geq 0$. Then:
\begin{enumerate}[$(i)$]
\item\label{i:l:an:Stability:1} $\hat P^{\lm,0}_t\ttabs{\hat f}\leq C \ttparen{\car-\Defi_t}+C\, \hat\msss<\infty$ everywhere on~$\widehat M$; in particular,~$\hat P^{\lm,0}_t\hat f$ and~$\hat P^\lm_t\hat f$ are well-defined everywhere on~$\widehat M$;
\item\label{i:l:an:Stability:2} $\hat P^{\lm,0}_t\hat f\in\Bpo$, with~$\tparen{\hat P^{\lm,0}_t\hat f}(\mrmo)=0$ for every~$t>0$;
\item\label{i:l:an:Stability:3} $\hat P^{\lm}_t\hat f\in\Bpo$, with~$\ttabs{\hat P^\lm_t\hat f}\le C\ttparen{\car+\hat\msss}$ and~$\tparen{\hat P^\lm_t\hat f}(\mrmo)=\hat f(\mrmo)$.
\end{enumerate}
\begin{proof}
For~$t=0$ all assertions are trivial, since~$\Defi_0=0$.
Thus, let~$t>0$.

\ref{i:l:an:Stability:1} Since~$\hat P^{\lm,0}_t$ is order-preserving, the identities~$\hat P^{\lm,0}_t\car=\car-\Defi_t$ and~$\hat P^{\lm,0}_t\hat\msss=\hat\msss$ of~\eqref{eq:an:Transfer} give
\[
\hat P^{\lm,0}_t\ttabs{\hat f}\leq C\,\hat P^{\lm,0}_t\car+C\,\hat P^{\lm,0}_t\hat\msss=C(\car-\Defi_t)+C\hat\msss\fstop
\]

\ref{i:l:an:Stability:2} By~\ref{i:l:an:Stability:1} and~$\Defi_t=g_{1/(4t)}$ in Lemma~\ref{l:an:Transfer}, at every~$(s,x)\in\widehat M$,
\[
\bigl|\hat P^{\lm,0}_t\hat f(s,x)\bigr|\leq C\ttparen{1-e^{-s/(4t)}}+C s\xrightarrow{\ s\downarrow0\ }0\comma
\]
uniformly in~$x$. Thus the limit exists, is uniform in~$x$, and vanishes.
The condition in Definition~\ref{d:an:Bbo}\ref{i:d:an:Bbo:2} holds by~\ref{i:l:an:Stability:1}, since~$\Defi_t\ge0$.

\ref{i:l:an:Stability:3} By~\ref{i:l:an:Stability:1}, since~$\ttabs{\hat f(\mrmo)}\leq C$ (see after Definition~\ref{d:an:Bbo}) and~$0\le\Defi_t\le\car$, we have
\[
\ttabs{\hat P^\lm_t\hat f}\le \hat P^{\lm,0}_t\ttabs{\hat f}+\ttabs{\hat f(\mrmo)}\Defi_t\leq C\ttparen{\car-\Defi_t}+C\hat\msss+C\,\Defi_t=C\ttparen{\car+\hat\msss}\fstop
\]
By~\ref{i:l:an:Stability:2} and~$\Defi_t(\mrmo)=1$, the value at the tip is~$0+\hat f(\mrmo)\cdot 1=\hat f(\mrmo)$.
\end{proof}
\end{lemma}

\begin{proposition}[Semigroup property]\label{p:AbsorptionSG}
$\hat P^\lm_\bullet$ is a conservative Markovian semigroup on~$\Bpo$.

\begin{proof}
$\hat P^\lm_0=\id$ on~$\Bpo$ since~$\Defi_0\equiv 0$.
That~$\hat P^\lm_\bullet\colon \Bpo\to\Bpo$ was shown in Lemma~\ref{l:an:Stability}.

\paragraph{Semigroup property}
Combining the last assertion in Lemma~\ref{l:an:Transfer} with~\eqref{eq:an:Transfer},
\begin{equation*}
\hat P^{\lm,0}_t\Defi_u = \hat P^{\lm,0}_tg_{1/(4u)}=g_{(1/(4u))_t}-g_{1/(4t)}=g_{1/(4(t+u))}-g_{1/(4t)}=\Defi_{t+u}-\Defi_t\comma
\end{equation*}
since, with the same notation as in~\eqref{eq:LebFamily},~$(1/(4u))_t=1/(4u+4t)$.
Rearranging the terms above we obtain the cocycle relation
\begin{equation}\label{eq:p:LebesgueSemigroup:1}
\Defi_{t+u}=\Defi_t+\hat P^{\lm,0}_t\Defi_u \comma \qquad t,u\geq 0\fstop
\end{equation}

Fix~$\hat f \in\Bpo$ and~$t,u>0$.
By the semigroup property and the linearity of~$\hat P^{\lm,0}_\bullet$,
\begin{align*}
\hat P^\lm_t \hat P^\lm_u \hat f
&= \hat P^{\lm,0}_t \tparen{\hat P^{\lm,0}_u \hat f + \hat f(\mrmo)\, \Defi_u} + \tparen{\hat P^\lm_u\hat f}(\mrmo)\, \Defi_t
\\
&= \hat P^{\lm,0}_t\hat P^{\lm,0}_u \hat f + \hat f(\mrmo)\, \hat P^{\lm,0}_t \Defi_u
   + \tparen{\tparen{\hat P^{\lm,0}_u \hat f}(\mrmo) + \hat f(\mrmo)\, \Defi_u(\mrmo)}\, \Defi_t
\\
&= \hat P^{\lm,0}_{t+u} \hat f + \hat f(\mrmo)\, \hat P^{\lm,0}_t \Defi_u + \hat f(\mrmo)\, \Defi_t
\\
&= \hat P^{\lm,0}_{t+u} \hat f + \hat f(\mrmo)\, \Defi_{t+u}
 = \hat P^\lm_{t+u} \hat f \comma
\end{align*}
where in the third equality we used~$\tparen{\hat P^{\lm,0}_u \hat f}(\mrmo)=0$ together with~$\Defi_u(\mrmo)=1$; 
and in the fourth equality we used~\eqref{eq:p:LebesgueSemigroup:1}.

\paragraph{Markovianity and conservativeness}
Let~$\hat f\in \Bpo$ be such that~$0\leq \hat f \leq \car$.
Since~$\hat P^{\lm,0}_\bullet$ is sub-Markovian (hence positivity preserving), and since~$\Defi_t\geq 0$ for every~$t>0$ and~$\hat f(\mrmo)\geq 0$, it follows that~$\hat P^\lm_t \hat f\geq 0$ for every~$t>0$.
Analogously, again since~$\hat P^{\lm,0}_\bullet$ is order-preserving,
\[
\hat P^\lm_t \hat f = \hat P^{\lm,0}_t \hat f + \hat f(\mrmo) \Defi_t \le \hat P^{\lm,0}_t \car + 1 \cdot (\car - \hat P^{\lm,0}_t \car) = \car \fstop
\]

Conservativeness is the second equality in~\eqref{eq:BESQ}.
\end{proof}
\end{proposition}

\paragraph{A stable class for the absorbing extension}
In analogy with~\eqref{eq:Trinorma}, on smooth functions~$\hat \rho\colon \widehat M\to\R$, we introduce the family of weighted seminorms
\begin{equation}\label{eq:trinormLeb}
\trinorm{\hat\rho}_c\eqdef \sup_{\widehat M}\frac{\ttabs{\hat\Delta^\lm \hat\rho}}{h_c} = \sup_{\widehat M}\frac{\ttabs{\hat\Delta^\lm \hat\rho}}{\hat\msss\,\exp(-c\, \hat\msss)} \comma \qquad c>0\comma
\end{equation}
and, for~$0<c\le C<\infty$, the sets
\begin{equation}\label{eq:HatPLeb}
\widehat\msR^\lm_{c,C}\eqdef\set{\hat\rho \in \Cinfty(\widehat M) : \begin{gathered} g_C\le \hat\rho \le g_c \ \text{ on } \widehat M\comma 
\\ 
\hat\rho - g_{1/2}\in W^2_0(\hat\nu^\lm)\comma \trinorm{\hat\rho}_c<\infty\end{gathered}}\comma \qquad \widehat\msR^\lm\eqdef \bigcup_{0<c\le C<\infty} \widehat\msR^\lm_{c,C}\fstop
\end{equation}

Note that~$\hat\rho\in\widehat\msR^\lm_{c,C}$ immediately implies that~$0<\hat\rho\le1$ and that~$\hat\rho\in\Bpo$ with~$\hat\rho(\mrmo)=1$, since~$g_C\le\hat\rho\le g_c$ and~$g_c(\mrmo)=g_C(\mrmo)=1$.
For~$\hat\rho\in\widehat\msR^\lm_{c,C}$ we have~$\ttabs{\hat\Delta^\lm\hat\rho}\le\trinorm{\hat\rho}_c\,h_c$ by~\eqref{eq:trinormLeb}, so that
\begin{equation}\label{eq:an:DeltaPIntegrable}
\hat\Delta^\lm\hat\rho\in L^1 \cap L^\infty(\hat\nu^\lm)\qquad \text{and} \qquad \hat\Delta^\lm\hat\rho\in\Bpo \ \text{ with } \ \tparen{\hat\Delta^\lm\hat\rho}(\mrmo)=0\fstop
\end{equation}

\begin{lemma}\label{l:an:Differences}
For all~$a,b>0$ we have~$g_a-g_b\in W^2_0(\hat\nu^\lm)$ and~$\hat P^{\lm,0}_t\ttparen{g_a-g_b}=g_{a_t}-g_{b_t}$ for every~$t\geq0$.
\begin{proof}
The second statement is a direct consequence of Lemma~\ref{l:an:Transfer}; for the first statement, assume~$a<b$, the other case being symmetric.
Since, by Lemma~\ref{l:an:Core}, the map~$[a,b]\ni\tau\mapsto h_\tau$ is continuous with values in the Hilbert space~$W^2_0(\hat\nu^\lm)$ endowed with the graph norm of~$\hat\Delta^\lm$, it is a $W^2_0(\hat\nu^\lm)$-Bochner integrable map, and satisfies~$g_a-g_b=\int_a^bh_\tau\diff\tau$; thus~$g_a-g_b \in W^2_0(\hat\nu^\lm)$.
\end{proof}
\end{lemma}

\begin{proposition}\label{p:FixedHatP}
For every~$0<c\le C<\infty$ and every~$t>0$,
\begin{equation}\label{eq:p:FixedHatP:0}
\hat P^\lm_t \widehat\msR^\lm_{c,C}\subset \widehat\msR^\lm_{c_t,C_t}\comma \qquad \trinorm{\hat P^\lm_t \hat\rho}_{c_t}\leq \frac{\trinorm{\hat\rho}_c}{(1+4ct)^2}\leq \trinorm{\hat\rho}_c \comma \qquad \hat\rho\in\widehat\msR^\lm_{c,C} \fstop
\end{equation}
In particular,~$\hat P^\lm_t\widehat\msR^\lm\subset\widehat\msR^\lm$.

\begin{proof}
Fix~$\hat\rho\in\widehat\msR^\lm_{c,C}$ and write
\begin{equation}\label{eq:an:Splitting}
\hat\rho=g_{1/2}+\hat r\comma \qquad \hat r\eqdef\hat\rho-g_{1/2}\in W^2_0(\hat\nu^\lm)\comma \qquad \hat r(\mrmo)=0\comma
\end{equation}
so that, by~\eqref{eq:an:Absorbing} and Lemma~\ref{l:BESQ},
\begin{equation}\label{eq:an:pt}
\hat\rho_t\eqdef\hat P^\lm_t\hat\rho=g_{(1/2)_t}+\hat P^{\lm,0}_t\hat r\fstop
\end{equation}

In particular~$\hat\rho_t$ is smooth on~$\widehat M$, the first summand being explicit and the second one being smooth by parabolic regularity, cf.~\eqref{eq:P0}.

\paragraph{Two-sided bound} $\hat P^\lm_t$ is linear and order-preserving on~$\Bpo$: linearity is clear from~\eqref{eq:an:Absorbing}, and the positivity argument in the proof of Proposition~\ref{p:AbsorptionSG} does not use the bound~$\hat f\le\car$.
Since~$g_C\le\hat\rho\le g_c$, Lemma~\ref{l:BESQ} gives at once
\[
g_{C_t}=\hat P^\lm_tg_C\, \leq\, \hat\rho_t\, \leq\, \hat P^\lm_tg_c = g_{c_t}\fstop
\]

\paragraph{Commutation} 
We claim that
\begin{equation}\label{eq:CommutationLeb}
\hat\Delta^\lm \hat\rho_t = \hat P^\lm_t \hat\Delta^\lm\hat\rho\fstop
\end{equation}
Indeed, on the second summand~$\hat r\in W^2_0(\hat\nu^\lm)$ in~\eqref{eq:an:Splitting},
\begin{equation}\label{p:FixedHatP:5}
\hat\Delta^\lm\hat P^{\lm,0}_t\hat r=\hat P^{\lm,0}_t\hat\Delta^\lm\hat r
\end{equation}
follows from the spectral theorem for the self-adjoint operator~$\tparen{\hat\Delta^\lm,W^2_0(\hat\nu^\lm)}$, both sides being identified with their smooth versions; while on the first summand~$g_{1/2}$ in~\eqref{eq:an:Splitting} it is the identity
\begin{equation}\label{p:FixedHatP:6}
\hat\Delta^\lm g_{(1/2)_t}
= 4\tparen{\tfrac12}_t^2\,h_{(1/2)_t} = \hat P^{\lm,0}_t( h_{1/2} ) 
= \hat P^{\lm,0}_t \hat\Delta^\lm g_{1/2}\comma
\end{equation}
where the three equalities follow, respectively, from the first equality in~\eqref{eq:an:RadialAction} together with the definition~\eqref{eq:LebFamily} of~$a_t$ with~$a=1/2$, from~\eqref{eq:an:Core}, and again from the first equality in~\eqref{eq:an:RadialAction} with~$a=1/2$.
Adding~\eqref{p:FixedHatP:5} and~\eqref{p:FixedHatP:6}, and observing that~$\hat\Delta^\lm\hat\rho$ vanishes at~$\mrmo$ by~\eqref{eq:an:DeltaPIntegrable}, so that~$\hat P^\lm_t$ and~$\hat P^{\lm,0}_t$ agree on it, yields~\eqref{eq:CommutationLeb}.

\paragraph{Bound on~$\hat\Delta^\lm\hat\rho_t$}
In light of~\eqref{eq:CommutationLeb}, order preservation and Lemma~\ref{l:BESQ} give
\[
\ttabs{\hat\Delta^\lm \hat\rho_t}=\ttabs{\hat P^\lm_t\hat\Delta^\lm\hat\rho} \le \hat P^\lm_t\ttabs{\hat\Delta^\lm\hat\rho}\le \trinorm{\hat\rho}_c\, \hat P^\lm_t h_c = \frac{\trinorm{\hat\rho}_c}{(1+4ct)^2}\ h_{c_t}\comma
\]
which is the asserted bound on~$\trinorm{\hat\rho_t}_{c_t}$.

\paragraph{$W^2_0$-regularity} By~\eqref{eq:an:pt},
\[
\hat\rho_t-g_{1/2}=\hat P^{\lm,0}_t\hat r+\ttparen{g_{(1/2)_t}-g_{1/2}}\fstop
\]
The first summand lies in~$W^2_0(\hat\nu^\lm)=\dom{\hat\Delta^\lm}$ since the semigroup~$\hat P^{\lm,0}_\bullet$ preserves the domain of its generator; the second one lies in~$W^2_0(\hat\nu^\lm)$ by Lemma~\ref{l:an:Differences}.
Hence~$\hat\rho_t\in\widehat\msR^\lm_{c_t,C_t}$.
\end{proof}
\end{proposition}

\begin{remark}[The case~$\hat\rho=g_a$]\label{r:an:Example}
For~$\hat\rho\eqdef g_a$ one may take~$c=C=a$ (indeed,~$g_a\in\widehat\msR^\lm_{c,C}$ for all~$0<c\le a\le C$),~$\trinorm{g_a}_a=4a^2$ by the first equality in~\eqref{eq:an:RadialAction} and the definition~\eqref{eq:trinormLeb} of~$\trinorm{\emparg}_a$. The first equality in~\eqref{eq:BESQ} then yields~$\hat P_t^{\lm} \hat\rho=g_{a_t}$ with
$\trinorm{g_{a_t}}_{a_t}=4a_t^2=4a^2/(1+4at)^2=\trinorm{g_a}_a/(1+4at)^2$.
In particular, the first bound in~\eqref{eq:p:FixedHatP:0} is attained, hence sharp.
\end{remark}

\subsection{Exponential cylinder functions}\label{ss:ExpCyl}
We are finally ready to introduce the class of exponential cylinder functions on which we will prove essential self-adjointness of the generators.

\subsubsection{The Gamma case}
Let~$\widehat\msR^\gm$ be as in~\eqref{eq:HatR} and define, for every~$\hat\varrho\in\widehat\msR^\gm$, the function
\begin{equation}\label{eq:PhiDefinition}
\hat\varphi^\gm_{\hat\varrho} \eqdef -\hat \msss^{-1}\log\ttparen{1-\hat \varrho} \fstop
\end{equation}

\begin{lemma}\label{l:PhiGamma}
For every~$\hat\varrho\in\widehat\msR^\gm$ one has~$\hat\varphi^\gm_{\hat\varrho} \in \mcC^\infty(\widehat M) \cap \mcC_b(\widehat M)$ with
\begin{equation}\label{eq:PhiBounds}
0 \le \hat\varphi^\gm_{\hat\varrho}\le \frac{ \trinorm{\hat \varrho}}{1- \norm{\hat\varrho}_{L^\infty}}\defeq K_{\hat\varrho}<\infty \fstop
\end{equation}
Furthermore,~$\hat\varrho\mapsto \hat\varphi^\gm_{\hat\varrho}$ is non-decreasing.
\begin{proof}
By~\eqref{eq:HatR} we have~$0\le\hat\varrho\le\norm{\hat\varrho}_{L^\infty}<1$ pointwise on~$\widehat M$. 
Hence~$\car-\hat\varrho$ is a smooth, strictly positive function on~$\widehat M$, and~$\hat\varphi^\gm_{\hat\varrho}\in\Cinfty(\widehat M)$ since~$\hat\msss>0$ on~$\widehat M$.
The inequality~$0\le -\log(1-t)\le \tfrac{t}{1-t}$, with~$t\in[0,1)$, together with~$0\le \hat\varrho\le\trinorm{\hat\varrho}\, \hat\msss$ {(by~\eqref{eq:Trinorma}) and~$1-\hat\varrho\ge 1-\norm{\hat\varrho}_{L^\infty}$}, gives
\[
0 \le -\hat\msss^{-1}\log\ttparen{1-\hat \varrho} \le  \hat\msss^{-1} \, \frac{\hat \varrho}{1-\hat \varrho} \le \frac{ \trinorm{\hat \varrho}}{1- \norm{\hat\varrho}_{L^\infty}}\comma 
\]
which is~\eqref{eq:PhiBounds}.
In particular~$\hat\varphi^\gm_{\hat\varrho}$ is bounded, hence in~$\mcC_b(\widehat M)$.
Monotonicity is immediate from~\eqref{eq:PhiDefinition}.
\end{proof}
\end{lemma}

By Lemma~\ref{l:PhiGamma} and~\eqref{eq:FundAugmentedCyl}, the functional~$\tparen{\hat\varphi^\gm_{\hat\varrho}}^\trid$ is well-defined, with~$0\le \tparen{\hat\varphi^\gm_{\hat\varrho}}^\trid(\mu)\le K_{\hat\varrho}\,\mu M<\infty$ for every~$\mu\in\msM$. This allows us to set
\begin{equation}\label{eq:uRho}
u^{\hat\varrho}\eqdef \exp\tbraket{-\tparen{\hat\varphi^\gm_{\hat\varrho}}^\trid} \comma \qquad \hat\varrho\in\widehat\msR^\gm\comma
\end{equation}
and
\begin{equation}\label{eq:UGamma}
\mcU^\gm_0 \eqdef \tset{u^{\hat\varrho} : \hat\varrho \in \widehat\msR^\gm}\fstop
\end{equation}
We denote by~$\mcU^\gm$ the linear span of~$\mcU^\gm_0$.
Since~$\hat\varphi^\gm_{\hat\varrho} \ge 0$, we have~$0<u^{\hat\varrho}\le \car$.
In particular, functions in~$\mcU^\gm$ are bounded and thus~$\mcU^\gm \subset L^1 \cap L^\infty(\GP{\theta,\nu})$.

\begin{lemma}\label{l:IndependenceU} $\mcU_0^\gm$ is a linearly independent subset of~$L^2(\GP{\theta,\nu})$.

\begin{proof}
We show that, if~$\hat \varrho_1, \dots, \hat \varrho_n \in \widehat \msR^\gm$ are pairwise distinct and~$\lambda_1, \dots, \lambda_n\in\R$ satisfy~$\sum_{k} \lambda_k u^{\hat\varrho_k} =0$ in~$L^2(\GP{\theta, \nu})$, then~$\lambda_1=\dotsb=\lambda_n=0$.

Write~$u\eqdef \sum_{k=1}^n\lambda_k u^{\hat\varrho_k}$.

\nparagraph{Step 1: from~$\GP{\theta,\nu}$-a.e.\ to everywhere on~$\msM^\pa \cup \set{\zero}$.}
By Lemma~\ref{l:PhiGamma} we have~$\hat\varphi^\gm_{\hat\varrho_k}\in\mcC_b(\widehat M)$, so that~$u$ is~$\T_\mrma$-continuous on~$\msM^\pa$ by Lemma~\ref{l:tauacont}.
Assume~$u(\mu_0)\neq0$ for some~$\mu_0\in\msM^\pa$. 
Then~$\GP{\theta,\nu}\ttparen{\ttset{u\neq0}\cap\msM^\pa}>0$ since~$\ttset{u\neq0}\cap\msM^\pa$ is a relatively~$\T_\mrma$-open subset of~$\msM^\pa$ containing~$\mu_0 \in \msM^\pa \subset\T_\mrma\text{-}\supp (\GP{\theta, \nu})$ by Proposition~\ref{p:supp}. This contradicts~$u=0$~$\GP{\theta, \nu}$-a.e.. This proves that~$u=0$ on~$\msM^\pa$. 
Since~$0\le(\hat\varphi^\gm_{\hat\varrho_k})^\trid(q^{-1}\delta_x)\le K_{\hat\varrho_k}/q$ by~\eqref{eq:PhiBounds}, for every~$x\in M$ we have~$0=u(q^{-1}\delta_x)\to\sum_k\lambda_k=u(\boldsymbol{0})$ as~$q\to\infty$, so that~$u(\boldsymbol{0})=0$.

\nparagraph{Step 2: evaluation on finite measures.}
Let~$N \in \N$ and~$\ttset{(s_j, x_j)}_{j=1}^N \subset \widehat M$ with pairwise distinct~$x_j$, and set~$\mu\eqdef \sum_{j=1}^N s_j \delta_{x_j} \in \msM^\pa$.
Evaluating~$u=0$ at~$\mu$ gives
\begin{equation}\label{eq:FiniteEvaluation}
u(\mu) =\sum_{k=1}^n \lambda_k \exp\tbraket{-\tparen{\hat\varphi^\gm_{\hat\varrho_k}}^\trid(\mu)} = \sum_{k=1}^n \lambda_k \prod_{j=1}^N \tparen{1-\hat \varrho_k(s_j, x_j)} =0 \fstop
\end{equation}
Approximating any family~$\ttset{(s_j, x_j)}_{j=1}^N \subset \widehat M$,~$N\in\N$, with a sequence $\tparen{\ttset{(s_j^h, x_j^h)}_{j=1}^N}_h \subset \widehat M^N$ with pairwise distinct~$x_j^h$ as above, by continuity of~$\hat \varrho_k$, we get
\[
\sum_{k=1}^n \lambda_k \bigotimes_{j=1}^N (1-\hat \varrho_k) =0 \quad \text{ on } \widehat M^N\fstop
\]
Also using the identity~$0=u(\boldsymbol{0})=\sum_{k=1}^n \lambda_k$, we obtain, for every polynomial~$p$ on~$\R^m$, for every~$m\in\N$,
\[
\sum_{k=1}^n \lambda_k\, p\tparen{(1-\hat \varrho_k)(\hat x_1), \dots, (1-\hat \varrho_k)(\hat x_m)}=0 \comma \qquad (\hat x_1,\dots,\hat x_m)\in\widehat M^m
\fstop
\]
Since the functions~$\{(1-\hat \varrho_k)\}_{k=1}^n$ are pairwise distinct, we can find~$m \in \N$ and points~$\hat x_1, \dots, \hat x_m \in \widehat M$ such that, setting~$v_k\eqdef \tseq{(1-\hat \varrho_k)(\hat x_1), \dots, (1-\hat \varrho_k)(\hat x_m)}$, we have~$v_k\neq v_\ell$ for every~$k\neq \ell$.
For every~$k=1, \dots, n$, let~$p_k$ be a polynomial on~$\R^m$ such that~$p_k(v_k)=1$ and~$p_k(v_{\ell})=0$ for every~$\ell \ne k$.
Then
\[
0 = \sum_{k=1}^n \lambda_k\, p_i(v_k)= \lambda_i \comma \qquad i=1, \dots, n\fstop \qedhere
\]
\end{proof}
\end{lemma}

As an immediate consequence of Lemma~\ref{l:IndependenceU}, we further have the following.

\begin{corollary}
The map~$\widehat\msR^\gm\ni\hat\varrho\mapsto u^{\hat\varrho}$ is injective.
\end{corollary}

\begin{lemma}\label{l:DensityU}
$\mcU^\gm$ is a dense subspace of~$L^2(\GP{\theta,\nu})$.

\begin{proof}
Let~$\mcV$ be the linear span of
\[
\mcV_0 \eqdef \set{ e^{-f^\trid} : f \in \mcC^\infty(M)^+} \fstop
\]
Since~$f^\trid$ is~$\T_\mrmn$-continuous and non-negative for~$f\in\mcC^\infty(M)^+$, we have~$\mcV\subseteq \mcC_b(\msM,\T_\mrmn)$; furthermore,~$\mcV$ is a unital subalgebra and separates the points of~$\msM$.
Hence~$\mcV$ is dense in~$L^2(\GP{\theta,\nu})$, see e.g.~\cite[Lem.~2.1.27]{Sav22}, and it suffices to approximate every element of~$\mcV_0$ in~$L^2(\GP{\theta,\nu})$ by a sequence in~$\mcU^\gm_0$.

Let therefore~$f \in \mcC^\infty(M)^+$.
Let~$(\chi_n)_n \subset \Cc^\infty(\R^+)$ be the truncations~\eqref{eq:chin0}, so that~$0\le\chi_n\le\car$, $\supp\chi_n\subset[1/n,2n]$, and~$\chi_n\to\car$ pointwise on~$\R^+$.
Further let~$(\psi_n)_{n\ge3} \subset \mcC^\infty(\R^+_0)$ be non-negative, non-decreasing,~$1$-Lipschitz functions with
\[
\psi_n(t) = t \ \text{ if } t \in [0, 1-2/n]\comma \quad \psi_n(t) \le t \ \text{ if } t \in [1-2/n, 1]\comma \quad \psi_n(t) = 1-1/n \ \text{ if } t \ge 1 \fstop
\]
In particular~$\psi_n(0)=0$ and
\[
0 < \psi_n(t) \leq t \wedge ( 1-1/n) \comma \qquad t \in \R^+ \fstop
\]
For~$(s,x) \in \widehat M$ set
\[
\hat \sigma_n (s,x)\eqdef 1-e^{-s\chi_n(s)f(x)}\comma \quad \hat\varrho(s,x) \eqdef 1-e^{-sf(x)}\comma \qquad \text{and} \qquad \hat \varrho_n \eqdef \psi_n \circ \hat\sigma_n \fstop
\]

Clearly~$0 \le \hat\sigma_n < 1$, $0\le \hat \varrho <1$, and
\[
\hat\varphi^\gm_{\hat\varrho}(s,x) \eqdef -\tfrac1s\log\tparen{1-\hat\varrho(s,x)}= f(x)\comma \qquad (s,x) \in \widehat M \fstop
\]
Since~$\chi_n$ is compactly supported in~$\R^+$ and~$M$ is compact, $\hat\sigma_n$~is compactly supported in~$\widehat M$, so that~$\hat \sigma_n\in \Cc^\infty(\widehat M)$.
Furthermore,~$0 \le \hat \varrho_n \le 1-1/n$ and the function~$\hat\varrho_n$ vanishes wherever~$\hat\sigma_n$ does; therefore~$\hat\varrho_n$ is compactly supported in~$\widehat M$ as well, and~$\hat \varrho_n\in \Cc^\infty(\widehat M) \subset W^2_0(\hat\nu^\gm)$.
The compact-support property also gives~$\trinorm{\hat\varrho_n}<\infty$.
In particular~$(\hat \varrho_n)_n \subset \widehat \msR^\gm$.

We have, for every~$(s,x) \in \widehat M$, that
\begin{align*}
\ttabs{\hat \varrho_n(s,x) - \hat \varrho(s,x)} &\le \ttabs{ (\psi_n \circ \hat \sigma_n)(s,x) - (\psi_n \circ \hat \varrho)(s,x) } + \ttabs{(\psi_n \circ \hat \varrho)(s,x) - \hat \varrho(s,x)}
\\
& \le \ttabs{\hat \sigma_n(s,x) - \hat \varrho(s,x)} + \ttabs{(\psi_n \circ \hat \varrho)(s,x) - \hat \varrho(s,x)} \xrightarrow{n\to\infty} 0 \comma
\end{align*}
where we used that~$\psi_n$ is~$1$-Lipschitz, that~$\chi_n\to\car$ pointwise, and that~$\psi_n(t)=t$ as soon as~$t\le 1-2/n$, which holds eventually since~$\hat\varrho(s,x)<1$.
By continuity of~$t\mapsto -\log(1-t)$ on~$[0,1)$, this proves that
\[
\nlim \hat\varphi^\gm_{\hat\varrho_n}(s,x) = -\tfrac{1}{s} \log\tparen{1 - \hat\varrho(s,x)} = f(x)  \comma \qquad (s,x) \in \widehat M \fstop
\]
Moreover, since~$\hat\varrho\mapsto\hat\varphi^\gm_{\hat\varrho}$ is non-decreasing by Lemma~\ref{l:PhiGamma} and~$\hat\varrho_n\le\hat\sigma_n$,
\[
0 \le \hat\varphi^\gm_{\hat\varrho_n} \leq \chi_n \otimes f \leq \car\otimes f \fstop
\]
Since~$f\in L^1(\mu)$ for every~$\mu\in\msM^\pa$,
dominated convergence in~$L^1(\mu)$ with dominating function~$f$ gives
\[
\tparen{\hat\varphi^\gm_{\hat\varrho_n}}^\trid(\mu) \xrightarrow{n\to\infty} f^\trid(\mu) \comma \qquad \mu \in \msM^\pa \fstop
\]
Therefore~$u^{\hat\varrho_n}\to e^{-f^\trid}$ pointwise, everywhere on~$\msM^\pa$, thus~$\GP{\theta,\nu}$-a.e., since~$\GP{\theta,\nu}$ is concentrated on~$\msM^\pa$.
Since~$0<u^{\hat\varrho_n}, e^{-f^\trid}\le\car$, by dominated convergence in~$L^1(\GP{\theta,\nu})$ with dominating function~$4\cdot\car \in L^1(\GP{\theta,\nu})$,
\[
\tnorm{ e^{-f^\trid} - u^{\hat\varrho_n} }^2_{L^2(\GP{\theta,\nu})} \xrightarrow{n\to\infty} 0 \comma
\]
which concludes the proof.
\end{proof}
\end{lemma}

\subsubsection{The Lebesgue case}
Let~$\widehat\msR^\lm$ be as in~\eqref{eq:HatPLeb} and define, for every~$\hat\rho\in\widehat\msR^\lm$, the function
\begin{equation}\label{eq:PsiDefinition}
\hat\varphi^\lm_{\hat\rho} \eqdef -\hat \msss^{-1}\log \hat\rho \comma
\end{equation}
so that, if~$\hat\rho\in\widehat\msR^\lm_{c,C}$ with~$0<c\le C<\infty$,~$0< c\le\hat\varphi^\lm_{\hat\rho}\le C$, since $\hat\rho$ satisfies the two-sided bound in~\eqref{eq:HatPLeb} and by definition~\eqref{eq:LebFamily} of~$g_a$ with~$a=c,C$.
In particular,~$\hat\varphi^\lm_{\hat\rho}\in\Cinfty(\widehat M)\cap\mcC_b(\widehat M)$, and~$0 \le c\,\mu M\le \tparen{\hat\varphi^\lm_{\hat\rho}}^\trid(\mu)\le C\,\mu M$ for every~$\mu\in\msM^\pa$.
In analogy with~\eqref{eq:uRho}, this allows us to set
\begin{equation}\label{eq:uRhoLeb}
v^{\hat\rho}\eqdef \exp\tbraket{-\tparen{\hat\varphi^\lm_{\hat\rho}}^\trid}\comma \qquad \hat\rho\in\widehat\msR^\lm\comma
\end{equation}
and
\begin{equation}\label{eq:ULeb}
\mcU^\lm_0\eqdef \tset{v^{\hat\rho} : \hat\rho \in \widehat\msR^\lm} \fstop
\end{equation}

We denote by~$\mcU^\lm$ its linear span. For any~$\hat \rho \in  \widehat\msR^\lm_{c,C}$,~$q \in [1,\infty)$, we can compute
\[
\int_{\msM} (v^{\hat \rho})^q \diff \LP{\theta, \nu} \le \int_{\msM}e^{-q c\car^\trid} \diff \LP{\theta, \nu} = \int_0^\infty e^{-q ct} \diff \lambda_\theta(t) = (qc)^{-\theta} \comma
\]
where we have used that~$(\hat\varphi^\lm_{\hat\rho})^\trid\ge c\,\car^\trid$ on~$\msM^\pa$, that~$\LP{\theta,\nu}$ is concentrated on~$\msM^\pa$, and~\eqref{eq:LebPushForward}.
As a consequence,~$\mcU^\lm \subset L^q(\LP{\theta, \nu})$ for every~$q \in [1,\infty]$.

\begin{lemma}[Ground-state transformation]\label{l:GroundState}
Multiplication by~$g_{1/2}^{-1}$ is a unitary operator~$L^2(\hat\nu^\lm)\to L^2(\hat\nu^\gm)$, and
\begin{equation}\label{eq:GroundStateOneParticle}
g_{1/2}^{-1}\, \hat\Delta^\lm\, g_{1/2} = \hat\Delta^\gm + \hat\msss
\end{equation}
as differential operators on~$\Cinfty(\widehat M)$.
Furthermore,~$ g_{1/2}\hat\varrho\in W^2_0(\hat\nu^\lm)$ for every~$\hat\varrho\in\widehat\msR^\gm$.

\begin{proof}
Unitarity is straightforward.
For~\eqref{eq:GroundStateOneParticle}, it is enough to use the definitions in~\eqref{eq:WeightedLaplacianParabolic} and~\eqref{eq:WeightedLaplacianParabolicLeb}.
For the last assertion, set~$\hat r\eqdef g_{1/2}\hat\varrho$; since~$\hat\varrho \in L^2(\hat \nu^\gm)$ and multiplication by~$g_{1/2}$ is unitary from~$L^2(\hat\nu^\gm)$ to~$L^2(\hat\nu^\lm)$, we have that~$\hat r \in L^2(\hat\nu^\lm)$.
We can compute
\begin{align*}
\int_{\widehat M} \tabs{\nabla^{\hat g}\hat r}^2_{\hat g}\diff\hat\nu^\lm &= \int_{\widehat M}\tabs{g_{1/2}\ttparen{\nabla^{\hat g}\hat\varrho-\tfrac12\hat\varrho\,\nabla^{\hat g}\hat\msss}}^2_{\hat g}\diff\hat\nu^\lm
\\
& \le 2 \int_{\widehat M} \tabs{\nabla^{\hat g}\hat \varrho}^2_{\hat g} \diff \hat \nu^\gm + \frac{1}{2} \int_{\widehat M} \hat \varrho^2 \tabs{\nabla^{\hat g}\hat \msss}^2_{\hat g}  \diff \hat \nu^\gm
\\
& \le 2 \int_{\widehat M} \tabs{\nabla^{\hat g}\hat \varrho}^2_{\hat g} \diff \hat \nu^\gm + 2\trinorm{\hat \varrho}^2 \int_{\widehat M} \hat \msss^3 \diff \hat \nu^\gm < \infty \comma
\end{align*}
where we have used that~$\tabs{\nabla^{\hat g}\hat\msss}^2_{\hat g}=4\hat\msss$ by~\eqref{eq:gradnorm} and the inequality~$\hat\varrho\le\trinorm{\hat\varrho}\, \hat\msss$; the terms in the last estimate are finite by the inclusion~$\widehat\msR^\gm\subset  W^1(\hat\nu^\gm)$ and the definition of~$\hat \nu^\gm$ in~\eqref{eq:ParabolicWeight}.
By~\eqref{eq:GroundStateOneParticle} and the definition of~$\trinorm{\emparg}$,
\[
\ttabs{\hat\Delta^\lm\hat r}=g_{1/2}\,\ttabs{\ttparen{\hat\Delta^\gm+\hat\msss}\hat\varrho}\le \trinorm{\hat\varrho}\,g_{1/2}\ttparen{\hat\msss+\hat\msss^2}\comma
\]
so that
\[
\tnorm{\hat\Delta^\lm\hat r}^2_{L^2(\hat\nu^\lm)}\le\trinorm{\hat\varrho}^2\int_{\widehat M}\ttparen{\hat\msss+\hat\msss^2}^2\diff\hat\nu^\gm<\infty
\]
again by~\eqref{eq:ParabolicWeight}.

It remains to prove that~$\hat r\in W^1_0(\hat\nu^\lm)$. Let~$(\chi_n)_n$ be the truncations~\eqref{eq:chin0} and set~$\hat r_n\eqdef \chi_n\hat r\in\Cc^\infty(\widehat M)$.
Then~$\norm{\hat r-\hat r_n}^2_{L^2(\hat\nu^\lm)}=\int_{\widehat M}(1-\chi_n)^2\hat\varrho^2\diff\hat\nu^\gm\to0$ by dominated convergence, with dominating function~$\hat\varrho^2\in L^1(\hat\nu^\gm)$.
Furthermore, also using~\eqref{eq:gradnorm},
\begin{align*}
\int_{\widehat M}\tabs{\nabla^{\hat g}\ttparen{\hat r-\hat r_n}}^2_{\hat g}\diff\hat\nu^\lm &\le 2\int_{\widehat M}(1-\chi_n)^2\tabs{\nabla^{\hat g}\hat r}^2_{\hat g}\diff\hat\nu^\lm + 8\int_{\widehat M}\hat\msss\,\ttabs{\chi_n'}^2\hat\varrho^2\diff\hat\nu^\gm
\\
&\le 2\int_{\widehat M}(1-\chi_n)^2\tabs{\nabla^{\hat g}\hat r}^2_{\hat g}\diff\hat\nu^\lm + 8\theta\trinorm{\hat\varrho}^2\!\!\int_0^\infty\!\! s^2\ttabs{\chi_n'(s)}^2e^{-s}\diff s\comma
\end{align*}
where we used~$\hat\varrho\le\trinorm{\hat\varrho}\, \hat\msss$ and~\eqref{eq:ParabolicWeight}.
The first summand vanishes as~$n\to\infty$ by dominated convergence, with dominating function~$\tabs{\nabla^{\hat g}\hat r}^2_{\hat g} \in L^1(\hat\nu^\lm)$; the second one is bounded, by~\eqref{eq:chin0}, by
\[
8\theta\trinorm{\hat\varrho}^2\braket{4n^2\!\!\int_{0}^{2/n}\!\!\! s^2\diff s + \frac{4}{n^2}\int_0^\infty\!\! s^2e^{-s}\diff s} = 8\theta\trinorm{\hat\varrho}^2\braket{\frac{32}{3n}+\frac{8}{n^2}}\xrightarrow{\,n\to\infty\,}0\fstop
\]
Hence~$\hat r_n\to\hat r$ in~$W^1(\hat\nu^\lm)$, so that~$\hat r\in W^1_0(\hat\nu^\lm)$ and, by the above,~$\hat r\in W^2_0(\hat\nu^\lm)$.
\end{proof}
\end{lemma}

Let now~$\phi(\mu)\eqdef e^{-\mu M/2}$ be as in the proof of Corollary~\ref{cor:closgamma}, so that~$\GP{\theta,\nu}=\phi^2\LP{\theta,\nu}$ by~\eqref{eq:gavsleb} and multiplication~$\mathsf T_\phi\colon u \mapsto \phi u$ is unitary from~$L^2(\GP{\theta,\nu})$ onto~$L^2(\LP{\theta,\nu})$. Then, for~$\hat\varrho\in\widehat\msR^\gm$, set~$\hat\rho\eqdef g_{1/2}\,(\car-\hat\varrho)$; by Lemma~\ref{l:DensityULeb}$(i)$ below,~$\hat\rho\in\widehat\msR^\lm$, so that~$v^{\hat\rho}$ is defined by~\eqref{eq:uRhoLeb}, and
\begin{equation}\label{eq:LebVsGamma}
\phi\,u^{\hat\varrho} = v^{\hat\rho} \quad \text{on~$\msM^\pa$, hence} \quad \mathsf T_\phi u^{\hat\varrho} = v^{\hat\rho} \ \text{in } L^2(\LP{\theta,\nu})\comma \quad \text{since } \hat\varphi^\lm_{\hat\rho}=\tfrac12+\hat\varphi^\gm_{\hat\varrho} \text{ on } \widehat M\fstop
\end{equation}

\begin{lemma}\label{l:DensityULeb}
The following assertions hold:
\begin{enumerate*}[$(i)$]
\item for every~$\hat \varrho \in\widehat\msR^\gm$, the function~$\hat\rho$ in~\eqref{eq:LebVsGamma} satisfies~$\hat\rho\in \widehat\msR^\lm_{1/2,\,1/2+K_{\hat\varrho}}$ with~$K_{\hat\varrho}$ as in~\eqref{eq:PhiBounds}, and~$\trinorm{\hat\rho}_{1/2}\le 1+\trinorm{\hat\varrho}$;

\item in particular, the map $\hat\varrho \mapsto \hat\rho\eqdef g_{1/2}\,(\car-\hat\varrho)$ as in~\eqref{eq:LebVsGamma} sends~$\widehat\msR^\gm$ into~$\widehat\msR^\lm$;

\item $\mathsf T_\phi\,\mcU^\gm\subset\mcU^\lm$;

\item the space~$\mcU^\lm$ is dense in~$L^2(\LP{\theta,\nu})$;

\item $\mcU^\lm_0$ is a linearly independent subset of~$L^2(\LP{\theta,\nu})$;

\item the map~$\widehat\msR^\lm\ni\hat\rho\mapsto v^{\hat\rho}$ is injective.
\end{enumerate*}

\begin{proof}
Let~$\hat\varrho\in\widehat\msR^\gm$ and~$\hat\rho$ be as in~\eqref{eq:LebVsGamma}; clearly~$\hat\rho\in\Cinfty(\widehat M)$.

\paragraph{Two-sided bound}
Since~$\hat \varrho \ge 0$, we have~$\hat\rho\le g_{1/2}$; since~$\hat\varphi^\gm_{\hat\varrho}\le K_{\hat\varrho}$ by~\eqref{eq:PhiBounds}, we get~$\car-\hat\varrho=\exp\tbraket{-\hat\msss\, \hat\varphi^\gm_{\hat\varrho}}\ge g_{K_{\hat\varrho}}$, i.e.~$\hat\rho\geq g_{1/2+K_{\hat\varrho}}$.

\paragraph{Graph norm}
By~\eqref{eq:GroundStateOneParticle},
\[
\hat\Delta^\lm\hat\rho = g_{1/2}\tparen{\hat\Delta^\gm+\hat\msss}(\car-\hat\varrho) = g_{1/2}\tparen{-\hat\Delta^\gm\hat\varrho + \hat\msss(\car-\hat\varrho)}\comma
\]
so that~$\ttabs{\hat\Delta^\lm\hat\rho}\le \tparen{\trinorm{\hat\varrho}+1}\hat\msss\, g_{1/2}=\tparen{1+\trinorm{\hat\varrho}}h_{1/2}$, i.e.~$\trinorm{\hat\rho}_{1/2}\le1+\trinorm{\hat\varrho}$ by~\eqref{eq:trinormLeb}.

\paragraph{Dirichlet condition}
By the last assertion in Lemma~\ref{l:GroundState}, we have $\hat\rho-g_{1/2}=-g_{1/2}\hat\varrho\in W^2_0(\hat\nu^\lm)$.
Together with the previous arguments, this shows that~$\hat\rho\in\widehat\msR^\lm_{1/2,1/2+K_{\hat\varrho}}$ by~\eqref{eq:HatPLeb}. 
Combining this with~\eqref{eq:LebVsGamma} and linearity, we conclude~$\mathsf T_\phi\mcU^\gm\subset\mcU^\lm$.

\paragraph{Density}
$\mcU^\gm$ is dense in~$L^2(\GP{\theta,\nu})$ by Lemma~\ref{l:DensityU} and~$\mathsf T_\phi$ is unitary, hence~$\mathsf T_\phi\mcU^\gm$ is dense in~$L^2(\LP{\theta,\nu})$, and thus so is the (larger) set~$\mcU^\lm$.

\paragraph{Linear independence and injectivity}
The argument in the proof of Lemma~\ref{l:IndependenceU} applies verbatim, with~$\car-\hat\varrho_k$ replaced by~$\hat\rho_k$ and~$\GP{\theta,\nu}$ by~$\LP{\theta,\nu}$.

Indeed: 
\begin{enumerate*}[$(a)$]
\item functions in~$\mcU^\lm_0$ are~$\T_\mrma$-continuous on~$\msM^\pa$ by Lemma~\ref{l:tauacont}, since $\hat\varphi^\lm_{\hat\rho}\in\mcC_b(\widehat M)$ as noted after~\eqref{eq:PsiDefinition}; 

\item the measure~$\LP{\theta,\nu}$ is concentrated on~$\msM^\pa$ and~$\msM^\pa\subset\T_\mrma\text{-}\supp \LP{\theta,\nu}$ by Proposition~\ref{p:supp}; 

\item for every~$\hat\rho\in\widehat\msR^\lm$ and~$x\in M$, we have~$v^{\hat\rho}(q^{-1}\delta_x)=\hat\rho(q^{-1},x)\to1=v^{\hat\rho}(\boldsymbol{0})$ as~$q\to\infty$, which gives Step~1; 

\item evaluating a vanishing linear combination at~$\mu=\sum_{j=1}^Ns_j\delta_{x_j}$,~$N \in \N$, with pairwise distinct~$x_j$ gives $\sum_{k=1}^n\lambda_k\prod_{j=1}^N\hat\rho_k(s_j,x_j)=0$, and~$\sum_k\lambda_k=0$ at~$\mu=\zero$; 

\item the rest of the proof only uses that the~$\hat\rho_k$ are pairwise distinct continuous functions on~$\widehat M$.
\end{enumerate*}

\end{proof}
\end{lemma}

\subsection{The generators on the exponential cylinder functions}\label{ssec:4}
Given a smooth function~$\hat f \in \Cinfty(\widehat M)$, we define its \emph{flux} as
\begin{equation}\label{eq:Flux} 
\mssF(\hat f)\eqdef 4\theta \lim_{s\downarrow0}\int_M \partial_s \hat f(s,x) \diff\nu(x)
\end{equation}
whenever the limit exists. For~$\sharp=\lm, \gm$, we show in the next proposition that the flux exists for every function~$\hat f \in \widehat \msR^\sharp$, and we express~$ \mssF(\hat f)$ as minus the~$\hat\nu^\sharp$-integral of~$\hat\Delta^\sharp\hat f$.
Such an identity is the Gauss--Green formula on the weighted manifold~$(\widehat M,\hat g,\hat\nu^\sharp)$, whose only boundary is the tip of the cone. 
We prove in full detail the case~$\sharp=\gm$ and only sketch the proof for the case~$\sharp = \lm$, since it is almost identical.
\begin{proposition}[Flux through~$\mrmo$]\label{p:Flux} For~$\sharp=\lm, \gm$ and every~$\hat f \in \widehat \msR^\sharp$ the following assertions hold:
\begin{enumerate}[$(i)$]
\item\label{i:p:Flux:1} the flux~$\mssF(\hat f)$ is well-defined, i.e.~the limit in~\eqref{eq:Flux} exists and is finite;
\item\label{i:p:Flux:2} $\hat\Delta^\sharp\hat f\in L^1(\hat\nu^\sharp)$, and
\begin{equation}\label{eq:FluxLaplacian}
\mssF(\hat f)= -\int_{\widehat M} \hat\Delta^\sharp \hat f \diff \hat\nu^\sharp \semicolon
\end{equation}
\item\label{i:p:Flux:3} if~$\sharp=\gm$, then~$\mssF(\hat f) \ge 0$; if~$\sharp=\lm$, then~$-4\theta C \le \mssF(\hat f) \le -4\theta c$ whenever~$\hat f \in \widehat\msR^\lm_{c,C}$ for some~$0<c\leq C<\infty$.
\end{enumerate}
\begin{proof} 
We first consider the case~$\sharp=\gm$.
We point out at the end the few modifications that have to be taken into account in the case~$\sharp=\lm$.
Fix~$\hat\varrho\in\widehat\msR^\gm$ and set
\[
\bar\varrho(s)\eqdef \int_M\hat\varrho(s,x)\diff\nu(x) \comma \qquad G(s)\eqdef \bar\varrho'(s)\,e^{-s}\comma \qquad s>0\fstop
\]
Since~$\hat\varrho\in\Cinfty(\widehat M)$ and~$M$ is compact, we have~$ G, \bar\varrho\in\Cinfty(\R^+)$, and the derivatives of~$\bar\varrho$ may be computed by differentiating under the integral sign.
By definition~\eqref{eq:HatR} of~$\widehat\msR^\gm$ and by~\eqref{eq:Trinorma},
\[
0\le\hat\varrho \leq 1 \wedge \trinorm{\hat\varrho}\, \hat\msss \qquad \text{and} \qquad \ttabs{\hat\Delta^\gm\hat\varrho}\le\trinorm{\hat\varrho}\,\hat\msss \comma
\]
whence, since~$\nu$ is a probability measure,
\begin{equation}\label{eq:FluxBarRho}
0\le \bar\varrho(s) \leq 1 \wedge \trinorm{\hat\varrho}\, s \comma \qquad s>0\fstop
\end{equation}
Since~$M$ is closed and~$\nu$ is the normalized volume measure of~$(M,g)$, the divergence theorem gives~$\int_M\Delta\hat\varrho(s,x)\diff\nu(x)=0$ for every~$s>0$, whence the angular part~$\hat\msss^{-1}\Delta$ of~$\hat\Delta^\gm$ integrates to zero in~$x$.
Thus, by~\eqref{eq:WeightedLaplacianParabolic},
\begin{equation}\label{eq:FluxExact}
G'(s)=\tparen{\bar\varrho''(s)-\bar\varrho'(s)}e^{-s} = \frac{e^{-s}}{4s}\int_M \hat\Delta^\gm\hat\varrho(s,x)\diff\nu(x)\comma \qquad s>0\fstop
\end{equation}
Together with the bound on~$\hat\Delta^\gm\hat\varrho$ above, this yields~$\ttabs{G'(s)}\le\tfrac14\trinorm{\hat\varrho}\,e^{-s}$ for every~$s>0$, so that~$G'\in L^1(\R^+)$.
Since~$G(t)-G(s)=\int_s^t G'(r)\diff r$ for every~$0<s<t$, the limits~$G(0^+)\eqdef\lim_{s\downarrow0}G(s)$ and~$G(\infty)\eqdef\lim_{s\to\infty}G(s)$ exist, are finite, and satisfy
\begin{equation}\label{eq:FluxFTC}
\int_0^\infty G'(s)\diff s= G(\infty)-G(0^+)\fstop
\end{equation}

\paragraph{\ref{i:p:Flux:1}} Since~$\int_M\partial_s\hat\varrho(s,x)\diff\nu(x)=\bar\varrho'(s)=e^{s}G(s)$ for every~$s>0$, the limit in~\eqref{eq:Flux} exists, is finite, and
\begin{equation}\label{eq:FluxG}
\mssF(\hat\varrho)=4\theta\, G(0^+)\fstop
\end{equation}

\paragraph{\ref{i:p:Flux:2}} Since~$\int_{\widehat M}\hat\msss\diff\hat\nu^\gm=\theta\int_0^\infty e^{-s}\diff s=\theta$ by~\eqref{eq:ParabolicWeight}, the bound~$\ttabs{\hat\Delta^\gm\hat\varrho}\le\trinorm{\hat\varrho}\,\hat\msss$ gives~$\hat\Delta^\gm\hat\varrho\in L^1(\hat\nu^\gm)$.
Thus, by~\eqref{eq:ParabolicWeight}, Fubini's theorem,~\eqref{eq:FluxExact}, and~\eqref{eq:FluxFTC},
\begin{align}
\nonumber
\int_{\widehat M}\hat\Delta^\gm\hat\varrho\diff\hat\nu^\gm &= \theta\int_0^\infty \frac{e^{-s}}{s}\int_M \hat\Delta^\gm\hat\varrho(s,x)\diff\nu(x)\diff s
\\
\label{eq:p:Flux:1}
&= 4\theta\int_0^\infty G'(s)\diff s = 4\theta\tparen{G(\infty)-G(0^+)}\fstop
\end{align}
We claim that~$G(\infty)=0$.
Indeed, if~$L\eqdef G(\infty)\neq 0$, then there exists~$s_0>0$ such that~$G$ has the sign of~$L$ and~$\ttabs{G}\ge \ttabs{L}/2$ on~$[s_0,\infty)$, whence
\[
\ttabs{\bar\varrho(s)-\bar\varrho(s_0)}=\int_{s_0}^s \ttabs{G(r)}\,e^{r}\diff r\ge \frac{\ttabs{L}}{2}\tparen{e^{s}-e^{s_0}}\xrightarrow{\ s\to\infty\ }\infty\comma
\]
which contradicts~\eqref{eq:FluxBarRho}.
Therefore~$\int_{\widehat M}\hat\Delta^\gm\hat\varrho\diff\hat\nu^\gm=-4\theta\,G(0^+)$, and~\eqref{eq:FluxLaplacian} follows by combining~\eqref{eq:p:Flux:1} with~\eqref{eq:FluxG}.

\paragraph{\ref{i:p:Flux:3}}
In order to show that~$G(0^+)\ge 0$, note that~$\bar\varrho(0^+)=0$ by~\eqref{eq:FluxBarRho}, and extend~$\bar\varrho$ by continuity to~$\R_0^+$ by setting~$\bar\varrho(0)\eqdef 0$.
By the mean value theorem, for every~$s>0$ there exists~$\zeta_s\in(0,s)$ such that~$\bar\varrho(s)/s=\bar\varrho'(\zeta_s)=e^{\zeta_s}G(\zeta_s)$.
Letting~$s\downarrow0$, and since~$\bar\varrho\ge 0$, we conclude that
\[
G(0^+)=\lim_{s\downarrow0}\frac{\bar\varrho(s)}{s}\ge0\fstop
\]

For the case~$\sharp =\lm$, fix~$\hat\rho\in\widehat\msR^\lm$ and~$0<c\le C<\infty$ such that~$\hat\rho\in\widehat\msR^\lm_{c,C}$, and set
\[
\bar\rho(s)\eqdef \int_M\hat\rho(s,x)\diff\nu(x) \comma \qquad H(s)\eqdef \bar\rho'(s)\comma \qquad s>0\fstop
\]
The proof then follows the same lines as that in case~$\sharp =\gm$, with $H$ in place of $G$, noting that in this case the bounds on $\mssF$ follow from the ones on~$\hat\rho$.
\end{proof}
\end{proposition}

In some expressions involving functions of the form~\eqref{eq:umu}, we will need to integrate by parts on the weighted manifold~$(\widehat M,\hat g,\hat\nu^\sharp)$, for which we need the following result.

\begin{proposition}\label{p:ibpflux} Let~$w \in \hCylP{c}{c,0}$ and~$\mu \in \msM$. For~$\sharp = \gm, \lm$, we have
\begin{equation}\label{eq:ibpflux}
\int_{\widehat M} \hat g(\nabla^{\hat g} \hat f, \tilde \nabla^{\hat g} \hat w_\mu) \diff \hat \nu^{\sharp} = -\int_{\widehat M} (\hat \Delta^\sharp \hat f) (\hat w_\mu - w(\mu)) \diff \hat \nu^\sharp \comma \quad \hat f \in \widehat \msR^\sharp \comma
\end{equation}
where~$\hat w_\mu$ is as in~\eqref{eq:umu}, and~$\tilde \nabla^{\hat g}\eqdef 4 \hat\msss\, \tilde \partial + \hat\msss^{-1}\tilde \nabla$.
\begin{proof}
 Write~$w= F \circ \hat \mbff^\trid$.
 By Lemma~\ref{l:local}, for~$\hat \nu^\sharp$-a.e.~$(s,x) \in \widehat M$,
\[
\hat w_\mu(s,x) = F\tparen{\hat f_0^\trid(\mu)+s, \hat f_1^\trid(\mu)+s\hat f_1(s,x),\dotsc, \hat f_k^\trid(\mu)+s\hat f_k(s,x)} \comma
\]
so that~$\hat w_\mu$ coincides~$\hat\nu^\sharp$-a.e.~with a smooth function on~$\widehat M$, again denoted by~$\hat w_\mu$, whose gradient~$\nabla^{\hat g} \hat w_\mu$ coincides with the approximate gradient~$\tilde \nabla^{\hat g} \hat w_\mu$ appearing above.

Moreover,~$\hat w_\mu$ extends continuously to the tip of the cone with~$\lim_{s\downarrow0}\hat w_\mu(s,x)=F\tparen{\hat\mbff^\trid(\mu)}= w(\mu)$ for every~$x \in M$, and it vanishes for~$s$ large, since~$F$ is compactly supported. We set
\[
\hat z_\mu \eqdef \hat w_\mu - w(\mu) \comma
\]
so that~$\hat z_\mu \in \mcC^\infty(\widehat M)$ with~$\nabla^{\hat g}\hat z_\mu=\nabla^{\hat g}\hat w_\mu$, and~$\lim_{s\downarrow0}\hat z_\mu(s,x)=0$ for every~$x \in M$. 

Furthermore, by the formulas in Lemma~\ref{l:local} and by Taylor expansion, there exists a constant~$C=C(w,\mu)>0$ such that~$\ttabs{\hat z_\mu}\le C \,(\hat \msss \wedge \car)$, $\ttabs{\partial_s \hat z_\mu}\leq C$ and~$\ttabs{\nabla \hat z_\mu}_{g}\le C\, \hat\msss$ on~$\widehat M$, whence also~$\ttabs{\nabla^{\hat g}\hat z_\mu}^2_{\hat g}\le 5\, C^2\,\hat\msss$ by~\eqref{eq:gradnorm}.
Furthermore,~$\ttabs{\nabla^{\hat g}\hat z_\mu}^2_{\hat g}$ vanishes for~$s$ large. 
As a consequence of the above facts,~$\ttabs{\nabla^{\hat g}\hat z_\mu}_{\hat g} \in L^2(\hat \nu^\sharp)$ by~\eqref{eq:ParabolicWeight}.

With~$(\chi_n)_n$ as in~\eqref{eq:chin0} we have~$\chi_n\hat z_\mu\in\mcC^\infty_c(\widehat M)$, so that, since $\hat f$ is smooth, the Green formula on~$(\widehat M,\hat g,\hat\nu^\sharp)$ gives
\begin{equation}\label{eq:GreenTruncated0}
\int_{\widehat M} \hat g\tparen{\nabla^{\hat g}\hat f,\nabla^{\hat g}(\chi_n\hat z_\mu)}\diff\hat\nu^\sharp = -\int_{\widehat M}\tparen{\hat\Delta^\sharp\hat f}\chi_n\hat z_\mu\diff\hat\nu^\sharp\comma \qquad n \geq 2 \fstop
\end{equation}
The right-hand side of~\eqref{eq:GreenTruncated0} converges to~$-\int_{\widehat M}\tparen{\hat\Delta^\sharp\hat f}\hat z_\mu\diff\hat\nu^\sharp$ by dominated convergence, since~$\hat z_\mu$ is bounded and~$\hat\Delta^\sharp\hat f \in L^1(\hat\nu^\sharp)$ by Proposition~\ref{p:Flux}\ref{i:p:Flux:2}.

As for the left-hand side of~\eqref{eq:GreenTruncated0}, we have $\nabla^{\hat g}(\chi_n\hat z_\mu)=\chi_n\nabla^{\hat g}\hat z_\mu+\hat z_\mu\nabla^{\hat g}\chi_n$. 

The first summand contributes to~$\int_{\widehat M}\hat g\tparen{\nabla^{\hat g}\hat f,\nabla^{\hat g}\hat z_\mu}\diff\hat\nu^\sharp$ in the limit, by dominated convergence with dominating function~$\ttabs{\nabla^{\hat g}\hat z_\mu}_{\hat g} \ttabs{\nabla^{\hat g}\hat f}_{\hat g}\in L^1(\hat\nu^\sharp)$.
Indeed, we have already observed that~$\ttabs{\nabla^{\hat g}\hat z_\mu}_{\hat g} \in L^2(\hat \nu^\sharp)$, while~$\ttabs{\nabla^{\hat g}\hat f}_{\hat g}\in L^2(\hat\nu^\sharp)$ since:
\begin{itemize}
\item in the case~$\sharp=\gm$, we have~$\hat f \in W^1(\hat \nu^\gm)$ by definition of~$\widehat \msR^\gm$ in~\eqref{eq:HatR};
\item in the case~$\sharp=\lm$, we have~$\hat f-g_{1/2}\in W^2_0(\hat\nu^\lm)\subset W^1(\hat\nu^\lm)$ by~\eqref{eq:HatPLeb}, while~$\ttabs{\nabla^{\hat g}g_{1/2}}^2_{\hat g}=h_1$ by~\eqref{eq:gradnorm} and~\eqref{eq:LebFamily}, with~$h_1\in L^1(\hat\nu^\lm)$ of integral~$\theta$ by~\eqref{eq:SigmaGcIntegrals}, so that
\begin{equation*}
\int_{\widehat M} \ttabs{\nabla^{\hat g}\hat f}^2_{\hat g}\diff\hat\nu^\lm \le 2\int_{\widehat M} \ttabs{\nabla^{\hat g}\tparen{\hat f-g_{1/2}}}^2_{\hat g}\diff\hat\nu^\lm + 2\theta <\infty\fstop
\end{equation*}
\end{itemize}
The second summand~$\int_{\widehat M} \hat z_\mu\,  \hat g(\nabla^{\hat g} \hat f,  \nabla^{\hat g} \chi_n) \diff \hat \nu^{\sharp}$ vanishes in the limit, since $\hat g\tparen{\nabla^{\hat g}\hat f,\nabla^{\hat g}\chi_n}=4\hat\msss\,\partial_s \hat f\chi_n'$ by~\eqref{eq:gradlapl}, so that, writing~$A_n\eqdef[1/n,2/n]\times M$ and~$B_n\eqdef[n,2n]\times M$ and using~\eqref{eq:chin0},~\eqref{eq:gradnorm}, $\ttabs{\hat z_\mu}\le C\, (\hat \msss \wedge \car)$, and the Cauchy--Schwarz inequality,
\begin{align*}
&\abs{\int_{\widehat M} \hat z_\mu\,\hat g\tparen{\nabla^{\hat g}\hat f,\nabla^{\hat g}\chi_n}\diff\hat\nu^\sharp} \le 8C n\int_{A_n}\hat\msss^2\ttabs{\partial_s \hat f}\diff\hat\nu^\sharp + \frac{8C}{n}\int_{B_n}\hat\msss\,\ttabs{\partial_s \hat f}\diff\hat\nu^\sharp
\\
&\qquad \le 8C\braket{\int_{\widehat M}\hat\msss\,\ttabs{\partial_s \hat f}^2\diff\hat\nu^\sharp}^{1/2}\braket{n\paren{\int_{A_n}\!\!\hat\msss^3\diff\hat\nu^\sharp}^{1/2}\!\!+\frac1n\paren{\int_{B_n}\!\!\hat\msss\diff\hat\nu^\sharp}^{1/2}}
\\
& \qquad \le 4C\braket{\int_{\widehat M} \ttabs{\nabla^{\hat g}\hat f}^2_{\hat g}\diff\hat\nu^\sharp}^{1/2}\braket{\paren{\frac{8\theta}{3n}}^{1/2}+\paren{\frac{\theta}{n}}^{1/2}}\xrightarrow{n\to\infty}0\comma
\end{align*}
where the integral in the last line is finite since we have already observed that~$\ttabs{\nabla^{\hat g}\hat f}_{\hat g}\in L^2(\hat\nu^\sharp)$. Passing to the limit in~\eqref{eq:GreenTruncated0} we therefore obtain
\[
\int_{\widehat M} \hat g\tparen{\nabla^{\hat g}\hat f,\tilde\nabla^{\hat g}\hat w_\mu}\diff\hat\nu^\sharp = -\int_{\widehat M}\tparen{\hat\Delta^\sharp\hat f}\hat z_\mu\diff\hat\nu^\sharp =  -\int_{\widehat M} (\hat \Delta^\sharp \hat f) (\hat w_\mu - w(\mu)) \diff \hat \nu^\sharp \fstop
\qedhere
\]
\end{proof}
\end{proposition}

\subsubsection{The Gamma case}\label{sss:ESAGamma}

For every~$\hat \varrho \in \widehat \msR^\gm$ let us set
\begin{equation}\label{eq:kappa}
\hat k^\gm_{\hat\varrho}\eqdef \hat\msss (1-\hat \varrho) 
\end{equation}
and, for~$\mu\in\msM$ and~$x\in M$,
\begin{equation}\label{eq:GradExpGamma}
\begin{aligned}
\mbfG^\hor\tbraket{u^{\hat\varrho}}_\mu(x)&\eqdef -u^{\hat\varrho}(\mu)\,\frac{\nabla\hat\varrho(\mu_x,x)}{\mu_x\tparen{1-\hat\varrho(\mu_x,x)}}\,\car_{\R^+}(\mu_x)\comma
\\
\mbfG^\ver\tbraket{u^{\hat\varrho}}_\mu(x)&\eqdef -u^{\hat\varrho}(\mu)\,\frac{\partial_s\hat\varrho(\mu_x,x)}{1-\hat\varrho(\mu_x,x)}\,\car_{\R^+}(\mu_x) \fstop
\end{aligned}
\end{equation}

\begin{proposition}\label{p:derphiphi} We have~$\mcU^\gm \subseteq\dom{\mcL^\gm}$, and, for every~$\hat \varrho \in \widehat\msR^\gm$,
\begin{equation}\label{eq:GeneratorGam}
 \mcL^\gm u^{\hat\varrho} = -u^{\hat\varrho} \braket{\paren{\frac{ \hat\Delta^\gm \hat \varrho}{\hat k^\gm_{\hat\varrho}}}^\trid + \mssF(\hat \varrho)}\fstop
\end{equation}
\end{proposition}

\begin{proof} Throughout the proof, fix~$\hat \varrho \in \widehat \msR^\gm$ and observe that~$u^{\hat\varrho}$ belongs to~$L^2(\GP{\theta,\nu})$, since~$0<u^{\hat\varrho}\le\car$.
Further note that the function~$U\colon \msM \to \R$ defined as the right-hand side of~\eqref{eq:GeneratorGam}
is well-defined since~$\frac{ \hat\Delta^\gm \hat \varrho}{\hat k^\gm_{\hat\varrho}} \in \mcC^\infty(\widehat M) \cap \mcC_b(\widehat M)$ thanks to the bound
\begin{equation}\label{eq:BoundFract}
\abs{\frac{ \hat\Delta^\gm \hat \varrho}{\hat k^\gm_{\hat\varrho}}} \le \frac{\trinorm{\hat \varrho}}{1-\|\hat \varrho\|_{L^\infty}} < \infty
\end{equation}
which holds by definition of~$\widehat \msR^\gm$. We also have that~$U \in L^2(\GP{\theta,\nu})$ since
\[
\int_\msM |U|^2 \diff  \GP{\theta,\nu} \le 2\frac{\trinorm{\hat \varrho}^2}{(1-\|\hat \varrho\|_{L^\infty})^2}\int_\msM (\mu M)^2 \diff \GP{\theta,\nu}(\mu) +2 \, \mssF(\hat\varrho)^2 < \infty \fstop
\]
For brevity, let us write~$G^\sharp \eqdef \mbfG^\sharp\tbraket{u^{\hat\varrho}}$, with~$\sharp=\hor, \ver$, and define Borel functions~$H^\hor\colon\msM\times M\to TM$ and~$H^\ver\colon \msM \times M \to \R$ by setting, for every~$(\mu, x)\in \msM \times M$,
\begin{align*}
H^\hor_\mu(x) &\eqdef \frac{1}{\mu_x} \frac{\nabla \hat \varrho(\mu_x, x)}{1-\hat \varrho(\mu_x,x)}\car_{\R^+}(\mu_x) \comma 
&
H^\ver_\mu(x) &\eqdef \frac{\partial_s \hat \varrho(\mu_x,x)}{1-\hat \varrho(\mu_x,x)}\car_{\R^+}(\mu_x)\fstop 
\end{align*}

\paragraph{Claim~1: for~$\sharp=\hor, \ver$ we have~$G^\sharp, H^\sharp \in L^2(\msM \to T^\sharp, \GP{\theta,\nu})$}
We compute
\begin{align*}
\norm{G^\hor}&_{L^2(\msM \to T^\hor, \GP{\theta,\nu})}^2 \leq \norm{H^\hor}_{L^2(\msM \to T^\hor, \GP{\theta,\nu})}^2
\\
&=\int_\msM \int_M \abs{H^\hor_\mu(x)}^2_{g_x} \diff \mu(x) \diff \GP{\theta, \nu}(\mu) 
\\
&\leq \frac{1}{(1-\norm{\hat\varrho}_{L^\infty})^2} \int_\msM \int_M \mu_x^{-2} \abs{\nabla \hat \varrho (\mu_x,x)}_{g_x}^2 \diff \mu(x)  \diff \GP{\theta, \nu}(\mu) 
\\
&= \frac{\theta}{(1-\norm{\hat\varrho}_{L^\infty})^2} \int_\msM \int_M \int_0^\infty s^{-2} \abs{\nabla \hat \varrho (s,x)}_{g_x}^2 e^{-s} \diff s \diff \nu(x) \diff \GP{\theta, \nu}(\mu) 
\\
& = \frac{1}{(1-\norm{\hat\varrho}_{L^\infty})^2} \int_{\widehat M} s^{-1} |\nabla \hat \varrho (s,x)|_{g_x}^2 \diff \hat\nu^\gm(s,x) 
\\
& \le \frac{1}{(1-\norm{\hat\varrho}_{L^\infty})^2} \int_{\widehat M} | \nabla^{\hat g} \hat \varrho |^2_{\hat g}  \diff \hat\nu^\gm < \infty \comma
\end{align*}
where we have used the Mecke identity~\eqref{eq:MeckeGamma} for the Gamma measure, the fact that~$\hat \varrho \in W^1(\hat\nu^\gm)$ coming from the definition of~$\widehat \msR^\gm$, and~\eqref{eq:gradnorm}.

Regarding~$G^\ver$, we compute analogously
\begin{align*}
\|G^\ver\|_{L^2(\msM \to T^\ver, \GP{\theta,\nu})}^2  &\leq \|H^\ver\|_{L^2(\msM \to T^\ver, \GP{\theta,\nu})}^2 =\int_\msM \int_M \abs{H^\ver_\mu(x)}^2 \diff \mu(x) \diff \GP{\theta, \nu}(\mu) 
\\
& \leq \frac{1}{(1-\norm{\hat\varrho}_{L^\infty})^2} \int_\msM \int_M \abs{\partial_s \hat \varrho(\mu_x, x)}^2 \diff \mu(x) \diff \GP{\theta, \nu}(\mu) 
\\
& = \frac{\theta}{(1-\norm{\hat\varrho}_{L^\infty})^2} \int_\msM \int_M \int_0^\infty \abs{\partial_s \hat \varrho(s,x)}^2 e^{-s} \diff s \diff \nu(x) \diff \GP{\theta, \nu}(\mu) 
\\
& = \frac{1}{4(1-\norm{\hat\varrho}_{L^\infty})^2} \int_{\widehat M} 4s \abs{\partial_s \hat \varrho(s,x)}^2 \diff \hat\nu^\gm(s,x)
\\
& \leq \frac{1}{4(1-\norm{\hat\varrho}_{L^\infty})^2} \int_{\widehat M} \abs{\nabla^{\hat g} \hat \varrho }^2_{\hat g}  \diff \hat\nu^\gm < \infty \fstop
\end{align*}
This proves the claim.

\medskip

In particular,~$G\eqdef (G^\hor, G^\ver)$ and~$H\eqdef (H^\hor, H^\ver)$ are in~$L^2(\msM\to T, \GP{\theta,\nu})$.

\nparagraph{Claim~2: $u^{\hat \varrho} \in \dom{\mcE^\gm}$ and
\begin{equation}\label{eq:egammarep}
\mcE^\gm(u^{\hat \varrho}, u) = \int_{\msM} \tscalar{ G_\mu}{ (\boldnabla u)_\mu}_{T_\mu} \diff \GP{\theta,\nu}(\mu) \comma \qquad u \in \hCylP{c}{c,0} \fstop
\end{equation} 
}

It is enough to construct a sequence~$(u_n)_n \subset \hCylP{c}{c,0}$ such that
\begin{enumerate}[$(a)$]
\item\label{U:it:1} $ u_n \to u^{\hat \varrho}$ in~$L^2(\GP{\theta, \nu})$ as~$n \to \infty$;
\item\label{U:it:2} $\boldnabla^\hor u_n \to G^\hor$ in~$L^2(\msM\to T^\hor, \GP{\theta,\nu})$ as~$n \to \infty$;
\item\label{U:it:3} $\boldnabla^\ver u_n \to G^\ver$ in~$L^2(\msM\to T^\ver, \GP{\theta,\nu})$ as~$n \to \infty$.
\end{enumerate}
Indeed,~\ref{U:it:2} and~\ref{U:it:3} give in particular that~$\sup_n \mcE^\gm( u_n) < \infty$.
Thus,~$\seq{u_n}_n$ is bounded in~$(\dom{\mcE^\gm},\mcE^\gm_1)$, and each of its weakly convergent subsequences has limit~$u^{\hat\varrho}$, since~$u_n\to u^{\hat\varrho}$ in~$L^2(\GP{\theta,\nu})$.
This, together with~\ref{U:it:1} and an application of~\cite[Lem.~I.2.12, p.~22]{MaRoe92}, gives that~$u^{\hat \varrho} \in \dom{\mcE^\gm}$ and that~$ u_n \to u^{\hat \varrho}$ weakly in~$\dom{\mcE^\gm}$. 
Using again~\ref{U:it:2} and~\ref{U:it:3}, we get
\begin{align*}
\mcE^\gm(u^{\hat \varrho}, u) &= \lim_{n \to \infty} \mcE^\gm( u_n, u) = \lim_{n \to \infty} \widehat \mcE^\gm( u_n, u) =  \lim_{n \to \infty}  \int_\msM  \tscalar{ (\boldnabla u_n)_\mu}{ (\boldnabla u)_\mu}_{T_\mu} \diff \GP{\theta,\nu}(\mu) 
\\ &= \int_{\msM} \tscalar{ G_\mu}{ (\boldnabla u)_\mu}_{T_\mu} \diff \GP{\theta,\nu}(\mu)\comma
\end{align*}
which shows~\eqref{eq:egammarep}. 

To construct~$\seq{u_n}_n$ as above, let~$\seq{\chi_n}_n\subset \mcC^\infty_c(\R^+)$ be as in~\eqref{eq:chin0} and~$\seq{\eta_n}_n \subset \mcC^\infty_c(\R_0^+)$ be such that
\begin{equation} \label{eq:etan}
\eta_n \text{ is non-increasing}\comma \quad \car_{[0, n]} \leq \eta_n \le \car_{[0, 2n]}\comma \quad \abs{\eta'_n} \le \frac{2}{n} \car_{[n,2n]} \comma \qquad n \in \N \fstop
\end{equation}
Then, define
\[
 u_n \eqdef \exp \tbraket{-\hat f_n^\trid} \eta_n (\car^\trid)\comma \quad \hat f_n \eqdef -\hat\msss^{-1} \log\tparen{\car-\hat\varrho\cdot (\chi_n\circ\hat\msss)}\comma \qquad n \geq 2  \fstop
\]
By construction,~$( u_n)_n \subset \hCylP{c}{c,0}$.
By the monotone convergence theorem, it is easy to see that~$\hat f_n^\trid(\mu) \to \tparen{\hat\varphi^\gm_{\hat\varrho}}^\trid(\mu)$ for every~$\mu \in \msM^\pa$. We proceed to show separately the points~\ref{U:it:1}--\ref{U:it:3}.

\paragraph{Proof of~\ref{U:it:1}} The pointwise convergence~$\hat f_n^\trid \to \tparen{\hat\varphi^\gm_{\hat\varrho}}^\trid$ (together with~$\eta_n\to\car$ and~$\chi_n\to\car$ pointwise) and the dominated convergence theorem (with dominating function~$4 \cdot\car\in L^1(\GP{\theta,\nu})$) give that~$ u_n \to u^{\hat \varrho}$ in~$L^2(\GP{\theta, \nu})$ as~$n \to \infty$.

\paragraph{Proof of~\ref{U:it:2}} 
According to Proposition~\ref{p:grad}, the horizontal gradient of~$ u_n$ is
\[
(\gradW  u_n)_\mu(x) = -\eta_n(\mu M) \exp \tbraket{- \hat f_n^\trid (\mu)} \frac{\chi_n(\mu_x)}{\mu_x} \frac{\nabla \hat \varrho(\mu_x, x)}{1-\hat \varrho(\mu_x,x) \chi_n(\mu_x)} \car_{\R^+}(\mu_x)\comma
\]
for every~$(\mu, x) \in \msM \times M$, and thus we have
\begin{equation}\label{eq:lebhor}
\abs{(\gradW u_n)_\mu(x)}_{g_x} \leq \abs{H^\hor_\mu(x)}_{g_x} \comma \qquad (\mu, x) \in \msM \times M\comma \quad n\in\N \fstop
\end{equation}
The pointwise convergence~$\hat f_n^\trid \to \tparen{\hat\varphi^\gm_{\hat\varrho}}^\trid$ (together with~$\eta_n\to\car$ and~$\chi_n\to\car$ pointwise), the fact that~$H^\hor \in L^2(\msM\to T^\hor, \GP{\theta,\nu})$, and the dominated convergence theorem give the desired convergence. 

\paragraph{Proof of~\ref{U:it:3}} 
By Proposition~\ref{p:grad}, for every~$(\mu, x) \in \msM \times M$,
\begin{align*}
(\gradH u_n)_\mu(x) &= \eta_n'(\mu M) \exp \tbraket{- \hat f_n^\trid (\mu)} 
\\
&\qquad - \eta_n(\mu M) \exp \tbraket{- \hat f_n^\trid (\mu)} \frac{\partial_s \hat \varrho(\mu_x,x)\chi_n(\mu_x)}{1-\hat \varrho(\mu_x,x) \chi_n(\mu_x)}
\\
& \qquad - \eta_n(\mu M) \exp \tbraket{- \hat f_n^\trid (\mu)} \frac{ \hat \varrho(\mu_x,x)\chi'_n(\mu_x)}{1-\hat \varrho(\mu_x,x) \chi_n(\mu_x)}
\fstop
\end{align*}
Let us denote the three summands above by~$G^\ver_{1,n}, G^\ver_{2,n}, G^\ver_{3,n}$.
We have
\begin{align*}
\norm{G^\ver_{1,n}}^2_{L^2(\msM \to T^\ver, \GP{\theta,\nu})} & = \int_\msM \int_M |(G^\ver_{1,n})_\mu(x)|^2 \diff \mu(x) \diff \GP{\theta, \nu}(\mu) 
\\
& \leq \int_\msM \int_M |\eta_n'(\mu M) |^2 \diff \mu(x) \diff \GP{\theta, \nu}(\mu) 
\\
& = \frac{1}{\Gamma(\theta)} \int_0^\infty |\eta_n'(\tau)|^2 \tau^\theta e^{-\tau} \diff \tau
\\
&\leq \frac{4}{\Gamma(\theta)n^2} \int_{0}^{\infty} \tau^\theta e^{-\tau} \diff \tau
= \frac{4\theta}{n^2} \xrightarrow{n\to\infty} 0 \comma
\end{align*}
where we have used~\eqref{eq:GammaPushForward} and the bounds in~\eqref{eq:etan}. Concerning the second summand,
\[
\abs{(G^\ver_{2,n})_\mu(x)} \le \abs{H^\ver_\mu(x)} \comma \qquad (\mu, x) \in \msM \times M \comma\qquad n\in\N \fstop
\]
As for the third summand,
\begin{align*}
\norm{G^\ver_{3,n}}&^2_{L^2(\msM \to T^\ver, \GP{\theta,\nu})} = \int_\msM \int_M |(G^\ver_{3,n})_\mu(x)|^2 \diff \mu(x) \diff \GP{\theta, \nu}(\mu) 
\\
& \le \frac{1}{(1-\norm{\hat\varrho}_{L^\infty})^2}  \int_\msM \int_M \abs{\hat \varrho(\mu_x,x) \chi_n'(\mu_x)}^2 \diff \mu(x) \diff \GP{\theta, \nu}(\mu) 
\\
& = \frac{\theta}{(1-\norm{\hat\varrho}_{L^\infty})^2} \int_\msM \int_M \int_0^\infty \abs{\hat \varrho(s,x) \chi_n'(s)}^2 e^{-s} \diff s \diff \nu(x) \diff \GP{\theta, \nu}(\mu) 
\\
& \le \frac{\theta}{(1-\norm{\hat\varrho}_{L^\infty})^2} \int_\msM \int_M \int_{1/n}^{2/n} \trinorm{\hat \varrho}^2 s^2 \abs{\chi_n'(s)}^2 e^{-s} \diff s \diff \nu(x) \diff \GP{\theta, \nu}(\mu) 
\\
& \quad + \frac{\theta}{(1-\norm{\hat\varrho}_{L^\infty})^2} \int_\msM \int_M \int_{n}^{2n} \abs{\chi_n'(s)}^2 e^{-s} \diff s \diff \nu(x) \diff \GP{\theta, \nu}(\mu) 
\\
& \le \frac{\theta \trinorm{\hat \varrho}^2}{(1-\norm{\hat\varrho}_{L^\infty})^2} \int_0^{2/n} s^2 \abs{\chi_n'(s)}^2 \diff s + \frac{\theta}{(1-\norm{\hat \varrho}_{L^\infty})^2} \int_n^{\infty} |\chi_n'(s)|^2 e^{-s} \diff s
\\
& \le \frac{2^5 \theta \trinorm{\hat \varrho}^2}{3n(1-\norm{\hat\varrho}_{L^\infty})^2}  + \frac{4 \theta}{n^2(1-\norm{\hat \varrho}_{L^\infty})^2} \xrightarrow{n\to\infty} 0 \comma
\end{align*}
where we have used again the Mecke identity~\eqref{eq:MeckeGamma} for the Gamma measure and the bounds in~\eqref{eq:chin0}, as well as~$0\le\hat\varrho\le1\wedge\trinorm{\hat\varrho}\,\hat\msss$, cf.~\eqref{eq:HatR} and~\eqref{eq:Trinorma}.
The pointwise convergence~$\hat f_n^\trid \to \tparen{\hat\varphi^\gm_{\hat\varrho}}^\trid$ (together with~$\eta_n\to\car$ and~$\chi_n\to\car$ pointwise), the fact that~$H^\ver \in L^2(\msM\to T^\ver, \GP{\theta,\nu})$ and the dominated convergence theorem give the desired convergence. 

This concludes the proof that~$u^{\hat \varrho} \in \dom{\mcE^\gm}$ and of~\eqref{eq:egammarep}, thus showing Claim~2.

\paragraph{Conclusion}
We integrate by parts in~\eqref{eq:egammarep} as follows: let~$u \in \hCylP{c}{c,0}$, then
\begin{align}
\nonumber
\mcE^\gm(u^{\hat \varrho},  u) &= \int_\msM \tscalar{G_\mu}{ (\boldnabla  u)_\mu}_{T_{\mu}} \diff \GP{\theta,\nu}(\mu)
\\
\nonumber
&= \int_\msM \int_M g_x\tparen{ G^\hor_\mu(x), (\boldnabla^\hor  u)_\mu(x)} \diff \mu(x) \diff \GP{\theta,\nu}(\mu) 
\\
\nonumber
&\quad + 4\int_\msM \int_M G^\ver_\mu(x) (\boldnabla^\ver  u)_\mu(x) \diff \mu(x) \diff \GP{\theta,\nu}(\mu) 
\\
\label{eq:p:derphiphi:1}
&= \theta \int_\msM \int_M \int_0^\infty g_x\tparen{ G^\hor_{\mu+s \delta_x}(x), (\boldnabla^\hor  u)_{\mu+ s \delta_x}(x)} e^{-s} \diff s \diff \nu(x) \diff \GP{\theta,\nu}(\mu) 
\\
\nonumber
& \quad + 4 \theta \int_\msM \int_M \int_0^\infty G^\ver_{\mu+s \delta_x}(x) (\boldnabla^\ver  u)_{\mu+s \delta_x}(x) e^{-s} \diff s \diff \nu(x) \diff \GP{\theta,\nu}(\mu) \comma
\end{align}
where we have used again the Mecke identity~\eqref{eq:MeckeGamma} for the Gamma measure (applied to the positive and negative parts of the integrand, which is integrable by Claim~1 and Proposition~\ref{p:grad}). Since~$\nu \otimes \GP{\theta,\nu}$-a.e.~we have~$\mu_x=0$ (see e.g.~\cite[Lemma 5.10]{LzDSSod25}), we can assume in the latter two integrals above that~$\mu_x=0$.
In this case, we note that
\begin{align}
G^\hor_{\mu+s \delta_x}(x) &= -\frac{u^{\hat\varrho}(\mu+ s \delta_x)}{(\mu+ s \delta_x)_x} \frac{\nabla \hat \varrho\tparen{(\mu+ s \delta_x)_{x}, x}}{1-\hat \varrho\tparen{(\mu+ s \delta_x)_x,x}}\car_{\R^+}\tparen{(\mu+ s \delta_x)_x}
\\
&= -u^{\hat\varrho}(\mu) \tparen{1-\hat \varrho(s, x)} \frac{1}{s} \frac{\nabla \hat \varrho(s,x)}{1-\hat \varrho(s,x)} 
\\ \label{eq:la1}
&=-u^{\hat\varrho}(\mu) \frac{1}{s} \nabla \hat \varrho(s,x) \fstop
\end{align}
The same calculations show that
\begin{equation} \label{eq:la2}
G^\ver_{\mu+s \delta_x}(x) = -u^{\hat\varrho}(\mu) \partial_s \hat \varrho(s,x) \fstop
\end{equation}
On the other hand, the gradients of~$u$ at~$\mu+s\delta_x$ are given by~\eqref{eq:cor:expl:hor}, resp.~\eqref{eq:cor:expl:ver}, where~$ \hat u_\mu\colon \widehat M \to \R$ is as in~\eqref{eq:umu}.
Using~\eqref{eq:la1},~\eqref{eq:la2}, and~\eqref{eq:cor:expl:hor}--\eqref{eq:cor:expl:ver}
in the expression for~$\mcE^\gm(u^{\hat\varrho}, u)$ in~\eqref{eq:p:derphiphi:1}, we get
\begin{align}
\nonumber
\mcE^\gm( u^{\hat \varrho},  u) & = - \theta \int_\msM u^{\hat\varrho}(\mu) \int_M \int_0^\infty s^{-1} g_x\tparen{ \nabla \hat \varrho(s,x), \tilde \nabla \hat u_\mu(s,x)} \frac{e^{-s}}{ s} \diff s \diff \nu(x) \diff \GP{\theta,\nu}(\mu) 
\\
\nonumber
& \quad - \theta \int_\msM u^{\hat\varrho}(\mu)\int_M \int_0^\infty 4s \partial_s \hat \varrho(s,x) \tilde \partial \hat u_\mu(s,x) \frac{e^{-s}}{ s} \diff s \diff \nu(x) \diff \GP{\theta,\nu}(\mu) 
\\
\nonumber
&= - \int_\msM u^{\hat\varrho}(\mu) \int_{\widehat M} \hat g(\nabla^{\hat g} \hat \varrho, \tilde \nabla^{\hat g} \hat u_\mu) \diff \hat\nu^\gm \diff \GP{\theta,\nu}
\\
\nonumber
&= \int_\msM u^{\hat\varrho}(\mu) \int_{\widehat M} (\hat\Delta^\gm \hat \varrho) \hat u_\mu \diff \hat\nu^\gm \diff \GP{\theta,\nu} + \int_\msM u^{\hat\varrho}(\mu)\, \mssF(\hat\varrho)\,  u(\mu) \diff \GP{\theta,\nu}(\mu)
\\
\nonumber
&=  \theta \int_\msM  \int_M \int_0^\infty u^{\hat\varrho}(\mu)(\hat\Delta^\gm \hat \varrho)(s,x) \, u(\mu+ s \delta_x) \frac{e^{-s}}{s} \diff s \diff \nu(x) \diff \GP{\theta,\nu}(\mu)  
\\
\nonumber
& \quad + \int_\msM u^{\hat\varrho}\, \mssF(\hat\varrho)\, u \diff \GP{\theta,\nu}\comma
\end{align}
where we have used the definition of~$\hat g$ in~\eqref{eq:MetricCone}, of~$\nabla^{\hat g}$ in~\eqref{eq:gradlapl}, and of~$\hat\nu^\gm$ in~\eqref{eq:ParabolicWeight}, the expression for the flux in Proposition~\ref{p:Flux}, and integration by parts in~$(\widehat M,\hat g,\hat\nu^\gm)$ using Proposition~\ref{p:ibpflux} with~$w\eqdef u$,~$\sharp=\gm$, and~$\hat f\eqdef \hat \varrho$.
The same calculations as in~\eqref{eq:la1} show that
\begin{equation}
u^{\hat\varrho}(\mu) = \frac{ u^{\hat\varrho}(\mu+s\delta_x)}{1-\hat \varrho(s,x)}\comma \qquad (s,x)\in\widehat M\comma\ \mu\in\msM \text{ with } \mu_x=0\comma
\end{equation}
so that we can rewrite the expression for~$\mcE^\gm( u^{\hat \varrho}, u)$ above as
\begin{align*}
\mcE^\gm( u^{\hat \varrho}, u) & = \theta \int_\msM  \int_M \int_0^\infty u^{\hat\varrho}(\mu+s\delta_x)\frac{(\hat\Delta^\gm \hat \varrho)(s,x)}{s(1-\hat \varrho(s,x))} u(\mu+ s \delta_x) e^{-s}\diff s \diff \nu(x) \diff \GP{\theta,\nu}(\mu) 
\\
& \quad + \int_\msM u^{\hat\varrho}\, \mssF(\hat\varrho)\,  u \diff \GP{\theta,\nu}
\\
&= \int_\msM  \int_M u^{\hat\varrho}(\mu)\frac{(\hat\Delta^\gm \hat \varrho)(\mu_x,x)}{\mu_x(1-\hat \varrho(\mu_x,x))}  u(\mu) \diff \mu(x) \diff \GP{\theta,\nu}(\mu)
+ \int_\msM u^{\hat\varrho}\, \mssF(\hat\varrho)\,  u \diff \GP{\theta,\nu}
\\
&=  -\int_\msM U u \diff \GP{\theta,\nu} \comma
\end{align*}
where we have used again the Mecke identity~\eqref{eq:MeckeGamma} for the Gamma measure (applied to the positive and negative parts of the integrand, which is integrable since~$0<u^{\hat\varrho}\le\car$, $u\in L^2(\GP{\theta,\nu})$, and~$\tparen{\ttabs{\hat\Delta^\gm\hat\varrho}/\hat k^\gm_{\hat\varrho}}^\trid\le K\,\car^\trid\in L^2(\GP{\theta,\nu})$ with~$K\eqdef\trinorm{\hat\varrho}/(1-\norm{\hat\varrho}_{L^\infty})$, by~\eqref{eq:BoundFract}) and the definition of~$U$. 
Since~$U\in L^2(\GP{\theta,\nu})$ and~$\hCylP{c}{c,0}$ is a core for~$(\mcE^\gm, \dom{\mcE^\gm})$ by Corollary~\ref{cor:closgamma}, this shows that~$u^{\hat\varrho}\in\dom{\mcL^\gm}$ with~$\mcL^\gm u^{\hat\varrho}=U$, which is~\eqref{eq:GeneratorGam}. 
The inclusion~$\mcU^\gm\subseteq\dom{\mcL^\gm}$ then follows by linearity, recalling~\eqref{eq:UGamma}.
\end{proof}
\subsubsection{The Lebesgue case}\label{ss:genLebesgue}

Here we argue as in~\S\ref{sss:ESAGamma}. For every~$\hat \rho \in \widehat \msR^\lm$ let us set
\begin{equation}\label{eq:kappaleb}
\hat k^\lm_{\hat\rho}\eqdef \hat\msss \, \hat\rho 
\end{equation}
and, for~$\mu\in\msM$ and~$x\in M$,
\begin{equation}\label{eq:GradExpLeb}
\begin{aligned}
\mbfG^\hor\tbraket{v^{\hat\rho}}_\mu(x)&\eqdef v^{\hat\rho}(\mu)\,\frac{\nabla\hat\rho(\mu_x,x)}{\mu_x\,\hat\rho(\mu_x,x)}\,\car_{\R^+}(\mu_x)\comma
\\
\mbfG^\ver\tbraket{v^{\hat\rho}}_\mu(x)&\eqdef v^{\hat\rho}(\mu)\,\frac{\partial_s\hat\rho(\mu_x,x)}{\hat\rho(\mu_x,x)}\,\car_{\R^+}(\mu_x)\fstop
\end{aligned}
\end{equation}
Before stating the expression for the generator~$\mcL^\lm$ on functions in~$\mcU^\lm$, we need a technical lemma.
For every~$\eps\ge 0$, define~$\hat\car_\eps\colon \widehat M \to \set{0,1}$ by~$\hat\car_\eps\colon (s,x) \longmapsto \car_{[\eps,\infty)}(s)$ and set
\begin{equation}\label{eq:DepsDef}
\Psi_\eps\colon \mu\longmapsto \exp\braket{-\hat\car_\eps^\trid(\mu)}\fstop 
\end{equation}

\begin{lemma}\label{l:DomLeb}
$\Psi_\eps \in L^p(\LP{\theta,\nu})$ for every~$p\in(0,\infty)$ and every~$\eps\geq 0$. 

\begin{proof}

Since~$0<\Psi_\eps\le\car$, we have~$\Psi_\eps^p\le \Psi_\eps^q$ whenever~$p\ge q>0$.
It therefore suffices to prove the assertion for~$q\in(0,1)$, which we fix from now on.

Write~$\varpi_\mu\eqdef\sum_i\delta_{(s_i,x_i)}$ for the point process of the atoms of~$\mu\in \msM^\pa$, which under~$\GP{\theta,\nu}$ is distributed according to a Poisson point process on~$\widehat M$ with intensity measure~$\hat\nu^\gm$, as recalled after Proposition~\ref{p:Mecke}.
We have
\[
\int_\msM \Psi_\eps^q\diff\LP{\theta,\nu} = \int_\msM \exp\braket{(\hat\car_0-q\hat\car_\eps)^\trid }\diff\GP{\theta,\nu} = \int_\msM \exp\braket{\int_{\widehat M}\hat h\diff\varpi_\mu}\diff\GP{\theta,\nu}(\mu) \comma
\]
with
\[
\hat h\eqdef \hat\msss\tparen{\hat\car_0-q\hat\car_\eps} \geq 0\fstop
\]
By the Laplace transform for Poisson random measures, e.g.~\cite[Exer.~3.4]{LasPen17},
\[
\int_\msM \Psi_\eps^q\diff\LP{\theta,\nu} = \exp\braket{\int_{\widehat M}\tparen{e^{\hat h}-1}\diff\hat\nu^\gm}\fstop
\]
Finally, by~\eqref{eq:ParabolicWeight},
\[
\int_{\widehat M}\tparen{e^{\hat h}-1}\diff\hat\nu^\gm = \theta\int_0^\eps \frac{1-e^{-s}}{s}\diff s + \theta\int_\eps^\infty \frac{e^{-qs}-e^{-s}}{s}\diff s<\infty\comma
\]
since the first integrand is bounded by~$1$, and the second one is continuous on~$\R^+$, with limit~$1-q$ as~$s\downarrow0$ and exponential decay as~$s\to\infty$.
\end{proof}
\end{lemma}

\begin{proposition}\label{p:derphiphilm}
We have~$\mcU^\lm\subseteq\dom{\mcL^\lm}$ and, for every~$\hat\rho\in\widehat\msR^\lm$,
\begin{equation}\label{eq:GeneratorLeb}
\mcL^\lm\, v^{\hat\rho} = v^{\hat\rho}\braket{\paren{\frac{\hat\Delta^\lm \hat\rho}{\hat k^\lm_{\hat\rho}}}^\trid  +  \mssF(\hat\rho)}\fstop
\end{equation}
\end{proposition}

\begin{proof} The proof closely follows that of Proposition~\ref{p:derphiphi}. However, calculations are more involved since~$\LP{\theta, \nu}$ is an infinite measure; therefore we report all steps carefully.
Throughout the proof, fix~$0<c\le C<\infty$ and~$\hat \rho \in \widehat \msR^\lm_{c,C}$, and note that~$v^{\hat\rho}$ belongs to~$L^2(\LP{\theta,\nu})$ by the computation preceding Lemma~\ref{l:GroundState}.
We set
\[
\hat \ell \eqdef \frac{ \hat\Delta^\lm \hat \rho}{\hat k^\lm_{\hat\rho}} \comma
\]
and we record, for later use, that, whenever~$\mu= \EM(\gamma,\mbfs, \mbfx)$ for some~$(\gamma,\mbfs, \mbfx) \in \widehat \mbfM$ with~$\mbfx \in \mbfM_\circ$, we have
\begin{equation}\label{eq:vrhoev}
v^{\hat \rho}(\mu) = \prod_{j: s_j>0} \hat \rho(\gamma  s_j, x_j) 
\end{equation}
and, by the same computation as in the proof of Lemma~\ref{l:local},
\begin{equation}\label{eq:vrhoshift}
v^{\hat \rho}(\mu+ s\delta_x) = v^{\hat \rho} (\mu) \, \hat\rho(s,x) \comma \qquad (s,x, \mu) \in \widehat M \times \msM \text{ with } \mu_x=0 \fstop
\end{equation}
By~$g_C\le\hat\rho\le g_c\leq\car$ in~\eqref{eq:HatPLeb} and~\eqref{eq:LebFamily}, we get
\begin{equation}\label{eq:SigmaBounds}
0\le \car - \hat \rho \leq \car \wedge\, C\,\hat\msss \fstop
\end{equation}

\paragraph{Claim~0: the function~$U^\lm\colon \msM \to \R$ given by
\[
U^\lm \eqdef v^{\hat\rho}\tparen{\hat \ell ^\trid + \mssF(\hat\rho)} \comma
\]
is well-defined and belongs to~$L^2(\LP{\theta, \nu})$}

To see that~$\hat \ell^\trid$ is well-defined, it is sufficient to observe that~$\hat \ell \in \mcC^\infty(\widehat M)$ and, by definition of~$\widehat \msR^\lm_{c,C}$, satisfies
\begin{equation}\label{eq:p:derphiphilm:11}
\tabs{\hat \ell} \le \trinorm{\hat \rho}_c\frac{h_c}{\hat\msss\, \hat\rho} \le  \trinorm{\hat \rho}_c\frac{ g_c}{g_C} = \trinorm{\hat \rho}_c \exp\braket{(C-c)\, \hat \msss} \comma
\end{equation}
so that~\eqref{eq:sbound} holds. To see that~$U^\lm \in L^2(\LP{\theta, \nu})$, it suffices to notice that, if~$\mu= \EM(\gamma,\mbfs, \mbfx)$ for some~$(\gamma,\mbfs, \mbfx) \in \widehat \mbfM$ with~$\mbfx \in \mbfM_\circ$, then
\begin{align}
\nonumber
v^{\hat \rho}(\mu) |\hat \ell^\trid (\mu)| &\leq  \prod_{j: s_j>0} \hat \rho(\gamma  s_j, x_j) \sum_{i: s_i>0} \trinorm{\hat \rho}_c\, \gamma  s_i \frac{e^{-c \gamma  s_i}} {\hat\rho(\gamma  s_i, x_i)} \\
&= \trinorm{\hat \rho}_c \sum_{i: s_i>0} \gamma s_i e^{-c\gamma s_i} \prod_{j: s_j>0, j\ne i} \hat \rho(\gamma  s_j, x_j) 
\\
\label{eq:p:derphiphilm:12}
& \leq \trinorm{\hat \rho}_c\, \mu M\,  e^{-c \mu M} \comma
\end{align}
so that, since~$\msM \ni \mu \mapsto \mu M e^{-c \mu M}$ belongs to~$L^2(\LP{\theta, \nu})$ and~$\LP{\theta, \nu}$ is concentrated on~$\msM^\pa$ by Proposition~\ref{p:supp}, we get~$U^\lm \in L^2(\LP{\theta, \nu})$, which proves the claim.

For brevity, let us write~$G^{\lm, \sharp}\eqdef \mbfG^\sharp\tbraket{v^{\hat\rho}}$, with~$\sharp=\hor, \ver$; analogously to~\eqref{eq:la1} and~\eqref{eq:la2}, by~\eqref{eq:vrhoshift} we get that
\begin{equation}\label{eq:Gshift}
G^{\lm,\hor}_{\mu+s \delta_x} (x) = v^{\hat\rho}(\mu) \frac{\nabla \hat \rho(s,x)}{s} \comma \qquad G^{\lm,\ver}_{\mu+s \delta_x} (x) = v^{\hat\rho}(\mu) \partial_s \hat \rho(s,x) 
\end{equation}
for every~$ (s,x, \mu) \in \widehat M \times \msM$ with~$\mu_x=0$.

\paragraph{Claim~1: $G^{\lm,\sharp} \in L^2(\msM \to T^\sharp, \LP{\theta,\nu})$ for~$\sharp=\hor, \ver$}
We compute
\begin{align*}
\norm{G^{\lm,\hor}}_{L^2(\msM \to T^\hor, \LP{\theta,\nu})}^2  &=\int_\msM \int_M \abs{G^{\lm,\hor}_\mu(x)}^2_{g_x} \diff \mu(x) \diff \LP{\theta, \nu}(\mu)
\\
&= \theta \int_\msM \int_M \int_0^\infty \abs{G^{\lm,\hor}_{\mu+s\delta_x}(x)}^2_{g_x} \diff s \diff \nu(x) \diff \LP{\theta, \nu}(\mu)
\\
&= \theta \int_\msM \tparen{v^{\hat\rho}(\mu)}^2 \int_M \int_0^\infty s^{-2} \abs{\nabla \hat \rho (s,x)}_{g_x}^2  \diff s \diff \nu(x) \diff \LP{\theta, \nu}(\mu)
\\
& = \norm{v^{\hat\rho}}^2_{L^2(\LP{\theta,\nu})} \int_{\widehat M} s^{-1} |\nabla \hat \rho (s,x)|_{g_x}^2 \diff \hat\nu^\lm(s,x) \comma
\end{align*}
where we have used the Mecke identity~\eqref{eq:MeckeLebesgue} for the multiplicative infinite-dimensional Lebesgue measure, the factorization~\eqref{eq:Gshift}, and~\eqref{eq:ParabolicWeight}.
The analogous computations for~$G^{\lm,\ver}$ give
\begin{align*}
\norm{G^{\lm,\ver}}_{L^2(\msM \to T^\ver, \LP{\theta,\nu})}^2 = \frac{1}{4}\norm{v^{\hat\rho}}^2_{L^2(\LP{\theta,\nu})} \int_{\widehat M} 4s \abs{\partial_s \hat \rho(s,x)}^2 \diff \hat\nu^\lm(s,x) \fstop
\end{align*}
Therefore, by~\eqref{eq:gradnorm}, we get
\[
\norm{G^{\lm,\hor}}_{L^2(\msM \to T^\hor, \LP{\theta,\nu})}^2 + 4 \norm{G^{\lm,\ver}}_{L^2(\msM \to T^\ver, \LP{\theta,\nu})}^2 = \norm{v^{\hat\rho}}^2_{L^2(\LP{\theta,\nu})} \int_{\widehat M}  \abs{\nabla^{\hat g}\hat \rho }_{\hat g}^2 \diff \hat\nu^\lm \fstop
\]
The right-hand side above is finite: indeed~$\hat\rho-g_{1/2}\in W^2_0(\hat\nu^\lm)\subset W^1(\hat\nu^\lm)$ by~\eqref{eq:HatPLeb}, while~$\ttabs{\nabla^{\hat g}g_{1/2}}^2_{\hat g}=h_1$ by~\eqref{eq:gradnorm} and~\eqref{eq:LebFamily}, with~$h_1\in L^1(\hat\nu^\lm)$ of integral~$\theta$ by~\eqref{eq:SigmaGcIntegrals}, so that
\begin{equation*}
\int_{\widehat M} \ttabs{\nabla^{\hat g}\hat\rho}^2_{\hat g}\diff\hat\nu^\lm \le 2\int_{\widehat M} \ttabs{\nabla^{\hat g}\tparen{\hat\rho-g_{1/2}}}^2_{\hat g}\diff\hat\nu^\lm + 2\theta <\infty\fstop
\end{equation*}
Together with~$\norm{v^{\hat\rho}}_{L^2(\LP{\theta,\nu})}<\infty$, this proves the claim.

\medskip

In particular,~$G^\lm\eqdef \tparen{G^{\lm,\hor}, G^{\lm,\ver}}$ is in~$L^2(\msM\to T, \LP{\theta,\nu})$.

\nparagraph{Claim~2: $v^{\hat \rho} \in \dom{\mcE^\lm}$ and
\begin{equation}\label{eq:elebrep}
\mcE^\lm(v^{\hat \rho}, v) = \int_\msM \tscalar{ G^\lm_\mu}{ (\boldnabla v)_\mu}_{T_\mu} \diff \LP{\theta,\nu}(\mu) \comma \qquad v \in \hCylP{c}{c,0} \fstop
\end{equation}
}

As in the proof of Proposition~\ref{p:derphiphi}, it is enough to construct a sequence~$\seq{v_n}_n \subset \hCylP{c}{c,0}$ such that
\begin{enumerate}[$(a)$]
\item\label{V:it:1} $ v_n \to v^{\hat \rho}$ in~$L^2(\LP{\theta, \nu})$ as~$n \to \infty$;
\item\label{V:it:2} $\boldnabla^\hor v_n \to G^{\lm,\hor}$ in~$L^2(\msM\to T^\hor, \LP{\theta,\nu})$ as~$n \to \infty$;
\item\label{V:it:3} $\boldnabla^\ver v_n \to G^{\lm,\ver}$ in~$L^2(\msM\to T^\ver, \LP{\theta,\nu})$ as~$n \to \infty$.
\end{enumerate}

To construct~$\seq{v_n}_n$ as above, let~$\seq{\chi_n}_n\subset \mcC^\infty_c(\R^+)$ be as in~\eqref{eq:chin0} and~$\seq{\eta_n}_n \subset \mcC^\infty_c(\R_0^+)$ be as in~\eqref{eq:etan}. Then, define
\[
 v_n \eqdef \exp \tbraket{-\hat f_n^\trid} \eta_n (\car^\trid)\comma \qquad \hat f_n \eqdef -\hat\msss^{-1} \log\tparen{\car-(\car - \hat \rho)\,(\chi_{2n}\circ\hat\msss)}\comma \qquad n \in \N \fstop
\]
As in~\eqref{eq:vrhoshift}, we get
\begin{equation}\label{eq:vnshift}
v_n(\mu+ s\delta_x) = \exp \tbraket{-\hat f_n^\trid(\mu)}\eta_n(\mu M+s) \tparen{1-(1-\hat \rho(s,x)) \chi_{2n}(s)} 
\end{equation}
for every~$ (s,x, \mu) \in \widehat M \times \msM$ with~$\mu_x=0$. 
By construction,~$\seq{v_n}_n \subset \hCylP{c}{c,0}$. Note that, for every~$\mu \in \msM^\pa$, we have
\begin{align}
\nonumber
v_n(\mu) &\le  \exp \tbraket{-\hat f_n^\trid(\mu)} \car_{[0,2n]}(\mu M)
\\
\nonumber
&\le  \exp \braket{ \int_{M} \frac{\log(1-(1-g_c(\mu_x,x)) \chi_{2n}(\mu_x))}{\mu_x} \car_{[1, \infty)} (\mu_x) \diff \mu(x) } \car_{[0,2n]}(\mu M)  
\\
\label{eq:dom1}
& \le \Psi_1(\mu)^c \comma
\end{align}
where we have used that:~$g_C \le \hat \rho \le g_c$ by~\eqref{eq:HatPLeb}; that~$\chi_{2n}=\car$ on~$[1,2n]$; that all~$\mu \in \msM$ with~$\mu M \le 2n$ also satisfy~$\mu_x \le 2n$ for every~$x \in M$, and that these are the only measures we have to consider in the inequality above, since~$\eta_n=0$ on~$(2n, \infty)$; and, finally, the definition of~$\Psi_1$ in~\eqref{eq:DepsDef}. Clearly, we also have
\begin{equation}\label{eq:dom2}
v^{\hat\rho}\le \exp\braket{-c\,\car^\trid}\le \Psi_{1}^c \quad \text{on } \msM^\pa \fstop
\end{equation}
By the monotone convergence theorem, it is easy to see that~$\hat f_n^\trid(\mu) \to \tparen{\hat\varphi^\lm_{\hat\rho}}^\trid(\mu)$ for every~$\mu \in \msM^\pa$. We proceed to show separately the points~\ref{V:it:1}--\ref{V:it:3}.

\paragraph{Proof of~\ref{V:it:1}} The pointwise convergence~$\hat f_n^\trid \to \tparen{\hat\varphi^\lm_{\hat\rho}}^\trid$ on~$\msM^\pa$ and~$\eta_n\to\car$ pointwise give~$v_n\to v^{\hat\rho}$ pointwise.
By dominated convergence theorem, with dominating function~$4\Psi_1^{2c} \in L^1(\LP{\theta,\nu})$ by Lemma~\ref{l:DomLeb}, we thus conclude that~$ v_n \to v^{\hat \rho}$ in~$L^2(\LP{\theta, \nu})$ as~$n \to \infty$.

\paragraph{Proof of~\ref{V:it:2}} The horizontal gradient of~$ v_n$ can be computed according to Proposition~\ref{p:grad}:
\[
(\gradW  v_n)_\mu(x) = v_n(\mu) \frac{\chi_{2n}(\mu_x)}{\mu_x} \frac{\nabla \hat \rho(\mu_x, x)}{1-(1 - \hat \rho(\mu_x,x)) \chi_{2n}(\mu_x)}\car_{\R^+}(\mu_x)\comma \qquad (\mu, x) \in \msM \times M \fstop
\]
As in~\eqref{eq:Gshift}, using~\eqref{eq:vnshift}, we get
\begin{equation}\label{eq:lebhorn}
(\gradW  v_n)_{\mu+s\delta_x}(x) = \eta_n(\mu M+s) \exp \tbraket{- \hat f_n^\trid (\mu)}\ \chi_{2n}(s)\ \frac{\nabla \hat \rho(s,x)}{s}\comma
\end{equation}
for every~$ (s,x, \mu) \in \widehat M \times \msM$ with~$\mu_x=0$. Therefore, for any such~$(s,x,\mu)$, we have
\begin{align}
\nonumber
R^\hor_n(s,x,\mu) &\eqdef \abs{G^{\lm,\hor}_{\mu+s\delta_x}(x)-(\gradW  v_n)_{\mu+s\delta_x}(x)}^2_{g_x}
\\
\label{eq:vaa0}
&= \abs{ \frac{ \nabla \hat \rho(s,x)}{s}}_{g_x}^2  \abs{ v^{\hat \rho}(\mu) - e^{- \hat f_n^\trid (\mu)}  \eta_n(\mu M+s) \chi_{2n}(s)}^2
\\
\label{eq:p:derphiphilm:35}
& \le  \abs{ \frac{ \nabla \hat \rho(s,x)}{s}}_{g_x}^2 \paren{2 (v^{\hat \rho}(\mu))^2 + 2 v_n(\mu)^2}
\\
\label{eq:domi}
& \le 4\abs{ \frac{ \nabla \hat \rho(s,x)}{s}}_{g_x}^2 \Psi_1^{2c}(\mu) \defeq R^\hor(s,x,\mu)\comma
\end{align}
where, in~\eqref{eq:p:derphiphilm:35}, we used that~$\eta_n$ is non-increasing and that~$\chi_{2n}\le\car$, and~\eqref{eq:dom1}--\eqref{eq:dom2} in~\eqref{eq:domi}.
By~\eqref{eq:vaa0} and the convergence~$\hat f_n^\trid(\mu) \to \tparen{\hat\varphi^\lm_{\hat\rho}}^\trid(\mu)$, together with~$\eta_n\to\car$ and~$\chi_{2n}\to\car$ pointwise, we see that~$R^\hor_n$ vanishes pointwise as~$n \to \infty$. Moreover
\[
\theta\int_\msM \int_M \int_0^\infty R^\hor(s,x,\mu) \diff s \diff \nu(x) \diff \LP{\theta, \nu}(\mu) = 4 \norm{\Psi_1^{2c}}_{L^1(\LP{\theta, \nu})} \int_{\widehat M}\hat\msss^{-1}\ttabs{\nabla\hat\rho}^2_g\diff\hat\nu^\lm<\infty \comma
\]
where the right-hand side is finite by Lemma~\ref{l:DomLeb} (first factor) and by the proof of Claim~1 (second factor).
The Mecke identity~\eqref{eq:MeckeLebesgue} for the multiplicative infinite-dimensional Lebesgue measure gives
\begin{align*}
&\norm{\gradW  v_n - G^{\lm,\hor}}_{L^2(\msM \to T^\hor, \LP{\theta,\nu})}^2  
\\
&\quad =\int_\msM \int_M \abs{G^{\lm,\hor}_\mu(x)-(\gradW  v_n)_\mu(x)}^2_{g_x} \diff \mu(x) \diff \LP{\theta, \nu}(\mu)
\\
&\quad = \theta \int_\msM \int_M \int_0^\infty R^\hor_n(s,x,\mu) \diff s \diff \nu(x) \diff \LP{\theta, \nu}(\mu) \comma
\end{align*}
so that we conclude the proof of~\ref{V:it:2} using~\eqref{eq:domi} and the dominated convergence theorem.

\paragraph{Proof of~\ref{V:it:3}} The vertical gradient of~$ v_n$ can be computed according to Proposition~\ref{p:grad}: for every~$(\mu, x) \in \msM \times M$,
\begin{align*}
(\gradH v_n)_\mu(x) &= \eta_n'(\mu M)\, e^{- \hat f_n^\trid (\mu)} 
\\
&\quad +\eta_n(\mu M) \, e^{- \hat f_n^\trid (\mu)} \frac{\partial_s \hat \rho(\mu_x,x)\chi_{2n}(\mu_x)}{1-(1-\hat \rho(\mu_x,x))\chi_{2n}(\mu_x)}
\\
& \quad- \eta_n(\mu M) \, e^{- \hat f_n^\trid (\mu)} \frac{ (1-\hat \rho(\mu_x,x))\chi'_{2n}(\mu_x)}{1-(1-\hat \rho(\mu_x,x)) \chi_{2n}(\mu_x)} 
 \fstop
\end{align*}
Let us denote the three summands above by~$G^{\lm,\ver}_{1,n}, G^{\lm,\ver}_{2,n}, G^{\lm,\ver}_{3,n}$. As in the proof of~\ref{V:it:2} we evaluate them at~$\mu+s\delta_x$ with~$(s,x,\mu) \in \widehat M \times \msM$,~$\mu_x=0$, obtaining
\begin{align*}
(G^{\lm,\ver}_{1,n})_{\mu+s\delta_x}(x) &= \tparen{1-(1-\hat\rho(s,x))\chi_{2n}(s)}\ \eta_n'(\mu M+s) \, e^{- \hat f_n^\trid (\mu)}\comma
\\
(G^{\lm,\ver}_{2,n})_{\mu+s\delta_x}(x) &= \eta_n(\mu M+s) \, e^{- \hat f_n^\trid (\mu)}\ \chi_{2n}(s)\,\partial_s \hat \rho(s,x)\comma
\\
(G^{\lm,\ver}_{3,n})_{\mu+s\delta_x}(x) &= -\eta_n(\mu M+s) \, e^{- \hat f_n^\trid (\mu)}\ (1-\hat\rho(s,x))\,\chi'_{2n}(s)\fstop
\end{align*}
We compute, using~\eqref{eq:MeckeLebesgue} and~\eqref{eq:dom1}, 
\begin{align*}
\norm{G^{\lm,\ver}_{1,n}}^2_{L^2(\msM \to T^\ver, \LP{\theta,\nu})} & = \theta\int_\msM \int_M\int_0^\infty \ttabs{(G^{\lm,\ver}_{1,n})_{\mu+s\delta_x}(x)}^2 \diff s \diff\nu(x) \diff \LP{\theta, \nu}(\mu)
\\
& \leq \theta\int_\msM \int_0^\infty \ttabs{\eta_n'(\mu M+s)}^2 \, \tparen{e^{- \hat f_n^\trid (\mu)}}^2 \diff s \diff \LP{\theta, \nu}(\mu)
\\
& \leq\frac{4\theta}{n^2}  \int_\msM \int_0^{2n} \car_{[n, 2n]}(\mu M+s) \tparen{e^{- \hat f_n^\trid (\mu)}}^2 \diff s \diff \LP{\theta, \nu}(\mu)
\\
& \leq\frac{4\theta}{n^2}  \int_\msM \int_0^{2n} \car_{[0, 2n]}(\mu M) \tparen{e^{- \hat f_n^\trid (\mu)}}^2\diff s \diff \LP{\theta, \nu}(\mu)
\\
& \le \tfrac{8\theta}{n} \norm{\Psi_1^{2c}}_{L^1(\LP{\theta, \nu})}  \xrightarrow{n\to\infty} 0 \comma
\end{align*}
where we also used Lemma~\ref{l:DomLeb}.
Regarding $G^{\lm,\ver}_{2,n}$,
we can see that for every~$(s,x,\mu) \in \widehat M \times \msM$ with~$\mu_x=0$, by~\eqref{eq:Gshift}, we have
\begin{align}
R^\ver_n(s,x,\mu) &\eqdef \abs{G^{\lm,\ver}_{\mu+s\delta_x}(x)-(G^{\lm, \ver}_{2,n})_{\mu+s\delta_x}(x)}^2 \nonumber
\\
&= \abs{  \partial_s \hat \rho(s,x)}^2  \abs{ v^{\hat \rho}(\mu) - e^{- \hat f_n^\trid (\mu)}  \eta_n(\mu M+s) \chi_{2n}(s)}^2 \label{eq:vaa0leb}
\\
& \leq  \abs{  \partial_s \hat \rho(s,x)}^2 \paren{2 (v^{\hat \rho}(\mu))^2 + 2 v_n(\mu)^2} \nonumber
\\
& \leq 4\abs{ \partial_s \hat \rho(s,x)}^2 \Psi_1^{2c}(\mu) \defeq R^\ver(s,x,\mu)\fstop \label{eq:domileb}
\end{align}
The inequality in~\eqref{eq:domileb} follows from~\eqref{eq:dom1}--\eqref{eq:dom2}.
By~\eqref{eq:vaa0leb} and the convergence~$\hat f_n^\trid(\mu) \to \tparen{\hat\varphi^\lm_{\hat\rho}}^\trid(\mu)$, together with~$\eta_n\to\car$ and~$\chi_{2n}\to\car$ pointwise, we see that~$R^\ver_n$ vanishes pointwise as~$n \to \infty$. Furthermore,
\[
\theta \int_\msM \int_M \int_0^\infty R^\ver(s,x,\mu) \diff s \diff \nu(x) \diff \LP{\theta, \nu}(\mu) = 4 \norm{\Psi_1^{2c}}_{L^1(\LP{\theta, \nu})} \int_{\widehat M}\hat\msss\, \ttabs{\partial_s \hat \rho}^2\diff\hat\nu^\lm<\infty \comma
\]
where the right-hand side is finite by Lemma~\ref{l:DomLeb} (first factor) and by the proof of Claim~1 (second factor).
The Mecke identity~\eqref{eq:MeckeLebesgue} for the multiplicative infinite-dimensional Lebesgue measure gives
\begin{align*}
&\norm{G^{\lm, \ver}_{2,n} - G^{\lm,\ver}}_{L^2(\msM \to T^\ver, \LP{\theta,\nu})}^2  
\\
&\quad =\int_\msM \int_M \abs{G^{\lm,\ver}_\mu(x)-(G^{\lm, \ver}_{2,n})_\mu(x)}^2 \diff \mu(x) \diff \LP{\theta, \nu}(\mu)
\\
&\quad = \theta \int_\msM \int_M \int_0^\infty R^\ver_n(s,x,\mu) \diff s \diff \nu(x) \diff \LP{\theta, \nu}(\mu) \xrightarrow{n\to\infty} 0 \comma
\end{align*}
where we have used the dominated convergence theorem and~\eqref{eq:domileb} to conclude that the integral above vanishes.

Regarding~$G^{\lm,\ver}_{3,n}$,
using~\eqref{eq:MeckeLebesgue},~\eqref{eq:dom1}, and~\eqref{eq:SigmaBounds}, we compute
\begin{align*}
\norm{G^{\lm,\ver}_{3,n}}&^2_{L^2(\msM \to T^\ver, \LP{\theta,\nu})} = \theta\int_\msM \int_M\int_0^\infty \ttabs{(G^{\lm,\ver}_{3,n})_{\mu+s\delta_x}(x)}^2 \diff s \diff\nu(x) \diff \LP{\theta, \nu}(\mu)
\\
& \leq \theta\int_\msM \int_0^\infty (Cs \wedge 1)^2 \ttabs{\eta_n(\mu M+s)}^2  \, e^{- 2\hat f_n^\trid (\mu)} \ttabs{\chi'_{2n}(s)}^2 \diff s \diff \LP{\theta, \nu}(\mu)
\\
& \leq  \theta\int_\msM \int_0^\infty  (Cs \wedge 1)^2 \car_{[0, 2n]}(\mu M)\, \ttabs{\chi'_{2n}(s)}^2 \diff s \diff \LP{\theta, \nu}(\mu)
\\
& \le \theta\norm{\Psi_1^{2c}}_{L^1(\LP{\theta,\nu})} \int_0^\infty  (Cs \wedge 1)^2\ttabs{\chi'_{2n}(s)}^2 \diff s
\\
& \le \theta\norm{\Psi_1^{2c}}_{L^1(\LP{\theta,\nu})}  \braket{16n^2C^2\!\!\int_{0}^{1/n}\!\!\! s^2\diff s + \frac{1}{n^2}\int_{2n}^{4n}\!\!\diff s}
\\
& = \frac{\theta\norm{\Psi_1^{2c}}_{L^1(\LP{\theta,\nu})}}{n}\braket{\frac{16\, C^2}{3}+2} \xrightarrow{n\to\infty} 0 \comma
\end{align*}
where we have also used~$\ttabs{\chi'_{2n}}\le 4n\car_{[1/(2n),1/n]}+\frac{1}{n}\car_{[2n,4n]}$ coming from~\eqref{eq:chin0}.

This concludes the proof that~$v^{\hat \rho} \in \dom{\mcE^\lm}$ and of~\eqref{eq:elebrep}, thus showing Claim~2.

\paragraph{Conclusion}
We integrate by parts in~\eqref{eq:elebrep} as follows: let~$v \in \hCylP{c}{c,0}$, then
\begin{align*}
\mcE^\lm(v^{\hat \rho},  v) &= \int_\msM \tscalar{G^\lm_\mu}{ (\boldnabla  v)_\mu}_{T_\mu} \diff \LP{\theta,\nu}(\mu)
\\
&= \int_\msM \tscalar{G^{\lm,\hor}_\mu}{ (\boldnabla^\hor  v)_\mu}_{T^\hor_\mu} \diff \LP{\theta,\nu}(\mu)
\\
& \quad +  4\int_\msM \tscalar{G^{\lm,\ver}_\mu}{ (\boldnabla^\ver  v)_\mu}_{T^\ver_\mu} \diff \LP{\theta,\nu}(\mu)
\\
&= \int_\msM \int_M g_x\tparen{ G^{\lm,\hor}_\mu(x), (\boldnabla^\hor  v)_\mu(x)} \diff \mu(x) \diff \LP{\theta,\nu}(\mu)
\\
&\quad + 4\int_\msM \int_M G^{\lm,\ver}_\mu(x) (\boldnabla^\ver  v)_\mu(x) \diff \mu(x) \diff \LP{\theta,\nu}(\mu)
\\
&= \theta \int_\msM \int_M \int_0^\infty g_x\tparen{ G^{\lm,\hor}_{\mu+s \delta_x}(x), (\boldnabla^\hor  v)_{\mu+ s \delta_x}(x)} \diff s \diff \nu(x) \diff \LP{\theta,\nu}(\mu)
\\
& \quad + 4 \theta \int_\msM \int_M \int_0^\infty G^{\lm,\ver}_{\mu+s \delta_x}(x) (\boldnabla^\ver  v )_{\mu+s \delta_x}(x) \diff s \diff \nu(x) \diff \LP{\theta,\nu}(\mu) \comma
\end{align*}
where we have used the Mecke identity~\eqref{eq:MeckeLebesgue} for the multiplicative infinite-dimensional Lebesgue measure, applied to the positive and negative parts of the integrands, which are integrable by the Cauchy--Schwarz inequality, since~$G^\lm\in L^2(\msM\to T,\LP{\theta,\nu})$ by Claim~1 and~$\boldnabla v\in L^2(\msM\to T,\LP{\theta,\nu})$ by Proposition~\ref{p:grad}. Since~$\nu \otimes \LP{\theta,\nu}$-a.e.~we have~$\mu_x=0$ (see e.g.~\cite[Lemma 5.10]{LzDSSod25}), we can assume in the latter two integrals above that~$\mu_x=0$.
In this case, \eqref{eq:cor:expl:hor} and \eqref{eq:cor:expl:ver} with~$u=v$ give the gradients of~$v$ at~$\mu+s\delta_x$, where~$ \hat v_\mu\colon \widehat M \to \R$ is as in~\eqref{eq:umu} for~$u=v$.
Using~\eqref{eq:Gshift} and~\eqref{eq:cor:expl:hor}--\eqref{eq:cor:expl:ver} in the expression for~$\mcE^\lm(v^{\hat\rho},  v)$ above, we get
\begin{align*}
\mcE^\lm( v^{\hat \rho},  v) & = \theta \int_\msM v^{\hat\rho}(\mu) \int_M \int_0^\infty s^{-1} g_x\tparen{ \nabla \hat \rho(s,x), \tilde \nabla \hat v_\mu(s,x)} \frac{\diff s}{s} \diff \nu(x) \diff \LP{\theta,\nu}(\mu)
\\
& \quad + \theta \int_\msM v^{\hat\rho}(\mu)\int_M \int_0^\infty 4s\, \partial_s \hat \rho(s,x)\, \tilde \partial \hat v_\mu(s,x) \frac{\diff s}{s} \diff \nu(x) \diff \LP{\theta,\nu}(\mu)
\\
&= \int_\msM v^{\hat\rho}(\mu) \int_{\widehat M} \hat g(\nabla^{\hat g} \hat \rho, \tilde \nabla^{\hat g} \hat v_\mu) \diff \hat\nu^\lm \diff \LP{\theta,\nu}(\mu)
\\
&= -\int_\msM v^{\hat\rho}(\mu) \int_{\widehat M} (\hat\Delta^\lm \hat \rho) \hat v_\mu \diff \hat\nu^\lm \diff \LP{\theta,\nu}  -  \int_\msM v^{\hat\rho}(\mu)\, \mssF(\hat\rho)\,  v(\mu) \diff \LP{\theta,\nu}(\mu)
\\
&=  -\theta \int_\msM  \int_M \int_0^\infty v^{\hat\rho}(\mu)(\hat\Delta^\lm \hat \rho)(s,x)\, v(\mu+ s \delta_x) \frac{\diff s}{s} \diff \nu(x) \diff \LP{\theta,\nu}(\mu)
\\
& \quad - \int_\msM v^{\hat\rho}\, \mssF(\hat\rho)\, v \diff \LP{\theta,\nu} \comma
\end{align*}
where we have used the definition of the metric~$\hat g$ in~\eqref{eq:MetricCone} and of~$\nabla^{\hat g}$ in~\eqref{eq:gradlapl}, the identity~$\theta\,\Leb^1\otimes\nu=\hat\msss\,\hat\nu^\lm$ of~\eqref{eq:ParabolicWeight}, the expression for the flux in Proposition~\ref{p:Flux}, and integration by parts in~$(\widehat M,\hat g,\hat\nu^\lm)$ using Proposition~\ref{p:ibpflux} with~$w\eqdef v$,~$\sharp=\lm$, and~$\hat f\eqdef \hat \rho$.
Using~\eqref{eq:vrhoshift}, we can rewrite the expression for~$\mcE^\lm( v^{\hat \rho}, v)$ above as
\begin{align*}
\mcE^\lm( v^{\hat \rho}, v) & = -\theta \int_\msM  \int_M \int_0^\infty v^{\hat\rho}(\mu+s\delta_x)\frac{(\hat\Delta^\lm \hat \rho)(s,x)}{s\,\hat \rho(s,x)}\, v(\mu+ s \delta_x) \diff s \diff \nu(x) \diff \LP{\theta,\nu}(\mu)
\\
& \quad - \int_\msM v^{\hat\rho}\, \mssF(\hat\rho)\,  v \diff \LP{\theta,\nu}
\\
&= -\int_\msM  \int_M v^{\hat\rho}(\mu)\frac{(\hat\Delta^\lm \hat \rho)(\mu_x,x)}{\mu_x\,\hat \rho(\mu_x,x)}\,  v(\mu) \diff \mu(x) \diff \LP{\theta,\nu}(\mu)
- \int_\msM v^{\hat\rho}\, \mssF(\hat\rho)\,  v \diff \LP{\theta,\nu}
\\
&=  -\int_\msM U^\lm\, v \diff \LP{\theta,\nu} \comma
\end{align*}
where we have used again the Mecke identity~\eqref{eq:MeckeLebesgue} for the multiplicative infinite-dimensional Lebesgue measure, the definition~\eqref{eq:kappaleb} of~$\hat k^\lm_{\hat\rho}$, and the definition of~$U^\lm$.
Precisely, in order to apply the Mecke identity, we argue as follows. Note that the estimate~\eqref{eq:p:derphiphilm:12} holds also with~$\ttabs{\hat\ell}$ in place of~$\hat\ell$ (i.e., with~$\ttabs{\hat\ell}^\trid$ in place of~$\ttabs{\hat\ell^\trid}$); thus, the same estimate shows that~$v^{\hat\rho}\,(\ttabs{\hat\ell})^\trid\in L^2(\LP{\theta,\nu})$.
We may then apply the Mecke identity~\eqref{eq:MeckeLebesgue} to the positive and negative parts of the integrand, which is integrable by the Cauchy--Schwarz inequality since~$v\in L^2(\LP{\theta,\nu})$ and~$v^{\hat\rho}\,(\ttabs{\hat\ell})^\trid\in L^2(\LP{\theta,\nu})$ as shown above.
 
Since~$U^\lm \in L^2(\LP{\theta,\nu})$ by Claim~0 and~$\hCylP{c}{c,0}$ is a core for~$(\mcE^\lm, \dom{\mcE^\lm})$ by Theorem~\ref{t:Closability}, this shows that~$v^{\hat\rho}\in\dom{\mcL^\lm}$ with~$\mcL^\lm v^{\hat\rho}=U^\lm$, which is~\eqref{eq:GeneratorLeb}; the inclusion~$\mcU^\lm\subseteq\dom{\mcL^\lm}$ then follows by linearity, recalling~\eqref{eq:ULeb}. This concludes the proof.
\end{proof}

\subsection{The semigroups and essential self-adjointness}\label{ssec:5}

\subsubsection{The Gamma case}
For every~$t\geq 0$ define a linear operator~$\bmssP^\gm_t\colon \mcU^\gm \to L^2(\GP{\theta,\nu})$ as the linear extension to~$\mcU^\gm$ of the map
\begin{align*}
\bmssP^\gm_t \colon  u^{\hat\varrho} \longmapsto e^{-\int_0^t \mssF(\hat \varrho_r)\diff r} u^{\hat\varrho_t}\comma \qquad \hat\varrho \in \widehat \msR^\gm \comma
\end{align*}
where~$\hat \varrho_t \eqdef \hat P_t^{\gm,0}\hat\varrho \in \widehat\msR^\gm$ by Proposition~\ref{p:FixedHatR}, and where~$\mssF$ is the flux in~\eqref{eq:Flux}.
Note that the operator~$\bmssP^\gm_t$ is well-defined because of the linear independence of~$\mcU^\gm_0$ proven in Lemma~\ref{l:IndependenceU}.

By construction,~$\bmssP^\gm_t\,\mcU^\gm_0\subset\R\, \mcU^\gm_0$, hence~$\bmssP^\gm_t\,\mcU^\gm\subset\mcU^\gm$.

\begin{proposition}\label{p:SemigroupSemigroup}
Fix~$\hat \varrho \in \widehat\msR^\gm$.
Then, the map~$t\mapsto \bmssP^\gm_t u^{\hat \varrho}$ is~$L^2(\GP{\theta,\nu})$-differentiable at every~$t>0$, with 
\begin{equation}\label{eq:isdiff}
L^2(\GP{\theta,\nu})\text{-}\diff_t \bmssP^\gm_t u^{\hat \varrho} = \mcL^\gm \bmssP^\gm_t  u^{\hat \varrho}  \comma \qquad t>0\comma
\end{equation}
and~$\bmssP^\gm_t u^{\hat \varrho} \to u^{\hat \varrho}$ in~$L^2(\GP{\theta,\nu})$ as~$t \downarrow 0$.
\end{proposition}
\begin{proof} 
Using~\eqref{eq:PhiBounds}, it is easy to check that~$\R^+_0 \ni t \mapsto  \tparen{\hat\varphi^\gm_{\hat\varrho_t}}^\trid$ is well-defined and takes values in~$L^2(\GP{\theta,\nu})$. Since the map~$f\colon a\mapsto e^{-a}$ belongs to~$\mcC_b^\infty(\R^+_0)$, in order to show~\eqref{eq:isdiff}, it suffices to show that~$t\mapsto \tparen{\hat\varphi^\gm_{\hat\varrho_t}}^\trid$ is~$L^2(\GP{\theta,\nu})$-differentiable with derivative
\[
L^2(\GP{\theta,\nu})\text{-}\diff_t \tparen{\hat\varphi^\gm_{\hat\varrho_t}}^\trid =  \paren{\frac{\hat\Delta^\gm \hat\varrho_t}{\hat k^\gm_{\hat\varrho_t}}}^\trid \comma \quad t>0 \fstop
\]
Suppose we have shown this.
Then, the map~$t\mapsto u^{\hat\varrho_t}$ is~$L^2(\GP{\theta,\nu})$-differentiable with derivative $-u^{\hat\varrho_t}\tparen{\hat\Delta^\gm\hat\varrho_t / \hat k^\gm_{\hat\varrho_t}}^\trid$; the map~$t\mapsto \exp\tbraket{-\int_0^t \mssF(\hat\varrho_r)\diff r}$ is of class~$\mcC^1$ with derivative~$-\mssF(\hat\varrho_t) \exp\tbraket{-\int_0^t \mssF(\hat\varrho_r)\diff r}$, since~$r\mapsto \mssF(\hat\varrho_r)=-\int_{\widehat M}\hat\Delta^\gm\hat\varrho_r\diff\hat\nu^\gm$ (by~\eqref{eq:FluxLaplacian}, as~$\hat\varrho_r\in\widehat\msR^\gm$) is continuous on~$\R^+$ by dominated convergence.
Indeed,~$r\mapsto\hat\Delta^\gm\hat\varrho_r(s,x)$ is continuous on~$\R^+$ for every~$(s,x)\in\widehat M$, by the smoothness of~$(r,s,x)\mapsto\hat\varrho_r(s,x)$, cf.~\eqref{eq:P0}--\eqref{eq:WeightedHeatEq}, and the bound~$\ttabs{\hat\Delta^\gm\hat\varrho_r}\le\trinorm{\hat\varrho}\hat\msss\in L^1(\hat\nu^\gm)$ is uniform in~$r\ge0$ by Proposition~\ref{p:FixedHatR}.

Thus finally, applying the Leibniz rule and Proposition~\ref{p:derphiphi} to~$\hat\varrho_t\in\widehat\msR^\gm$, we obtain
\[
\diff_t \bmssP^\gm_t u^{\hat \varrho} = -e^{-\int_0^t \mssF(\hat\varrho_r)\diff r}u^{\hat\varrho_t}\braket{\paren{\frac{\hat\Delta^\gm\hat\varrho_t}{\hat k^\gm_{\hat\varrho_t}}}^\trid + \mssF(\hat\varrho_t)} = \mcL^\gm \bmssP^\gm_t u^{\hat \varrho} \fstop
\]

\paragraph{Claim 1} For every~$t>0$ and~$h \in \R\setminus\set{0}$ such that~$t+h>0$, set
\[
\hat u^h_t \eqdef  \frac{-\log(1-\hat\varrho_{t+h}) +\log(1-\hat\varrho_{t})}{h} - \frac{ \hat\Delta^\gm \hat \varrho_t}{1-\hat \varrho_t} \comma \qquad \hat v^h_t \eqdef \hat \msss^{-1/2} \hat u^h_t\fstop
\]
Then
\[
\lim_{h \to 0} \tnorm{\hat u^h_t}_{L^2(\hat \nu^\gm)} = \lim_{h \to 0} \tnorm{\hat v^h_t}_{L^2(\hat \nu^\gm)} =0\comma \qquad t>0 \fstop
\]

\paragraph{Proof of Claim~1} For every~$t>0$ and~$h \in \R\setminus\set{0}$ such that~$t+h>0$, we set
\[
\hat r^h_t \eqdef \frac{\hat \varrho_{t+h} - \hat \varrho_t}{h} - \hat\Delta^\gm \hat \varrho_t \comma \qquad \hat q^h_t \eqdef \hat \msss^{-1/2} \hat r^h_t \fstop
\]
Since~$\hat\varrho_t=\hat P^{\gm,0}_t\hat\varrho$ and the semigroup~$\hat P^{\gm,0}_\bullet$ is analytic (see e.g.~\cite[Approach to the proof of Theorem 3.1]{Gri05}), the map~$t\mapsto\hat\varrho_t$ is $L^2(\hat\nu^\gm)$-differentiable on~$\R^+$ with derivative~$\hat\Delta^\gm\hat\varrho_t$, i.e.
\begin{equation}\label{eq:applgam}
\lim_{h \to 0} \norm{\hat r^h_t}_{L^2(\hat \nu^\gm)} =0\comma \qquad t>0 \fstop
\end{equation}
We can write
\begin{align*}
\tnorm{\hat u^h_t }^2_{L^2(\hat \nu^\gm)} &= \int_{\widehat M} \bigg | \frac{-\log(1-\hat\varrho_{t+h}) +\log(1-\hat\varrho_{t})}{ \hat \varrho_{t+h} - \hat \varrho_t} \hat r_t^h +    
\\
& \quad \quad \quad \quad + \hat\Delta^\gm \hat \varrho_t \braket{\frac{-\log(1-\hat\varrho_{t+h}) +\log(1-\hat\varrho_{t})}{ \hat \varrho_{t+h} - \hat \varrho_t} -\frac{1}{1-\hat \varrho_t} }  \bigg |^2 \diff \hat\nu^\gm \fstop
\end{align*}
Since~$\hat\varrho \in \widehat \msR^\gm$, by~\eqref{eq:OrderPresEstimate}, there exists some~$\eps \in (0,1)$ such that~$0 \leq \hat \varrho_t \leq 1-\eps$ for every~$t>0$.
Since~$r \mapsto - \log(1-r)$ is Lipschitz continuous on~$[0, 1-\eps]$, dominated convergence and~\eqref{eq:applgam} give that
\[
\lim_{h \to 0} \tnorm{\hat u^h_t}_{L^2(\hat \nu^\gm)}=0 \fstop
\]
To show the other limit, we proceed as follows: fix~$t>0$ and let~$\seq{h_k}_k \subset \R$ be any sequence such that~$t+h_k>0$ for every~$k \in \N$ and~$h_k \to 0$ as~$k \to \infty$. The limit in~\eqref{eq:applgam} also holds along such a sequence, so that we can extract a (non-relabeled) subsequence such that
\[
\lim_{k \to \infty} \hat r^{h_k}_t =0 \quad \as{\hat \nu^\gm}\fstop
\]
This gives in particular that
\[
\lim_{k \to \infty} \hat q^{h_k}_t =0 \quad \as{\hat \nu^\gm}\fstop
\]
Furthermore,
\begin{align*}
| \hat q_t^{h_k}|^2 &\le 2\, \hat \msss^{-1} \paren{ \left | \frac{\hat \varrho_{t+h_k} - \hat \varrho_t}{h_k} \right |^2 + \tabs{ \hat\Delta^\gm \hat \varrho_t }^2} 
\\
& \le 2\, \hat \msss^{-1} \paren{ \paren{ \frac{1}{|h_k|}\int_{t \wedge (t+h_k)}^{t \vee (t+h_k)} \tabs{ \hat\Delta^\gm \hat \varrho_r} \diff r }^2 + \tabs{ \hat\Delta^\gm \hat \varrho_t }^2} 
\\
& \le 2\, \hat \msss^{-1}\paren{ \paren{ \frac{1}{|h_k|}\int_{t \wedge (t+h_k)}^{t \vee (t+h_k)} \trinorm{\hat\varrho}\, \hat \msss \diff r }^2 + \trinorm{\hat\varrho}^2\, \hat \msss^2} 
\\
& = 4\trinorm{\hat\varrho}^2\, \hat\msss \comma
\end{align*}
where we have used, in the second inequality, that~$\partial_r\hat\varrho_r=\hat\Delta^\gm\hat\varrho_r$ pointwise on~$\widehat M$ for~$r>0$, by~\eqref{eq:WeightedHeatEq}, and, in the third one, Proposition~\ref{p:FixedHatR}.
Since~$\hat\msss \in L^1(\hat\nu^\gm)$, we deduce by dominated convergence that
\[
\lim_{k \to \infty} \tnorm{ \hat q^{h_k}_t }_{L^2(\hat \nu^\gm)} =0 \fstop
\]
Since every sequence~$\seq{h_k}_k$ as above has a subsequence along which~$\tnorm{\hat q^{h_k}_t}_{L^2(\hat\nu^\gm)}\to0$, and~$t>0$ was arbitrary, we conclude that
\begin{equation}
\lim_{h \to 0} \tnorm{ \hat q^h_t }_{L^2(\hat \nu^\gm)} =0\comma \quad t>0 \fstop
\end{equation}

We can write
\begin{align*}
\norm{\hat v^h_t }^2_{L^2(\hat \nu^\gm)} &= \int_{\widehat M} \bigg | \frac{-\log(1-\hat\varrho_{t+h}) +\log(1-\hat\varrho_{t})}{ \hat \varrho_{t+h} - \hat \varrho_t} \hat q_t^h +    
\\
& \quad \quad \quad \quad + \hat\msss^{-1/2}\hat\Delta^\gm \hat \varrho_t \braket{\frac{-\log(1-\hat\varrho_{t+h}) +\log(1-\hat\varrho_{t})}{ \hat \varrho_{t+h} - \hat \varrho_t} -\frac{1}{1-\hat \varrho_t} }  \bigg |^2 \diff \hat\nu^\gm \fstop
\end{align*}
The same argument as before shows that
\[
\lim_{h \to 0} \tnorm{\hat v^h_t}_{L^2(\hat \nu^\gm)}=0 \fstop
\]

\paragraph{Claim 2} We have
\[
D^h_t\eqdef \left \| \frac{\tparen{\hat\varphi^\gm_{\hat\varrho_{t+h}}}^\trid - \tparen{\hat\varphi^\gm_{\hat\varrho_t}}^\trid}{h} - \paren{\frac{ \hat\Delta^\gm \hat \varrho_t}{\hat k^\gm_{\hat\varrho_t}}}^\trid\right  \|^2_{L^2(\GP{\theta,\nu})} \xrightarrow{\ h\to 0\ } 0\comma \quad t>0 \fstop
\]

\paragraph{Proof of Claim~2}
Using the Mecke identity~\eqref{eq:MeckeGamma} for~$\GP{\theta,\nu}$, we can compute
\begin{align*}
D^h_t&= \int_{\msM}\left | \int_M \frac{\hat u_t^h(\mu_x, x)}{\mu_x} \diff \mu(x)\right |^2  \diff \GP{\theta,\nu}(\mu)
\\
& \le  \int_{\msM} \int_M \frac{\mu M}{\mu_x^2}  \left | \hat u^h_t(\mu_x,x) \right |^2 \diff \mu(x)  \diff \GP{\theta,\nu}(\mu)
\\
& = \theta \int_{\msM} \int_M \int_0^\infty (\mu M/s^2 +1/s) \left | \hat u^h_t(s,x) \right |^2 e^{-s} \diff \nu(x) \diff s \diff \GP{\theta,\nu}(\mu) 
\\
& =  \int_{\msM} \int_{\widehat M} (\mu M/s +1)  \abs{ \hat u^h_t(s,x) }^2 \diff \hat\nu^\gm(s,x) \diff \GP{\theta,\nu}(\mu) 
\\
& = \| \hat v_t^h\|^2_{L^2(\hat \nu^\gm)}\int_{\msM} \mu M \diff \GP{\theta,\nu}(\mu)  + \|\hat u^h_t \|^2_{L^2(\hat \nu^\gm)} \xrightarrow{\ h\to 0\ } 0 \comma
\end{align*}
where the convergence holds in light of Claim 1. This proves Claim~2.

\paragraph{Conclusion} Claim~2 gives the sought differentiability of~$t\mapsto \bmssP^\gm_t u^{\hat \varrho}$ and~\eqref{eq:isdiff}.
To see that~$\R^+_0 \ni t \mapsto  \tparen{\hat\varphi^\gm_{\hat\varrho_t}}^\trid$ is continuous in~$L^2(\GP{\theta,\nu})$, it is enough to repeat the argument of Claim~1.
This time, we use the domination~$0\le\hat\varrho_r\le\trinorm{\hat\varrho}\hat\msss$ (Proposition~\ref{p:FixedHatR}) in place of the bound on~$\hat\Delta^\gm\hat\varrho_r$, and we replace~$\hat u^h_t$ by
\[
\hat w^h_t \eqdef -\log(1-\hat \varrho_{t+h}) + \log(1-\hat \varrho_t)\comma \quad t,t+h \in \R_0^+\comma
\]
to get that~$\lim_{h \to 0} \norm{\hat w^h_t}_{L^2(\hat \nu^\gm)} = \lim_{h \to 0}\norm{ \hat \msss^{-1/2} \hat w^h_t}_{L^2(\hat \nu^\gm)} =0$, also using that~$\R_0^+ \ni t \mapsto \hat \varrho_t$ is continuous in~$L^2(\hat \nu^\gm)$.
Then, exactly the same calculations as in Claim~2 with~$D^h_t$ replaced by
\[
R_t^h \eqdef  \norm{ \tparen{\hat\varphi^\gm_{\hat\varrho_{t+h}}}^\trid - \tparen{\hat\varphi^\gm_{\hat\varrho_t}}^\trid}^2_{L^2(\GP{\theta,\nu})} \comma \quad t,t+h \in \R_0^+
\]
give that~$R_t^h \to 0$ as $h \to 0$ for every~$t \in \R_0^+$. In particular,~$\R_0^+ \ni t \mapsto  \bmssP^\gm_t u^{\hat \varrho}$ is continuous in~$L^2(\GP{\theta, \nu})$. This concludes the proof.
\end{proof}

\begin{theorem}\label{t:ESAGamma}
The operator~$\ttparen{\mcL^\gm,\mcU^\gm}$ is essentially self-adjoint on~$L^2(\GP{\theta,\nu})$.
\begin{proof}
It follows from Proposition~\ref{p:SemigroupSemigroup} and the uniqueness for the Cauchy problem for the self-adjoint operator~$(\mcL^{\gm}, \dom{\mcL^\gm})$ (e.g.~\cite[Thm.~3.1, p.~54]{Bre73}) that the strongly continuous contraction semigroup~$\mcT^\gm_\bullet$ generated by~$\mcL^\gm$ on~$L^2(\GP{\theta,\nu})$ satisfies
\[
\mcT^\gm_t u = \bmssP^\gm_t u \comma \qquad u\in \mcU^\gm \comma \quad t>0 \fstop
\]
In particular,~$\mcU^\gm\subset L^2(\GP{\theta,\nu})$ is a linear subspace, dense in~$L^2(\GP{\theta,\nu})$ by Lemma~\ref{l:DensityU}, contained in~$\dom{\mcL^\gm}$ by Proposition~\ref{p:derphiphi}, and satisfying~$\mcT^\gm_t \, \mcU^\gm \subset \mcU^\gm$ for every~$t>0$ by combining Proposition~\ref{p:SemigroupSemigroup} with Proposition~\ref{p:FixedHatR}. 
Hence, by~\cite[Thm.~X.49, p.~241]{ReeSim80b}, $\mcU^\gm$ is a core for the self-adjoint operator~$\mcL^\gm$, i.e.\ $(\mcL^\gm,\mcU^\gm)$ is essentially self-adjoint.
\end{proof}
\end{theorem}

\subsubsection{The Lebesgue case}\label{ss:ESALebesgue}
For every~$t \geq 0$ define a linear operator~$\bmssP^\lm_t\colon \mcU^\lm \to L^2(\LP{\theta,\nu})$ as the linear extension to~$\mcU^\lm$ of the map
\begin{align*}
\bmssP^\lm_t \colon  v^{\hat\rho} \longmapsto  \exp\braket{\int_0^t \mssF(\hat \rho_r)\diff r} v^{\hat\rho_t}\comma \qquad \hat\rho \in \widehat \msR^\lm \comma
\end{align*}
where~$\hat \rho_t \eqdef \hat P_t^{\lm}\hat\rho\in \widehat \msR^\lm$ by Proposition~\ref{p:FixedHatP}, and where~$\mssF$ is the flux in~\eqref{eq:Flux}. 
Note that the operator~$\bmssP^\lm_t$ is well-defined because of the linear independence of~$\mcU^\lm_0$ proven in Lemma~\ref{l:DensityULeb}.

By construction,~$\bmssP^\lm_t\,\mcU^\lm_0\subset \R \mcU^\lm_0$, hence~$\bmssP^\lm_t\,\mcU^\lm\subset\mcU^\lm$. 

\begin{proposition}\label{p:SemigroupSemigroupLeb} Fix~$\hat \rho \in \widehat\msR^\lm$. The map~$t\mapsto \bmssP^\lm_t v^{\hat \rho}$ is~$L^2(\LP{\theta,\nu})$-differentiable at every~$t>0$, with
\begin{equation}\label{eq:isdiffleb}
L^2(\LP{\theta,\nu})\text{-}\diff_t \bmssP^\lm_t v^{\hat \rho} = \mcL^\lm \bmssP^\lm_t  v^{\hat \rho}  \comma \qquad t>0\comma
\end{equation}
and~$\bmssP^\lm_t v^{\hat \rho}\to v^{\hat \rho}$ in~$L^2(\LP{\theta,\nu})$ as~$t \downarrow 0$.
\end{proposition}
\begin{proof}
Let~$0<c \le C < \infty$ be such that~$\hat\rho\in\widehat\msR^\lm_{c,C}$, and fix~$T>0$. By Proposition~\ref{p:FixedHatP}, for every~$r\in[0,T]$ we have~$\hat\rho_r\in\widehat\msR^\lm_{c_r,C_r}$ with
\begin{equation}\label{eq:UniformOnCompact}
c_T\le c_r\le c\comma \qquad C_T \le C_r\le C\comma \qquad \trinorm{\hat\rho_r}_{c_T}\le \trinorm{\hat\rho_r}_{c_r}\le\trinorm{\hat\rho}_c\comma \qquad r \in [0,T]\comma
\end{equation}
the left inequality in the third assertion holding because~$h_{c_T}\ge h_{c_r}$ pointwise, by~\eqref{eq:LebFamily} and~$c_T\le c_r$.
Since moreover~$g_C\le g_{C_r}\le\hat\rho_r\le g_{c_r}\le g_{c_T}$, we conclude that
\begin{equation}\label{eq:UniformClass}
\hat\rho_r\in\widehat\msR^\lm_{c_T,C}\comma \qquad \trinorm{\hat\rho_r}_{c_T}\le\trinorm{\hat\rho}_c\comma \qquad r \in [0,T] \fstop
\end{equation}
Throughout we write
\begin{equation}\label{eq:p:SemigroupSemigroupLeb:13}
v_r\eqdef v^{\hat\rho_r}\comma \qquad \hat \ell_r\eqdef \frac{\hat\Delta^\lm\hat\rho_r}{\hat k^\lm_{\hat\rho_r}} = \frac{\hat\Delta^\lm\hat\rho_r}{\hat\msss\,\hat\rho_r}\comma \qquad \alpha(t)\eqdef \exp\braket{\int_0^t\mssF(\hat\rho_r)\diff r}\comma
\end{equation}
so that~$\bmssP^\lm_t v^{\hat\rho}=\alpha(t)\,v_t$. 

By~\eqref{eq:UniformClass}, the analogous bounds  
in~\eqref{eq:p:derphiphilm:11},~\eqref{eq:p:derphiphilm:12}
hold for~$\hat \ell_r$, uniformly in~$r\in[0,T]$, i.e.,
\begin{align}\label{eq:UnifRBound}
\ttabs{\hat \ell_r} &\le \trinorm{\hat\rho}_{c}\, e^{(C-c_T)\hat\msss} \comma
\\ \label{eq:UnifCancellation}
v_r\,\ttabs{\hat \ell_r^\trid} &\le \trinorm{\hat\rho}_{c}\ \car^\trid\, e^{-c_T\car^\trid}\defeq \Xi_T \in L^2(\LP{\theta,\nu}) \comma \qquad r\in[0,T]\fstop
\end{align}
Finally, by~\eqref{eq:trinormLeb} and~\eqref{eq:UniformClass}, together with~\eqref{eq:SigmaGcIntegrals},
\begin{equation}\label{eq:UnifDeltaBound}
\ttabs{\hat\Delta^\lm\hat\rho_r}\le \trinorm{\hat\rho}_c\, h_{c_T} \in L^1\cap L^2(\hat\nu^\lm)\comma \qquad r \in [0,T]\fstop
\end{equation}

\paragraph{Step 0: pointwise solution to the heat equation}
We claim that
\begin{equation}\label{eq:PointwiseHeat}
\partial_r\hat\rho_r(s,x)=\hat\Delta^\lm\hat\rho_r(s,x)\comma \qquad (r,s,x)\in\R^+\times\widehat M\fstop
\end{equation}
Indeed, by~\eqref{eq:an:Splitting} and~\eqref{eq:an:pt} we have~$\hat\rho_r=g_{(1/2)_r}+\hat P^{\lm,0}_r\ttparen{\hat\rho-g_{1/2}}$, and the two summands may be treated separately.
On the first one the assertion is an explicit computation: by~\eqref{eq:LebFamily} we have~$\partial_r a_r=-4a_r^2$, whence
\[
\partial_r g_{a_r} = -\hat\msss\,(\partial_ra_r)\,e^{-a_r\hat\msss} = 4a_r^2\, h_{a_r} = \hat\Delta^\lm g_{a_r}
\]
by~\eqref{eq:an:RadialAction}, for every~$a>0$ --- and we apply this with~$a=1/2$.
On the second one, $\hat\rho-g_{1/2}\in W^2_0(\hat\nu^\lm)\subset L^2(\hat\nu^\lm)$ by~\eqref{eq:HatPLeb}, so that the smooth version of~$\hat P^{\lm,0}_\bullet\ttparen{\hat\rho-g_{1/2}}$ solves the heat equation~\eqref{eq:WeightedHeatEq} pointwise on~$\R^+\times\widehat M$.
Adding the two and using~$\hat\Delta^\lm\ttparen{g_{(1/2)_r}}+\hat\Delta^\lm\hat P^{\lm,0}_r\ttparen{\hat\rho-g_{1/2}}=\hat\Delta^\lm\hat\rho_r$ gives~\eqref{eq:PointwiseHeat}.

We also claim that
\begin{equation}\label{eq:RhoContinuity}
\hat\rho_t(s,x)\xrightarrow{\ t\downarrow0\ }\hat\rho(s,x)\comma \qquad (s,x) \in \widehat M\fstop
\end{equation}
By~\eqref{eq:PointwiseHeat} and~\eqref{eq:UnifDeltaBound}, for every~$(s,x)\in\widehat M$ and~$0<t_1\le t_2\le T$,
\[
\ttabs{\hat\rho_{t_2}(s,x)-\hat\rho_{t_1}(s,x)} = \abs{\int_{t_1}^{t_2}\hat\Delta^\lm\hat\rho_r(s,x)\diff r}\le (t_2-t_1)\,\trinorm{\hat\rho}_c\,h_{c_T}(s)\comma
\]
so that~$\hat\rho_{0^+}\eqdef\lim_{t\downarrow0}\hat\rho_t$ exists on~$\widehat M$, the convergence being uniform on compact subsets of~$\widehat M$.
In particular~$\hat\rho_{0^+}\colon \widehat M\to\R$ is continuous.
On the other hand~$\hat\rho_t -\hat\rho\to 0$ in~$L^2(\hat\nu^\lm)$: the summand~$\hat P^{\lm,0}_t\ttparen{\hat\rho-g_{1/2}}\to\hat\rho-g_{1/2}$ by strong continuity of~$\hat P^{\lm,0}_\bullet$, while, by~\eqref{eq:LebFamily} and~$0\le \tfrac12-\tparen{\tfrac12}_t\le t$,
\[
\ttabs{g_{(1/2)_t}-g_{1/2}} = g_{(1/2)_t}\paren{\car-e^{-\tparen{\frac{1}{2}-\tparen{\frac12}_t}\hat\msss}}\le t\, h_{(1/2)_t}\le t\, h_{(1/2)_T}\in L^2(\hat\nu^\lm)
\]
by~\eqref{eq:SigmaGcIntegrals}.
Therefore~$\hat\rho_{0^+}=\hat\rho$ $\hat\nu^\lm$-a.e.
Since both functions are continuous on~$\widehat M$ and~$\hat\nu^\lm$ has full support there by~\eqref{eq:ParabolicWeight}, they coincide everywhere, which is~\eqref{eq:RhoContinuity}.

\paragraph{Step 1: pointwise differentiability}
Fix~$\mu\in\msM^\pa$, and write~$\mu=\sum_is_i\delta_{x_i}$ with~$s_i>0$ and pairwise distinct~$x_i\in M$.
By~\eqref{eq:vrhoev} and~$\hat\rho_r>0$,
\[
\log v_r(\mu)=\sum_i \log\hat\rho_r(s_i,x_i)\comma \qquad r \in [0,T]\comma
\]
and the series is absolutely convergent, since~$0\le-\log\hat\rho_r\le C\, \hat\msss$ by~\eqref{eq:UniformClass} and~$\sum_is_i=\mu M<\infty$.
By~\eqref{eq:PointwiseHeat}, each summand is differentiable in~$r$ with
\[
\partial_r \log\hat\rho_r(s_i,x_i) = \frac{\hat\Delta^\lm\hat\rho_r(s_i,x_i)}{\hat\rho_r(s_i,x_i)}=s_i\,\hat \ell_r(s_i,x_i)\comma
\]
and, by~\eqref{eq:UnifRBound},
\begin{equation}\label{eq:p:SemigroupSemigroupLeb:11}
\sum_i \sup_{r\in[0,T]}\ttabs{s_i\,\hat \ell_r(s_i,x_i)}\ \le\ \trinorm{\hat\rho}_c\sum_i s_ie^{(C-c_T)s_i}\ \le\ \trinorm{\hat\rho}_c\,\mu M\,e^{(C-c_T)\mu M}\ <\ \infty\fstop
\end{equation}
The series of the derivatives therefore converges uniformly on~$(0,T)$, so that~$r\mapsto\log v_r(\mu)$ is term-by-term differentiable and
\begin{equation}\label{eq:PointwiseDeriv}
\partial_r v_r(\mu) = v_r(\mu)\,\hat \ell^\trid_r(\mu)\comma \qquad r \in (0,T)\fstop
\end{equation}
Moreover~$r\mapsto v_r(\mu)\hat \ell^\trid_r(\mu)$ is continuous on~$(0,T)$, since the map~$r\mapsto\hat \ell_r(s,x)$ is continuous and the series~$\hat \ell^\trid_r(\mu)=\sum_is_i\hat \ell_r(s_i,x_i)$ converges uniformly in~$r$ by~\eqref{eq:p:SemigroupSemigroupLeb:11}.

\paragraph{Step 2: $L^2$-differentiability of~$t\mapsto v_t$}
Combining~\eqref{eq:PointwiseDeriv} with the fundamental theorem of calculus, for~$t,t+h\in(0,T)$ we have~$v_{t+h}-v_t=\int_t^{t+h}v_r\hat \ell^\trid_r\diff r$ pointwise on~$\msM^\pa$, whence
\begin{align*}
\norm{\frac{v_{t+h}-v_t}{h}-v_t\hat \ell^\trid_t}_{L^2(\LP{\theta,\nu})} &= \norm{\frac1h\int_t^{t+h}\tparen{v_r\hat \ell^\trid_r-v_t\hat \ell^\trid_t}\diff r}_{L^2(\LP{\theta,\nu})}
\\
&\le \frac1{\abs{h}}\int_{I_h}  \norm{v_r\hat \ell^\trid_r-v_t\hat \ell^\trid_t}_{L^2(\LP{\theta,\nu})} \diff r
\end{align*}
with~$I_h\eqdef[t\wedge(t+h),t\vee(t+h)]$.
Since the right-hand side is the average over~$I_h$ of~$r\mapsto\tnorm{v_r\hat \ell^\trid_r-v_t\hat \ell^\trid_t}_{L^2(\LP{\theta,\nu})}$, in order to show that it vanishes as~$h\to0$ it suffices to prove that~$(0,T) \ni r \mapsto v_r\hat \ell^\trid_r$ is~$L^2(\LP{\theta,\nu})$-continuous.
To this end, let~$r \in (0,T)$ and~$\seq{r_k}_k \subset (0,T)$ be any sequence such that~$r_k \to r$. 
Then,~$v_{r_k}\hat \ell^\trid_{r_k}\to v_r\hat \ell^\trid_r$ pointwise on~$\msM^\pa$ by the continuity established in Step~1, with~$\ttabs{v_{r_k}\hat \ell^\trid_{r_k}-v_r\hat \ell^\trid_r}\le 2\, \Xi_T \in L^2(\LP{\theta,\nu})$ by~\eqref{eq:UnifCancellation}, and dominated convergence applies.
Hence~$t\mapsto v_t$ is~$L^2(\LP{\theta,\nu})$-differentiable on~$(0,T)$, with
\begin{equation}\label{eq:L2Deriv}
L^2(\LP{\theta,\nu})\text{-}\diff_t\, v_t = v_t\,\hat \ell^\trid_t\fstop
\end{equation}

\paragraph{Step 3: scalar prefactor}
The map~$r\mapsto\mssF(\hat\rho_r)=-\int_{\widehat M}\hat\Delta^\lm\hat\rho_r\diff\hat\nu^\lm$ (by Proposition~\ref{p:Flux}\ref{i:p:Flux:2}) is continuous on~$(0,T)$: the integrand~$\hat\Delta^\lm\hat\rho_r(s,x)$ is continuous in~$r$ and dominated, uniformly in~$r\in[0,T]$, by the function~$\trinorm{\hat\rho}_c h_{c_T}\in L^1(\hat\nu^\lm)$ of~\eqref{eq:UnifDeltaBound}, so that dominated convergence applies.
Therefore the prefactor~$\alpha$ in~\eqref{eq:p:SemigroupSemigroupLeb:13} is of class~$\mcC^1$ on~$(0,T)$, with
\begin{equation}\label{eq:AlphaDeriv}
\alpha'(t)= \mssF(\hat\rho_t)\,\alpha(t)\comma \qquad t \in (0,T)\fstop
\end{equation}

\paragraph{Step 4: conclusion}
Let~$t\in(0,T)$. Since~$\alpha$ is real-valued and of class~$\mcC^1$ by Step~3, and~$t\mapsto v_t$ is~$L^2(\LP{\theta,\nu})$-differentiable by Step~2, the Leibniz rule gives that~$t\mapsto\bmssP^\lm_tv^{\hat\rho}=\alpha(t)v_t$ is~$L^2(\LP{\theta,\nu})$-differentiable, with
\[
L^2(\LP{\theta,\nu})\text{-}\diff_t\,\bmssP^\lm_t v^{\hat\rho} = \alpha'(t)\,v_t+\alpha(t)\,v_t\,\hat \ell^\trid_t = \alpha(t)\,v_t\braket{\hat \ell^\trid_t +  \mssF(\hat\rho_t)}
\]
by~\eqref{eq:L2Deriv} and~\eqref{eq:AlphaDeriv}.
Since~$\hat\rho_t\in\widehat\msR^\lm$ by Proposition~\ref{p:FixedHatP}, formula~\eqref{eq:GeneratorLeb} applied to~$\hat\rho_t$ and the linearity of~$\mcL^\lm$ give 
\[
L^2(\LP{\theta,\nu})\text{-}\diff_t\,\bmssP^\lm_t v^{\hat\rho} =  \alpha(t)\,v_t\braket{\hat \ell^\trid_t + \mssF(\hat\rho_t)}= \alpha(t)\,\mcL^\lm v^{\hat\rho_t} = \mcL^\lm\tparen{\alpha(t)\,v^{\hat\rho_t}} = \mcL^\lm\,\bmssP^\lm_t v^{\hat\rho}\comma
\]
which is~\eqref{eq:isdiffleb}.
As~$T>0$ was arbitrary, this holds for every~$t>0$.

It remains to prove that~$\bmssP^\lm_tv^{\hat\rho}\to v^{\hat\rho}$ in~$L^2(\LP{\theta,\nu})$ as~$t\downarrow0$.
The scalar prefactor satisfies~$\alpha(t)\to1$.
As for~$v_t$: by~\eqref{eq:RhoContinuity} and dominated convergence in the series of Step~1 (with dominating function~$i\mapsto C s_i$, summable since~$\mu M<\infty$) we get~$\log v_t(\mu)\to\log v^{\hat\rho}(\mu)$, hence~$v_t\to v^{\hat\rho}$ pointwise on~$\msM^\pa$.
Since~$0<v_t\le \exp\ttbraket{-c_t\,\car^\trid}\le \exp\ttbraket{-c_1\car^\trid}$ for every~$t\in(0,1]$, by~\eqref{eq:PsiDefinition} and~\eqref{eq:UniformOnCompact} with~$1$ in place of~$T$, and since~$\exp\ttbraket{-c_1\car^\trid}\in L^2(\LP{\theta,\nu})$ (as~$\exp\ttbraket{-c_1\car^\trid}\le\Psi_1^{c_1}$ on~$\msM^\pa$, cf.~\eqref{eq:dom2}, and by Lemma~\ref{l:DomLeb}), dominated convergence gives~$v_t\to v^{\hat\rho}$ in~$L^2(\LP{\theta,\nu})$, and therefore~$\bmssP^\lm_tv^{\hat\rho}=\alpha(t)v_t\to v^{\hat\rho}$ in~$L^2(\LP{\theta,\nu})$.
\end{proof}

\begin{theorem}\label{t:ESALebesgue}
The operator~$(\mcL^\lm,\mcU^\lm)$ is essentially self-adjoint on~$L^2(\LP{\theta,\nu})$.
\begin{proof}
It follows from Proposition~\ref{p:SemigroupSemigroupLeb} and the uniqueness for the Cauchy problem for the self-adjoint operator~$(\mcL^{\lm}, \dom{\mcL^\lm})$ (e.g.~\cite[Thm.~3.1, p.~54]{Bre73}) that the strongly continuous contraction semigroup~$ \mcT^\lm_\bullet$ generated by~$\mcL^\lm$ on~$L^2(\LP{\theta,\nu})$ satisfies
\[
 \mcT^\lm_t u = \bmssP^\lm_t u \comma \qquad u\in \mcU^\lm \comma t>0 \fstop
\]
In particular,~$\mcU^\lm\subset L^2(\LP{\theta,\nu})$ is a linear subspace, dense in~$L^2(\LP{\theta,\nu})$ by Lemma~\ref{l:DensityULeb}, contained in~$\dom{\mcL^\lm}$ by Proposition~\ref{p:derphiphilm}, and satisfying~$ \mcT^\lm_t \, \mcU^\lm \subset \mcU^\lm$ for every~$t>0$ by combining Proposition~\ref{p:SemigroupSemigroupLeb} with Proposition~\ref{p:FixedHatP}. 
Hence, by~\cite[Thm.~X.49, p.~241]{ReeSim80b}, $\mcU^\lm$ is a core for the self-adjoint operator~$\mcL^\lm$, i.e.\ $(\mcL^\lm,\mcU^\lm)$ is essentially self-adjoint.
\end{proof}
\end{theorem}

\section{Uniqueness for the martingale problem}\label{s:MP}
Throughout this section let~$\sharp=\gm,\lm$, and set~$\mssm^\gm\eqdef\GP{\theta,\nu}$ and~$\mssm^\lm\eqdef\LP{\theta,\nu}$.
We denote by~$\mbfX^\sharp$ the $\mssm^\sharp$-symmetric Hunt diffusion process with state space~$(\msM,\T_\mrmn)$ properly associated with~$\tparen{\mcE^\sharp,\dom{\mcE^\sharp}}$: the Gamma diffusion if~$\sharp=\gm$, which exists by Corollary~\ref{cor:closgamma}; and the Vershik diffusion of Theorem~\ref{t:Main}\ref{i:t:Main:4} if~$\sharp=\lm$.
As is customary, we enlarge~$\msM$ by an isolated cemetery point~$\partial$, setting~$\msM_\partial\eqdef \msM\cup\set{\partial}$.

Following~\cite{AlbRoe95}, we formulate the martingale problem in an $L^2$-setting relative to the reference measure~$\mssm^\sharp$.

Let~$\mbfX=\tparen{\Omega,\msF,\seq{\msF_t}_{t\geq 0},\seq{X_t}_{t\geq 0},\seq{P_\mu}_{\mu\in\msM_\partial}}$ be an $\mssm^\sharp$-special standard process with state space~$(\msM,\T_\mrmn)$, see~\cite[\S IV.1]{MaRoe92}.
We write~$E_\mu$ for the expectation with respect to~$P_\mu$.
For every Borel~$f\colon\msM\to[0,\infty]$, extended to~$\msM_\partial$ by~$f(\partial)\eqdef0$, we let the transition semigroup~$p_t$ of~$\mbfX$ be defined by
\[
p_tf(\mu)\eqdef E_\mu\braket{f(X_t)} \in[0,\infty] \comma
\]
and we set~$p_tf\eqdef p_tf^+-p_tf^-$ for Borel~$f$ with~$p_t\abs{f}<\infty$.
We say that~$\mbfX$ is \emph{$L^2(\mssm^\sharp)$-contractive} if
\begin{equation}\label{eq:MPContractive}
\int_\msM \tparen{p_tf}^2\diff\mssm^\sharp\leq\int_\msM f^2\diff\mssm^\sharp\comma\qquad t>0\comma\quad f\colon\msM\to[0,\infty)\ \text{Borel}\fstop
\end{equation}
This is condition~\cite[(3.0)]{AlbRoe95}. It holds in particular if~$\mssm^\sharp$ is a \emph{sub-invariant measure} for~$\mbfX$, i.e.\ $\int p_tf\diff\mssm^\sharp\le\int f\diff\mssm^\sharp$ for every Borel~$f\geq 0$, since~$(p_tf)^2\le p_t(f^2)$ by the Cauchy--Schwarz inequality, as~$p_t\car\le\car$.

\begin{definition}[Martingale problem, cf.~{\cite[Dfn.~3.1]{AlbRoe95}}]\label{d:MP}
We say that~$\mbfX$ \emph{solves the martingale problem for~$\ttparen{\mcL^\sharp,\mcU^\sharp}$} if for every~$u\in\mcU^\sharp$ there exist Borel $\mssm^\sharp$-versions~$\reptwo{u}$ of~$u$ and~$\reptwo{g}$ of~$\mcL^\sharp u$ such that, for $\mssm^\sharp$-a.e.~$\mu\in\msM$, the process
\[
Z^u_t\eqdef\reptwo{u}(X_t)-\reptwo{u}(X_0)-\int_0^t\reptwo{g}(X_s)\diff s\comma\qquad t\geq 0\comma
\]
is well-defined and an $\seq{\msF_t}_{t\geq 0}$-martingale under~$P_\mu$. 
\end{definition}

\begin{theorem}[Well-posedness of the martingale problem]\label{t:MP}
Up to $\mssm^\sharp$-equivalence, $\mbfX^\sharp$ is the unique $L^2(\mssm^\sharp)$-contractive $\mssm^\sharp$-special standard process with state space~$(\msM,\T_\mrmn)$ which solves the martingale problem for~$(\mcL^\sharp,\mcU^\sharp)$.
\end{theorem}

\begin{proof}
\paragraph{Existence}
Recall that every Hunt process, hence~$\mbfX^\sharp$, is $\mssm^\sharp$-special standard, see~\cite[\S IV.1]{MaRoe92}.
For every bounded Borel~$f\in L^2(\mssm^\sharp)$ and every~$t>0$, the function~$p_tf$ is an $\mssm^\sharp$-version of~$\mcT^\sharp_tf$, and~$\mcT^\sharp_t$ is a contraction on~$L^2(\mssm^\sharp)$; thus~\eqref{eq:MPContractive} holds for bounded~$f \in L^2(\mssm^\sharp)$, and for general Borel~$f\geq 0$ by monotone convergence.

Now let~$u\in\mcU^\sharp$. Then~$u\in\dom{\mcL^\sharp}$ by Proposition~\ref{p:derphiphi} if~$\sharp=\gm$, resp.\ by Proposition~\ref{p:derphiphilm} if~$\sharp=\lm$.
Since~$\tparen{\mcE^\sharp,\dom{\mcE^\sharp}}$ is $\T_\mrmn$-regular, $u$~has an $\mcE^\sharp$-quasi-continuous $\mssm^\sharp$-version~$\reptwo{u}$~\cite[Thm.~2.1.3, p.~71]{FukOshTak11}, which may be chosen to be Borel, cf.\ the proof of~\cite[Thm.~2.1.3, p.~71]{FukOshTak11}.

By the Fukushima decomposition~\cite[Thm.~5.2.2, p.~247]{FukOshTak11},
\[
\reptwo{u}(X_t)-\reptwo{u}(X_0)=M^{[u]}_t+N^{[u]}_t\comma
\]
where~$M^{[u]}$ is a martingale additive functional of finite energy and~$N^{[u]}$ is a continuous additive functional of zero energy.
Let~$\reptwo{g}$ be a Borel $\mssm^\sharp$-version of~$\mcL^\sharp u$. Then~$A_t\eqdef\int_0^t\reptwo{g}(X_s)\diff s$ is well-defined and a continuous additive functional of zero energy~\cite[Eq.~(5.2.15), p.~244]{FukOshTak11}.
Note that
\begin{equation}\label{eq:TonelliXFubini}
E_\mu\int_0^t\abs{\reptwo{g}}(X_s)\diff s=\int_0^tp_s\abs{\reptwo{g}}(\mu)\diff s
\end{equation}
by Tonelli's theorem for $\mssm^\sharp$-a.e.~$\mu$, and the right-hand side in~\eqref{eq:TonelliXFubini} has $L^2(\mssm^\sharp)$-norm bounded above by~$t\norm{\mcL^\sharp u}_{L^2(\mssm^\sharp)}$ by Minkowski's integral inequality and $L^2(\mssm^\sharp)$-contractivity~\eqref{eq:MPContractive}.
Thus, for every~$t>0$, 
\begin{equation*}
\begin{aligned}
E_\mu[A_t] &=\int_0^t p_s\reptwo{g}(\mu)\diff s=\int_0^t \mcT^\sharp_s\mcL^\sharp u\diff s\,(\mu)=\mcT^\sharp_t u(\mu)-u(\mu)
\\
&=p_t\reptwo{u}(\mu)-\reptwo{u}(\mu)
\end{aligned}
\qquad \forallae{\mssm^\sharp}\mu\comma
\end{equation*}
where we used: Fubini's theorem, which applies by the above reasoning and~\eqref{eq:TonelliXFubini}; and~\cite[Thm.~4.2.3(i), p.~162]{FukOshTak11}.

Hence~$A=N^{[u]}$ by~\cite[Thm.~5.2.4, p.~251]{FukOshTak11}, and~$Z^u=M^{[u]}$ is an $\seq{\msF_t}_{t\geq 0}$-martingale under~$P_\mu$ for $\mcE^\sharp$-q.e.~$\mu$, see~\cite[Eq.~(5.2.4) and p.~242]{FukOshTak11} and~\cite[p.~415]{FukOshTak11}, hence for $\mssm^\sharp$-a.e.~$\mu$, since $\mcE^\sharp$-exceptional sets are $\mssm^\sharp$-negligible~\cite[p.~152]{FukOshTak11}.

\paragraph{Uniqueness}
Let~$\mbfX$ be an $L^2(\mssm^\sharp)$-contractive $\mssm^\sharp$-special standard process solving the martingale problem for~$(\mcL^\sharp,\mcU^\sharp)$, with transition semigroup~$\seq{p_t}_{t>0}$.

\paragraph{Step 1: the $L^2$-semigroup}
By~\eqref{eq:MPContractive}, $p_tf=0$ $\mssm^\sharp$-a.e.\ whenever~$f\geq 0$ vanishes $\mssm^\sharp$-a.e., and~$\abs{p_tf}\leq p_t\abs{f}$. Hence~$\mcS_tf\eqdef p_tf^+-p_tf^-$ defines a contraction~$\mcS_t$ on~$L^2(\mssm^\sharp)$, and~$\seq{\mcS_t}_{t>0}$ is a semigroup by the Markov property of~$\mbfX$.
For~$f\in\Cb(\msM,\T_\mrmn)\cap L^2(\mssm^\sharp)$ and~$v\in L^1\cap L^2(\mssm^\sharp)$, the right-continuity of the paths of~$\mbfX$, the normality condition~$P_\mu(X_0=\mu)=1$, and dominated convergence with dominating function~$\norm{f}_\infty\abs{v}$ give~$\scalar{\mcS_tf}{v}_{L^2(\mssm^\sharp)}\to\scalar{f}{v}_{L^2(\mssm^\sharp)}$ as~$t\downarrow 0$.
Since such~$f$'s and~$v$'s are dense in~$L^2(\mssm^\sharp)$ and~$\norm{\mcS_t}_{L^2(\mssm^\sharp)\to L^2(\mssm^\sharp)}\leq 1$, the semigroup~$\mcS_\bullet$ is weakly continuous at~$0$.
Since~$\norm{\mcS_tf}\le\norm{f}$, we have~$\norm{\mcS_tf-f}^2\le2\norm{f}^2-2\scalar{\mcS_tf}{f}\to0$, so that~$\mcS_\bullet$ is in fact strongly continuous.
We denote by~$\tparen{\mcA,\dom{\mcA}}$ its generator.

\paragraph{Step 2: $\tparen{\mcA,\dom{\mcA}}$ extends~$(\mcL^\sharp,\mcU^\sharp)$}
Let~$u\in\mcU^\sharp$, let~$\reptwo{u}$ and~$\reptwo{g}$ be as in Definition~\ref{d:MP}, and fix~$t>0$.
By~\eqref{eq:MPContractive} and Minkowski's integral inequality,
\[
\norm{\int_0^tp_s\abs{\reptwo{g}}\diff s}_{L^2(\mssm^\sharp)}\leq t\,\norm{\mcL^\sharp u}_{L^2(\mssm^\sharp)}\comma
\]
so that~$E_\mu\int_0^t\abs{\reptwo{g}}(X_s)\diff s=\int_0^tp_s\abs{\reptwo{g}}(\mu)\diff s<\infty$ for $\mssm^\sharp$-a.e.~$\mu$.
Since~$P_\mu(X_0=\mu)=1$ and~$E_\mu\braket{Z^u_t}=E_\mu\braket{Z^u_0}=0$, we obtain
\[
(p_t\reptwo{u})(\mu)-\reptwo{u}(\mu)=\int_0^t (p_s\reptwo{g})(\mu)\diff s \quad \forallae{\mssm^\sharp} \mu\in\msM\fstop
\]
Multiplying by~$v\in L^2(\mssm^\sharp)$ and integrating (Fubini's theorem applies by the previous estimate and the Cauchy--Schwarz inequality) we get
\[
\tscalar{\mcS_t u-u}{v}_{L^2(\mssm^\sharp)}=\int_0^t\tscalar{\mcS_s\mcL^\sharp u}{v}_{L^2(\mssm^\sharp)}\diff s\comma\qquad v\in L^2(\mssm^\sharp)\fstop
\]
Dividing by~$t$ and letting~$t\downarrow 0$, the strong continuity of~$\mcS_\bullet$ shows that~$u$ belongs to the domain of the weak generator of~$\mcS_\bullet$, which coincides with~$\dom{\mcA}$, and that~$\mcA u=\mcL^\sharp u$; cf.~the proof of~\cite[Lem.~3.3]{AlbRoe95}.

\paragraph{Step 3: $\mcA=\mcL^\sharp$}
By Theorem~\ref{t:ESAGamma} if~$\sharp=\gm$, resp.\ Theorem~\ref{t:ESALebesgue} if~$\sharp=\lm$, the closure of~$(\mcL^\sharp,\mcU^\sharp)$ coincides with~$\tparen{\mcL^\sharp,\dom{\mcL^\sharp}}$.
Since~$\mcA$ is closed, Step~2 thus gives~$\mcL^\sharp\subset\mcA$.
Since both~$\mcA$ and~$\mcL^\sharp$ generate strongly continuous contraction semigroups, $1$ belongs to the resolvent set of both operators by the Hille--Yosida Theorem.
Thus, for~$f\in\dom{\mcA}$ there exists~$h\in\dom{\mcL^\sharp}$ with~$(1-\mcL^\sharp)h=(1-\mcA)f$, whence~$(1-\mcA)(f-h)=0$ and therefore~$f=h\in\dom{\mcL^\sharp}$.
Hence~$\tparen{\mcA,\dom{\mcA}}=\tparen{\mcL^\sharp,\dom{\mcL^\sharp}}$ and~$\mcS_t=\mcT^\sharp_t$ for every~$t>0$.

\paragraph{Step 4: conclusion}
By Step~3, $p_tf$ is an $\mssm^\sharp$-version of~$\mcT^\sharp_tf$ for every~$t>0$ and every Borel~$f\in L^2(\mssm^\sharp)$, i.e.~$\mbfX$ is associated with~$\tparen{\mcE^\sharp,\dom{\mcE^\sharp}}$.
The latter form is regular by Corollary~\ref{cor:closgamma} if~$\sharp=\gm$, resp.\ by Theorem~\ref{t:Main}\ref{i:t:Main:3} if~$\sharp=\lm$, hence quasi-regular. 
Furthermore,~$(\msM,\T_\mrmn)$ is locally compact Polish, hence in particular metrizable Luzin.
Thus,~$\mbfX$ is in fact \emph{properly} associated with~$\tparen{\mcE^\sharp,\dom{\mcE^\sharp}}$ by~\cite[Thm.~IV.6.7, p.~142]{MaRoe92} since it is $\mssm^\sharp$-special standard (thus, in particular, a right process).
Therefore~$\mbfX$ is $\mssm^\sharp$-equivalent to~$\mbfX^\sharp$ by~\cite[Thm.~IV.6.4]{MaRoe92}, cf.~the proof of~\cite[Thm.~3.5]{AlbRoe95}.
\end{proof}

\begin{remark}\label{r:MP}
\begin{enumerate*}[$(i)$]
\item\label{i:r:MP:1} \emph{Formulation.} Definition~\ref{d:MP} differs from~\cite[Dfn.~3.1]{AlbRoe95} in two respects.
Firstly, the martingale property is required under~$P_\mu$ for $\mssm^\sharp$-a.e.~$\mu$, rather than under~$P_{\mssm^\sharp}\eqdef\int P_\mu\diff\mssm^\sharp(\mu)$, since~$\LP{\theta,\nu}$ is not finite, whereas~\cite[\S3, (A)]{AlbRoe95} assumes the reference measure to be a probability.
Secondly, \cite[\S3, (A)]{AlbRoe95} fixes the continuous version of each test function. Functions in~$\mcU^\sharp$ are $\T_\mrma$-continuous on~$\msM^\pa$ by Lemma~\ref{l:tauacont}, cf.~the proof of Lemma~\ref{l:IndependenceU}, but in general not $\T_\mrmn$-continuous, since distinct atoms may merge in the narrow limit, cf.~\cite[Rmk.~5.3(b)]{LzDS22}.
In the proof of Theorem~\ref{t:MP}, versions only enter through expectations at fixed times and their time integrals, which by~\eqref{eq:MPContractive} and Fubini's theorem do not depend on the choice of versions.
(We will show in future work that the form~$\tparen{\mcE^\sharp,\dom{\mcE^\sharp}}$ is additionally $\T_\mrma$-quasi-regular, which will allow us to choose the above representatives to be $\T_\mrma$-quasi-continuous.

\item\label{i:r:MP:2} \emph{Strong uniqueness.} 
By Theorem~\ref{t:ESAGamma} if~$\sharp=\gm$, resp.\ Theorem~\ref{t:ESALebesgue} if~$\sharp=\lm$, the space~$\mcU^\sharp$ is an operator core for~$\mcL^\sharp$, and in particular a form core for~$\tparen{\mcE^\sharp,\dom{\mcE^\sharp}}$. Thus, by~\cite[Prop.~2.5]{AlbRoe95}, $\tparen{\mcE^\sharp,\dom{\mcE^\sharp}}$ is the only coercive closed form~$\tparen{\mcE,\dom{\mcE}}$ on~$L^2(\mssm^\sharp)$ such that~$\mcU^\sharp\subset\dom{L(\mcE)}$ and~$\mcE=\mcE^\sharp$ on~$\mcU^\sharp\times\mcU^\sharp$, where~$L(\mcE)$ denotes the generator of~$\mcE$; this is strong uniqueness in the sense of~\cite[Dfn.~2.4]{AlbRoe95}. In particular, $(\mcL^\sharp,\mcU^\sharp)$ is Markov unique.
\end{enumerate*}
\end{remark}

\section{The Dean--Kawasaki--Dawson--Watanabe equation}\label{s:SPDE}
Throughout this section let~$\sharp=\gm,\lm$, and let~$\mssm^\sharp$ and~$\mbfX^\sharp$ be as in~\S\ref{s:MP}.
We further set~$\kappa^\gm\eqdef 1$ and~$\kappa^\lm\eqdef 0$, and we consider the stochastic partial differential equation
\begin{equation}\label{eq:SPDE}
\diff\mu_t=\div\tparen{\sqrt{\mu_t}\,\xi^\hor}+2\sqrt{\mu_t}\,\xi^\ver+\paren{\sum_{x\in\mu_t}\Delta\delta_x+4\theta\,\nu-4\kappa^\sharp\mu_t}\diff t\comma
\end{equation}
which, for~$\sharp=\gm$, is the Dean--Kawasaki--Dawson--Watanabe equation~\eqref{eq:IntroDKDW}, and, for~$\sharp=\lm$, is its undamped counterpart discussed in~\S\ref{ss:IntroDKDW}.
As explained there, \eqref{eq:SPDE} cannot be tested against the linear functionals~$f^\trid$ with~$f\in \mcC^\infty(M)$ and~$\Delta f\not\equiv 0$, since the resulting singular drift~$\sum_{x\in\mu_t}\Delta f(x)$ diverges almost surely as soon as the law of~$\mu_t$ is absolutely continuous with respect to~$\mssm^\sharp$.
(Recall that~$\GP{\theta,\nu}$ and~$\LP{\theta,\nu}$ are mutually absolutely continuous by~\eqref{eq:gavsleb}.)
We test it instead against the exponential cylinder functions in~$\mcU^\sharp$, on which the drift of~\eqref{eq:SPDE} is given by the absolutely convergent expressions~\eqref{eq:GeneratorGam}, resp.~\eqref{eq:GeneratorLeb}.
Accordingly, we first define solutions to~\eqref{eq:SPDE} as solutions to the martingale problem for~$(\mcL^\sharp,\mcU^\sharp)$, and show that they exist and are unique for every initial law with square-integrable density with respect to~$\mssm^\sharp$.
We then introduce weak solutions driven by a noise on the tangent bundle, defined through the It\^o formula for exponential cylinder functions, and show that the law of every such solution is a martingale solution, which yields their uniqueness in law.

\begin{remark}[Immigration for every~$\theta>0$]\label{r:ImmigrationAllTheta}
The immigration term~$4\theta\nu$ in~\eqref{eq:SPDE} is present for every~$\theta>0$, both for~$\sharp=\gm$ and for~$\sharp=\lm$: it is the flux term in~\eqref{eq:GeneratorGam}, resp.~\eqref{eq:GeneratorLeb}, whose derivation does not depend on the value of~$\theta$.
By contrast, the behavior of the total mass at~$0$ depends on~$\theta$ in a discontinuous way.
Testing~\eqref{eq:SPDE} against~$\car$, for which both the horizontal noise and the singular drift vanish, formally gives the \textsc{sde} for the total-mass process~$\mu_\bullet M$
\[
\diff(\mu_t M)=4(\theta-\kappa^\sharp\,\mu_t M)\diff t+2\sqrt{\mu_t M}\,\diff\beta_t\comma
\]
with~$\beta$ a Brownian motion on~$\R$.
That is,~$\mu_\bullet M$ is a Cox--Ingersoll--Ross process with stationary law~$\Gam{\theta}$ if~$\sharp=\gm$, and a squared Bessel process of dimension~$2\theta$ run at speed~$2$ if~$\sharp=\lm$.
In both cases the zero measure is hit if and only if~$\theta<1$, and it is then left instantaneously because of the immigration.
For~$\sharp=\lm$ the threshold~$\theta=1$ also separates recurrence from transience, consistently with Theorem~\ref{t:Main}\ref{i:t:Main:2}.
\end{remark}

\subsection{Martingale solutions}\label{ss:MartSol}
Let~$\Omega_\msM\eqdef\mcC\tparen{\R^+_0;(\msM,\T_\mrmn)}$ be the space of narrowly continuous paths with values in~$\msM$, endowed with the topology of locally uniform convergence and with its Borel $\sigma$-algebra.
We denote by~$\mu_\bullet$ the canonical process on~$\Omega_\msM$, by~$\seq{\mcF_t}_{t\geq0}$ its natural filtration, and by~$\Theta_s\colon\Omega_\msM\to\Omega_\msM$, $s\geq 0$, the shift operators~$(\Theta_s\omega)(t)\eqdef\omega(s+t)$.
Since~$(\msM,\T_\mrmn)$ is Polish, the Borel $\sigma$-algebra of~$\Omega_\msM$ is generated by the evaluations~$\mu_t$, $t\geq 0$, so that a Borel probability measure on~$\Omega_\msM$ is uniquely determined by its finite-dimensional distributions.

\paragraph{Representatives}
Throughout this section, the elements of~$\mcU^\sharp$ and their images under~$\mcL^\sharp$ are always understood as the following everywhere-defined Borel functions on~$\msM$.
For~$\hat\varrho\in\widehat\msR^\gm$, resp.~$\hat\rho\in\widehat\msR^\lm$, the function~$u^{\hat\varrho}$, resp.~$v^{\hat\rho}$, is given by~\eqref{eq:uRho}, resp.~\eqref{eq:uRhoLeb}, and~$\mcL^\gm u^{\hat\varrho}$, resp.~$\mcL^\lm v^{\hat\rho}$, is given by the right-hand side of~\eqref{eq:GeneratorGam}, resp.~\eqref{eq:GeneratorLeb}.
These definitions extend by linearity to~$\mcU^\sharp$, unambiguously since~$\mcU^\sharp_0$ is linearly independent by Lemma~\ref{l:IndependenceU}, resp.~Lemma~\ref{l:DensityULeb}.
Every~$u\in\mcU^\sharp$ is bounded, and~$\mcL^\sharp u\in L^2(\mssm^\sharp)$ by Proposition~\ref{p:derphiphi}, resp.~Proposition~\ref{p:derphiphilm}.

\begin{definition}[Admissible laws]\label{d:Admissible}
A Borel probability measure~$\mbbP$ on~$\Omega_\msM$ is \emph{$\mssm^\sharp$-admissible} if, for every~$t\geq 0$, the law~$\lambda^{(t)}$ of~$\mu_t$ under~$\mbbP$ is absolutely continuous with respect to~$\mssm^\sharp$ with density~$\mssh_t\in L^2(\mssm^\sharp)$, and
\[
\sup_{t\in[0,{\bar t}]}\norm{\mssh_t}_{L^2(\mssm^\sharp)}<\infty\comma\qquad {\bar t}>0\fstop
\]
\end{definition}

Let~$\mbbP$ be $\mssm^\sharp$-admissible, and~$u\in\mcU^\sharp$.
Since~$\mu_\bullet$ has $\T_\mrmn$-continuous paths, the map~$(r,\omega)\mapsto(\mcL^\sharp u)\tparen{\mu_r(\omega)}$ is jointly measurable, and, by Fubini's theorem and the Cauchy--Schwarz inequality,
\begin{equation}\label{eq:AdmissibleIntegrability}
\begin{aligned}
\mbbE_{\mbbP}
\braket{\int_0^t\tabs{\mcL^\sharp u}(\mu_r)\diff r}&=\int_0^t\int_\msM\tabs{\mcL^\sharp u}\,\mssh_r\diff\mssm^\sharp\diff r
\\
&\leq t\,\sup_{r\in[0,t]}\norm{\mssh_r}_{L^2(\mssm^\sharp)}\norm{\mcL^\sharp u}_{L^2(\mssm^\sharp)}<\infty\fstop
\end{aligned}
\end{equation}
In particular, the process
\begin{equation}\label{eq:MartingaleSPDE}
M^u_t\eqdef u(\mu_t)-u(\mu_0)-\int_0^t(\mcL^\sharp u)(\mu_r)\diff r\comma\qquad t\geq 0\comma
\end{equation}
is well-defined and integrable under~$\mbbP$.

\begin{definition}[Martingale solutions]\label{d:MartSol}
Let~$\lambda$ be a Borel probability measure on~$\msM$ of the form~$\lambda=\mssh_0\,\mssm^\sharp$ with~$\mssh_0\in L^2(\mssm^\sharp)$.
A Borel probability measure~$\mbbP$ on~$\Omega_\msM$ is a \emph{martingale solution to~\eqref{eq:SPDE} with initial law~$\lambda$} if:
\begin{enumerate}[$(a)$]
\item $\mbbP$ is $\mssm^\sharp$-admissible;
\item the law of~$\mu_0$ under~$\mbbP$ is~$\lambda$;
\item for every~$u\in\mcU^\sharp$, the process~$M^u$ in~\eqref{eq:MartingaleSPDE} is an $\seq{\mcF_t}_{t\geq 0}$-martingale under~$\mbbP$.
\end{enumerate}
\end{definition}

\begin{remark}[On the choice of representatives]\label{r:Versions}
Let~$\mbbP$ be $\mssm^\sharp$-admissible, and let~$\reptwo{u}$ and~$\reptwo{g}$ be Borel $\mssm^\sharp$-versions of~$u\in\mcU^\sharp$ and of~$\mcL^\sharp u$, with~$\reptwo{u}$ bounded.
Denote by~$\reptwo{M}^u$ the process obtained by replacing~$u$ and~$\mcL^\sharp u$ in~\eqref{eq:MartingaleSPDE} by~$\reptwo{u}$ and~$\reptwo{g}$.
For every~$t\geq 0$ we have~$\mbbP\tparen{\reptwo{u}(\mu_t)\neq u(\mu_t)}=\lambda^{(t)}\tparen{\set{\reptwo{u}\neq u}}=0$ and~$\mbbE\int_0^t\tabs{\reptwo{g}-\mcL^\sharp u}(\mu_r)\diff r=0$, since~$\lambda^{(r)}\ll\mssm^\sharp$ for every~$r\geq0$ by admissibility (and by Fubini's theorem for the time integral).
Thus~$\reptwo{M}^u$ is a modification of~$M^u$, and~$\reptwo{M}^u$ is a martingale if and only if~$M^u$ is.
That is, Definition~\ref{d:MartSol} does not depend on the choice of representatives, cf.~Remark~\ref{r:MP}\ref{i:r:MP:1}.
We stress that no Markov property is assumed in Definition~\ref{d:MartSol}.
\end{remark}

The key step towards uniqueness is the identification of the one-dimensional marginals, for which the invariance of~$\mcU^\sharp$ under the semigroup~$\mcT^\sharp_\bullet$ is used, cf.~\eqref{eq:IntroSemigroup}.

\begin{lemma}[One-dimensional marginals]\label{l:Marginals}
Let~$\lambda=\mssh_0\,\mssm^\sharp$ be as in Definition~\ref{d:MartSol}, and let~$\mbbP$ be a martingale solution to~\eqref{eq:SPDE} with initial law~$\lambda$.
Then, for every~$t\geq 0$, the law of~$\mu_t$ under~$\mbbP$ is~$(\mcT^\sharp_t\mssh_0)\,\mssm^\sharp$.

\begin{proof}
Write~$\scalar{\emparg}{\emparg}$ and~$\norm{\emparg}$ for the scalar product and the norm of~$L^2(\mssm^\sharp)$, let~$\mssh_t$ be as in Definition~\ref{d:Admissible}, fix~${\bar t}>0$, and set~$K_{\bar t}\eqdef\sup_{t\in[0,{\bar t}]}\norm{\mssh_t}$.
We recall three facts established in~\S\ref{s:ESA}:
\begin{enumerate}[$(a)$]
\item\label{i:l:Marginals:1} $\mcU^\sharp$ is dense in~$L^2(\mssm^\sharp)$, by Lemma~\ref{l:DensityU}, resp.\ Lemma~\ref{l:DensityULeb};
\item\label{i:l:Marginals:2} $\mcU^\sharp\subset\dom{\mcL^\sharp}$, by Proposition~\ref{p:derphiphi}, resp.\ Proposition~\ref{p:derphiphilm};
\item\label{i:l:Marginals:3} $\mcT^\sharp_t\,\mcU^\sharp\subset\mcU^\sharp$ for every~$t\geq 0$, since~$\mcT^\sharp_t u=\bmssP^\sharp_t u\in\mcU^\sharp$ for~$u\in\mcU^\sharp$, as shown in the proof of Theorem~\ref{t:ESAGamma}, resp.\ Theorem~\ref{t:ESALebesgue}.
\end{enumerate}

\paragraph{Step 1: Fokker--Planck equation}
Let~$u\in\mcU^\sharp$.
Since~$u$ is bounded and~$u\in L^2(\mssm^\sharp)$, and by Fubini's theorem and~\eqref{eq:AdmissibleIntegrability},
\[
\mbbE_{\mbbP}\braket{u(\mu_t)}=\scalar{\mssh_t}{u}\comma\qquad \mbbE_{\mbbP}\braket{\int_s^t(\mcL^\sharp u)(\mu_r)\diff r}=\int_s^t\scalar{\mssh_r}{\mcL^\sharp u}\diff r\fstop
\]
Thus, taking expectations in the martingale property of~$M^u$,
\begin{equation}\label{eq:FokkerPlanck}
\scalar{\mssh_t}{u}=\scalar{\mssh_s}{u}+\int_s^t\scalar{\mssh_r}{\mcL^\sharp u}\diff r\comma\qquad 0\leq s\leq t\comma\quad u\in\mcU^\sharp\fstop
\end{equation}

\paragraph{Step 2: weak continuity}
By~\eqref{eq:FokkerPlanck}, the map~$r\mapsto\scalar{\mssh_r}{u}$ is continuous on~$[0,{\bar t}]$ for every~$u\in\mcU^\sharp$.
Let~$\varphi\in L^2(\mssm^\sharp)$ and~$\eps>0$, and choose~$u\in\mcU^\sharp$ with~$\norm{\varphi-u}<\eps$ by~\ref{i:l:Marginals:1}.
Then~$\tabs{\scalar{\mssh_r-\mssh_{r'}}{\varphi}}\leq 2K_{\bar t}\eps+\tabs{\scalar{\mssh_r-\mssh_{r'}}{u}}$ for all~$r,r'\in[0,{\bar t}]$, which shows that~$r\mapsto\mssh_r$ is weakly continuous in~$L^2(\mssm^\sharp)$ on~$[0,{\bar t}]$.

\paragraph{Step 3: duality}
Fix~$v\in\mcU^\sharp$, and set~$g\eqdef\mcL^\sharp v$ and
\[
\Phi(r)\eqdef\ttscalar{\mssh_r}{\mcT^\sharp_{{\bar t}-r}v}\comma\qquad r\in[0,{\bar t}]\fstop
\]
The function~$\Phi$ is continuous on~$[0,{\bar t}]$, since
\[
\abs{\Phi(s)-\Phi(r)}\leq\tabs{\ttscalar{\mssh_s-\mssh_r}{\mcT^\sharp_{{\bar t}-r}v}}+K_{\bar t}\tnorm{\mcT^\sharp_{{\bar t}-s}v-\mcT^\sharp_{{\bar t}-r}v}\comma
\]
where the first term vanishes as~$s\to r$ by Step~2, and the second one by the strong continuity of~$\mcT^\sharp_\bullet$.
Now let~$0\leq r<s\leq {\bar t}$.
Since~$w\eqdef\mcT^\sharp_{{\bar t}-s}v\in\mcU^\sharp$ by~\ref{i:l:Marginals:3}, and~$\mcL^\sharp w=\mcT^\sharp_{{\bar t}-s}\,g$ since~$v\in\dom{\mcL^\sharp}$ by~\ref{i:l:Marginals:2}, we may apply~\eqref{eq:FokkerPlanck} with~$w$ in place of~$u$, between the times~$r$ and~$s$.
Together with the identity~$\mcT^\sharp_{{\bar t}-r}v-\mcT^\sharp_{{\bar t}-s}v=\int_0^{s-r}\mcT^\sharp_{{\bar t}-s+c}\,g\diff c$, this gives
\[
\Phi(s)-\Phi(r)=\int_0^{s-r}\braket{\tscalar{\mssh_{r+c}}{\mcT^\sharp_{{\bar t}-s}\,g}-\tscalar{\mssh_r}{\mcT^\sharp_{{\bar t}-s+c}\,g}}\diff c\fstop
\]
Since~$\mcT^\sharp_\bullet$ is a contraction semigroup, for every~$c\in[0,s-r]$ the integrand is bounded in absolute value by
\[
\tabs{\tscalar{\mssh_{r+c}-\mssh_r}{\mcT^\sharp_{{\bar t}-r}\,g}}+2K_{\bar t}\tnorm{\mcT^\sharp_{s-r}\,g-g}+K_{\bar t}\norm{\mcT^\sharp_c\,g-g}\comma
\]
which converges to~$0$ as~$s\downarrow r$, uniformly in~$c\in[0,s-r]$, by Step~2 and by the strong continuity of~$\mcT^\sharp_\bullet$.
Thus~$\lim_{s\downarrow r} (s-r)^{-1}\tparen{\Phi(s)-\Phi(r)}=0$ for every~$r\in[0,{\bar t})$.
A continuous function on~$[0,{\bar t}]$ with vanishing right derivative \emph{everywhere} on~$[0,{\bar t})$ is constant, hence~$\Phi({\bar t})=\Phi(0)$.
By symmetry of~$\mcT^\sharp_{\bar t}$ on~$L^2(\mssm^\sharp)$,
\[
\scalar{\mssh_{\bar t}}{v}=\Phi({\bar t})=\Phi(0)=\ttscalar{\mssh_0}{\mcT^\sharp_{\bar t}v}=\ttscalar{\mcT^\sharp_{\bar t}\mssh_0}{v}\comma\qquad v\in\mcU^\sharp\comma
\]
and therefore~$\mssh_{\bar t}=\mcT^\sharp_{\bar t}\mssh_0$ by~\ref{i:l:Marginals:1}.
Since~${\bar t}>0$ was arbitrary, the conclusion follows.
\end{proof}
\end{lemma}

For a Borel probability measure~$\lambda\ll\mssm^\sharp$ on~$\msM$, we denote by~$\mbbP^\sharp_\lambda$ the law on~$\Omega_\msM$ of~$\mbfX^\sharp$ with initial distribution~$\lambda$, that is, the image of~$P_\lambda\eqdef\int_\msM P_\mu\diff\lambda(\mu)$ under the canonical map of~$\mbfX^\sharp$.
This is a Borel probability measure on~$\Omega_\msM$.
Indeed, $\tparen{\mcE^\sharp,\dom{\mcE^\sharp}}$ is conservative by Corollary~\ref{cor:closgamma} if~$\sharp=\gm$, resp.\ by Theorem~\ref{t:Main}\ref{i:t:Main:1} if~$\sharp=\lm$.
Thus,~$P_\mu(\zeta=\infty)=1$ for $\mssm^\sharp$-a.e.~$\mu$, where~$\zeta$ is the lifetime of~$\mbfX^\sharp$.
Furthermore, since~$\mbfX^\sharp$ is a diffusion and~$\lambda\ll\mssm^\sharp$, the paths of~$\mbfX^\sharp$ are then $P_\lambda$-a.s.\ $\T_\mrmn$-continuous on~$\R^+_0$.

\begin{theorem}[Well-posedness]\label{t:SPDEWellPosed}
Let~$\lambda=\mssh_0\,\mssm^\sharp$ be a Borel probability measure on~$\msM$ with~$\mssh_0\in L^2(\mssm^\sharp)$.
Then, $\mbbP^\sharp_\lambda$ is the unique martingale solution to~\eqref{eq:SPDE} with initial law~$\lambda$.
In particular, every martingale solution to~\eqref{eq:SPDE} with initial law~$\lambda$ is the law of a Markov process, and its one-dimensional marginals are~$(\mcT^\sharp_t\mssh_0)\,\mssm^\sharp$ for every~$t\geq 0$.

\begin{proof}
We adapt to our setting the standard proof of~\cite[Thm.~4.4.2]{EthKur05}, restricted to the class of admissible laws.
Existence follows from the existence part of Theorem~\ref{t:MP}, once the two notions of solution are compared, as detailed below.
Apart from Theorem~\ref{t:MP}, the proof below only uses the density of~$\mcU^\sharp$, the inclusion~$\mcU^\sharp\subset\dom{\mcL^\sharp}$, the invariance~$\mcT^\sharp_t\,\mcU^\sharp\subset\mcU^\sharp$, and the symmetry of~$\mcT^\sharp_t$ on~$L^2(\mssm^\sharp)$, already used in the last step of the proof of Lemma~\ref{l:Marginals}.

\paragraph{Existence}
Let~$u\in\mcU^\sharp$.
By the existence part of Theorem~\ref{t:MP}, there exist Borel $\mssm^\sharp$-versions~$\reptwo{u}$ of~$u$ and~$\reptwo{g}$ of~$\mcL^\sharp u$ such that the process~$Z^u$ in Definition~\ref{d:MP} is a martingale under~$P_\mu$ for $\mssm^\sharp$-a.e.~$\mu$.
The version~$\reptwo{u}$ constructed in the proof of Theorem~\ref{t:MP} is $\mcE^\sharp$-quasi-continuous; its truncation at level~$\norm{u}_\infty$ is again a quasi-continuous version of~$u$, hence it coincides with~$\reptwo{u}$ outside an $\mcE^\sharp$-exceptional set, which may be taken Borel and properly exceptional for~$\mbfX^\sharp$~\cite[Thm.~4.1.1]{FukOshTak11}. Since~$\mbfX^\sharp$ started outside a properly exceptional set a.s.\ never hits it, replacing~$\reptwo{u}$ by its truncation does not affect the martingale property of~$Z^u$ under~$P_\mu$ for $\mssm^\sharp$-a.e.~$\mu$.
Thus we may and will assume that~$\reptwo{u}$ is bounded.

We first show that~$\mbbP^\sharp_\lambda$ is $\mssm^\sharp$-admissible, with~$\mssh_t=\mcT^\sharp_t\mssh_0$.
Let~$f\colon\msM\to[0,\infty)$ be bounded Borel. If~$f\in L^2(\mssm^\sharp)$, then~$p_tf$ is an $\mssm^\sharp$-version of~$\mcT^\sharp_tf$, and
\[
\int_{\msM}  f \diff \tparen{\mbbP^\sharp_\lambda\circ\mu_t^{-1}}  =\int_\msM p_tf\,\mssh_0\diff\mssm^\sharp=\tscalar{\mcT^\sharp_tf}{\mssh_0}_{L^2(\mssm^\sharp)}=\tscalar{f}{\mcT^\sharp_t\mssh_0}_{L^2(\mssm^\sharp)}
\]
by the symmetry of~$\mcT^\sharp_t$.
For general bounded Borel non-negative~$f$, the same identity, with right-hand side~$\int_\msM f\,\mcT^\sharp_t\mssh_0\diff\mssm^\sharp$, follows by monotone convergence, applied to~$f\car_{\set{\car^\trid\leq n}}\in L^2(\mssm^\sharp)$, with~$n\in\N$, since~$\mssm^\sharp$ is finite on mass-bounded sets, see~\cite[Lem.~5.1]{LzDSSod25}.
Thus the law of~$\mu_t$ under~$\mbbP^\sharp_\lambda$ is~$\ttparen{\mcT^\sharp_t\mssh_0}\,\mssm^\sharp$, and~$\ttnorm{\mcT^\sharp_t\mssh_0}_{L^2(\mssm^\sharp)}\leq\norm{\mssh_0}_{L^2(\mssm^\sharp)}$.

As a consequence, and arguing as in~\eqref{eq:AdmissibleIntegrability},
\[
E_\lambda\tabs{Z^u_t}\leq 2\norm{\reptwo{u}}_\infty+\int_0^t\int_\msM\tabs{\mcL^\sharp u}\, (\mcT^\sharp_r\mssh_0) \diff\mssm^\sharp\diff r<\infty\comma\qquad t\geq 0\fstop
\]
Integrating the martingale property of~$Z^u$ under~$P_\mu$ with respect to~$\lambda\ll\mssm^\sharp$, we conclude that~$Z^u$ is a martingale under~$P_\lambda$ with respect to the filtration of~$\mbfX^\sharp$, hence with respect to the natural filtration of~$\mbfX^\sharp$.
That is, $\reptwo{M}^u$ as in Remark~\ref{r:Versions} is an $\seq{\mcF_t}_{t\geq0}$-martingale under~$\mbbP^\sharp_\lambda$, and so is~$M^u$, again by Remark~\ref{r:Versions}.
Finally, the law of~$\mu_0$ under~$\mbbP^\sharp_\lambda$ is~$\lambda$, and~$\mbbP^\sharp_\lambda$ is a martingale solution to~\eqref{eq:SPDE} with initial law~$\lambda$.

\paragraph{Uniqueness}
Let~$\mbbP$ and~$\mbbQ$ be martingale solutions to~\eqref{eq:SPDE} with initial law~$\lambda$.
We show by induction on~$n\in\N$ that
\begin{equation}\label{eq:FDD}
\mbbE_\mbbP\braket{\prod_{k=1}^n\Psi_k(\mu_{t_k})}=\mbbE_\mbbQ\braket{\prod_{k=1}^n\Psi_k(\mu_{t_k})}
\end{equation}
for all~$0\leq t_1<\dotsb<t_n$ and all bounded non-negative Borel functions~$\Psi_1,\dotsc,\Psi_n$ on~$\msM$, which implies~$\mbbP=\mbbQ$.
For~$n=1$, \eqref{eq:FDD} holds by Lemma~\ref{l:Marginals}.
Assume that~\eqref{eq:FDD} holds for some~$n\in\N$.
Fix times~$0\leq t_1<\dotsb<t_{n+1}$, and bounded non-negative Borel functions~$\Psi_1,\dotsc,\Psi_{n+1}$ on~$\msM$.
Set~$Y\eqdef\prod_{k=1}^n\Psi_k(\mu_{t_k})$, so that~$Y$ is bounded, non-negative and $\mcF_{t_n}$-measurable.
By the inductive hypothesis, the number~$y\eqdef\mbbE_\mbbP\braket{Y}$ satisfies~$y=\mbbE_\mbbQ\braket{Y}$.
If~$y=0$, then both sides of~\eqref{eq:FDD} with~$n+1$ in place of~$n$ vanish. Thus, assume~$y>0$, and set
\[
\mbbP^Y\eqdef(y^{-1}Y\,\mbbP)\circ\Theta_{t_n}^{-1}\comma \qquad \mbbQ^Y\eqdef(y^{-1}Y\,\mbbQ)\circ\Theta_{t_n}^{-1}\fstop
\]
We claim that~$\mbbP^Y$ is a martingale solution to~\eqref{eq:SPDE} with initial law~$\lambda^Y_\mbbP$, the law of~$\mu_{t_n}$ under~$y^{-1}Y\,\mbbP$.
Indeed:
\begin{enumerate}[$(a)$]
\item the law of~$\mu_t$ under~$\mbbP^Y$ coincides with the law of~$\mu_{t_n+t}$ under~$y^{-1}Y\,\mbbP$, which is dominated by~$y^{-1}\norm{Y}_\infty\lambda^{(t_n+t)}$; hence it has a density bounded by~$y^{-1}\norm{Y}_\infty\,\mssh_{t_n+t}$, and~$\mbbP^Y$ is $\mssm^\sharp$-admissible;
\item for the same reason, $\lambda^Y_\mbbP=\mssh^Y_\mbbP\,\mssm^\sharp$ with~$\mssh^Y_\mbbP\in L^2(\mssm^\sharp)$;
\item for~$u\in\mcU^\sharp$, $0\leq s<t$ and~$A\in\mcF_s$, we have~$M^u_t\circ\Theta_{t_n}=M^u_{t_n+t}-M^u_{t_n}$ and~$\Theta_{t_n}^{-1}(A)\in\mcF_{t_n+s}$, whence
\[
\mbbE_{\mbbP^Y}\braket{\tparen{M^u_t-M^u_s}\car_A}=y^{-1}\,\mbbE_\mbbP\braket{Y\,\car_{\Theta_{t_n}^{-1}(A)}\tparen{M^u_{t_n+t}-M^u_{t_n+s}}}=0\comma
\]
since the random variable~$Y\,\car_{\Theta_{t_n}^{-1}(A)}$ is bounded and $\mcF_{t_n+s}$-measurable, and since~$M^u$ is a $\mbbP$-martingale.
\end{enumerate}
The same holds for~$\mbbQ^Y$, with initial law~$\lambda^Y_\mbbQ$.
Furthermore, for every Borel~$B\subset\msM$,
\[
\lambda^Y_\mbbP(B)=y^{-1}\,\mbbE_\mbbP\braket{\prod_{k=1}^{n-1}\Psi_k(\mu_{t_k})\cdot\tparen{\Psi_n\car_B}(\mu_{t_n})}=\lambda^Y_\mbbQ(B)
\]
by the inductive hypothesis, so that~$\lambda^Y_\mbbP=\lambda^Y_\mbbQ\eqdef\lambda^Y$.
By Lemma~\ref{l:Marginals} applied to~$\mbbP^Y$ and to~$\mbbQ^Y$, the laws of~$\mu_{t_{n+1}-t_n}$ under~$\mbbP^Y$ and under~$\mbbQ^Y$ coincide, both being equal to~$\tparen{\mcT^\sharp_{t_{n+1}-t_n}\mssh^Y}\mssm^\sharp$, where~$\mssh^Y$ is the density of~$\lambda^Y$.
Therefore,
\[
\begin{aligned}
\mbbE_\mbbP\braket{Y\,\Psi_{n+1}(\mu_{t_{n+1}})}&=y\,\mbbE_{\mbbP^Y}\braket{\Psi_{n+1}(\mu_{t_{n+1}-t_n})}
\\
&=y\,\mbbE_{\mbbQ^Y}\braket{\Psi_{n+1}(\mu_{t_{n+1}-t_n})}=\mbbE_\mbbQ\braket{Y\,\Psi_{n+1}(\mu_{t_{n+1}})}\comma
\end{aligned}
\]
which is~\eqref{eq:FDD} with~$n+1$ in place of~$n$.

\paragraph{Conclusion}
By the existence and uniqueness parts, every martingale solution with initial law~$\lambda$ coincides with~$\mbbP^\sharp_\lambda$, which is the law of the Markov process~$\mbfX^\sharp$, and its one-dimensional marginals are identified in the proof of existence.
\end{proof}
\end{theorem}

\begin{remark}\label{r:SPDEvsMP}
\begin{enumerate*}[$(a)$]
\item Theorem~\ref{t:SPDEWellPosed} complements Theorem~\ref{t:MP}.
The latter asserts uniqueness, up to~$\mssm^\sharp$-equivalence, among $\mssm^\sharp$-special standard processes for which~$\mssm^\sharp$ is sub-invariant (more generally, which are $L^2(\mssm^\sharp)$-contractive); in particular, their laws coincide for every initial distribution~$\lambda\ll\mssm^\sharp$, without integrability assumptions on~$\diff\lambda/\diff\mssm^\sharp$.
The former asserts uniqueness among all ---not necessarily Markovian--- processes whose one-dimensional marginals have densities with respect to~$\mssm^\sharp$ which are square-integrable, locally uniformly in time.

\item For~$\sharp=\lm$, an example of an initial law as in Theorem~\ref{t:SPDEWellPosed} is~$\lambda=\GP{\theta,\nu}=e^{-\car^\trid}\LP{\theta,\nu}$, since~$\int_\msM e^{-2\car^\trid}\diff\LP{\theta,\nu}=2^{-\theta}$ by~\eqref{eq:LebPushForward}.
\end{enumerate*}
\end{remark}

\subsection{Weak solutions and the It\^o formula}\label{ss:WeakSol}
We now introduce a notion of solution to~\eqref{eq:SPDE} driven by an explicit noise, and show that every such solution induces a martingale solution in the sense of Definition~\ref{d:MartSol}.

\paragraph{Gradients of exponential cylinder functions}
For~$\hat\varrho\in\widehat\msR^\gm$, resp.~$\hat\rho\in\widehat\msR^\lm$, and~$*=\hor,\ver$, recall the definition of~$\mbfG^*\tbraket{u^{\hat\varrho}}$ in~\eqref{eq:GradExpGamma}, resp.~$\mbfG^*\tbraket{v^{\hat\rho}}$ in~\eqref{eq:GradExpLeb}, and extend~$u\mapsto\mbfG[u]\eqdef\tparen{\mbfG^\hor[u],\mbfG^\ver[u]}$ by linearity to~$\mcU^\sharp$.
We have already discussed some properties of~$\mbfG$ in the proofs of Propositions~\ref{p:derphiphi} and~\ref{p:derphiphilm}.
In particular, $\mbfG[u]\in L^2(\msM\to T, \mssm^\sharp)$ by Claim~1 in the respective proofs.
For~$\mu\in\msM^\pa$, the section~$\mbfG[u]_\mu$ is the derivative of~$u$ along perturbations of the masses and of the locations of the atoms of~$\mu$.
Let us denote by~$\boldGamma^\sharp$ the carr\'e du champ operator of~$\tparen{\mcE^\sharp,\dom{\mcE^\sharp}}$, cf.~\eqref{eq:cdc} (with~$\sharp=\emp$ there) and the proof of Corollary~\ref{cor:closgamma}, so that~$\mcE^\sharp(w)=\int_\msM\boldGamma^\sharp(w)\diff\mssm^\sharp$ for~$w\in\dom{\mcE^\sharp}$.

\begin{lemma}\label{l:CdCExp}
For every~$u,w\in\mcU^\sharp$ we have~$\boldGamma^\sharp(u,w)=\scalar{\mbfG[u]}{\mbfG[w]}_{T}$ $\mssm^\sharp$-a.e.\ on~$\msM$.

\begin{proof}
By polarization, it suffices to show that~$\boldGamma^\sharp(u)=\ttnorm{\mbfG[u]}^2_T$ for every~$u\in\mcU^\sharp$.
Write~$u=\sum_{k=1}^{N} c_k\,u_k$ with~$N \in \N$,~$c_k\in\R$ and~$u_k\in\mcU^\sharp_0$, and, for each~$k$, let~$\seq{u_{k,n}}_n\subset\hCylP{c}{c,0}$ be the approximating sequence constructed in Claim~2 of the proof of Proposition~\ref{p:derphiphi}, resp.\ Proposition~\ref{p:derphiphilm}.
By items~\ref{U:it:1}--\ref{U:it:3} in the respective proofs, the functions~$u_n\eqdef\sum_k c_k\,u_{k,n}$ satisfy~$u_n\to u$ in~$L^2(\mssm^\sharp)$ and~$\boldnabla u_n\to\mbfG[u]$ in~$L^2(\msM\to T, \mssm^\sharp)$.
Since~$\mcE^\sharp(u_n-u_m)=\int_\msM\tnorm{\boldnabla(u_n-u_m)}^2_T\diff\mssm^\sharp$, the sequence~$\seq{u_n}_n$ is $\mcE^\sharp_1$-Cauchy, and thus converges to~$u$ in~$\mcE^\sharp_1$-norm by closedness of the form.
As a consequence, $\boldGamma^\sharp(u_n)\to\boldGamma^\sharp(u)$ in~$L^1(\mssm^\sharp)$, while~$\boldGamma^\sharp(u_n)=\ttnorm{\boldnabla u_n}^2_T$ by~\eqref{eq:cdc}, and this converges to~$\ttnorm{\mbfG[u]}^2_T$ in~$L^1(\mssm^\sharp)$ by the Cauchy--Schwarz inequality, since~$\boldnabla u_n\to\mbfG[u]$ in~$L^2(\msM\to T,\mssm^\sharp)$, which concludes the proof.
\end{proof}
\end{lemma}

\paragraph{Tangent noises}
Let~$\tparen{\Omega,\mcF,\seq{\mcF_t}_{t\geq0},\mbbP}$ be a filtered probability space satisfying the usual conditions, and let~$\mu_\bullet$ be an $\seq{\mcF_t}_{t\geq0}$-adapted process with $\T_\mrmn$-continuous paths in~$\msM$.
We denote by~$\PTSD(\mu_\bullet)$ the space of \emph{predictable tangent maps}, i.e.\ (classes of) maps~$Y=\ttparen{Y^\hor,Y^\ver}$ on~$\R^+_0\times\Omega\times M$, measurable with respect to the product of the predictable $\sigma$-algebra on~$\R^+_0\times\Omega$ and the Borel $\sigma$-algebra~$\Bo{M}$ of~$M$, with~$Y^\hor(r,\omega,x)\in T_xM$ and~$Y^\ver(r,\omega,x)\in\R$, and such that
\[
\int_0^t\tnorm{Y_r}^2_{T_{\mu_r}}\diff r<\infty \quad \text{$\mbbP$-a.s.}\comma\qquad t\geq 0\fstop
\]
Two such maps are identified in the sense of Hilbert tangent bundles, i.e.\ whenever~$\int_0^t\tnorm{Y_r-Y'_r}^2_{T_{\mu_r}}\diff r=0$ $\mbbP$-a.s.\ for every~$t\geq 0$.

\begin{definition}[Tangent noise]\label{d:TangentNoise}
A (\emph{space-time}) \emph{tangent noise over~$\mu_\bullet$} is a linear map~$Y\mapsto\mbfW(Y)$ from~$\PTSD(\mu_\bullet)$ to the space of continuous $\seq{\mcF_t}_{t\geq0}$-local martingales vanishing at~$t=0$, such that
\begin{equation}\label{eq:TangentNoise}
\sharpb{\mbfW(Y),\mbfW(Y')}_t=2\int_0^t\tscalar{Y_r}{Y'_r}_{T_{\mu_r}}\diff r\comma\qquad Y,Y'\in\PTSD(\mu_\bullet)\comma\quad t\geq0\fstop
\end{equation}
We write~$\int_0^t\mbfW(\diff r)(Y_r)\eqdef\mbfW(Y)_t$.
\end{definition}

\begin{remark}[Tangent noises and white noises]\label{r:TangentNoise}
A tangent noise is a cylindrical Brownian motion on the moving tangent spaces~$T_{\mu_t}$, normalized consistently with our convention that Brownian motions are generated by the Laplacian.
For~$w,w'\in\mfX^\infty(M)$ and~$a,a'\in\mcC^\infty(M)$, regarded as constant elements of~$\PTSD(\mu_\bullet)$, set
\[
W^\hor(w)\eqdef-\mbfW\tparen{(w,0)}\comma\qquad W^\ver(a)\eqdef\tfrac12\,\mbfW\tparen{(0,a)}\fstop
\]
The minus sign in the definition of~$W^\hor$ makes~$W^\hor(w)$ the formal counterpart of~$\int\!\!\int w\cdot\sqrt{\mu_t}\,\xi^\hor$, since~$\int_M f\,\div(\sqrt{\mu}\,\xi^\hor)=-\int_M\nabla f\cdot\sqrt{\mu}\,\xi^\hor$.
By~\eqref{eq:TangentNoise} and the definition of~$\scalar{\emparg}{\emparg}_{T_\mu}$ in~\S\ref{sec:grad},
\[
\begin{aligned}
\sharpb{W^\hor(w),W^\hor(w')}_t&=2\int_0^t\!\!\int_M g(w,w')\diff\mu_r\diff r\comma
\\
\sharpb{W^\ver(a),W^\ver(a')}_t&=2\int_0^t\!\!\int_M a\,a'\diff\mu_r\diff r\comma
\end{aligned}
\]
and~$\sharpb{W^\hor(w),W^\ver(a)}=0$.
That is, formally,
\[
W^\hor(\diff t,\diff x)=\sqrt{\mu_t}\,\xi^\hor\comma\qquad W^\ver(\diff t,\diff x)=\sqrt{\mu_t}\,\xi^\ver\comma
\]
for a $TM$-valued and a real-valued space-time white noise~$\xi^\hor$ and~$\xi^\ver$, independent of each other, normalized as in~\S\ref{ss:IntroDKDW}, i.e.\ with covariance~$2\,\delta(t-t')\,\delta(x-x')$.
Accordingly, tested against~$f\in\Cinfty(M)$, the martingale part of~\eqref{eq:SPDE} is, formally,
\[
\begin{aligned}
\int_M f\,\div\tparen{\sqrt{\mu_t}\,\xi^\hor} + \int_M f\,2\sqrt{\mu_t}\,\xi^\ver&= -W^\hor(\diff t)(\nabla f)+2\,W^\ver(\diff t)(f)
\\
&= \mbfW(\diff t)\tparen{(\nabla f,f)}= \mbfW(\diff t)\tparen{(\boldnabla f^\trid)_{\mu_t}}\comma
\end{aligned}
\]
where the first identity holds by integration by parts on~$M$, and the last one holds by Proposition~\ref{p:grad}.
\end{remark}

\begin{definition}[Weak solutions]\label{d:WeakSol}
Let~$\lambda=\mssh_0\,\mssm^\sharp$ be as in Definition~\ref{d:MartSol}.
A \emph{weak solution to~\eqref{eq:SPDE} with initial law~$\lambda$} is a tuple~$\tparen{\Omega,\mcF,\seq{\mcF_t}_{t\geq0},\mbbP;\mu_\bullet,\mbfW}$ consisting of:
\begin{enumerate}[$(a)$]
\item a filtered probability space satisfying the usual conditions;
\item an $\seq{\mcF_t}_{t\geq0}$-adapted process~$\mu_\bullet$ with narrowly continuous paths in~$\msM$, whose law on~$\Omega_\msM$ is $\mssm^\sharp$-admissible, and such that the law of~$\mu_0$ is~$\lambda$;
\item a tangent noise~$\mbfW$ over~$\mu_\bullet$;
\end{enumerate}
such that, for every~$u\in\mcU^\sharp$, the section~$(r,\omega,x)\mapsto\mbfG[u]_{\mu_r(\omega)}(x)$ belongs to~$\PTSD(\mu_\bullet)$, and, for every~$t\geq 0$, $\mbbP$-a.s.,
\begin{equation}\label{eq:ItoSPDE}
u(\mu_t)=u(\mu_0)+\int_0^t(\mcL^\sharp u)(\mu_r)\diff r+\int_0^t\mbfW(\diff r)\tparen{\mbfG[u]_{\mu_r}}\fstop
\end{equation}
\end{definition}

\begin{remark}[It\^o's formula for exponential cylinder functions]\label{r:ItoHeuristics}
Identity~\eqref{eq:ItoSPDE} results from the application of It\^o's formula to~$u(\mu_t)$, with~$u\in\mcU^\sharp_0$, for a solution~$\mu_\bullet$ to~\eqref{eq:SPDE}.
Let us explain this at a formal level for~$\sharp=\gm$ and~$u=u^{\hat\varrho}$, writing~$\mu_t=\sum_i s_i(t)\,\delta_{x_i(t)}$.

Localizing~\eqref{eq:SPDE} around a single atom, the vertical noise~$2\sqrt{\mu_t}\,\xi^\ver$ acts on its mass~$s_i$ as~$2\sqrt{s_i}\,\diff\beta^i$ (with~$\beta^i$ a Brownian motion on~$\R$), the damping~$-4\mu_t\diff t$ as~$-4s_i\diff t$, and the horizontal noise, together with the singular drift~$\Delta\delta_{x_i}$, moves its location~$x_i$ as a Brownian motion on~$M$ run at speed~$s_i^{-1}$, as for the Dean--Kawasaki equation~\eqref{eq:IntroDK}, but with a speed which now changes in time.
Since the covariance of~$\sqrt{\mu_t}\,\xi$ is~$2\mu_t$, the noises driving distinct atoms are orthogonal.
Thus, each atom evolves as the diffusion on the cone~$\widehat M$ with generator~$\hat\Delta^\gm$, cf.~\eqref{eq:IntroMasses}--\eqref{eq:IntroLocations}.
Since~$u^{\hat\varrho}(\mu_t)=\prod_i\tparen{1-\hat\varrho(s_i(t),x_i(t))}$ is multiplicative, and in the absence of cross-variations, the existing atoms contribute to the drift of~$u^{\hat\varrho}(\mu_t)$ the term
\[
-\sum_i\frac{\hat\Delta^\gm\hat\varrho\tparen{s_i(t),x_i(t)}}{1-\hat\varrho\tparen{s_i(t),x_i(t)}}\,u^{\hat\varrho}(\mu_t)=-\paren{\frac{\hat\Delta^\gm\hat\varrho}{\hat k^\gm_{\hat\varrho}}}^\trid\!(\mu_t)\,u^{\hat\varrho}(\mu_t)\comma
\]
and to its martingale part the term~$\mbfW(\diff t)\tparen{\mbfG[u^{\hat\varrho}]_{\mu_t}}$, by~\eqref{eq:GradExpGamma}.
Since~$\nu$ is diffuse, the immigration term~$4\theta\nu\diff t$ does not act on existing atoms: it creates atoms of infinitesimal mass, and it therefore contributes the radial derivative at the tip of the factor~$1-\hat\varrho$ carried by a newborn atom, integrated against~$4\theta\nu$, namely
\[
u^{\hat\varrho}(\mu_t)\cdot 4\theta\lim_{s\downarrow0}\int_M\partial_s\tparen{1-\hat\varrho(s,x)}\diff\nu(x)=-\mssF(\hat\varrho)\,u^{\hat\varrho}(\mu_t)
\]
by~\eqref{eq:Flux}.
Altogether, the drift of~$u^{\hat\varrho}(\mu_t)$ is~$(\mcL^\gm u^{\hat\varrho})(\mu_t)$ by~\eqref{eq:GeneratorGam}, which is~\eqref{eq:ItoSPDE}.
The same computation for~$\sharp=\lm$ and~$u=v^{\hat\rho}=\prod_i\hat\rho(s_i,x_i)$, now without damping, yields~\eqref{eq:GeneratorLeb} and~\eqref{eq:GradExpLeb}.
In this case a newborn atom multiplies~$v^{\hat\rho}$ by~$\hat\rho(s,x)$, with~$\hat\rho(\mrmo)=1$, rather than by~$1-\hat\varrho(s,x)$, so that the immigration contributes the drift term~$+\mssF(\hat\rho)\,v^{\hat\rho}(\mu_t)$.
Since~$\mssF(\hat\varrho)\geq0$ and~$\mssF(\hat\rho)<0$ by Proposition~\ref{p:Flux}\ref{i:p:Flux:3}, in both cases the immigration \emph{decreases} the test function, as it should, since the functions in~$\mcU^\sharp_0$ are products over the atoms of factors in~$(0,1]$.

This computation shows in particular that the flux~$\mssF$ through the tip of the cone is the contribution of the immigration of atoms, and that the singular drift~$\sum_{x\in\mu_t}\Delta\delta_x$ only enters through the angular parts~$\mu_x^{-1}\Delta\hat\varrho(\mu_x,\emparg)$ of~$\hat\Delta^\gm\hat\varrho(\mu_x,\emparg)$.
The bound~$\tabs{\hat\Delta^\gm\hat\varrho}\leq\trinorm{\hat\varrho}\,\hat\msss$ controls these angular parts only in combination with the radial ones, and it is this combination whose sum over the atoms of~$\mu_t$ converges absolutely, cf.~\S\ref{ss:IntroDKDW}.
\end{remark}

\begin{proposition}[Weak solutions are martingale solutions]\label{p:WeakIsMart}
Let~$(\mu_\bullet,\mbfW)$ be a weak solution to~\eqref{eq:SPDE} with initial law~$\lambda$ defined on a filtered probability space~$\tparen{\Omega,\mcF,\seq{\mcF_t}_{t\geq0},\mbbP}$.
Then, the law of~$\mu_\bullet$ on~$\Omega_\msM$ is a martingale solution to~\eqref{eq:SPDE} with initial law~$\lambda$.

\begin{proof}
Admissibility and the initial condition hold by assumption.
Let~$u\in\mcU^\sharp$, let~$M^u_t\eqdef u(\mu_t)-u(\mu_0)-\int_0^t(\mcL^\sharp u)(\mu_r)\diff r$, which is well-defined and integrable by~\eqref{eq:AdmissibleIntegrability}, and set~$I_t\eqdef\int_0^t\mbfW(\diff r)\tparen{\mbfG[u]_{\mu_r}}$.
The process~$I$ is a continuous local martingale by Definition~\ref{d:TangentNoise}, and~$I_t=M^u_t$ $\mbbP$-a.s.\ for every~$t\geq 0$ by~\eqref{eq:ItoSPDE}.
Hence, by continuity of~$I$, $\mbbP$-a.s.,
\[
\sup_{s\in[0,t]}\tabs{I_s}=\sup_{s\in([0,t]\cap\Q)}\tabs{M^u_s}\leq 2\norm{u}_\infty+\int_0^t\tabs{\mcL^\sharp u}(\mu_r)\diff r\comma\qquad t\geq0\comma
\]
and the right-hand side is integrable by~\eqref{eq:AdmissibleIntegrability}.
A continuous local martingale with integrable running supremum is a martingale.
Thus~$I$, and therefore its modification~$M^u_\bullet$, is an $\seq{\mcF_t}_{t\geq0}$-martingale.
Since~$M^u_t$ is a Borel function of~$\ttseq{\mu_r}_{r\in[0,t]}$, $M^u_\bullet$ is a martingale with respect to the natural filtration of~$\mu_\bullet$ as well, and the conclusion follows.
\end{proof}
\end{proposition}

Conversely, along the unique martingale solution, the martingale part~$M^u$ induced by any~$u\in\mcU^\sharp$ has a continuous version whose quadratic covariations are exactly those prescribed by~\eqref{eq:TangentNoise} for the stochastic integrals in~\eqref{eq:ItoSPDE}; a driving noise is not constructed here, cf.\ Remark~\ref{r:WeakExistence}.

\begin{proposition}[It\^o formula along the martingale solution]\label{p:ItoAlong}
Let~$\lambda=\mssh_0\,\mssm^\sharp$ be as in Theorem~\ref{t:SPDEWellPosed}.
For every~$u\in\mcU^\sharp$, the process~$M^u_\bullet$ in~\eqref{eq:MartingaleSPDE} admits under~$\mbbP^\sharp_\lambda$ a modification which is a continuous martingale.
For every~$u,w\in\mcU^\sharp$ these modifications satisfy
\begin{equation}\label{eq:ItoBracket}
\sharpb{M^u,M^w}_t=2\int_0^t\tscalar{\mbfG[u]_{\mu_r}}{\mbfG[w]_{\mu_r}}_{T_{\mu_r}}\diff r\comma\qquad t\geq 0\comma\quad \text{$\mbbP^\sharp_\lambda$-a.s.}\comma
\end{equation}
and, in particular, $\int_0^t\tnorm{\mbfG[u]_{\mu_r}}^2_{T_{\mu_r}}\diff r<\infty$ $\mbbP^\sharp_\lambda$-a.s.\ for every~$t\geq 0$.

\begin{proof}
Let~$u\in\mcU^\sharp$, and let~$\reptwo{u}$ be a bounded $\mcE^\sharp$-quasi-continuous $\mssm^\sharp$-version of~$u$.
Such a version exists since the form is $\T_\mrmn$-regular, by Corollary~\ref{cor:closgamma}, resp.\ by Theorem~\ref{t:Main}\ref{i:t:Main:3}.
Since~$u\in\dom{\mcL^\sharp}$, the Fukushima decomposition of~$\reptwo{u}(X_t)$, see~\cite[\S5.2, in particular Thm.~5.2.4]{FukOshTak11}, reads
\[
\reptwo{u}(X_t)-\reptwo{u}(X_0)=M^{[u]}_t+\int_0^t(\mcL^\sharp u)(X_r)\diff r\comma\qquad t\geq 0\comma
\]
$P_\mu$-a.s.\ for $\mcE^\sharp$-q.e.~$\mu$, where~$M^{[u]}_\bullet$ is a martingale additive functional of finite energy, continuous since~$\mbfX^\sharp$ is a diffusion.
Furthermore, the sharp bracket~$\sharpb{M^{[u]},M^{[w]}}_\bullet$, with~$u,w\in\mcU^\sharp$, is the continuous additive functional with Revuz measure the energy measure~$\mu_{\sharpb{u,w}}$, see~\cite[Thm.~5.2.3]{FukOshTak11}.
Since~$\tparen{\mcE^\sharp,\dom{\mcE^\sharp}}$ is strongly local and admits the carr\'e du champ~$\boldGamma^\sharp$, satisfying~$\mcE^\sharp=\int\boldGamma^\sharp \diff\mssm^\sharp$, comparing the definition of energy measures in~\cite[\S3.2]{FukOshTak11} with this identity we have~$\mu_{\sharpb{u,w}}=2\,\boldGamma^\sharp(u,w)\,\mssm^\sharp$, hence~$\mu_{\sharpb{u,w}}=2\tscalar{\mbfG[u]}{\mbfG[w]}_T\,\mssm^\sharp$ by Lemma~\ref{l:CdCExp}, and therefore, by uniqueness in the Revuz correspondence,
\[
\tsharpb{M^{[u]},M^{[w]}}_t=2\int_0^t\tscalar{\mbfG[u]_{X_r}}{\mbfG[w]_{X_r}}_{T_{X_r}}\diff r\comma\qquad t\geq 0\fstop
\]
Since~$\lambda\ll\mssm^\sharp$ does not charge $\mcE^\sharp$-exceptional sets, all the above identities hold $P_\lambda$-a.s.
Finally, $\reptwo{u}(\mu_t)=u(\mu_t)$ $\mbbP^\sharp_\lambda$-a.s.\ for every~$t\geq 0$ as in Remark~\ref{r:Versions}, so that~$\reptwo{M}^u$ as in Remark~\ref{r:Versions} satisfies~$\reptwo{M}^u\circ X=M^{[u]}$ $P_\lambda$-a.s.; hence~$\reptwo{M}^u$ is a continuous modification of~$M^u_\bullet$, a martingale by Theorem~\ref{t:SPDEWellPosed}.
Formula~\eqref{eq:ItoBracket} follows since quadratic covariations are pathwise limits in probability.
\end{proof}
\end{proposition}

\begin{corollary}[Uniqueness in law of weak solutions]\label{c:WeakUnique}
Let~$\lambda=\mssh_0\,\mssm^\sharp$ be a Borel probability measure on~$\msM$ with~$\mssh_0\in L^2(\mssm^\sharp)$.
Then, the law on~$\Omega_\msM$ of every weak solution to~\eqref{eq:SPDE} with initial law~$\lambda$ is~$\mbbP^\sharp_\lambda$.
In particular, weak solutions to~\eqref{eq:SPDE} are unique in law, and their law is that of the Markov process~$\mbfX^\sharp$ (the Gamma diffusion if~$\sharp=\gm$ and the Vershik diffusion if~$\sharp=\lm$) with initial distribution~$\lambda$.

\begin{proof}
By Proposition~\ref{p:WeakIsMart}, the law of every weak solution with initial law~$\lambda$ is a martingale solution with initial law~$\lambda$, and it thus coincides with~$\mbbP^\sharp_\lambda$ by Theorem~\ref{t:SPDEWellPosed}.
\end{proof}
\end{corollary}

\begin{remark}[On the existence of weak solutions]\label{r:WeakExistence}
By Proposition~\ref{p:ItoAlong}, under~$\mbbP^\sharp_\lambda$ the martingales~$M^u$, with~$u\in\mcU^\sharp$, have exactly the quadratic covariations~\eqref{eq:TangentNoise} of the stochastic integrals in~\eqref{eq:ItoSPDE}.
We expect that a representation argument for continuous martingales with absolutely continuous brackets, as in~\cite[\S8.2]{DaPZab14}, allows one to construct, on an enlargement of~$\tparen{\Omega_\msM,\seq{\mcF_t}_{t\geq0},\mbbP^\sharp_\lambda}$, a tangent noise~$\mbfW$ over~$\mu_\bullet$ such that~\eqref{eq:ItoSPDE} holds, i.e.\ a weak solution with law~$\mbbP^\sharp_\lambda$.
Since this is not needed for uniqueness, we do not pursue it here.
\end{remark}

\appendix

\section{Technical results}

We collect in this appendix some technical results together with their proofs, and some of the proofs of results appearing in Section~\ref{s:pre}.

\subsection{The support of the Gamma and Lebesgue measures}
The support properties of the Gamma and multiplicative infinite-dimensional Lebesgue measures with respect to the narrow topology may be deduced from the analogous properties for Dirichlet--Ferguson measures, discussed by S.~Majumdar in~\cite{Maj92}.
Here, we are interested in support properties for these measures with respect to the \emph{finer} weak atomic topology; these require separate proofs.

\begin{lemma}\label{l:SupportPD}
$\PD{\theta}$ is concentrated on~$\mbfT_\circ$ and has full support on~$\mbfT$.
\begin{proof}
Let~$\Sigma_n\eqdef \set{\seq{x_1,\dotsc,x_n}\in [0,1]^\tym{n} : \sum_i x_i \leq 1}$.
Denote by~$\pr^\asym{n}\colon\mbfT\to \Sigma_n$ the projection onto the first~$n$ coordinates, and set~$\nabla_n\eqdef\set{x\in\Sigma_n: x_1\ge\dotsb\ge x_n}$. Recall that~$\pr^\asym{n}_\pfwd\PD{\theta}$ is concentrated on~$\nabla_n$ and absolutely continuous w.r.t.\ the Lebesgue measure~$\Leb^n$ with everywhere (strictly) positive density on the interior of~$\nabla_n$; see e.g.~\cite[Thm.~2.6, p.~23]{Fen10}.
Since the set~$\set{x\in\Sigma_n: x_i=x_j \text{ for some } i\neq j\text{, or } x_n=0}$ is $\Leb^n$-negligible for every~$n\in\N$, intersecting over~$n$ shows that~$\PD{\theta}$ is concentrated on~$\mbfT_\circ$.
A non-empty basic open subset of~$\mbfT$ is of the form~$(\pr^\asym{n})^{-1}(V)\cap\mbfT$ with~$V\subset\Sigma_n$ open and~$V\cap\nabla_n\neq\emptyset$. Since~$\nabla_n$ is convex with non-empty interior,~$V$ also meets the interior of~$\nabla_n$, where the density is positive; thus~$\pr^\asym{n}_\pfwd\PD{\theta}(V)>0$, and~$\PD{\theta}$ charges every non-empty open subset of~$\mbfT$.
\end{proof}
\end{lemma}

\begin{lemma}\label{l:JHomeo}
The map~$J\colon (\msM^\pa,\T_\mrma)\to \R^+ \times (\msP^\pa,\T_\mrma)$ is a homeomorphism onto.
\begin{proof}
All spaces involved in the proof are metrizable; thus it suffices to prove the sequential continuity of~$J$ and~$J^{-1}$.
This follows by combining the following three assertions:
\begin{enumerate*}[$(a)$]
\item $J\colon (\msM^\pa,\T_\mrmn)\to \R^+ \times (\msP^\pa,\T_\mrmn)$ is a homeomorphism onto;
\item $\mu^* \eqdef \sum_{x \in M} \mu_x^2 \delta_x  = (\mu M)^2 N(\mu)^*$;
\item $\T_\mrma$-$\nlim \mu_n=\mu$ if and only if~$\T_\mrmn$-$\nlim \mu_n=\mu$, and~$\T_\mrmn$-$\nlim \mu_n^*= \mu^*$, see~\cite[Lem.~2.2]{EthKur94}.
\end{enumerate*}
\end{proof}
\end{lemma}

\begin{lemma}\label{l:HomeoMbppaiso}
The following assertions hold.
\begin{enumerate}[$(i)$]
\item\label{i:l:HomeoMbppaiso:1} The map $\EM\colon (\R^+\times\mbfT\times\mbfM_\circ, \T_\mrmp) \to (\msM^\pa,\T_\mrma)$ is continuous;

\item\label{i:l:HomeoMbppaiso:2} it is surjective; 

\item\label{i:l:HomeoMbppaiso:3} its restriction~$\EM\colon (\widehat\mbfM_\circ, \T_\mrmp) \to (\Mbppaiso,\T_\mrma)$ is a homeomorphism onto.
\end{enumerate}

\begin{proof}
Denoting by~$\pr^i$, with~$i=1, 2, 3$, the projections from~$\widehat \mbfM$ to its three factors, we see that
\[
\EM = J^{-1} \circ \tparen{\pr^1, \EM(1, \pr^2, \pr^3)} \fstop
\]
Then, the assertions follow by combining Lemma~\ref{l:JHomeo} with the following facts:
\begin{enumerate}[$(a)$]
\item $J^{-1}(\R^+ \times \msP^\pa_\iso) = \msM^\pa_\iso$;
\item $\EM(1,\emparg,\emparg)\colon (\mbfT \times \mbfM_\circ, \T_\mrmp) \to (\msP^\pa,\T_\mrma)$ is continuous, as follows by the very same argument in the proof of~\cite[Prop.~4.9(ii)]{LzDS22};
\item $\EM(1,\emparg,\emparg)\colon \mbfT \times \mbfM_\circ \to \msP^\pa$ is surjective (immediate);
\item $\EM(1,\emparg,\emparg)\colon (\mbfT_\circ \times \mbfM_\circ, \T_\mrmp) \to (\msP^\pa_\iso,\T_\mrma)$ is a homeomorphism onto, as shown in~\cite[Prop.~4.9(ii)]{LzDS22}. \qedhere
\end{enumerate}
\end{proof}
\end{lemma}

\begin{proposition}\label{p:supp}
Both~$\LP{\theta,\nu}$ and~$\GP{\theta,\nu}$ have full support on~$(\msM^\pa,\T_\mrma)$ and are concentrated on~$\Mbppaiso$.

\begin{proof}
Since~$\LP{\theta,\nu}=e^{\car^\trid} \GP{\theta,\nu}$ by~\eqref{eq:gavsleb} and~$e^{\car^\trid}$ is everywhere positive and finite, it suffices to show both assertions for~$\GP{\theta,\nu}$.
Note that~$\Gam{\theta}$ has full support on~$\R^+$, that~$\PD{\theta}$ has full support on~$\mbfT$ and is concentrated on~$\mbfT_\circ$ by Lemma~\ref{l:SupportPD}, and that~$\nu$ has full support on~$M$ and~$\sotimes^\infty \nu$, being a product of atomless measures, does not charge any subdiagonal in~$\mbfM$.
It then follows from the definition of product topology that~$\Gam{\theta} \otimes \Pi_{\theta} \otimes (\sotimes^\infty \nu)$ has full $\T_\mrmp$-support  on~$\widehat\mbfM$ and is concentrated on~$\widehat\mbfM_\circ$.
Both assertions then follow by combining~\eqref{eq:GammaPushForward} with Lemma~\ref{l:HomeoMbppaiso}: since~$S\eqdef\R^+\times\mbfT\times\mbfM_\circ$ has full measure, the restriction of~$\EM$ to~$S$ is continuous, and~$\EM(S)=\msM^\pa$, for every non-empty $\T_\mrma$-open set~$U\subset\msM^\pa$ we have~$\EM^{-1}(U)\cap S=V\cap S$ for some non-empty open set~$V\subset\widehat\mbfM$, whence~$\GP{\theta,\nu}(U)\ge\tparen{\Gam{\theta} \otimes \Pi_{\theta} \otimes (\sotimes^\infty \nu)}(V)>0$.
\end{proof}
\end{proposition}

\begin{corollary}\label{c:Support}
Both~$\LP{\theta,\nu}$ and~$\GP{\theta,\nu}$ have full support on~$(\msM^\pa,\T_\mrmn)$ and on~$(\msM,\T_\mrmn)$.

\begin{proof}
It suffices to note that the weak atomic topology~$\T_\mrma$ is finer than the narrow topology~$\T_\mrmn$ and that~$\msM^\pa$ is $\T_\mrmn$-dense in~$\msM$.
\end{proof}
\end{corollary}

\subsection{Continuity of cylinder functions}
\begin{lemma}\label{l:tauacont} 
For every~$\hat f\in\mcC_b(\widehat M)$, the function~$\hat f^\trid$ is continuous on~$(\msM^\pa,\T_\mrma)$.
In particular, all functions in~$\hCylP{}{b}, \mcU^\gm, \mcU^\lm$ are continuous on~$(\msM^\pa, \T_\mrma)$.
\end{lemma}

\begin{proof} 
It suffices to show the assertion for~$\hat f^\trid$ with~$\hat f \in \mcC_b(\widehat M)$.
Since~$(\msM^\pa, \T_\mrma)$ is metrizable (see e.g.~\cite[\S2]{EthKur94}), it is enough to check sequential continuity.
Fix~$(\mu_n)_n \subset \msM^\pa$ and~$\mu_\infty \in \msM^\pa$ with~$\T_\mrma$-$\nlim \mu_n = \mu_\infty$.
By Lemma~\ref{l:HomeoMbppaiso}\ref{i:l:HomeoMbppaiso:2}, we can write
\[
\mu_n = \gamma_n\sum_i s_{n,i} \delta_{x_{n,i}}\comma \quad \mu_\infty = \gamma_\infty\sum_i s_{\infty,i} \delta_{x_{\infty,i}}
\]
for~$\mbfx_n, \mbfx_\infty \in \mbfM_\circ$,~$\mbfs_n, \mbfs_\infty \in \mbfT$, and~$\gamma_n,\gamma_\infty \in \R^+$. Let~$S_\infty\eqdef  \set{s_{\infty,i}}_{i}$. 
For every~$p \in S_\infty$, we set~$I_p\eqdef \set{j \in \N : s_{\infty,j} = p}$ and we observe that
\[
\mu_n = \gamma_n\sum_{p \in S_\infty} \sum_{j \in I_p} s_{n,j} \delta_{x_{n,j}}\comma \qquad \mu_\infty = \gamma_\infty\sum_{p \in S_\infty} \sum_{j \in I_p} p \delta_{x_{\infty,j}} \fstop
\]
By the characterization of convergence w.r.t.~$\T_\mrma$ in~\cite[Lem.~2.5(b)]{EthKur94}, we have that
\[
\gamma_n s_{n,i} \xrightarrow{n \to \infty} \gamma_\infty s_{\infty,i} \comma \quad \set{x_{n,j} : j \in I_p } \xrightarrow{n \to \infty} \set{x_{\infty,j} : j \in I_p} \comma \qquad  i \in \N, \, p \in S_\infty\setminus\set{0}  \comma
\]
where the set convergence is meant in the usual Kuratowski sense.
Thus, for every~$p \in S_\infty\setminus\set{0}$ and~$n \in \N$, we can find a permutation~$\sigma_{p,n}$ of~$I_p$ such that
\[
x_{n,\sigma_{p,n}(j)}  \xrightarrow{n \to \infty} x_{\infty,j} \comma \qquad j \in I_p, \, p \in S_\infty\setminus\set{0} \fstop
\]
If~$0\in S_\infty$ (i.e.\ if~$\mu_\infty$ has finitely many atoms), we set~$\sigma_{0,n}\eqdef\mathrm{id}_{I_0}$; no convergence of the corresponding locations is needed, since the respective terms below carry the weight~$s_{\infty,j}=0$.
Setting
\[
r_{n,j} \eqdef s_{n,\sigma_{p,n}(j)} \comma \quad y_{n,j} \eqdef x_{n,\sigma_{p,n}(j)}\comma \qquad j \in I_p, \, p \in S_\infty\comma
\]
we have
\[
\mu_n = \gamma_n \sum_{p \in S_\infty} \sum_{j \in I_p} r_{n,j} \delta_{y_{n,j}}
\]
with
\begin{align*}
&\gamma_nr_{n,j} \xrightarrow{n \to \infty} \gamma_\infty p=\gamma_\infty s_{\infty,j} \comma \qquad &&j \in I_p\comma  p \in S_\infty\comma
\\
&y_{n,j} \xrightarrow{n \to \infty} x_{\infty,j}\comma \qquad &&j \in I_p\comma  p \in S_\infty \setminus \{0\} \fstop
\end{align*}
We compute
\begin{align*}
&\abs{\hat f^\trid (\mu_n) - \hat f^\trid(\mu_\infty)}
\\
&\qquad \le \sum_j \abs{ \gamma_n r_{n,j} \hat f(\gamma_n r_{n,j}, y_{n,j}) - \gamma_\infty s_{\infty,j}\hat f(\gamma_\infty s_{\infty,j}, x_{\infty,j})}
\\
&\qquad \le\sum_j \abs{ \gamma_n r_{n,j} \hat f(\gamma_n r_{n,j}, y_{n,j}) - \gamma_\infty s_{\infty,j}\hat f(\gamma_n r_{n,j}, y_{n,j})} 
\\
&\qquad\qquad +\sum_j \abs{ \gamma_\infty s_{\infty,j} \hat f(\gamma_n r_{n,j}, y_{n,j}) - \gamma_\infty s_{\infty,j} \hat f(\gamma_\infty s_{\infty,j}, x_{\infty,j})}
\\
&\qquad  \le \ttnorm{\hat f}_\infty\sum_j \abs{ \gamma_n r_{n,j} - \gamma_\infty s_{\infty,j}} + \gamma_\infty \sum_j s_{\infty,j} \abs{ \hat f(\gamma_n r_{n,j}, y_{n,j}) - \hat f(\gamma_\infty s_{\infty,j}, x_{\infty,j})} 
\\
&\qquad  = \ttnorm{\hat f}_\infty \sum_i \abs{\gamma_n s_{n,i} -\gamma_\infty s_{\infty,i}} + \gamma_\infty \sum_j s_{\infty,j} \abs{ \hat f(\gamma_n r_{n,j}, y_{n,j}) - \hat f(\gamma_\infty s_{\infty,j}, x_{\infty,j})} \fstop
\end{align*}
As~$n \to \infty$, the first sum vanishes by~\cite[Lem.~2.5(c)]{EthKur94} while the second one vanishes by the dominated convergence theorem with dominating function~$j \mapsto 2\ttnorm{\hat f}_\infty s_{\infty,j}$.
\end{proof}

\subsection{Existence and integrability of gradients and generators}\label{proof:p:grad}

\begin{proof}[Proof of Proposition~\ref{p:grad}]
Formula~\eqref{eq:p:grad:0} is proven in~\cite[Lems.~5.14 and~5.17]{LzDSSod25}. Note that the aforementioned lemmas are stated for a class of cylinder functions containing~$\hCylP{c}{c,0}$ and not~$\hCylP{}{b}$, but the same proofs also work for~$\hCylP{}{b}$, since the derivation of the gradient formulas there is pointwise in~$\mu$ and only uses the smoothness of~$F$ and of the~$\hat f_i$, while the compactness of their supports only enters the integrability of the gradients, discussed below. 
For the second part of the statement, it is enough to observe the following:
\ref{i:p:grad:1} if~$u \in \hCylP{c}{b}$, then it is easy to see that there exists~$R>0$ such that~$(\boldnabla^\sharp u)_\mu=0$ for every~$\mu \in \msM$ with~$\mu M \ge R$, for~$\sharp=\hor, \ver$. Since~$\LP{\theta,\nu}$ assigns finite mass to sets of the form~$\set{\mu \in \msM : \mu M \le c}$,~$c\ge0$ (see~\cite[Lem.~5.1]{LzDSSod25}), we deduce the assertion;
\ref{i:p:grad:2} if~$u \in \hCylP{b}{b}$, then it can be easily checked that, with~$\sharp=\hor, \ver$, we have~$\tnorm{(\boldnabla^\sharp u)_\mu}_{T_\mu^\sharp} \leq p_u(\mu M)$ for every~$\mu\in\msM$, for some non-negative function~$t\mapsto p_u(t)$ depending on the function~$u$ and with polynomial growth as~$t\to\infty$.

Note that the law of~$\mu M$ under~$\GP{\theta,\nu}$ has~density~$\Gam{\theta}$ by~\eqref{eq:Disintegration}.
Since~$\Gam{\theta}$ has exponential decay at infinity, we conclude the assertion.

\end{proof}

\begin{lemma}\label{l:horwp}
Let~$u= F \circ \hat \mbff^\trid\in\hCylP{}{b}$ be as in~\eqref{eq:cylhatA}. Then, for every~$(\mu,x) \in \msM \times M$, the map
\[
M \ni z \mapsto u(\mu+\mu_x\delta_z-\mu_x\delta_x)
\]
admits approximate derivatives of any order at~$x$, and
\begin{equation}\label{eq:hgerexpl}
\begin{aligned}
&\tilde \Delta_z\restr{z=x}  u(\mu+\mu_x\delta_z-\mu_x\delta_x) =
\\ 
&\qquad \mu_x^2\sum_{i,j=0}^k (\partial^2_{ij} F)\tparen{\hat\mbff^\trid(\mu)}\, g_x\tparen{\nabla\hat f_i(\mu_x,x),\nabla\hat f_j(\mu_x,x)} + \mu_x\sum_{i=0}^k (\partial_i F)\tparen{\hat\mbff^\trid(\mu)} \Delta \hat f_i(\mu_x,x) 
 \fstop
\end{aligned}
\end{equation}
If, in addition,~$u \in \hCylP{b}{b,0}$, then
\[
\msM \ni \mu \mapsto \int_M  \frac{\tilde\Delta_z\restr{z=x}  u(\mu+\mu_x\delta_z-\mu_x\delta_x)}{{\mu_x}^2} \car_{\R^+}(\mu_x) \diff \mu(x)
\]
is a well-defined function belonging to~$L^2(\GP{\theta,\nu})$. If moreover~$u \in \hCylP{c}{b,0}$, then the function above belongs also to~$L^2(\LP{\theta,\nu})$.
\end{lemma}
\begin{proof} The first assertion comes from Lemma~\ref{l:local} applied to the measure~$\mu - \mu_x \delta_x \in \msM$ and the point~$(\mu_x,x) \in \widehat M_0$ which satisfies~$(\mu-\mu_x \delta_x)_x=0$. Now assume that~$u \in \hCylP{b}{b,0}$;~\eqref{eq:hgerexpl} shows that, for every~$\mu \in \msM$, the function
\[
M \ni x \mapsto  \tilde\Delta_z\restr{z=x}  u(\mu+\mu_x\delta_z-\mu_x\delta_x)
\]
is Borel and vanishes whenever~$\mu_x < \eps_u \eqdef \sup \ttset{\eps>0 : \hat f_1,\dotsc,\hat f_k \in
\widehat\msA_{b,\eps}}$, which is strictly positive since~$\hat f_1,\dotsc,\hat f_k\in\widehat\msA_{b,0}=
\bigcup_{\eps>0}\widehat\msA_{b,\eps}$ (the summands with~$i=0$ in~\eqref{eq:hgerexpl} vanish, since~$\hat
f_0=\car\otimes\car$). This observation and~\eqref{eq:hgerexpl} also show the existence of a non-negative
function~$t\mapsto p_u(t)$ depending on the function~$u$ and with polynomial growth as~$t\to\infty$ such
that
\[
\left | \frac{\tilde\Delta_z\restr{z=x}  u(\mu+\mu_x\delta_z-\mu_x\delta_x)}{{\mu_x}^2}  \right | \le p_u(\mu M) \comma \qquad (\mu,x) \in \msM \times M \fstop
\]
Recall that the law of~$\mu M$ under~$\GP{\theta,\nu}$ has~density~$\Gam{\theta}$ by~\eqref{eq:Disintegration}.
Since~$\Gam{\theta}$ has exponential decay at infinity, we conclude the second assertion.

The last assertion comes again from~\eqref{eq:hgerexpl}, the compact support of~$F$ and the fact that~$\LP{\theta,\nu}$ gives finite measure to mass-bounded sets, see~\cite[Lem.~5.1]{LzDSSod25}.
\end{proof}

\begin{lemma}\label{l:verwp}Let~$u= F \circ \hat \mbff^\trid\in\hCylP{}{b}$ be as in~\eqref{eq:cylhatA}. Then, for every~$(\mu,x) \in \msM \times M$, the map
\[
\R^+_0 \ni s \mapsto u(\mu+s\delta_x-\mu_x\delta_x)
\]
admits approximate derivatives of any order at~$\mu_x$, and
\begin{equation}\label{eq:vgerexpl}
\begin{aligned}
&\tilde\partial^2_s \restr{s=\mu_x} u(\mu+s\delta_x-\mu_x\delta_x) =
 \\
 &\qquad \sum_{i,j=0}^{k} (\partial^2_{ij} F)\tparen{\hat\mbff^\trid(\mu)} \braket{\hat f_i(\mu_x,x)+\mu_x \partial_s \hat f_i(\mu_x,x)} 
\braket{\hat f_j(\mu_x,x)+\mu_x \partial_s \hat f_j(\mu_x,x)} 
\\
& \qquad + \sum_{i=0}^k (\partial_i F)\tparen{\hat\mbff^\trid(\mu)} \braket{2\partial_s \hat f_i(\mu_x,x)+\mu_x \partial_s^2 \hat f_i(\mu_x,x)} 
 \fstop
\end{aligned}
\end{equation}
If, in addition,~$u \in \hCylP{b}{b}$, then 
\[
\msM \ni \mu \mapsto \int_M\tilde\partial^2_s \restr{s=\mu_x} u(\mu+s\delta_x-\mu_x\delta_x) \diff \mu(x)
\]
is a well-defined function belonging to~$L^2(\GP{\theta,\nu})$. If additionally~$u \in \hCylP{c}{b}$, then the function above belongs also to~$L^2(\LP{\theta,\nu})$.
\end{lemma}
\begin{proof}The first assertion comes from Lemma~\ref{l:local} applied to the measure~$\mu - \mu_x \delta_x \in \msM$ and the point~$(s,x) \in \widehat M_0$ which satisfies~$(\mu-\mu_x \delta_x)_x=0$. Now assume that~$u \in \hCylP{b}{b}$;~\eqref{eq:vgerexpl} shows that, for every~$\mu \in \msM$, the function
\[
M \ni x \mapsto  \tilde \partial^2_s \restr{s=\mu_x} u(\mu+s\delta_x-\mu_x\delta_x)
\]
is Borel, and it also shows the existence of a non-negative function~$t\mapsto p_u(t)$ depending on the function~$u$ and with polynomial growth as~$t\to\infty$ such that
\[
\left | \tilde \partial^2_s \restr{s=\mu_x} u(\mu+s\delta_x-\mu_x\delta_x)  \right | \le p_u(\mu M) \comma \qquad (\mu,x) \in \msM \times M \fstop
\]
Again, recall that the law of~$\mu M$ under~$\GP{\theta,\nu}$ has~density~$\Gam{\theta}$ by~\eqref{eq:Disintegration}.
Since~$\Gam{\theta}$ has exponential decay at infinity, we conclude the second assertion.

The last assertion comes again from~\eqref{eq:vgerexpl}, the compact support of~$F$ and the fact that~$\LP{\theta,\nu}$ gives finite measure to mass-bounded sets, see~\cite[Lem.~5.1]{LzDSSod25}.
\end{proof}

\subsection{Closability}\label{proof:closstand}
The following technical tool is a simple consequence of~\cite[Lem.~I.2.12, p.~21]{MaRoe92} and is used several times in the paper.
\begin{lemma}\label{l:usef}
Let~$\mssm$ be a non-negative,~$\sigma$-finite, Borel measure on~$\msM$,~$(\mcE_0, \dom{\mcE_0})$ be a closed symmetric form in~$L^2(\mssm)$, and~$\sharp=\emp, \hor, \ver$. Let~$u \in L^2(\mssm)$,~$U\in L^2(\msM\to T^\sharp, \mssm)$, and~$(u_n)_n \subset \dom{\mcE_0}$ be such that:
\begin{enumerate}[$(a)$]
\item the gradients~$\boldnabla^\sharp u_n$ exist everywhere on~$\msM$ and~$\boldnabla^{\sharp} u_n \in L^2(\msM\to T^\sharp, \mssm)$, for every~$n \in \N$;
\item the form~$\mcE_0$ computed at $(u_n, u_m)$ coincides with the scalar product of the gradients:
\[
 \mcE_0(u_n, u_m) = \int_\msM \tscalar{ (\boldnabla^\sharp u_n)_\mu}{ (\boldnabla^\sharp u_m)_\mu}_{T^\sharp_\mu} \diff \mssm(\mu) \comma \qquad n,m \in \N \semicolon 
\]
\item\label{l:usef:it:3} $u_n \to u$ in~$L^2(\mssm)$ and 
\[
\int_{\msM} \| \boldnabla^{\sharp} u_n - U \|_{T_\mu^\sharp}^2 \diff \mssm(\mu) \xrightarrow{\ n\to\infty\ } 0 \fstop
\]
\end{enumerate}

Then~$u \in \dom{\mcE_0}$ and
\[
\mcE_0(u) = \int_{\msM} \| U_\mu \|_{T_\mu^\sharp}^2 \diff \mssm(\mu) \fstop 
\]
\end{lemma}
\begin{proof}The given assumptions immediately imply that
\begin{equation}
\sup_n  \mcE_0 (u_n) < \infty \qquad \text{ and } \qquad L^2(\mssm)\text{-}\lim_n u_n=u \fstop 
\end{equation}
By~\cite[Lem.~I.2.12, p.~22]{MaRoe92} we get that~$u \in \dom{\mcE_0}$ and the existence of a subsequence~$(u_{n_k})_k$ of~$(u_n)_n$ such that the sequence of its Cesàro means~$w_n\eqdef \frac{1}{n} \sum_{k=1}^n u_{n_k}$ satisfies~$\mcE_0 (w_n - u) \to 0$ as~$n \to \infty$. This, together with~\ref{l:usef:it:3}, gives that
\[
\mcE_0 (u) \xleftarrow{n\to\infty} \mcE_0(w_n) = \int_{\msM}   \tnorm{\boldnabla^{\sharp} w_n}_{T_\mu^\sharp}^2 \diff \mssm(\mu)  \xrightarrow{n\to\infty} \int_{\msM}   \norm{U_\mu}_{T_\mu^\sharp}^2 \diff \mssm(\mu) \comma
\]
where we have used the bilinearity of~$\mcE_0$ and of the scalar product in~$T_\cdot^\sharp$ to deduce that~$\mcE_0$ coincides with the integral of the squared norm also on~$w_n$.
\end{proof}

\begin{proof}[Proof of Proposition~\ref{prop:restr}]
Let~$u \in \mcA^c$ and let~$( u_n)_n \subseteq \hCylP{c}{c,0}$ be the sequence constructed in the proof of~\cite[Lem.~5.19]{LzDSSod25}; the proof there shows that
\begin{equation}
L^2( \LP{\theta,\nu}) \text{-}\nlim  u_n = u \comma
\end{equation}
and similar calculations show that it also satisfies
\begin{equation}\
 \int_{\msM} \tnorm{ \boldnabla^{\sharp} ( u_n - u) }_{T_\mu^\sharp}^2 \diff \LP{\theta,\nu}(\mu) \to 0  \text{ as } n \to \infty\fstop
\end{equation}
By Lemma~\ref{l:usef}, we deduce that~$u \in \dom{\mcE^{\lm,\sharp}}$ and~$\mcE^{\lm,\sharp}(u) = \widehat \mcE^{\lm,\sharp}(u)$. Since~$u$ was arbitrary, we deduce that~$\mcA^c \subset \dom{\mcE^{\lm,\sharp}}$ and that~$\mcE^{\lm,\sharp}$ coincides with~$\widehat \mcE^{\lm,\sharp}$ on~$\mcA^c$. Since closability is inherited by restrictions, we deduce the closability of~$(\widehat \mcE^{\lm,\sharp}, \mcA^c)$, whose closure is provisionally denoted by~$(\tilde \mcE^{\lm,\sharp}, \dom{\tilde \mcE^{\lm,\sharp}})$. Clearly~$\dom{\tilde \mcE^{\lm,\sharp}} \subseteq \dom{\mcE^{\lm,\sharp}}$ and~$\mcE^{\lm,\sharp} = \tilde \mcE^{\lm,\sharp}$ on~$\dom{\tilde \mcE^{\lm,\sharp}}$.
To conclude the proof, it is therefore sufficient to show the reverse inclusion, which will follow from the inclusion~$\hCylP{c}{c,0} \subseteq \dom{\tilde \mcE^{\lm,\sharp}}$.
The latter holds by adapting the proofs of~\cite[Lems.~A.19 and~A.20]{LzDS22}, as we now show.

\medskip

Given~$R>0$,~$k \in \N \comma F \in \mcC^\infty(\R^{k+1})$, $\seq{\rho_i}_{1 \le i \le k} \subset \mcC^\infty(\R^+_0)$, $\seq{f_i}_{1 \le i \le k} \subset \mcC^\infty(M)$, and~$\seq{g_i}_{1 \le i \le k} \subset \mcC^\infty(M\times M)^+$ such that
\begin{equation}\label{eq:cpcspt}
F(t_0, t_1, \dots, t_k)=0 \comma \qquad (t_0, t_1, \dots, t_k) \in \R^{k+1} \comma t_0 \ge R \comma
\end{equation}
set
\[
u_i(\mu) \eqdef \int_M f_i(x) \rho_i \paren{\int_M g_i(x,y) \diff \mu(y)} \diff \mu(x) \comma \quad \mu \in \msM \comma i=1, \dots, k \fstop
\]
Further define a function~$u\colon \msM\to\R$ by
\begin{equation}\label{eq:ugen}
u \eqdef F \circ ( \car^\star, u_1, \dots, u_k) \fstop
\end{equation}

\paragraph{Claim 1: $u \in \dom{\tilde \mcE^{\lm,\sharp}}$}
For~$u$ as in~\eqref{eq:ugen}, we have~$u \in \dom{\tilde \mcE^{\lm,\sharp}}$ and
\[
\tilde \mcE^{\lm,\sharp}(u) = \int_{\msM} \| \boldnabla^{\sharp} u \|_{T_\mu^\sharp}^2 \diff \LP{\theta,\nu}(\mu) \fstop
\]
First, if the~$\rho_i$ are monomials on~$[0,\infty)$ and the~$g_i$ are of the form~$\sum_{\ell=1}^{N_i} a^\ell_i\otimes b^\ell_i$ for~$a^\ell_i, b^\ell_i \in \mcC^\infty(M)^+$, $N_i \in \N$, $i=1, \dots, k$, one actually has~$u \in \mcA^c$ so that Claim~1 follows. Then, if the~$\rho_i$ are polynomials on~$[0,\infty)$ and the~$g_i$ are again of the form~$\sum_{\ell=1}^{N_i} a^\ell_i\otimes b^\ell_i$ for~$a^\ell_i, b^\ell_i \in \mcC^\infty(M)^+$, $N_i \in \N$, $i=1, \dots, k$, $u$ is again of the previous form, with~$F$ replaced by its composition with a linear map (which still satisfies~\eqref{eq:cpcspt}) and each~$u_i$ replaced by the functions corresponding to the monomials of~$\rho_i$, so that Claim~1 follows as before.
Claim~1 for~$u$ as in~\eqref{eq:ugen} is then achieved using Lemma~\ref{l:usef} and appropriate approximations of the general~$\rho_i$ and~$g_i$ with sequences of the simpler form discussed above; the only difference w.r.t.~the proof of~\cite[Lem.~A.19]{LzDS22} is that the approximation of~$\rho_i$ with polynomials has to hold in~$\mcC^1$ on the compact set~$[0, RG]$, where~$G>0$ is a uniform bound for the~$\mcC^1(M\times M)$-norms of the~$g_i$'s and their approximations.

\paragraph{Claim 2: $ \hCylP{c}{c,0}\subset \dom{\tilde{\mcE}^{\lm,\sharp}}$ }
Let~$u \in \hCylP{c}{c,0}$.
Arguing as in the approximation part of Claim~1, note first that it suffices to show Claim~2 for~$u\eqdef F\circ \hat\mbff^\trid$ with~$F\in \mcC_{c}^\infty(\R^{k+1})$,~$k\in \N_0$,~$\hat f_0=\car\otimes\car$, and~$\hat f_i = \rho_i \otimes f_i$ with~$f_i \in \mcC^\infty(M)$ and~$\rho_i \in \mcC_c^\infty(\R^+_0)$ with~$\supp(\rho_i) \subset (0,\infty)$, for~$i=1, \dots, k$.
Claim~2 for such a simpler form of~$u$ can be again obtained using~Lemma~\ref{l:usef} and the result of Claim~1, approximating~$\hat f_i^\star$ with 
\[
u_i^n(\mu) \eqdef \int_M f_i(x) \rho_i \braket{\int_M g^n(x,y) \diff \mu(y)} \diff \mu(x) \comma \quad \mu \in \msM \comma i=1, \dots, k \comma \, n \in \N \comma
\]
where~$(g^n)_n \subset \mcC^\infty(M \times M)^+$ is a sequence as in the proof of~\cite[Lem.~A.20]{LzDS22}, which exists since~$d\geq 2$.
Also here the estimates rely on the Mecke identity~\eqref{eq:MeckeLebesgue} for the multiplicative infinite-dimensional Lebesgue measure and, crucially, on the fact that~$F$ is compactly supported and~$\LP{\theta, \nu}$ is finite on mass-bounded sets by~\cite[Lem.~5.1]{LzDSSod25}.
\end{proof}

\subsection{Identification}\label{proof:ident}

\begin{proof}[Proof of Theorem~\ref{t:Main}]
We divide the proof into several steps.

\paragraph{\ref{i:t:Main:3} Regularity}
By Proposition~\ref{prop:restr}, we already know that~$\Cyl{c}{}$ is~$\mcE^{\lm, \sharp}_1$-dense in~$\dom{\mcE^{\lm,\sharp}}$ and it remains to show that it is uniformly dense in~$\Cc(\msM,\T_\mrmn)$.
Since~$M$ is compact,~$(\msM,\T_\mrmn)$ is locally compact by Prokhorov's theorem.
The measure~$\LP{\theta,\nu}$ is Radon (see~\mbox{\cite[Rmk.~2.2]{LzDSSod25}}), and it has full $\T_\mrmn$-support by Corollary~\mbox{\ref{c:Support}}.

Since mass-bounded sets in~$\msM$ are $\T_\mrmn$-compact by Prokhorov's theorem, functions in~$\Cyl{c}{}$ are ($\T_\mrmn$-continuous and) compactly supported.
Since~$\Cyl{c}{}$ is a point-separating sub-algebra of~$\Cc(\msM,\T_\mrmn)$ and for every~$\mu \in \msM$ there exists~$u \in \Cyl{c}{}$ such that~$u(\mu) \ne 0$, it is uniformly dense in~$\Cc(\msM,\T_\mrmn)$ by the Stone--Weierstra\ss\ theorem.

\medskip

Since~$(\mcE^{\lm,\sharp},\dom{\mcE^{\lm,\sharp}})$ is a regular Dirichlet form on the locally compact Polish space~$(\msM,\T_\mrmn)$, the measure~$\LP{\theta,\nu}$ is Radon (see~\cite[Rmk.~2.2]{LzDSSod25}), and it has full $\T_\mrmn$-support by Corollary~\ref{c:Support}, the definition of ‘strong locality’ in the sense of~\cite{FukOshTak11} adopted here is equivalent to the definition of ‘locality’ in the sense of~\cite{BouHir91}, as noted in~\cite[p. 78]{tElRobSikZhu06}, so we can and will make use of these notions interchangeably.

\paragraph{\ref{i:t:Main:1} Conservativeness and strong locality} 
Since~$\Cyl{c}{}$ is~$\mcE^{\lm, \sharp}_1$-dense in~$\dom{\mcE^{\lm,\sharp}}$ by Proposition~\ref{prop:restr}, it suffices to verify strong locality on~$\Cyl{c}{}$, by e.g.~\cite[Rmk.~I.5.1.5, p.~31]{BouHir91}. 
Strong locality for~$(\mcE^{\lm,\sharp},\Cyl{c}{})$ follows from the chain rule for~$\boldnabla^\sharp$ on~$\Cyl{c}{}$. 
We show that~$(\mcE^{\lm,\sharp},\dom{\mcE^{\lm,\sharp}})$ is conservative for every~$\theta>0$ using the conservativeness criterion~\cite[Thm.~1.6.6, p.~63]{FukOshTak11}: we construct a sequence~$\seq{u_n}_n\subset\dom{\mcE^{\lm,\sharp}}$ such that
\begin{equation}\label{eq:crit1}
0 \le u_n \le 1 \comma \qquad u_n \uparrow_n\car\comma
\end{equation}
and
\begin{equation}\label{eq:crit2}
\lim_n \mcE^{\lm,\sharp}(u_n,v) =0 \comma \qquad v \in \dom{\mcE^{\lm,\sharp}} \cap L^1(\LP{\theta,\nu}) \fstop
\end{equation}
Fix~$\chi\in\mcC^\infty_c\ttparen{\R_0^+}$ with~$0\le\chi\le1$, non-increasing,~$\chi\equiv1$ on~$[0,1]$ and~$\chi\equiv0$ on~$[2,\infty)$, and set
\begin{equation}\label{eq:ConservativeCutoff}
u_n\eqdef \chi_n\circ\car^\trid \comma \qquad \chi_n(\emparg )\eqdef\chi(\emparg/n) \comma \qquad n\in\N\fstop
\end{equation}
Then~$\seq{u_n}_n\subset\Cyl{c}{}\subset\dom{\mcE^{\lm,\sharp}}$ by Proposition~\ref{prop:restr}, $0\le u_n\le1$, and~$u_n\nearrow_n\car$ pointwise on~$\msM$, so that~\eqref{eq:crit1} is satisfied. 
Let now~$v \in \Cyl{c}{}$; we compute
\begin{align*}
\tfrac{1}{4}\mcE^{\lm}(u_n,v) &= \mcE^{\lm, \ver}(u_n,v) = \int_\msM \tscalar{(\boldnabla^\ver u_n)_\mu}{(\boldnabla^\ver v)_\mu}_{T^\ver_\mu} \diff \LP{\theta,\nu}(\mu)
\\
&= \int_\msM \chi_n'(\mu M) \int_M (\boldnabla^\ver v)_\mu \diff \mu \diff \LP{\theta,\nu}(\mu)
\\
&=  \int_\msM \chi_n'(\mu M) \diff_t\restr{t=0} v(e^t \mu) \diff \LP{\theta,\nu}(\mu)
\\
&= \int_\msM \braket{ \diff_t\restr{t=0} \braket{\chi_n'(e^t \mu M)\, v(e^t \mu)} -v(\mu)  \diff_t\restr{t=0} \chi'_n(e^t \mu M)} \diff \LP{\theta,\nu}(\mu)
\\
&= \diff_t\restr{t=0} \int_\msM \chi_n'(e^t \mu M)\, v(e^t \mu) \diff \LP{\theta,\nu}(\mu) - \int_\msM v(\mu) \chi_n''(\mu M)\, \mu M \diff \LP{\theta,\nu}(\mu)
\\
&= \diff_t\restr{t=0} \int_\msM \braket{v \chi'_n \circ \car^\trid  } \diff (e^t\emparg)_\pfwd\LP{\theta,\nu} - \int_\msM \braket{ v \car^\trid\cdot \chi_n''\circ\car^\trid}\diff \LP{\theta,\nu}
\\
&= \diff_t\restr{t=0} e^{-\theta t} \int_\msM \braket{v \chi'_n \circ \car^\trid  }\diff \LP{\theta,\nu} -\int_\msM \braket{ v \car^\trid\cdot \chi_n''\circ\car^\trid}\diff \LP{\theta,\nu}
\\
&= - \int_\msM v \braket{\theta \chi'_n \circ \car^\trid +\car^\trid\cdot \chi_n''\circ\car^\trid }\diff \LP{\theta,\nu} \comma
\end{align*}
where we have used: Proposition~\ref{prop:restr} to compute~$\mcE^{\lm, \ver}$ on cylinder functions; formula~\eqref{eq:p:grad:0} to compute gradients; the definition of vertical gradient and the product rule for the derivative; the dominated convergence theorem and the fact that~$v \chi_n' \circ \car^\trid $ is compactly supported and the map~$[-1, 1] \ni r \mapsto (v \chi_n' \circ \car^\trid )(e^r \mu)$ is Lipschitz, uniformly w.r.t.~$\mu$ varying in a compact set, to exchange integral and differentiation; the projective invariance of~$\LP{\theta, \nu}$ under multiplication in~\cite[Prop.~1.4(ii)]{LzDSSod25} to compute~$(e^t\emparg)_\pfwd \LP{\theta,\nu}$. All in all, we have shown that 
\[
\tfrac{1}{4}\mcE^{\lm}(u_n,v) = \mcE^{\lm,\ver}(u_n,v)=-\int_\msM v\,h_n\diff\LP{\theta,\nu}\comma \qquad
h_n\eqdef \car^\trid\cdot \chi_n''\circ \car^\trid+\theta\,\chi_n'\circ \car^\trid\fstop
\]
Since~$h_n$ is bounded and supported in~$\set{n\le\car^\trid\le 2n}$, which has finite~$\LP{\theta,\nu}$-measure by~\cite[Lem.~5.1]{LzDSSod25}, we have~$h_n\in L^2(\LP{\theta,\nu})$.
Since $\Cyl{c}{}$ is~$\mcE^{\lm, \sharp}_1$-dense in~$\dom{\mcE^{\lm,\sharp}}$ by Proposition~\ref{prop:restr}, the identity above shows that
\begin{equation}\label{eq:genun}
\tfrac{1}{4} \mcL^{\lm}u_n = \mcL^{\lm,\ver}u_n = h_n \comma \qquad \mcL^{\lm, \hor} u_n =0 \fstop
\end{equation}

The identity~$\mcL^{\lm,\hor}u_n=0$ in~\eqref{eq:genun} concludes the proof for~$\sharp=\hor$.
As for~$\sharp=\emp,\ver$,
recalling that~$\chi'$ and~$\chi''$ are supported in~$[1,2]$, we obtain

\begin{equation}\label{eq:UniformGeneratorBound}
\norm{\mcL^{\lm,\ver}u_n}_{L^\infty(\LP{\theta,\nu})} \leq \norm{\mcL^{\lm}u_n}_{L^\infty(\LP{\theta,\nu})}\le \frac{4\tparen{2\norm{\chi''}_\infty+\theta\norm{\chi'}_\infty}}{n}\xrightarrow{\ n\to\infty\ }0 \fstop
\end{equation}
Finally, H\"older's inequality gives 
\begin{equation}\label{eq:ConservativenessCriterion}
\abs{\mcE^{\lm,\sharp}(u_n,v)}=\abs{\int_\msM v\,\mcL^{\lm,\sharp}u_n\diff\LP{\theta,\nu}}\leq \norm{\mcL^{\lm,\sharp}u_n}_{L^\infty(\LP{\theta,\nu})}\norm{v}_{L^1(\LP{\theta,\nu})}\xrightarrow{\ n\to\infty\ }0
\end{equation}
for every~$v\in\dom{\mcE^{\lm,\sharp}}\cap L^1(\LP{\theta,\nu})$. This shows~\eqref{eq:crit2}.

\paragraph{\ref{i:t:Main:2} Recurrence of~$(\mcE^{\lm,\hor},\dom{\mcE^{\lm,\hor}})$} 
We verify the assumptions in \cite[Thm.~1.6.3, p.~58]{FukOshTak11}.
Let~$\seq{\chi_n}_n\subset \Cc^\infty(\R^+_0)$ be a sequence of functions with~$0\leq \chi_n\uparrow \car$ on~$\R^+_0$, and set~$u_n\eqdef \chi_n\circ\car^\trid$.
Note that~$\seq{u_n}_n\subset \Cyl{c}{}\subset \dom{\mcE^{\lm,\hor}}$ by Proposition~\ref{prop:restr}, and~$u_n\uparrow \car$ pointwise on~$\msM$ as~$n\to\infty$.
Since~$u_n(\mu)=\chi_n(\mu M)$ does not depend on the simplicial part of~$\mu$, it is readily verified that~$\boldnabla^\hor u_n\equiv 0$, thus~$\mcE^{\lm,\hor}(u_n)=0$, for every~$n$, which verifies the assumptions in~\cite[Thm.~1.6.3(ii)]{FukOshTak11}.

\paragraph{\ref{i:t:Main:2} Recurrence of~$(\mcE^{\lm,\ver},\dom{\mcE^{\lm,\ver}})$ when~$\theta\in (0,1]$} Since~$\Cyl{c}{}$ is~$\mcE^{\lm, \sharp}_1$-dense in~$\dom{\mcE^{\lm,\sharp}}$ for both~$\sharp=\ver,\emp$ 
by Proposition~\ref{prop:restr} and~$\mcE^{\lm}$ dominates~$\mcE^{\lm, \ver}$ there, we get the inclusion~$\dom{\mcE^{\lm}} \subset \dom{\mcE^{\lm, \ver}}$, with~$4\mcE^{\lm,\ver}\le\mcE^\lm$ on~$\dom{\mcE^\lm}$. Hence, by~\cite[Thm.~1.6.3]{FukOshTak11}, a sequence witnessing the recurrence of~$(\mcE^{\lm},\dom{\mcE^{\lm}})$, stated in~\cite[Thm.~5.20]{LzDSSod25}, also witnesses that of~$(\mcE^{\lm,\ver},\dom{\mcE^{\lm,\ver}})$ for~$\theta \in (0,1]$.

\paragraph{\ref{i:t:Main:2} Transience of~$(\mcE^{\lm,\ver},\dom{\mcE^{\lm,\ver}})$ when~$\theta\in (1,\infty)$} 
We verify the definition of transience for~$(\mcE^{\lm,\ver},\dom{\mcE^{\lm,\ver}})$ in~\cite[Eqn.~(1.5.6), p.~40]{FukOshTak11}.
Since~$\theta\in (1,\infty)$, (the proof of)~\cite[Lemmas~5.29 and~A.4]{LzDSSod25} shows the existence of~$g\in L^1\cap L^\infty(\LP{\theta,\nu})$ with~$g>0$ $\LP{\theta,\nu}$-a.e.\ such that
\[
\int u\, g \diff \LP{\theta,\nu} 
\leq 2\, \mcE^{\lm,\ver}(u)^{1/2} \comma \qquad u\in  \dom{\mcE^\lm}^+\supset(\Cyl{c}{})^+\comma
\]
where the inequality follows from~\cite[Lem.~5.22]{LzDSSod25}.

Let now~$u\in\dom{\mcE^{\lm,\ver}}$ and let~$\seq{u_n}_n\subset\Cyl{c}{}$ converge to~$u$ in~$\mcE^{\lm,\ver}_1$-norm, by Proposition~\ref{prop:restr}. Then~$\abs{u_n}\in\dom{\mcE^\lm}^+$ and~$\mcE^{\lm,\ver}(\abs{u_n})\leq\mcE^{\lm,\ver}(u_n)$, so that~$\int\abs{u_n}\,g\diff\LP{\theta,\nu}\le 2\,\mcE^{\lm,\ver}(u_n)^{1/2}$.
Since~$g\in L^1\cap L^\infty(\LP{\theta,\nu})\subset L^2(\LP{\theta,\nu})$ and~$u_n\to u$ in~$L^2(\LP{\theta,\nu})$, letting~$n\to\infty$ gives~$\int\abs{u}\,g\diff\LP{\theta,\nu}\le 2\,\mcE^{\lm,\ver}(u)^{1/2}$ for every~$u\in\dom{\mcE^{\lm,\ver}}$.
Thus, the function~$g/2$ witnesses that~$(\mcE^{\lm,\ver},\dom{\mcE^{\lm,\ver}})$ is transient.

\medskip

\ref{i:t:Main:4} follows from the standard theory of regular Dirichlet forms.
Indeed, by~\ref{i:t:Main:3}, $(\mcE^{\lm,\sharp}, \dom{\mcE^{\lm,\sharp}})$ is a $\T_\mrmn$-regular Dirichlet form on~$L^2(\LP{\theta,\nu})$, so that, for the existence of a~$\LP{\theta, \nu}$-symmetric Hunt process properly associated with it, it suffices to apply~\cite[Thm.~7.2.1]{FukOshTak11}. Since, by~\ref{i:t:Main:1}, $(\mcE^{\lm,\sharp}, \dom{\mcE^{\lm,\sharp}})$ is also strongly local, the process is a diffusion by~\cite[Thm.~7.2.2]{FukOshTak11}. 
The recurrence/transience of the process is by definition the same property for the associated form, and thus follows from~\ref{i:t:Main:2}.
\end{proof}

\section*{Acknowledgments}
We are grateful to Fabian Rupp for supporting LDS's visit to the University of Vienna through the Austrian Science Fund (FWF) project \href{https://doi.org/10.55776/ESP557}{{10.55776/ESP5578}}.  We also thank François-Xavier Vialard for fruitful discussions related to this work.

LDS gratefully acknowledges funding from the Austrian Science Fund (FWF) project \href{https://doi.org/10.55776/ESP208}{{10.55776/ESP208}}; and from PRIN Department of Excellence MatMod@TOV (CUP: E83C23000330006).
Part of this research has been carried out while LDS was a guest of the IRIMAS of the University of Upper Alsace (Mulhouse).
He is grateful to his host Nicolas Juillet and to the IRIMAS for their very kind hospitality.
He gratefully acknowledges funding for his stay by the CNRS Postes Rouges funding scheme.

The research of GES was supported by the Austrian Science Fund (FWF) through the project \href{https://www.doi.org/10.55776/F100800}{10.55776/F100800}.

For open-access purposes, the authors have applied a CC BY public copyright license to any author-accepted manuscript version arising from this submission.

\medskip

\textbf{Declaration of Generative AI in Scientific Writing. } During the preparation of this work, the authors used AI tools to assist in drafting initial text for routine technical descriptions and to perform language editing and stylistic revisions. All AI-generated content was thoroughly reviewed, verified, and refined by the authors, who retain full responsibility for the scientific accuracy, integrity, and final content of the manuscript.


\begin{thebibliography}{10}

\bibitem{AlbKonRoe98}
S.~Albeverio, Y.~G. Kondratiev, and M.~R\"ockner.
\newblock Analysis and geometry on configuration spaces.
\newblock {\em J. Funct. Anal.}, 154(2):444--500, 1998.
\newblock \href {https://doi.org/10.1006/jfan.1997.3183}
  {\path{doi:10.1006/jfan.1997.3183}}.

\bibitem{AlbRoe95}
S.~Albeverio and M.~R{\"o}ckner.
\newblock Dirichlet form methods for uniqueness of martingale problems and
  applications.
\newblock In M.~C. Cranston and M.~A. Pinsky, editors, {\em Stochastic Analysis
  ({I}thaca, {NY}, 1993)}, volume~57 of {\em Proc. Sympos. Pure Math.}, pages
  513--528. Amer. Math. Soc., Providence, RI, 1995.

\bibitem{BouHir91}
N.~Bouleau and F.~Hirsch.
\newblock {\em Dirichlet forms and analysis on {W}iener space}, volume~14 of
  {\em De Gruyter Studies in Mathematics}.
\newblock Walter de Gruyter \& Co., Berlin, 1991.
\newblock \href {https://doi.org/10.1515/9783110858389}
  {\path{doi:10.1515/9783110858389}}.

\bibitem{Bre73}
H.~Br\'ezis.
\newblock {\em Op\'erateurs maximaux monotones et semi-groupes de contractions
  dans les espaces de {H}ilbert}, volume~5 of {\em North-Holland Mathematics
  Studies}.
\newblock North-Holland Publishing Co., Amsterdam-London; American Elsevier
  Publishing Co., Inc., New York, 1973.
\newblock Notas de Matem\'atica, No. 50. [Mathematical Notes].

\bibitem{Bre11}
H.~Br{\'{e}}zis.
\newblock {\em {Functional Analysis, Sobolev Spaces and Partial Differential
  Equations}}.
\newblock {Universitext}. {Springer-Verlag New York}, 2011.
\newblock \href {https://doi.org/10.1007/978-0-387-70914-7}
  {\path{doi:10.1007/978-0-387-70914-7}}.

\bibitem{ChiPeySchVia16}
L.~Chizat, G.~Peyr{\'{e}}, B.~Schmitzer, and F.-X. Vialard.
\newblock {An Interpolating Distance Between Optimal Transport and Fisher--Rao
  Metrics}.
\newblock {\em {Found.\ Comput.\ Math.}}, 18(1):1--44, October 2018.
\newblock \href {https://doi.org/10.1007/s10208-016-9331-y}
  {\path{doi:10.1007/s10208-016-9331-y}}.

\bibitem{ConKonLyt16}
D.~Conache, {\relax Yu}.~G. Kondratiev, and E.~W. Lytvynov.
\newblock {Equilibrium Diffusion on the Cone of Discrete Radon Measures}.
\newblock {\em {Potential Anal.}}, 44:71--90, 2016.
\newblock \href {https://doi.org/10.1007/s11118-015-9499-9}
  {\path{doi:10.1007/s11118-015-9499-9}}.

\bibitem{DaPZab14}
G.~Da~Prato and J.~Zabczyk.
\newblock {\em Stochastic equations in infinite dimensions}, volume 152 of {\em
  Encyclopedia of Mathematics and its Applications}.
\newblock Cambridge University Press, Cambridge, second edition, 2014.
\newblock \href {https://doi.org/10.1017/CBO9781107295513}
  {\path{doi:10.1017/CBO9781107295513}}.

\bibitem{Daw93}
D.~A. Dawson.
\newblock Measure-valued {M}arkov processes.
\newblock In {\em \'{E}cole d'\'{E}t\'{e} de {P}robabilit\'{e}s de
  {S}aint-{F}lour {XXI}---1991}, volume 1541 of {\em Lecture Notes in Math.},
  pages 1--260. Springer, Berlin, 1993.
\newblock \href {https://doi.org/10.1007/BFb0084190}
  {\path{doi:10.1007/BFb0084190}}.

\bibitem{DePSodTam25}
N.~De~Ponti, G.~E. Sodini, and L.~Tamanini.
\newblock The infimal convolution structure of the {H}ellinger--{K}antorovich
  distance, 2025.
\newblock \href {https://arxiv.org/abs/2503.12939} {\path{arXiv:2503.12939}}.

\bibitem{Dea96}
D.~S. Dean.
\newblock Langevin equation for the density of a system of interacting
  {L}angevin processes.
\newblock {\em J. Phys. A}, 29(24):L613--L617, 1996.
\newblock \href {https://doi.org/10.1088/0305-4470/29/24/001}
  {\path{doi:10.1088/0305-4470/29/24/001}}.

\bibitem{LzDS19a}
L.~Dello~Schiavo.
\newblock {Characteristic functionals of Dirichlet measures}.
\newblock {\em {Electron.\ J.\ Probab.}}, 24(115):1--38, 2019.
\newblock \href {https://doi.org/10.1214/19-EJP371}
  {\path{doi:10.1214/19-EJP371}}.

\bibitem{LzDS22}
L.~Dello~Schiavo.
\newblock The {D}irichlet-{F}erguson diffusion on the space of probability
  measures over a closed {R}iemannian manifold.
\newblock {\em Ann. Probab.}, 50(2):591--648, 2022.
\newblock \href {https://doi.org/10.1214/21-aop1541}
  {\path{doi:10.1214/21-aop1541}}.

\bibitem{LzDS25}
L.~Dello~Schiavo.
\newblock {M}assive {P}article {S}ystems, {W}asserstein {B}rownian {M}otions,
  and the {D}ean--{K}awasaki {E}quation, 2025.
\newblock \href {https://arxiv.org/abs/2411.14936} {\path{arXiv:2411.14936}}.

\bibitem{LzDSLyt17}
L.~Dello~Schiavo and E.~Lytvynov.
\newblock A {M}ecke-type characterization of the {D}irichlet-{F}erguson
  measure.
\newblock {\em Electron. Commun. Probab.}, 28:Paper No. 21, 12, 2023.
\newblock \href {https://doi.org/10.1214/23-ecp528}
  {\path{doi:10.1214/23-ecp528}}.

\bibitem{LzDSSod25}
L.~Dello~Schiavo and G.~E. Sodini.
\newblock The {H}ellinger--{K}antorovich metric measure geometry on spaces of
  measures, 2025.
\newblock \href {https://arxiv.org/abs/2503.07802} {\path{arXiv:2503.07802}}.

\bibitem{LzDSSuz22a}
L.~Dello~Schiavo and K.~Suzuki.
\newblock {Configuration Spaces over Singular Spaces II -- Curvature}, 2022.
\newblock \href {https://arxiv.org/abs/2205.01379} {\path{arXiv:2205.01379}}.

\bibitem{Ebe96}
A.~Eberle.
\newblock Girsanov-type transformations of local {D}irichlet forms: an analytic
  approach.
\newblock {\em Osaka J. Math.}, 33(2):497--531, 1996.
\newblock URL: \url{http://projecteuclid.org/euclid.ojm/1200786925}.

\bibitem{Eth00}
A.~M. Etheridge.
\newblock {\em An introduction to superprocesses}, volume~20 of {\em University
  Lecture Series}.
\newblock American Mathematical Society, Providence, RI, 2000.
\newblock \href {https://doi.org/10.1090/ulect/020}
  {\path{doi:10.1090/ulect/020}}.

\bibitem{EthKur94}
S.~N. Ethier and T.~G. Kurtz.
\newblock Convergence to {F}leming--{V}iot processes in the weak atomic
  topology.
\newblock {\em Stochastic Process. Appl.}, 54(1):1--27, 1994.
\newblock \href {https://doi.org/10.1016/0304-4149(94)00006-9}
  {\path{doi:10.1016/0304-4149(94)00006-9}}.

\bibitem{EthKur05}
S.~N. Ethier and T.~G. Kurtz.
\newblock {\em {Markov Processes: Characterization and Convergence}}.
\newblock {Wiley Series in Probability and Statistics}. Wiley-Interscience,
  Hoboken, NJ, 2005.
\newblock Reprint of the 1986 original.

\bibitem{Fen10}
S.~Feng.
\newblock {\em {The Poisson--Dirichlet Distribution and Related Topics}}.
\newblock {Probability and its Applications}. Springer Berlin Heidelberg,
  Berlin, Heidelberg, 2010.
\newblock \href {https://doi.org/10.1007/978-3-642-11194-5}
  {\path{doi:10.1007/978-3-642-11194-5}}.

\bibitem{Fer73}
T.~S. Ferguson.
\newblock {A Bayesian analysis of some nonparametric problems}.
\newblock {\em {Ann.\ Statist.}}, 1:{209--230}, 1973.
\newblock \href {https://doi.org/10.1214/aos/1176342360}
  {\path{doi:10.1214/aos/1176342360}}.

\bibitem{ForSavSod23}
M.~Fornasier, G.~Savar{\'e}, and G.~E. Sodini.
\newblock Density of subalgebras of {L}ipschitz functions in metric {S}obolev
  spaces and applications to {W}asserstein {S}obolev spaces.
\newblock {\em J. Funct. Anal.}, 285(11):Paper No. 110153, 2023.
\newblock \href {https://doi.org/10.1016/j.jfa.2023.110153}
  {\path{doi:10.1016/j.jfa.2023.110153}}.

\bibitem{FukOshTak11}
M.~Fukushima, Y.~Oshima, and M.~Takeda.
\newblock {\em Dirichlet forms and symmetric {M}arkov processes}, volume~19 of
  {\em De Gruyter Studies in Mathematics}.
\newblock Walter de Gruyter \& Co., Berlin, extended edition, 2011.

\bibitem{GalGheVia25}
T.~Gallou{\"{e}}t, R.~Ghezzi, and F.-X. Vialard.
\newblock {Regularity theory and geometry of unbalanced optimal transport}.
\newblock {\em {J.\ Funct.\ Anal.}}, 289(7):Paper No.~111042, 2025.
\newblock \href {https://doi.org/10.1016/j.jfa.2025.111042}
  {\path{doi:10.1016/j.jfa.2025.111042}}.

\bibitem{GalNatVia20}
T.~Gallou{\"{e}}t, A.~Natale, and F.-X. Vialard.
\newblock {Generalized Compressible Flows and Solutions of the
  $H(\mathrm{div})$ Geodesic Problem}.
\newblock {\em {Arch.\ Rational Mech.\ Anal.}}, 235(3):1707--1762, 2020.
\newblock \href {https://doi.org/10.1007/s00205-019-01453-x}
  {\path{doi:10.1007/s00205-019-01453-x}}.

\bibitem{GalVia17}
T.~Gallou{\"{e}}t and F.-X. Vialard.
\newblock {The Camassa--Holm equation as an incompressible Euler equation: A
  geometric point of view}.
\newblock {\em {J.\ Differ.\ Equat.}}, 264(7):4199--4234, 2018.
\newblock \href {https://doi.org/10.1016/j.jde.2017.12.008}
  {\path{doi:10.1016/j.jde.2017.12.008}}.

\bibitem{Gri05}
A.~Grigor'yan.
\newblock Heat kernels on weighted manifolds and applications.
\newblock In {\em The ubiquitous heat kernel}, volume 398 of {\em Contemp.
  Math.}, pages 93--191. Amer. Math. Soc., Providence, RI, 2006.
\newblock \href {https://doi.org/10.1090/conm/398/07486}
  {\path{doi:10.1090/conm/398/07486}}.

\bibitem{Gri09}
A.~Grigor'yan.
\newblock {\em {Heat Kernel and Analysis on Manifolds}}, volume~47 of {\em
  {AMS/IP Studies in Advanced Mathematics}}.
\newblock {American Mathematical Society, Providence, RI; International Press,
  Boston, MA}, 2009.

\bibitem{HagKonLytVer16}
D.~Hagedorn, {\relax Yu}.~G. Kondratiev, E.~W. Lytvynov, and A.~M. Vershik.
\newblock {Laplace operators in gamma analysis}.
\newblock In C.~Bernido, M.~V. Carpio-Bernido, M.~Grothaus, T.~Kuna, M.~J.
  Oliveira, and J.~L. da~Silva, editors, {\em {Stochastic and Infinite
  Dimensional Analysis}}, {Trends in Mathematics}, pages 119--147.
  {Birkh{\"{a}}user}, 2016.

\bibitem{HagKonPasRoe13}
D.~Hagedorn, {\relax Yu}.~G. Kondratiev, T.~Pasurek, and M.~R{\"{o}}ckner.
\newblock {Gibbs states over the cone of discrete measures}.
\newblock {\em {J.~Funct.\ Anal.}}, 264(11):2550--2583, June 2013.

\bibitem{Kaw94}
K.~Kawasaki.
\newblock Stochastic model of slow dynamics in supercooled liquids and dense
  colloidal suspensions.
\newblock {\em Phys. A}, 208(1):35--64, 1994.
\newblock \href {https://doi.org/10.1016/0378-4371(94)90533-9}
  {\path{doi:10.1016/0378-4371(94)90533-9}}.

\bibitem{KheLenMisPre13}
B.~Khesin, J.~Lenells, G.~Misio{\l}ek, and S.~C. Preston.
\newblock Geometry of diffeomorphism groups, complete integrability and
  geometric statistics.
\newblock {\em {Geom.\ Funct.\ Anal.}}, 23(1):334--366, 2013.
\newblock \href {https://doi.org/10.1007/s00039-013-0210-2}
  {\path{doi:10.1007/s00039-013-0210-2}}.

\bibitem{KheMisMod19}
B.~Khesin, G.~Misio{\l}ek, and K.~Modin.
\newblock {Geometry of the Madelung transform}.
\newblock {\em {Arch.\ Rational Mech.\ Anal.}}, 234(2):549--573, 2019.
\newblock \href {https://doi.org/10.1007/s00205-019-01397-2}
  {\path{doi:10.1007/s00205-019-01397-2}}.

\bibitem{KheMisMod21}
B.~Khesin, G.~Misio{\l}ek, and K.~Modin.
\newblock {Geometric hydrodynamics and infinite-dimensional Newton's
  equations}.
\newblock {\em {Bull.\ Amer.\ Math.\ Soc.}}, 58(3):377--442, 2021.
\newblock \href {https://doi.org/10.1090/bull/1728}
  {\path{doi:10.1090/bull/1728}}.

\bibitem{KheModVol24}
B.~Khesin, K.~Modin, and L.~Volk.
\newblock {Simple Unbalanced Optimal Transport}.
\newblock {\em {Intern.\ Math.\ Res.\ Not.}}, 2024(10):8839--8855, 2024.
\newblock \href {https://doi.org/10.1093/imrn/rnae020}
  {\path{doi:10.1093/imrn/rnae020}}.

\bibitem{KonLehvRe19}
V.~Konarovskyi, T.~Lehmann, and M.-K. von Renesse.
\newblock Dean-{K}awasaki dynamics: ill-posedness vs.\ triviality.
\newblock {\em Electron. Commun. Probab.}, 24:1--9, 2019.
\newblock \href {https://doi.org/10.1214/19-ECP208}
  {\path{doi:10.1214/19-ECP208}}.

\bibitem{KonvRe18}
V.~V. Konarovskyi and M.-K. von Renesse.
\newblock {Modified Massive Arratia flow and Wasserstein diffusion}.
\newblock {\em {Comm.\ Pure Appl.\ Math.}}, 72(4):764--800, 2019.
\newblock \href {https://doi.org/10.1002/cpa.21758}
  {\path{doi:10.1002/cpa.21758}}.

\bibitem{KonvRe17}
V.~V. Konarovskyi and M.-K. von Renesse.
\newblock {Reversible coalescing-fragmentating Wasserstein dynamics on the real
  line}.
\newblock {\em {J.~Funct.\ Anal.}}, 286(8):110342, April 2024.
\newblock \href {https://doi.org/10.1016/j.jfa.2024.110342}
  {\path{doi:10.1016/j.jfa.2024.110342}}.

\bibitem{KonLytVer15}
{\relax Yu}.~G. Kondratiev, E.~W. Lytvynov, and A.~M. Vershik.
\newblock {Laplace operators on the cone of Radon measures}.
\newblock {\em {J.\ Funct.\ Anal.}}, 269(9):2947--2976, 2015.
\newblock \href {https://doi.org/10.1016/j.jfa.2015.06.007}
  {\path{doi:10.1016/j.jfa.2015.06.007}}.

\bibitem{KonMonVor16}
S.~Kondratyev, L.~Monsaingeon, and D.~Vorotnikov.
\newblock {A new optimal transport distance on the space of finite Radon
  measures}.
\newblock {\em {Adv.\ Differential Equations}}, 21(11/12):1117--1164, November
  2016.
\newblock \href {https://doi.org/10.57262/ade/1476369298}
  {\path{doi:10.57262/ade/1476369298}}.

\bibitem{LasPen17}
G.~Last and M.~Penrose.
\newblock {\em Lectures on the {P}oisson process}, volume~7 of {\em Institute
  of Mathematical Statistics Textbooks}.
\newblock Cambridge University Press, Cambridge, 2018.
\newblock URL: \url{https://www.cambridge.org/9781107088016}.

\bibitem{LieMieSav17}
M.~Liero, A.~Mielke, and G.~Savar{\'{e}}.
\newblock {Optimal Entropy-Transport problems and a new Hellinger--Kantorovich
  distance between positive measures}.
\newblock {\em {Invent.\ Math.}}, 211(3):969--1117, dec 2018.
\newblock \href {https://doi.org/10.1007/s00222-017-0759-8}
  {\path{doi:10.1007/s00222-017-0759-8}}.

\bibitem{MaRoe92}
Z.~M. Ma and M.~R\"ockner.
\newblock {\em Introduction to the theory of (nonsymmetric) {D}irichlet forms}.
\newblock Universitext. Springer-Verlag, Berlin, 1992.
\newblock \href {https://doi.org/10.1007/978-3-642-77739-4}
  {\path{doi:10.1007/978-3-642-77739-4}}.

\bibitem{Maj92}
S.~Majumdar.
\newblock {On topological support of Dirichlet prior}.
\newblock {\em {Statist.\ Probab.\ Lett.}}, 15(5):385--388, 1992.
\newblock \href {https://doi.org/10.1016/0167-7152(92)90171-Z}
  {\path{doi:10.1016/0167-7152(92)90171-Z}}.

\bibitem{Mod15}
K.~Modin.
\newblock {Generalized Hunter--Saxton equations, optimal information transport,
  and factorization of diffeomorphisms}.
\newblock {\em {J.\ Geom.\ Anal.}}, 25(2):1306--1334, 2015.
\newblock \href {https://doi.org/10.1007/s12220-014-9469-2}
  {\path{doi:10.1007/s12220-014-9469-2}}.

\bibitem{NatVia19}
A.~Natale and F.-X. Vialard.
\newblock {Embedding Camassa--Holm equations in incompressible Euler}.
\newblock {\em {J.\ Geom.\ Mech.}}, 11(2):205--223, 2019.
\newblock \href {https://doi.org/10.3934/jgm.2019011}
  {\path{doi:10.3934/jgm.2019011}}.

\bibitem{Per02}
E.~Perkins.
\newblock {Dawson--Watanabe Superprocesses and Measure-Valued Diffusions}.
\newblock In P.~Bernard, editor, {\em {Lectures on Probability Theory and
  Statistics: {\'E}cole d'{\'E}t{\'{e}} de Probabilit{\'{e}}s de Saint-Flour
  XXIX -- 1999}}, volume 1781 of {\em Lecture Notes in Math.}, pages 125--324.
  Springer Berlin Heidelberg, 2002.
\newblock \href {https://doi.org/10.1007/b93152} {\path{doi:10.1007/b93152}}.

\bibitem{ReeSim80b}
M.~C. Reed and B.~Simon.
\newblock {\em {Methods of Modern Mathematical Physics II -- Fourier Analysis,
  Self-Adjointness}}.
\newblock Academic Press, New York, London, 1975.

\bibitem{Sav22}
G.~Savar\'e.
\newblock Sobolev spaces in extended metric-measure spaces.
\newblock In {\em New trends on analysis and geometry in metric spaces}, volume
  2296 of {\em Lecture Notes in Math.}, pages 117--276. Springer, Cham, 2022.
\newblock URL: \url{https://doi.org/10.1007/978-3-030-84141-6_4}, \href
  {https://doi.org/10.1007/978-3-030-84141-6\_4}
  {\path{doi:10.1007/978-3-030-84141-6\_4}}.

\bibitem{SavSod22}
G.~Savar{\'e} and G.~E. Sodini.
\newblock A simple relaxation approach to duality for optimal transport
  problems in completely regular spaces.
\newblock {\em J. Convex Anal.}, 29(1):1--12, 2022.

\bibitem{SavSod24}
G.~Savar{\'e} and G.~E. Sodini.
\newblock A relaxation viewpoint to unbalanced optimal transport: duality,
  optimality and {M}onge formulation.
\newblock {\em J. Math. Pures Appl. (9)}, 188:114--178, 2024.
\newblock \href {https://doi.org/10.1016/j.matpur.2024.05.009}
  {\path{doi:10.1016/j.matpur.2024.05.009}}.

\bibitem{Set94}
J.~Sethuraman.
\newblock {A constructive definition of Dirichlet priors}.
\newblock {\em {Stat.\ Sinica}}, 4(2):639--650, 1994.

\bibitem{Sod23}
G.~E. Sodini.
\newblock The general class of {W}asserstein {S}obolev spaces: density of
  cylinder functions, reflexivity, uniform convexity and {C}larkson's
  inequalities.
\newblock {\em Calc. Var. Partial Differential Equations}, 62(7):Paper No. 212,
  2023.
\newblock \href {https://doi.org/10.1007/s00526-023-02543-1}
  {\path{doi:10.1007/s00526-023-02543-1}}.

\bibitem{tElRobSikZhu06}
A.~F.~M. ter Elst, D.~W. Robinson, A.~Sikora, and Y.~Zhu.
\newblock {Dirichlet Forms and Degenerate Elliptic Operators}.
\newblock In E.~Koelink, J.~van Neerven, B.~de~Pagter, G.~H. Sweers, A.~Luger,
  and H.~Woracek, editors, {\em {Partial Differential Equations and Functional
  Analysis: The Philippe Cl{\'e}ment Festschrift}}, volume 168 of {\em Oper.
  Theory Adv. Appl.}, pages 73--95. {Birkh{\"a}user}, 2006.

\bibitem{TsiVerYor01}
N.~Tsilevich, A.~Vershik, and M.~Yor.
\newblock An infinite-dimensional analogue of the {L}ebesgue measure and
  distinguished properties of the gamma process.
\newblock {\em J. Funct. Anal.}, 185(1):274--296, 2001.
\newblock \href {https://doi.org/10.1006/jfan.2001.3767}
  {\path{doi:10.1006/jfan.2001.3767}}.

\bibitem{Ver07}
A.~M. Vershik.
\newblock {Does there exist the Lebesgue measure in the infinite-dimensional
  space?}
\newblock {\em {Proc.\ Steklov Inst.\ Math.}}, 259(1):248--272, 2007.
\newblock \href {https://doi.org/10.1134/S0081543807040153}
  {\path{doi:10.1134/S0081543807040153}}.

\bibitem{Ver08b}
A.~M. Vershik.
\newblock {Invariant measures for the continual Cartan subgroup}.
\newblock {\em {J.\ Funct.\ Anal.}}, 255(9):2661--2682, November 2008.
\newblock \href {https://doi.org/10.1016/j.jfa.2008.06.015}
  {\path{doi:10.1016/j.jfa.2008.06.015}}.

\end{thebibliography}
\end{document}